\documentclass{article}

\usepackage{CJK,CJKnumb,CJKulem,times,dsfont,ifthen,color}
\usepackage{makeidx,fontenc,bm,psfrag,listings,curves,extarrows}
\usepackage[utf8]{inputenc}
\usepackage[english]{babel}
\usepackage{multicol,graphicx,color}
\usepackage{pslatex}
\usepackage{authblk}
\usepackage{amsthm}
\usepackage{cite}
\usepackage{amsmath}
\usepackage{amssymb}
\usepackage{latexsym}
\usepackage{lscape}
\usepackage{epsfig}
\usepackage{amsfonts}
\usepackage{mathrsfs,bbm}
\usepackage[
hmarginratio={1:1},     % equal left and right margins
vmarginratio={1:1},     % equal top and bottom margins=
textwidth=15cm,        % new text width
textheight=21cm,
heightrounded,          % always useful
]{geometry}

\usepackage{tikz}

\usepackage[%backref=page,
linktocpage=true,colorlinks,citecolor=magenta,linkcolor=blue,urlcolor=magenta]{hyperref}
\makeatletter

\usepackage[showonlyrefs]{mathtools}  %% cites only the labels which are quoted
\mathtoolsset{showonlyrefs=true}

\newtheorem{theorem}{Theorem}[section]
\newtheorem{corollary}[theorem]{Corollary}

\newtheorem{lemma}[theorem]{Lemma}
\newtheorem{proposition}[theorem]{Proposition}
\newtheorem{remark}[theorem]{Remark}

\theoremstyle{definition} \theoremstyle{remark}
\numberwithin{equation}{section}

\newcommand{\R}{\mathbb{R}}
\newcommand{\la}{\lambda}

\begin{document}
\title{{\bf On the number of positive radial solutions to nonlinear Schr\"odinger equations in $\mathbb{R}^3$} 	
}

	\author{{\bf Linjie Song}\footnote{songlinjie18@mails.ucas.edu.cn, linjie.song@univ-fcomte.fr} }

	\affil{{\small Universit\'e Marie et Louis Pasteur, CNRS, LmB (UMR 6623), Besan\c{c}on F-25000, France}}
	
	\author{{\bf Wenming Zou}\footnote{zou-wm@mail.tsinghua.edu.cn} }
	
	\affil{{\small Department of Mathematical Sciences, Tsinghua University, Beijing 100084, China}}

	\date{}	
	\maketitle
	
	\begin{abstract}

            We study the uniqueness, multiplicity, nondegeneracy and Morse indices of positive radial solutions to the stationary nonlinear Schr\"odinger equation
            \[
             -\Delta u+\lambda u=\sum_{i=1}^n b_i|u|^{p_i-2}u \quad\text{in }\mathbb R^3,\qquad u\in H^1(\mathbb R^3),
            \]
            where $\lambda>0$, $n\ge2$, $b_i>0$ and $2<p_1<\cdots<p_n\le6$. We globally parametrize positive radial solutions by their central value, establish real analyticity of the corresponding frequency function, and classify their radial Morse indices and nullities. For $p_1\ge4$, we prove uniqueness and nondegeneracy whenever positive solutions exist. In fact, we establish a uniqueness criterion applying to general nonlinearities, rather than merely to finite sums of powers. For the cubic-quintic nonlinearity with $n = 2$, $p_1 = 4$ and $p_2 = 6$, we give an explicit threshold of $\la$, below which the positive radial solution is unique and nondegenerate with Morse index one, while at or above which no positive radial solution exists. In the Sobolev critical case $p_n=6$ with $p_{n-1}\le4$, excluding the cubic-quintic case, we establish multiplicity, nonexistence and uniform small-frequency classification. We further investigate subcritical double-power nonlinearities. In particular, we characterize the uniqueness and multiplicity regions by a strictly increasing, locally bi-Lipschitz threshold function. Moreover, near the critical exponent pair $(4,6)$, the threshold is real analytic, and the frequency function on the threshold has a unique stationary point with vanishing second derivative and positive third derivative. For $q<4$ sufficiently close to $4$ and $p<6$ above this threshold function, we determine the exact number, nondegeneracy and Morse indices of the positive solutions at every frequency. The proof relies on the global parametrization by the central value that remains regular even at radially degenerate solutions. Combined with the spectral classification of the solution curve and uniform differentiable asymptotic expansions, this parametrization provides a framework for studying uniqueness, multiplicity, nondegeneracy and their dependence on the nonlinear exponents.

		\vskip0.1in
		{\small \noindent \text{\bf Keywords:} Uniqueness and Multiplicity; Positive solutions; Morse index; Nondegeneracy; Nonlinear Schr\"odinger equations
		\vskip0.1in
		\noindent\text{\bf Mathematics Subject Classification:} 35A02, 35J61, 35B09
		}
		
	\end{abstract}

\clearpage
\tableofcontents
\clearpage

	\section{Introduction}

We study positive solutions of the stationary nonlinear
Schr\"odinger equation
\begin{equation}\label{eq:p}
 -\Delta u+\lambda u
 =\sum_{i=1}^n b_i|u|^{p_i-2}u
 \quad\text{in }\R^3,\qquad
 u>0,\quad u\in H^1(\R^3),
\end{equation}
where
\[
 n\ge2,\qquad 2<p_1<\cdots<p_n\le6,\qquad
 b_i>0,\qquad \lambda>0.
\]
We distinguish the subcritical case $p_n<6$ from the
Sobolev critical case $p_n=6$.

Equation~\eqref{eq:p} describes the positive standing-wave
profiles of the focusing nonlinear Schr\"odinger equation
\[
 \mathrm i\partial_t\Psi+\Delta\Psi
 +\sum_{i=1}^n b_i|\Psi|^{p_i-2}\Psi=0
 \quad\text{in }\R\times\R^3,
\]
through the ansatz $\Psi(t,x)=e^{\mathrm i\lambda t}u(x)$. For the evolution equation with combined power-type
nonlinearities, we refer to Tao, Visan and Zhang~\cite{TVZ2007}
for the Cauchy problem and the long-time behavior of solutions.

The associated action functional is
\[
 S_\lambda(u)=\frac12\int_{\R^3}
 (|\nabla u|^2+\lambda u^2)\,\mathrm dx
 -\sum_{i=1}^n\frac{b_i}{p_i}
       \int_{\R^3}|u|^{p_i}\,\mathrm dx.
\]
While ground states minimize $S_\lambda$ among its
nontrivial critical points, our purpose is to describe
the entire set of positive solutions of~\eqref{eq:p},
including their uniqueness, multiplicity, nondegeneracy and Morse
indices.

\subsection{Background and notation}

In the subcritical case, existence follows from the
classical scalar field theory of Berestycki and
Lions~\cite{BL1983}. For a pure-power nonlinearity,
the uniqueness theorem of Kwong~\cite{Kwong1989},
together with scaling, determines the positive solution
up to translations:
\[
 u_\lambda(x)
 =\lambda^{1/(j-2)}Q_j(\sqrt\lambda x),
 \qquad 2<j<6,
\]
where $Q_j$ is the unique positive radial $H^1(\R^3)$
solution of $-\Delta Q_j+Q_j=Q_j^{j-1}$.
For a sum of distinct powers, however, scaling does
not remove the frequency without changing the
nonlinear coefficients.

The radial shooting approach to uniqueness for general
scalar field equations was developed by McLeod and
Serrin~\cite{MS1987} and McLeod~\cite{McL1993};
see also~\cite{PS1983,PS1986,CL1991,CEF1998,PS1998,LRN2020} for related uniqueness and nondegeneracy
results in the whole space, and
\cite{SW1984,NN1985,ET1997a,ET1997b,Korman1998,
OS1999} for uniqueness and exact multiplicity
results for radial Dirichlet problems on balls and annuli. The shooting method also applies to the uniqueness
of radial bound states with a prescribed number of
zeros, as demonstrated recently by Tang~\cite{Tang2026}
for the subcritical pure-power nonlinearity.
An influential uniqueness criterion due to
Serrin and Tang~\cite{ST2000} requires that
$tf'(t)/f(t)$ be nonincreasing on the interval where
$f$ is positive. For
$f(t)=t^{q-1}+t^{p-1}-\lambda t$, with
$2<q<p$ and $\lambda>0$, this quotient approaches
$p-1$ from below as $t\to\infty$, and hence the
aforementioned monotonicity condition fails.
For double-power nonlinearities with competing signs,
Lewin and Rota Nodari~\cite{LRN2020} obtained uniqueness,
nondegeneracy and asymptotic properties of the positive
radial solution. The distinction in the signs of the
two powers is essential, since the present problem
allows multiple positive solutions.

For subcritical double-power nonlinearities in dimension
three, D\'avila, del Pino and Guerra~\cite{DDG2013}
established nonuniqueness of positive solutions of
\[
 -\Delta v+v=v^{p-1}+\mu v^{q-1}.
\]
More precisely, for $2<q<4$, this equation has at least
three positive radial solutions if $\mu$ is sufficiently
large and fixed, and $p<6$ is sufficiently close to $6$.
Song and Zou~\cite{SZ2026} established uniqueness
throughout the subcritical double-power range in
dimensions $N\ge5$, and under additional restrictions
on the exponents in lower dimensions. In dimension
three, the coexistence of uniqueness and multiplicity
raises the question of characterizing the transition
between these regimes in the exponent plane.

The Sobolev critical case presents an additional
difficulty. In dimension three, the Aubin--Talenti
profile~\cite{Aubin1976,Talenti1976}
\[
 W(r)=\left(1+\frac{r^2}{3}\right)^{-1/2},
 \qquad -\Delta W=W^5,
\]
belongs to $D^{1,2}(\R^3)$ but not to $L^2(\R^3)$.
Consequently, convergence of the rescaled solutions
to this profile in the concentration regime is
insufficient to determine the asymptotic behavior
of the frequency.

The existence and nonexistence of ground states for
subcritical perturbations of the Sobolev critical
Schr\"odinger equation were investigated by Akahori,
Ibrahim, Kikuchi and Nawa~\cite{AIKN2012,AIKN2022}.
In particular, for dimension three and lower-power
nonlinearities of at most cubic order, the latter work
establishes a threshold for the existence of ground
states. For the critical double-power problem with
$2<q<4$, Wei and Wu~\cite{WW2023} proved the existence
of two positive radial solutions when the coefficient
of the lower-power term is sufficiently large after
normalization of the frequency, or equivalently,
when the frequency is sufficiently small for fixed
positive coefficients.

The uniqueness and nondegeneracy of critical ground
states at sufficiently large frequencies in dimensions
$N\ge5$ were established in~\cite{AIIKN2019}, while
their nondegeneracy and linear instability were
investigated in~\cite{AIK2020}. In dimensions three
and four, the slow decay of the critical limiting
profile requires a more delicate analysis. Under
appropriate assumptions, Akahori and
Murata~\cite{AM2022,AM2023} established uniqueness
and nondegeneracy in the high-frequency regime.
We also refer to Coles and Gustafson~\cite{CG2020}
for a perturbative construction of solitary waves
and to Ma and Moroz~\cite{MM2023} for the asymptotic
profiles of critical ground states.

For Schr\"odinger equations involving finite sums
of positive powers with Sobolev critical growth,
Liu, Liu, Song and Zou~\cite{LLSZ2026} established
uniqueness and nondegeneracy in dimensions $N\ge5$
and investigated prescribed-mass solutions.
The three-dimensional problem exhibits a substantially
different solution structure, characterized by the
possible occurrence of multiple positive solutions
and turning points of the frequency function.

For the three-dimensional critical
double-power problem, Akahori, Ibrahim, Kikuchi,
Shibata and Wei~\cite{AIKSW2025}
established the existence of exactly two positive
solutions, up to translations, at sufficiently small
frequencies, and investigated their nondegeneracy
and Morse indices. In particular, the Morse index
of the large-amplitude solution was determined for
$10/3<q<4$ in our notation.

In contrast to studies restricted to ground states
or particular parameter regimes, the present work
aims to characterize the global structure of the
entire set of positive radial solutions for finite
sums of powers. To this end, we construct a global
parametrization by the central value that remains
regular even at radially degenerate solutions.
Combined with the spectral classification of the
solution curve and uniform differentiable asymptotic
expansions, this parametrization provides a framework
for studying uniqueness, multiplicity, nondegeneracy
and their dependence on the nonlinear exponents.

For equation~\eqref{eq:p}, we write
\[
 g(t)=\sum_{i=1}^n b_i|t|^{p_i-2}t.
\]
By the Brezis--Kato estimate~\cite{BK1979} and elliptic
regularity, positive $H^1$ solutions of~\eqref{eq:p}
are classical and vanish at infinity. By~\cite{GNN1981},
they are radially symmetric about some point and strictly
decreasing in the radial variable. Hereafter, positive
radial solutions are centered at the origin, and
$n_0(\lambda)$ defined in Theorem~\ref{th:graph} below gives their number for fixed exponents and coefficients.

Let
\[
 L= L_u :=-\Delta+\lambda-g'(u)
\]
be the linearized operator at a positive solution $u$.
We denote its Morse index and radial Morse index
by $m(u)$ and $m_{\rm rad}(u)$, respectively, and its
radial nullity by
\[
 \nu(u)=\dim\ker_{H^1_{\rm rad}(\R^3)}L.
\]
We call $u$ nondegenerate if
\[
 \ker_{H^1(\R^3)}L
 =\operatorname{span}\{\partial_{x_i}u:1\le i\le3\}.
\]
Since $-u'$ is a positive null eigenfunction of the
angular momentum one operator, that operator is nonnegative
and has a simple radial kernel. For angular momenta
$l\ge2$, the centrifugal potential is strictly larger
than that for $l=1$, so the corresponding quadratic
forms are strictly positive on nonzero functions.
Consequently, the spherical harmonic decomposition gives
\begin{equation}\label{eq:full-kernel-decomposition}
 m(u)=m_{\rm rad}(u),\qquad
 \ker_{H^1(\R^3)}L
 =
 \ker_{H^1_{\rm rad}(\R^3)}L
 \oplus\operatorname{span}\{\partial_{x_i}u:1\le i\le3\}.
\end{equation}
In particular, nondegeneracy is equivalent to $\nu(u)=0$.

\subsection{Main results}

A key point in our analysis is to parametrize the set
of positive radial solutions by the central value
$a=u(0)$ rather than the frequency $\lambda$.
The following Theorem~\ref{th:graph} establishes a global graph and the
corresponding Morse-index classification for a class of
general nonlinearities in dimension $N\ge3$. Thus the uniqueness, multiplicity, Morse indices and nondegeneracy of
positive solutions reduce to the study of the frequency
function.

\begin{theorem}\label{th:graph}
Let $N\ge3$ and consider the positive radial classical
solutions of
\begin{equation}\label{eqonRNforg}
 \begin{cases}
 -\Delta u+\lambda u=g(u) \qquad \text{in } \R^N,\\
 u\in H^1_{\rm rad}(\R^N)\cap C^2(\R^N),
 \end{cases}
\end{equation}
where $\la > 0$. Assume that $g$ satisfies \eqref{eq:basic_pohoz_condition}
and the following condition:
\begin{itemize}
 \item[$(g_1)$]
 $g\in C^1(\R)$ is odd, $g(0)=g'(0)=0$, and
 \[
  tg(t)>2G(t)\qquad\text{for all }t>0,
  \qquad G(t)=\int_0^t g(s)\,ds.
 \]
\end{itemize}
Set
\[
 h(t)=\frac{g(t)}{t},\qquad B(t)=th'(t),
 \qquad t>0,
\]
and suppose additionally:
\begin{itemize}
 \item[$(h_1)$]
 $h'(t)>0$ for all $t>0$, and the function
 \[
  t\mapsto\frac{4}{N-2}h(t)-B(t)
 \]
 is strictly increasing on $(0,\infty)$;

 \item[$(h_2)$]
 $B\circ h^{-1}$ is convex on $h((0,\infty))$.
\end{itemize}
We further assume that for some $j_-\in(2,2^*)$,
\begin{equation}\label{conditionato0}
 \frac{g(at)}{ah(a)}
 \longrightarrow |t|^{j_--2}t
 \quad\text{in }C^1_{\rm loc}(\R)
 \qquad\text{as }a\downarrow0.
\end{equation}
Then the following assertions hold.
\begin{itemize}
 \item[(i)]
 For every $a>0$, there exists a unique pair
 $(u_a,\lambda_a)$ such that $\lambda_a>0$ and
$u_a$ is a positive radial classical solution
of \eqref{eqonRNforg} at frequency $\lambda_a$
with $u_a(0)=a$.
 The frequency function
 \[
  \ell:(0,\infty)\to(0,\infty),
  \qquad \ell(a)=\lambda_a,
 \]
 is of class $C^1$. If the additional analytic
 assumptions of Proposition~\ref{lem:basic} hold,
 then $\ell$ is real analytic.

 \item[(ii)]
 For every $a>0$, the matching function constructed
 in Proposition~\ref{lem:basic} satisfies
 \[
  \widehat D_\lambda(a,\ell(a))<0.
 \]
 Moreover,
 \[
  m_{\rm rad}(u_a)+\nu(u_a)\le2,
 \]
 and the radial Morse index and nullity of $u_a$
 are characterised by the sign of $\ell'(a)$ as
 follows:
 \[
 \begin{array}{c|ccc}
  \operatorname{sgn}\ell'(a)&+&0&-\\ \hline
  m_{\rm rad}(u_a)&1&1&2\\
  \nu(u_a)&0&1&0
 \end{array}
 \]
 In particular, $u_a$ is radially degenerate if
 and only if $\ell'(a)=0$.

 \item[(iii)]
 As $a\downarrow0$,
 \[
  \ell(a)\sim Q_{j_-}(0)^{2-j_-}h(a).
 \]
 In particular,
 \[
  \lim_{a\downarrow0}\ell(a)=0.
 \]
 Moreover, $\ell'(a)>0$ for all sufficiently small
 $a>0$.
 \item[(iv)]
 Suppose in addition that, for some
 $j_+\in(2,2^*)$,
 \begin{equation}\label{conditionatoinfty}
  \frac{g(at)}{ah(a)}
  \longrightarrow |t|^{j_+-2}t
  \quad\text{in }C^1_{\rm loc}(\R)
  \qquad\text{as }a\to\infty.
 \end{equation}
 Then
 \[
  \ell(a)\sim Q_{j_+}(0)^{2-j_+}h(a)
  \qquad\text{as }a\to\infty.
 \]
 In particular,
 \[
  \lim_{a\to\infty}\ell(a)=\infty.
 \]
 Moreover, $\ell'(a)>0$ for all sufficiently large $a$.
For every $\lambda>0$, let
\[
 n_0(\lambda):=\#\{a>0:\ell(a)=\lambda\}
\]
denote the number of positive radial solutions of
\eqref{eqonRNforg} at frequency $\lambda$.
Then $n_0(\lambda)\ge1$ for every $\lambda>0$,
and $n_0(\lambda)$ is finite and odd whenever
$\lambda$ is a regular value of $\ell$.
For all sufficiently small and sufficiently large $\lambda>0$, we have $n_0(\lambda)=1$.
If the additional analytic assumptions of
Proposition~\ref{lem:basic} hold, then $\ell$
has only finitely many stationary points, and
$n_0(\lambda)$ is finite for every $\lambda>0$.
\end{itemize}
\end{theorem}

In the following we focus on finite sums of powers in dimension three. First of all, with $p_1\ge4$, uniqueness and nondegeneracy
hold at all admissible frequencies. The critical
cubic-quintic case is distinguished by the presence of
a finite upper threshold of the existence interval.

\begin{theorem} \label{thm:uniqueness}
		Let $n \ge 2$ and $b_i > 0$ for each $i = 1,\cdots,n$.
		\begin{itemize}
			\item[(i)] If $4\le p_1<\cdots<p_n<6$, then \eqref{eq:p} admits a unique positive radial solution $u_\la$ for each $\la > 0$. Moreover, $u_\la$ is nondegenerate, has Morse index one, forms a $C^1$ curve in $H^1(\R^3)$ and $\frac{d}{d\la}u_\la(0) > 0$.
			\item[(ii)] If $4\le p_1<\cdots<p_n=6$ and $p_{n-1} > 4$, then \eqref{eq:p} admits a unique positive radial solution $u_\la$ for each $\la > 0$. Moreover, $u_\la$ is nondegenerate, has Morse index one, forms a $C^1$ curve in $H^1(\R^3)$ and $\frac{d}{d\la}u_\la(0) > 0$.
			\item[(iii)] If $n = 2$, $p_1 = 4$ and $p_2 = 6$, setting $\lambda_b=3\pi^2 b_1^2/(64b_2)$, then \eqref{eq:p} admits a unique positive radial solution $u_\la$ for each $0 < \la < \la_b$ and admits no positive radial solution for $\la \ge \la_b$. Moreover, when $0 < \la < \la_b$, $u_\la$ is nondegenerate, has Morse index one, forms a $C^1$ curve in $H^1(\R^3)$ and $\frac{d}{d\la}u_\la(0) > 0$.
		\end{itemize}
	\end{theorem}

      The strict monotonicity of the central value,
\[
 \frac{d}{d\lambda}u_\lambda(0)>0,
\]
is also relevant to the uniqueness of normalized ground
states. Indeed, up to a change in the sign convention
for the frequency parameter, this property is precisely
assumption \textup{(A2)} in \cite{HS2025},
where it is used, together with additional structural
conditions, to establish the strict monotonicity of the
$L^2$-mass along the global solution branch and hence
the uniqueness of normalized ground states.
Theorem~\ref{thm:uniqueness} verifies this abstract
assumption for the nonlinearities considered therein.

The uniqueness criterion underlying
Theorem~\ref{thm:uniqueness} is different from the
classical criteria in~\cite{MS1987,McL1993,ST2000}.
It is based on the construction of a positive
supersolution of a conjugated radial linearized
equation and yields, in addition to uniqueness,
the nondegeneracy and Morse index of every positive
solution. Moreover, the criterion applies to general nonlinearities,
rather than merely to finite sums of powers. More precisely,
in dimension three, under the structural assumptions
of Theorem~\ref{th:graph}, Theorem~\ref{th:free7}
establishes uniqueness and nondegeneracy under the
concavity condition on the function
\[
 x\longmapsto\frac{h(\sqrt{x})}{x},
 \qquad h(t)=\frac{g(t)}{t}.
\]
As verified in Subsection~\ref{secnonpowers},
the admissible class includes nonlinearities of the form
\[
 g(t)=\sum_{i=1}^n b_i|t|^{p_i-2}t
       \prod_{j=1}^{m_i}
       (1+c_{ij}|t|^{\sigma_{ij}})^{\gamma_{ij}},
\]
where
\begin{equation} \label{conditionnonpower}
 \begin{gathered}
 b_i,c_{ij},\gamma_{ij}>0,\qquad
 0<\sigma_{ij}\le2,\qquad p_i\ge4,\\
 p_i+\sum_{j=1}^{m_i}\sigma_{ij}\gamma_{ij}\le6,
 \qquad \min_{1\le i\le n}p_i<6.
 \end{gathered}
\end{equation}
In particular, the criterion applies to nonlinearities
which cannot be expressed as finite sums of powers,
such as
\[
 g(t)=t^3(1+t^2)^{1/2},\qquad
 g(t)=t^3(1+|t|)^{1/2}(1+t^2)^{1/4}.
\]
For all these nonlinearities, every positive solution in the existence frequencies
is unique up to translations, nondegenerate and has
Morse index one. If, in addition, the growth at infinity
is strictly subcritical, namely,
\[
 \max_{1\le i\le n}
 \left(p_i+\sum_{j=1}^{m_i}\sigma_{ij}\gamma_{ij}\right)<6,
\]
the positive radial solution exists
for every $\lambda>0$. Further examples of nonlinearities satisfying the hypotheses of Theorem~\ref{th:free7} include
\[
    g(t)=t^3\bigl(8+\ln(1+t^2)\bigr)+|t|^3t
\]
and
\[
    g(t)=
    \frac{|t|^{\beta-2}t-|t|^{\alpha-2}t}{\ln|t|},
    \qquad 4\leq\alpha<\beta<6,
\]
where the latter is extended continuously at $t=0$ and $t=\pm1$.
The verification is left to the reader.

\vskip0.1in
In contrast to the uniqueness results in
Theorem~\ref{thm:uniqueness}, multiplicity arises
in the critical case when $p_{n-1}\le4$, except
for the cubic-quintic nonlinearity.
Indeed, if $p_{n-1}<4$, then
$\ell(a)\to0$ as $a\to\infty$.
If $p_{n-1}=4$ and $n\ge3$, then
\[
 \ell(a)\to\lambda_b
 :=\frac{3\pi^2b_{n-1}^2}{64b_n}
 \quad\text{as }a\to\infty,
\]
with $\ell(a)>\lambda_b$ for all sufficiently large $a$.
In both cases, the frequency function attains its
global maximum at a finite central value.
The following theorem establishes multiplicity,
nonexistence and the corresponding spectral properties
in these regimes.
In particular, the exact multiplicity at sufficiently
small frequencies holds uniformly with respect to the
exponents. We also establish generic nondegeneracy in the stated
frequency intervals with respect to the coefficient
of the critical term.

\begin{theorem}\label{thm:nonuniqueness}
        Let $n\ge2$, $b_i>0$ for $i=1,\ldots,n$, and $2<p_1<\cdots<p_n=6$.
        \begin{itemize}
            \item[(i)] If $p_{n-1}<4$, there exists $\lambda_1>0$, depending on the exponents $p_i$ and the coefficients $b_i$, such that the following assertions hold.
          \begin{itemize}
              \item For $0<\lambda<\lambda_1$, \eqref{eq:p} admits at least two positive radial solutions. Except possibly for finitely many frequencies in $(0,\lambda_1)$, there exist two nondegenerate solutions with Morse indices one and two, respectively.
              \item For $\lambda=\lambda_1$, \eqref{eq:p} admits at least one positive radial solution, and every such solution is degenerate and has Morse index one.
			  \item For $\lambda>\lambda_1$, \eqref{eq:p} admits no positive radial solution.
		  \end{itemize}
		  Moreover, there exists $\lambda_0\in(0,\lambda_1)$, depending only on $n$ and the coefficients $b_i$ but independent of the exponents $p_i$, such that, for every $0<\lambda<\lambda_0$, \eqref{eq:p} admits exactly two positive radial solutions. Both solutions are nondegenerate, with Morse indices one and two, respectively.
		    \item[(ii)] If $p_{n-1}=4$ and $n\ge3$, set $\lambda_b= 3\pi^2b_{n-1}^2/(64b_n)$.
			Then there exists $\lambda_1>\lambda_b$, depending on the exponents $p_i$ and the coefficients $b_i$, such that the following assertions hold.
		  \begin{itemize}
			\item For $0<\lambda\le\lambda_b$, \eqref{eq:p} admits at least one positive radial solution. Except possibly for finitely many frequencies in $(0,\lambda_b]$, there exists a nondegenerate solution with Morse index one.
			\item For $\lambda_b<\lambda<\lambda_1$, \eqref{eq:p} admits at least two positive radial solutions. Except possibly for finitely many frequencies in $(\lambda_b,\lambda_1)$, there exist two nondegenerate solutions with Morse indices one and two, respectively.
			\item For $\lambda=\lambda_1$, \eqref{eq:p} admits at least one positive radial solution, and every such solution is degenerate and has Morse index one.
			\item For $\lambda>\lambda_1$, \eqref{eq:p} admits no positive radial solution.
		\end{itemize}
		Moreover, there exists $\lambda_0\in(0,\lambda_b]$, depending only on $n$ and the coefficients $b_i$ but independent of the exponents $p_i$, such that, for every $0<\lambda<\lambda_0$, \eqref{eq:p} admits a unique positive radial solution, which is nondegenerate and has Morse index one.
	  \end{itemize}
	  Furthermore, if $n\ge3$, then, for fixed exponents $p_1,\ldots,p_n$ and fixed coefficients $b_1,\ldots,b_{n-1}>0$, there exists an at most countable set $\mathcal B\subset(0,\infty)$ such that, whenever $b_n\notin\mathcal B$, the exceptional sets of frequencies in the nondegeneracy assertions of (i) and (ii) are empty.
    \end{theorem}

\begin{remark}
For the critical double-power problem
\[
 -\Delta u+\lambda u=u^{q-1}+u^5
 \quad\text{in }\R^3,\qquad 2<q<4,
\]
the existence of two distinct positive solutions for
sufficiently small frequencies was established in
\cite{WW2023}. The exact multiplicity and radial
nondegeneracy were subsequently obtained in
\cite[Theorems~2.1 and~2.5]{AIKSW2025}, where the
large-amplitude solution was also shown to have Morse
index two for $10/3<q<4$.

Theorem~\ref{thm:nonuniqueness} extends the small-frequency
classification to finite sums of powers, with a frequency
interval uniform with respect to the exponents for fixed
coefficients. Moreover, the large-amplitude solution
is shown to have Morse index two throughout the
subquartic range.

The main ingredient of our approach is the global
parametrization of positive radial solutions by their
central values in Theorem~\ref{th:graph}, which
characterises the radial Morse index and nullity in
terms of the sign of the derivative of the frequency
function. This framework further allows us to
distinguish the subquartic and borderline cases,
derive global multiplicity results, and establish
generic transversality with respect to the coefficient
of the Sobolev-critical power.
\end{remark}

We next consider double-power nonlinearities.
For $2<q<p\le6$, positive coefficients $b_1,b_2$
can be normalized by the transformation
\[
 u(x)=A v(Bx),\qquad
 A=\left(\frac{b_1}{b_2}\right)^{1/(p-q)},
 \qquad B^2=b_1A^{q-2},
\]
with the frequency transformed to $\lambda/B^2$.
It therefore suffices to consider
\begin{equation}\label{eq:doublepower}
 -\Delta u+\lambda u=|u|^{q-2}u+|u|^{p-2}u
 \quad\text{in }\R^3,\qquad
 u>0,\quad u\in H^1(\R^3),\qquad 2<q<p\le6.
\end{equation}
We write $\ell(a;q,p)$ for the corresponding frequency
function. The rescaling
$u(x)=\lambda^{1/(p-2)}v(\sqrt\lambda x)$ transforms
\eqref{eq:doublepower} into
\[
 -\Delta v+v=v^{p-1}
       +\lambda^{-(p-q)/(p-2)}v^{q-1},
\]
relating the frequency parameter to the coefficient
of the lower power in~\cite{DDG2013}.

For $p=6$ and $q<4$ sufficiently close to $4$, the
frequency function has precisely one stationary point,
which is a nondegenerate maximum. This strengthens
Theorem~\ref{thm:nonuniqueness} to an exact multiplicity
result.

\begin{theorem} \label{thm:doublecritical}
		There exists $\delta > 0$ such that when $4-\delta < q < 4$ and $p=6$, there exists $\la_1 = \la_1(q) > 0$ such that
		\begin{itemize}
			\item for $0 < \la < \la_1$, \eqref{eq:doublepower} admits exactly two positive radial solutions, which are nondegenerate and have Morse indices one and two, respectively;
			\item for $\la = \la_1$, \eqref{eq:doublepower} admits a unique positive radial solution, which is degenerate and has Morse index one;
			\item for $\la > \la_1$, \eqref{eq:doublepower} admits no positive radial solution.
		\end{itemize}
	\end{theorem}

The proof also yields the asymptotics
\[
 a_*(q)^2\sim
 \frac{24}{4-q}\ln\frac1{4-q},
 \qquad
 \lambda_b-\lambda_1(q)\sim
 \lambda_b(4-q)\ln\frac1{4-q}
 \qquad\text{as }q\uparrow4,
\]
where $a_*(q)$ is the maximizing central value and
$\lambda_b=3\pi^2/64$.

In the subcritical exponent plane
\[
 \mathcal Q=\{(q,p):2<q<p<6\},
\]
we define the multiplicity region by
\[
 \mathcal M=\{(q,p)\in\mathcal Q:
                 n_0(\lambda)>1
                 \text{ for some }\lambda>0\}.
\]
Our next result characterizes the relative boundary of
$\mathcal M$ in $\mathcal Q$ as the graph of a strictly
increasing, locally bi-Lipschitz function $p_c$, and
determines its asymptotic behavior as $q\uparrow4$.
In the theorem below, the region above the curve
$\mathcal C$ consists of the points $(q,p)\in\mathcal Q$
with $2<q<4$ and $p>p_c(q)$; the region below it
consists of those with $2<q<4$ and $p<p_c(q)$,
together with those satisfying $q\ge4$.

\begin{theorem} \label{thm:double}
		There is a strictly increasing, locally bi-Lipschitz function $p_c: (2,4) \to (p_0,6)$ with
		\[
		\lim_{q \uparrow 4}p_c(q) = 6, \qquad p_0 :=  \lim_{q \downarrow 2}p_c(q) \ge 4,
		\]
		such that for $(q,p) \in \mathcal Q$,
		\begin{itemize}
			\item[(i)] \eqref{eq:doublepower} admits a unique positive radial solution for each $\la > 0$ if and only if $(q,p)$ is at or below the curve $\mathcal C = \{(q,p) \in \mathcal Q: p = p_c(q)\}$; moreover, when $(q,p)$ is below $\mathcal C$, the solution is nondegenerate and has Morse index one for every $\la > 0$ while when $(q,p)$ is at $\mathcal C$, the solution is degenerate and has Morse index one for at least one $\la > 0$;
			\item[(ii)] if $(q,p)$ is above $\mathcal C$, there exists an open interval of frequencies such that \eqref{eq:doublepower} admits at least three positive radial solutions for $\la$ in this interval, including three nondegenerate ones $u_{\la}^{\rm high}$, $u_{\la}^{\rm mid}$ and $u_{\la}^{\rm low}$ with $u_{\la}^{\rm high}(0) > u_{\la}^{\rm mid}(0) > u_{\la}^{\rm low}(0)$, the Morse indices of both $u_{\la}^{\rm high}$ and $u_{\la}^{\rm low}$ are one while the Morse index of $u_{\la}^{\rm mid}$ is two.
		\end{itemize}
		As $q \uparrow 4$ we further have
		\begin{equation}
			6 - p_c(q) \sim \frac{(4-q)^2}{16 \ln (1/(4-q))}.
		\end{equation}
	\end{theorem}

\begin{figure}[htbp]
 \centering
 \begin{tikzpicture}[x=2.25cm,y=1.75cm,>=stealth,
                     font=\small]

  % Uniqueness region
  \fill[blue!9]
   (2,2)--(2,4.4)
   .. controls (2.65,4.65) and (3.35,6) .. (4,6)
   --(6,6)--cycle;

  % Multiplicity region
  \fill[orange!22]
   (2,4.4)
   .. controls (2.65,4.65) and (3.35,6) .. (4,6)
   --(2,6)--cycle;

  % Boundary of the exponent domain
  \draw[dashed,gray] (2,6)--(6,6);
  \draw[dashed,gray] (2,2)--(6,6);

  % Coordinate axes
  \draw[->,thick] (2,2)--(6.35,2)
   node[right] {$q$};
  \draw[->,thick] (2,2)--(2,6.35)
   node[above] {$p$};

  % Horizontal axis ticks
  \foreach \x in {2,4,6}{
   \draw (\x,2)--(\x,1.94)
    node[below] {$\x$};
  }

  % Vertical axis ticks
  \foreach \y in {2,4,6}{
   \draw (2,\y)--(1.94,\y)
    node[left] {$\y$};
  }

  % Threshold curve
  \draw[red!75!black,very thick]
   (2,4.4)
   .. controls (2.65,4.65) and (3.35,6) .. (4,6);

  % Endpoint p_0
  \draw (2,4.4)--(1.94,4.4)
   node[left] {$p_0$};

  % Open endpoints of the threshold curve
  \draw[red!75!black,thick,fill=white]
   (2,4.4) circle[radius=1.6pt];
  \draw[red!75!black,thick,fill=white]
   (4,6) circle[radius=1.6pt];

  % Critical exponent pair
  \node[above right] at (4,6) {$(4,6)$};

  % Region labels
  \node[align=center] at (2.53,5.55)
   {\textbf{Multiplicity}\\[2pt] $\mathcal M$};

  \node[align=center] at (3.65,4.65)
   {\textbf{Uniqueness}};

  % Threshold label
  \node[red!75!black,below right] at (3.15,5.56)
   {$\mathcal C:\ p=p_c(q)$};

  % Diagonal
  \node[rotate=38,below right] at (4.65,4.65)
   {$p=q$};

 \end{tikzpicture}
 \caption{Schematic representation of the uniqueness and
 multiplicity regions in the subcritical exponent plane
 $\mathcal Q=\{(q,p):2<q<p<6\}$.
 Below $\mathcal C$, the positive radial solution is
 unique and nondegenerate for every $\lambda>0$.
 On $\mathcal C$, uniqueness persists, but degeneracy
 occurs at least at one frequency.
 Above $\mathcal C$, there are at least three positive
 radial solutions for an open interval of frequencies.
 The threshold curve satisfies
 $\lim_{q\downarrow2}p_c(q)=p_0\ge4$ and
 $\lim_{q\uparrow4}p_c(q)=6$.
 The indicated location of $p_0$ and the shape of the
 threshold curve are schematic, not numerical estimates.}
 \label{fig:exponent-plane}
\end{figure}
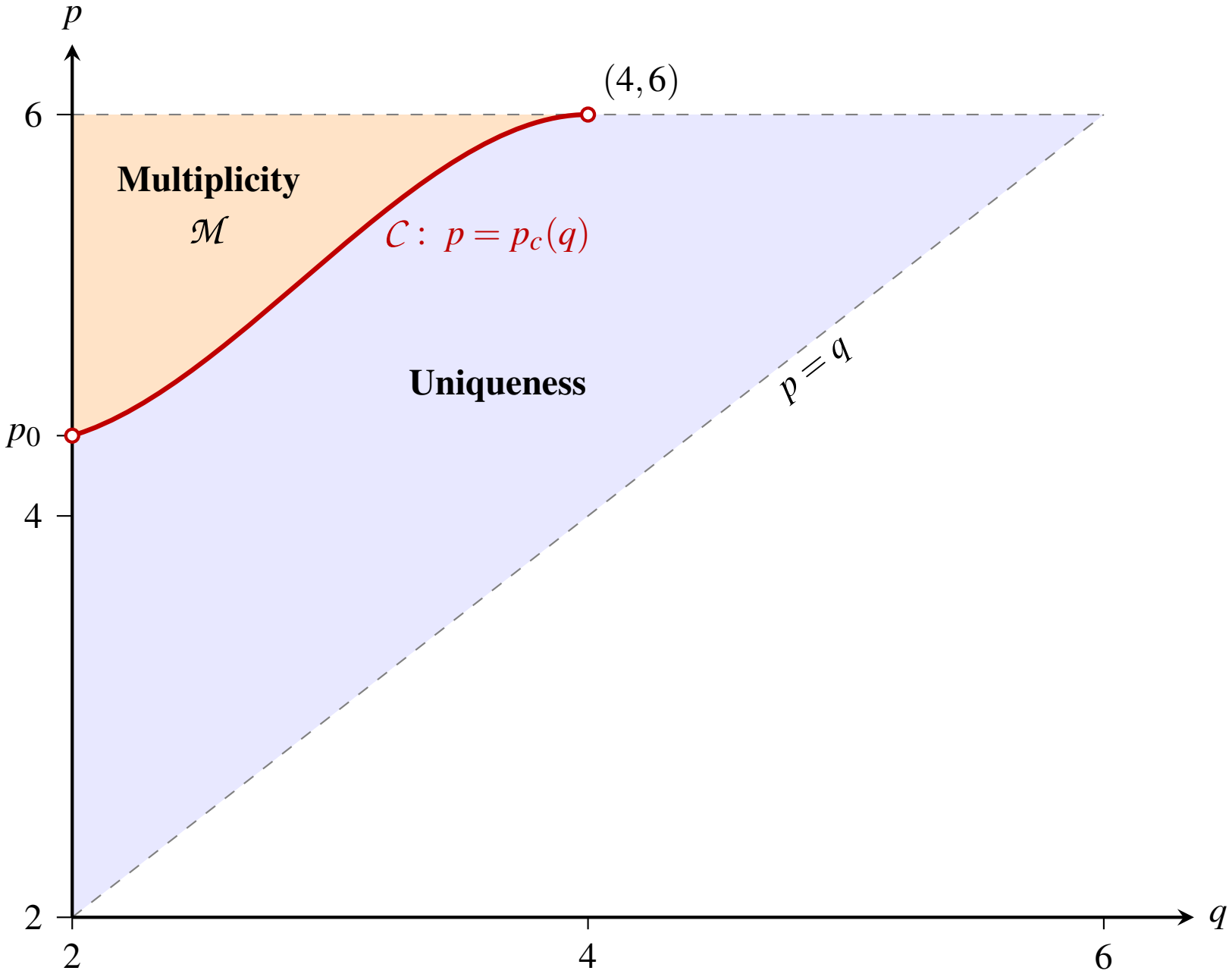

      In \cite[Section~1.1]{DDG2013}, D\'avila, del Pino
and Guerra observed numerically the monotonicity
of the solution curve when, in our notation,
$4<q<p<6$, and raised the corresponding uniqueness problem.
While~\cite{SZ2026} studies uniqueness for double-power
nonlinearities in several dimensions under restrictions on
the exponents, the present work is concerned with the global
transition between uniqueness and multiplicity in the entire
three-dimensional subcritical exponent plane $\mathcal Q$.
Theorem~\ref{thm:double} characterizes this transition by
a single threshold curve, including the uniqueness region
$4\le q<p<6$.
Moreover, the asymptotic formula for $p_c(q)$ describes
quantitatively how the multiplicity region shrinks
as $q\uparrow4$. The uniqueness and multiplicity regions characterized
in Theorem~\ref{thm:double} are illustrated
schematically in Figure~\ref{fig:exponent-plane}.

Theorem~\ref{thm:double} establishes the existence
of an interval of frequencies with at least three
positive solutions above the threshold. For $q<4$
sufficiently close to $4$ and $p_c(q)<p<6$, we prove
that the frequency function has exactly two stationary
points, a nondegenerate local maximum followed by
a nondegenerate local minimum as $a$ increases.
On the threshold itself these two stationary points
coalesce at a unique stationary point where the third
derivative of the frequency is positive.
Consequently, the exact number of positive solutions
and their spectral properties are determined at
every frequency.

\begin{theorem} \label{thm:doublepertubation}
		There exists $\delta>0$ such that:
\begin{enumerate}
\item[\textup{(a)}] On $(4-\delta,4)$ the function $p_c$
is real analytic. For every $q$ in this interval, at
$p=p_c(q)$ the frequency function has a unique stationary
point $a_c(q)>0$, satisfying
\[
 \ell_a(a_c;q,p_c(q))=\ell_{aa}(a_c;q,p_c(q))=0,
 \qquad \ell_{aaa}(a_c;q,p_c(q))>0.
\]
Moreover, $\ell_{ap}(a_c;q,p_c(q))<0$ and
$a_c(q)$ is real analytic in $q$. At the frequency
$\lambda_c(q)=\ell(a_c(q);q,p_c(q))$, the unique positive
radial solution has radial nullity one and Morse index one.
At every other positive frequency it is nondegenerate
and has Morse index one. Furthermore,
\[
 a_c(q)^2\sim \frac{48}{4-q}\ln\frac1{4-q}
 \qquad\text{as }q\uparrow4.
\]
\item[\textup{(b)}] When $4-\delta<q<4$ and $p_c(q)<p<6$,
there exist $0<\lambda_0<\lambda_1<\infty$ depending
on $(q,p)$ such that
		\begin{itemize}
			\item[(i)] for $0 < \la < \la_0$, \eqref{eq:doublepower} admits a unique positive radial solution, which is nondegenerate and has Morse index one;
			\item[(ii)] for $\la = \la_0$, \eqref{eq:doublepower} admits exactly two positive radial solutions $u_{\la_0}^{\rm high}$ and $u_{\la_0}^{\rm low}$ with $u_{\la_0}^{\rm high}(0) > u_{\la_0}^{\rm low}(0)$, both have Morse index one, $u_{\la_0}^{\rm low}$ is nondegenerate while $u_{\la_0}^{\rm high}$ is degenerate;
			\item[(iii)] for $\la_0 < \la < \la_1$, \eqref{eq:doublepower} admits exactly three positive radial solutions $u_{\la}^{\rm high}$, $u_{\la}^{\rm mid}$ and $u_{\la}^{\rm low}$ with $u_{\la}^{\rm high}(0) > u_{\la}^{\rm mid}(0) > u_{\la}^{\rm low}(0)$, all are nondegenerate, the Morse indices of both $u_{\la}^{\rm high}$ and $u_{\la}^{\rm low}$ are one while the Morse index of $u_{\la}^{\rm mid}$ is two;
			\item[(iv)]  for $\la = \la_1$, \eqref{eq:doublepower} admits exactly two positive radial solutions $u_{\la_1}^{\rm high}$ and $u_{\la_1}^{\rm low}$ with $u_{\la_1}^{\rm high}(0) > u_{\la_1}^{\rm low}(0)$, both have Morse index one, $u_{\la_1}^{\rm high}$ is nondegenerate while $u_{\la_1}^{\rm low}$ is degenerate;
			\item[(v)] for $\la > \la_1$, \eqref{eq:doublepower} admits a unique positive radial solution, which is nondegenerate and has Morse index one.
		\end{itemize}
	\end{enumerate}
\end{theorem}

\subsection{Strategy of the proofs}

The lack of scaling invariance and the possible occurrence
of radially degenerate solutions preclude, in general,
a global parametrization by the frequency.
In the Sobolev critical case, further difficulties arise
from the concentration of solutions and the slow decay
of the limiting Aubin--Talenti profile.
Our approach is based on the following ingredients.

\medskip
\noindent\textit{Global parametrization and spectral classification.}
Parametrizations of global solution curves by initial values
have been employed in the study of radial Dirichlet problems
\cite{Korman2014}; matching and transversality arguments
also arise in radial spatial dynamics
\cite[Chapter~3, Section~4]{Scheel2003}.
Here we adopt the central value $a=u(0)$ as the global
parameter. By matching the regular radial solution of
the initial-value problem with an exponentially decaying
exterior solution at a suitable radius, we reduce the
original problem to a scalar equation
$\widehat D(a,\lambda)=0$.
The crucial step is to establish the transversality inequality
$\widehat D_\lambda<0$ along the solution set, which ensures
regular continuation through radially degenerate solutions.
A further feature of the exterior construction is that it
establishes joint real analyticity with respect to the
central value, the coefficients and the exponents, despite
the lack of analyticity of nonintegral powers at zero.

The spectral analysis relies on the conjugation of the
radial linearized equation by the translation mode $-u'$.
The resulting weighted Sturm--Liouville equation permits
a precise control of the nodal structure of the regular
radial variation, leading to a characterization of the
radial Morse index and nullity in terms of the sign of
$\partial_a\ell$.
In dimension three, differential inequalities satisfied
by the radial profile enable us to construct positive
supersolutions of the conjugated equation.
This provides a unified approach to uniqueness and
nondegeneracy for general nonlinearities, without any
a priori monotonicity assumption on the frequency function.

\medskip
\noindent\textit{Critical endpoint asymptotics.}
The analysis of the large-height regime is complicated by
the slow decay of the Aubin--Talenti profile in dimension
three. Since the limiting profile does not belong to
$L^2(\R^3)$, convergence in the concentration region alone
is insufficient to determine the frequency asymptotics.
The contribution of the exponentially decaying exterior
profile is therefore essential.
To capture the interaction between these two spatial scales,
we combine the convergence of the rescaled profiles with
uniform estimates for the exterior integral representation.
The Pohozaev identity then relates the frequency to integral
quantities involving both the concentration and exterior
regions.

In the borderline case $p_{n-1}=4$, the leading-order
asymptotics do not determine the sign of $\ell(a)-\lambda_b$
for large $a$. This necessitates a higher-order expansion
that captures the competing contributions of the lower-power
nonlinearities and the exterior decay, and is crucial for
the multiplicity analysis in the critical case.
For the critical double-power problem near $q=4$, a further
difficulty is to control the stationary points of the
frequency function uniformly as $q\uparrow4$.
To this end, we establish a uniform logarithmic expansion
together with estimates for its parameter derivatives.
These differentiated estimates are essential for determining
the exact number and nondegeneracy of the stationary points.

\medskip
\noindent\textit{Transversality in the exponent plane.}
For subcritical double-power equations, one of the main
difficulties in characterizing the multiplicity region is
to understand the dependence of the frequency function
on the exponents at higher-order degenerate states.
At a point satisfying $\partial_a\ell=\partial_{aa}\ell=0$,
the spectral classification ensures that the first radial
variation has exactly one zero.
The principal difficulty is to establish the precise
nodal structure of a suitably modified second variation.
Combining this nodal structure with three moment identities
and a bound on the number of zeros of the associated
moment function, we establish the transversality inequalities
\[
 \partial_{ap}\ell<0<\partial_{aq}\ell.
\]
The underlying moment formulation is also applicable to
variations of the nonlinear coefficients.

These inequalities yield a local representation of the
zero set of $\partial_a\ell$ by graphs over the central
value and the lower exponent.
The multiplicity threshold is characterized as the lower
envelope of these graphs, from which its strict monotonicity
and local bi-Lipschitz regularity follow.
A distinctive feature of this argument is that neither
the uniqueness nor the order of degeneracy of the stationary
heights at a boundary point of the multiplicity region
needs to be established beforehand.

\medskip
\noindent\textit{Threshold asymptotics and exact multiplicity.}
Near the critical exponent pair $(q,p)=(4,6)$, we introduce
the parameters $e=4-q$, $d=6-p$ and $\eta=a^{q-p}$.
The main difficulty is to quantify the competition between
the subcritical exponent deficit $d$ and the logarithmic
correction arising in the critical problem, in the simultaneous
limit $e,d,\eta\to0$.
In particular, asymptotic estimates for fixed exponents
are insufficient to describe the onset of multiplicity.
By extending the interior-exterior matching construction
to the subcritical regime, we establish uniform asymptotic
expansions with control of the relevant higher-order
parameter derivatives.

A further transversality argument allows us to resolve
the stationary-point equation for $d$ as a function of
$\eta$. The differentiated asymptotic estimates imply
that this function has a unique nondegenerate maximum,
whose value characterizes the multiplicity threshold and
yields the asymptotic law
\[
 6-p_c(4-e)\sim\frac{e^2}{16\ln(1/e)}
 \qquad\text{as }e\downarrow0.
\]
For $0<d<6-p_c(4-e)$, the stationary-point equation has
exactly two simple roots, corresponding to a nondegenerate
local maximum and a nondegenerate local minimum of the
frequency function.
Combined with the global parametrization and spectral
classification, this determines the exact number of positive
radial solutions at every frequency, together with their
Morse indices and degeneracy properties.

\vskip0.1in
The remainder of the paper is organized as follows.
Section~\ref{sec:graph} establishes the global parametrization of positive
radial solutions and the corresponding spectral classification, proving Theorem~\ref{th:graph}.
Section~\ref{sec:threecmp} develops uniqueness and
nondegeneracy criteria in dimension three, while Section~4
is devoted to the critical endpoint asymptotics, thereby
completing the proof of Theorem~\ref{thm:uniqueness}.
Section~\ref{sec:critical-multiplicity} addresses the
multiplicity results in Theorem~\ref{thm:nonuniqueness}.
Section~\ref{sec:critical-doublepower} establishes
Theorem~\ref{thm:doublecritical}, together with uniform
matching estimates that are crucial for the subsequent
analysis near $(q,p)=(4,6)$.
Finally, Section~\ref{sec:exponent-monotonicity} proves
Theorem~\ref{thm:double} by characterizing the multiplicity
threshold in the exponent plane and its asymptotic behavior,
and Section~\ref{sec:double-exact-multiplicity} completes
the proof of Theorem~\ref{thm:doublepertubation} by establishing
the exact multiplicity near the critical exponent pair.

	\section{Global parametrization by the central value} \label{sec:graph}

This section is devoted to the proof of Theorem~\ref{th:graph}.
We first establish existence and compactness for positive
radial solutions with prescribed central values, and construct
a local matching equation with the requisite regularity
with respect to the parameters.
We then establish the transversality of the matching equation,
which leads to the global parametrization of positive radial
solutions and the corresponding characterization of their
radial Morse indices and nullities.
Finally, we derive a supersolution criterion that serves as
the basis for the uniqueness and nondegeneracy results in
the subsequent sections.

\subsection{Existence, compactness and local matching}

	    \begin{proposition}\label{lem:basic}
Assume that $N\ge3$ and $(g_1)$ holds. We further suppose that 
\begin{itemize}
	\item[$(H)$] for every $a>0$, the regular radial initial-value solution of
$-\Delta u=g(u)$ with $u(0)=a$ and $u'(0)=0$ has a zero at a finite positive radius. 
\end{itemize}
Considering the positive radial classical solutions of \eqref{eqonRNforg},
the following assertions hold.
\begin{itemize}
\item[(i)] For every $a>0$, there exists at least one $\lambda>0$ such that the equation \eqref{eqonRNforg} admits a positive radial solution with $u(0)=a$. Moreover, let $\{g_k\}$ be a sequence of nonlinearities satisfying $(g_1)$ and converging to $g$ in $C^1_{\rm loc}(\R)$, where the limiting nonlinearity $g$ satisfies both
$(g_1)$ and $(H)$. If $u_k$ are the corresponding positive radial solutions with $\la = \lambda_k$ and $a_-\le u_k(0)\le a_+$ for $0 < a_-\le a_+<\infty$, then, up to a subsequence,
\[
\lambda_k\to\lambda>0,\qquad u_k\to u \quad\text{in } H^1(\R^N)
\cap C^1_{\rm loc}(\R^N),
\]
where $u$ is a positive radial solution of the
limiting equation
\[
-\Delta u+\lambda u=g(u).
\]
\item[(ii)] Let $u = u_{a,\la}$ denote the unique solution of \eqref{eqofradialu}. For $a_* > 0$ and $\la_* > 0$ with $u_{a_*,\la_*}$ being a positive radial solution of \eqref{eqonRNforg} at $\la = \la_*$, there exists a $C^1$ matching equation $\widehat D(a,\lambda)=0$ defined on an open neighborhood in $(0,\infty)^2$ of $(a_*,\la_*)$ such that $\widehat D=0$ corresponds to a positive radial solution of \eqref{eqonRNforg} and $\widehat D>0$ if $u_{a,\la}$ has a zero in $r > 0$. Moreover, at $\widehat D=0$, $m_{\rm rad}(u)\ge1$, $\nu(u)\le1$, and
\begin{equation}\label{eq:orient}
 \nu(u)=1\ \Longleftrightarrow\ \widehat D_a=0,\qquad
 \operatorname{sgn}\widehat D_a=(-1)^{m_{\rm rad}(u)-1}
 \quad(\nu(u)=0).
\end{equation}
Let $g(t) = th(t)$. Assume further that $h$ is real analytic on $(0,\infty)$ and admits a holomorphic extension to the sector
\[
\Sigma_{\delta,\vartheta} :=\{z\in\mathbb C:0<|z|<\delta,\ |\arg z|<\vartheta\},
\]
where, for some $\delta,\vartheta,\alpha,C>0$,
\begin{equation} \label{sectorestimate}
|h(z)|\le C|z|^\alpha \qquad\text{for all }z\in\Sigma_{\delta,\vartheta}.
\end{equation}
Then the matching function $\widehat D(a,\lambda)$ can be chosen to be real analytic in $(a,\lambda)$. More generally, consider a family $h=h(t,\mu)$, where $\mu$ belongs to an open set $\mathcal D\subset\R^k$. Assume that $h$ is jointly real analytic on $(0,\infty)\times\mathcal D$ and for every $\mu_0\in\mathcal D$, there exist a complex neighborhood $\mathcal U_{\mu_0}$ of $\mu_0$ and positive constants $\delta,\vartheta,\alpha,C$ such that $h$ admits a joint holomorphic extension to $\Sigma_{\delta,\vartheta}\times\mathcal U_{\mu_0}$ satisfying
\[
|h(z,\mu)|\le C|z|^\alpha \qquad \text{for all }(z,\mu)\in \Sigma_{\delta,\vartheta}\times\mathcal U_{\mu_0}.
\]
Then the matching function
$\widehat D(a,\lambda,\mu)$ can be chosen to be jointly real analytic in $(a,\lambda,\mu)$.
\item[(iii)] Suppose that, for some $j\in(2,2^*)$,
\begin{equation}\label{eq:basic_rescaled}
g_a(t):=\frac{g(at)}{g(a)} \rightarrow |t|^{j-2}t \quad\text{in }C^1_{\rm loc}(\R)
\end{equation}
as $a\to0$ (respectively, as $a\to\infty$). Then, for every sufficiently small (respectively, large) $a>0$, there exists a unique pair $(u_a,\lambda_a)$ consisting of a positive radial classical solution and a positive frequency, with $u_a(0)=a$. Moreover,
\[
m_{\rm rad}(u_a)=1,\qquad \nu(u_a)=0,
\]
and
\[
\frac{a\lambda_a}{g(a)} \rightarrow Q_j(0)^{2-j}.
\]
\end{itemize}
\end{proposition}

\begin{proof}
We divide the proof into six steps.

\vskip0.1in
\textit{Step 1: The radial initial-value problem}

Write
\[
f_\lambda(t)=g(t)-\lambda t,\qquad
F_\lambda(t)=G(t)-\frac{\lambda}{2}t^2.
\]
Consider the radial initial value problem
\begin{align} \label{eqofradialu}
	u''+\frac{N-1}{r}u'+f_\lambda(u)=0, \qquad u(0)=a>0,\quad u'(0)=0.
\end{align}
Integrating the equation
\[
(r^{N-1}u')'=-r^{N-1}f_\lambda(u)
\]
twice and using the initial conditions, we obtain
\begin{equation}\label{eq:basic_ivp_integral}
\begin{aligned}
u(r) &=a-\frac1{N-2}\int_0^r t\bigl(1-(t/r)^{N-2}\bigr)f_\lambda(u(t))dt,\\
r^{N-1}u'(r) &=-\int_0^r t^{N-1}f_\lambda(u(t)) dt.
\end{aligned}
\end{equation}

Since $f_\lambda$ is locally Lipschitz continuous, the right-hand side of the first integral equation defines a contraction on
\[
\mathcal B_R
:=\{v\in C([0,R]):\|v-a\|_\infty\le1\}
\]
for sufficiently small $R>0$. Indeed, denoting this map by $\mathcal T$, we have
\[
\|\mathcal T v-a\|_\infty\le CR^2,\qquad
\|\mathcal T v-\mathcal T w\|_\infty
\le CR^2\|v-w\|_\infty
\]
for all $v,w\in\mathcal B_R$. The contraction mapping theorem therefore yields
local existence, uniqueness and continuous dependence on $a$, $\lambda$ and the nonlinearity. The second identity in \eqref{eq:basic_ivp_integral} further gives continuous dependence in $C^1([0,R])$. Moreover,
\[
\lim_{r\downarrow0}\frac{u'(r)}r
=-\frac{f_\lambda(a)}{N},
\]
so $u$ is of class $C^2$ at the origin. Since the coefficient $(N-1)/r$ is nonsingular for $r>0$, standard ODE theory yields the stated properties throughout the maximal interval of existence.

We next establish global existence. Define
\[
E_\lambda(r)
=\frac12u'(r)^2+F_\lambda(u(r)).
\]
A direct computation yields
\[
E_\lambda'(r)=-\frac {N-1} r u'(r)^2\le0.
\]
Since $G(t)\ge0$ for all $t\in\R$, it follows that
\[
u'(r)^2
\le 2E_\lambda(0)+\lambda u(r)^2
\le 2|E_\lambda(0)|+\lambda u(r)^2.
\]
Consequently,
\[
|u'(r)|\le C(1+|u(r)|).
\]
Gronwall's inequality implies that $u$ remains
bounded on every bounded subinterval of its maximal
interval of existence. The preceding energy estimate
then also bounds $u'$. The ODE continuation theorem
therefore yields global existence.

Finally, every zero of $u$ is simple. Indeed, if
$u(r_0)=u'(r_0)=0$ for some $r_0>0$, uniqueness
for the initial value problem at $r_0$ would imply
$u\equiv0$, contradicting $u(0)=a>0$.
In particular, if $r_0$ is the first zero of $u$,
then $u'(r_0)<0$. By continuous dependence,
the existence of a first zero persists under small
perturbations of the initial height, the frequency
and the nonlinearity in $C^1_{\rm loc}(\R)$.

\vskip0.1in
\textit{Step 2: Existence at each height and compactness}

Fix $a>0$ and define
\[
\mathcal N_a :=\{\lambda>0:u_{a,\lambda} \text{ has a zero in } (0,\infty)\}.
\]
By the persistence of simple zeros, $\mathcal N_a$ is open in $(0,\infty)$. Moreover, assumption $(H)$ and continuous dependence imply that $(0,\varepsilon)\subset \mathcal N_a$ for some $\varepsilon>0$.

On the other hand, if $\lambda\in\mathcal N_a$ and $r_0$ is the first zero of $u_{a,\lambda}$, then the energy identity shows
\[
0\le E_\lambda(r_0) \le E_\lambda(0) =F_\lambda(a) =G(a)-\frac{\lambda}{2}a^2.
\]
Consequently,
\[
\mathcal N_a\subset \left(0,\frac{2G(a)}{a^2}\right],
\]
and hence $\mathcal N_a$ is bounded.

Let $\bar\lambda>0$ be a boundary point of $\mathcal N_a$. Choose a sequence
$\lambda_k \in \mathcal N_a$ such that $\lambda_k \to \bar\lambda$, and denote by $r_k$ the first zero of $u_{a,\lambda_k}$. We claim that $r_k \to \infty$.
Otherwise, passing to a subsequence we have $r_k\to \bar r \in(0,\infty)$. By continuous dependence,
\[
u_{a,\bar\lambda}(\bar r)=0.
\]
Since every zero is simple, its persistence would imply that $\bar\lambda$ is an interior point of $\mathcal N_a$, a contradiction.

Set $u=u_{a,\bar\lambda}$. Since $r_k\to\infty$, local convergence of $u_{a,\la_k}$ yields $u \ge 0$ on $[0,\infty)$. If $u$ vanishes at some positive radius, then its derivative would also vanish there, a contradiction. Thus $u>0$ on $[0,\infty)$. Furthermore, for every fixed $r>0$ and all sufficiently large $k$, we have $r<r_k$ and
\[
E_{\lambda_k}(r)\ge E_{\lambda_k}(r_k)\ge0.
\]
Passing to the limit, we obtain
\[
E_{\bar\lambda}(r)\ge0 \qquad\text{for all }r\ge0.
\]

We next show that any positive solution of \eqref{eqofradialu} with $\lambda>0$ satisfying $E_\lambda(r)\ge0$ for all $r\ge0$ is strictly decreasing and tends to zero. By $(g_1)$,
\begin{equation} \label{eq:basic_energy_strict}
tf_\lambda(t)-2F_\lambda(t) =tg(t)-2G(t)>0 \qquad(t>0).
\end{equation}
In particular, since $F_\lambda(a)=E_\lambda(0)\ge0$, we have $f_\lambda(a)>0$. Hence
\[
u''(0)=-\frac{f_\lambda(a)}{N}<0,
\]
and $u'<0$ near the origin. If $u'$ admits a zero point, denote $r_1>0$ the first zero. Since $u'(r_1)=0$ and $E_\lambda(r_1)\ge0$, we have
\[
F_\lambda(u(r_1))=E_\lambda(r_1)\ge0.
\]
It follows from \eqref{eq:basic_energy_strict} that $f_\lambda(u(r_1))>0$, and therefore
\[
u''(r_1)=-f_\lambda(u(r_1))<0.
\]
This contradicts the fact that $u'<0$ on $(0,r_1)$ and $u'(r_1)=0$. Consequently,
\[
u'(r)<0\qquad\text{for all }r>0.
\]

Since $u$ is positive and decreasing, there exists $l\ge0$ such that $u(r)\to l$ as $r\to\infty$. The energy estimate and the boundedness of $u$ imply that $u'$ is bounded. The radial equation \eqref{eqofradialu} then shows that $u''$ is bounded on $[1,\infty)$. Moreover,
\[
\int_1^\infty |u'(r)| dr=u(1)-l<\infty.
\]
Thus $u'$ is uniformly continuous and integrable on $[1,\infty)$, which implies that $u'(r)\to0$ as $r\to\infty$. Passing to the limit in \eqref{eqofradialu} yields
\[
u''(r)\rightarrow-f_\lambda(l).
\]
Since $u'(r)\to0$, we necessarily have
$f_\lambda(l)=0$.
If $l>0$, then \eqref{eq:basic_energy_strict} yields
\[
2F_\lambda(l)<lf_\lambda(l)=0.
\]
This contradicts
\[
F_\lambda(l)=\lim_{r\to\infty}E_\lambda(r)\ge0.
\]
Hence $l=0$.

We now establish exponential decay of $u$. Since $h(t)\to0$ as $t\downarrow0$, there exists $R>0$ such that
\[
h(u(r))\le\frac{\lambda}{2} \qquad\text{for all }r\ge R.
\]
Consequently,
\[
-\Delta u+\frac{\lambda}{2}u =u\left(h(u)-\frac{\lambda}{2}\right)\le0
\qquad\text{for }r\ge R.
\]
Set $\kappa=\sqrt{\lambda/2}$ and define
\[
w(r)=u(R)e^{-\kappa(r-R)},\qquad r\ge R.
\]
A direct computation yields
\[
-w''-\frac {N-1} r w'+\frac{\lambda}{2}w =\frac{(N-1)\kappa}{r}w\ge0.
\]
Since $u(R)=w(R)$ and both functions tend to zero at infinity, the comparison principle yields
\[
0<u(r)\le u(R)e^{-\kappa(r-R)} \qquad(r\ge R).
\]

By \eqref{eqofradialu},
\[
(r^{N-1}u')'=r^{N-1}(\lambda-h(u))u.
\]
The right-hand side is integrable on $(R,\infty)$ by the exponential decay of $u$. Hence $r^{N-1}u'(r)$ has a finite limit as $r\to\infty$. This limit must be zero, since otherwise $u(r)\to0$ would imply
\[
u(r)\sim Cr^{-(N-2)}
\]
for some nonzero constant $C$, contradicting the exponential decay of $u$. Integrating from $r$ to infinity, we obtain
\[
-r^{N-1}u'(r) =\int_r^\infty
t^{N-1}(\lambda-h(u(t)))u(t) dt.
\]
It follows that
\[
|u'(r)| \le Cr^{1-N}\int_r^\infty t^{N-1}e^{-\kappa t} dt \le Ce^{-\kappa r}
\]
for all sufficiently large $r$. In particular, $u\in H^1_{\rm rad}(\R^N)$. Applying the preceding argument to $u_{a,\bar\lambda}$ proves the existence of a positive radial solution of \eqref{eqonRNforg} with central value $a$.

Conversely, let $u$ be any positive radial solution of \eqref{eqonRNforg} at a frequency $\lambda>0$. Since $u(r)\to0$ as $r\to\infty$, the same exterior comparison and radial integration argument give exponential decay of both $u$ and $u'$. In particular,
\[
\lim_{r\to\infty}E_\lambda(r)=0.
\]
Since $E_\lambda$ is nonincreasing, we have $E_\lambda(r)\ge0$ for every $r\ge0$.
The preceding argument therefore also proves that every positive radial solution is strictly decreasing.

It remains to establish compactness. Let $g_k$ and $u_k$ be stated as in (i). Up to a subsequence, $a_k = u_k(0) \to a$. Writing
\[
G_k(t)=\int_0^t g_k(s) ds,
\]
we deduce from the nonnegativity of the initial energy that
\[
0<\lambda_k\le\frac{2G_k(a_k)}{a_k^2}.
\]
Thus $\{\lambda_k\}$ is bounded, and, passing to a subsequence, we may assume that $\lambda_k\to\lambda\ge0$. If $\lambda=0$, hypothesis $(H)$ implies that $u_{a,0}$ has a simple zero at a finite radius. By continuous dependence and persistence of simple zeros, $u_k$ would also have a zero for all sufficiently large $k$, a contradiction. Hence $\lambda>0$.

By continuous dependence, the radial profiles converge in $C^1_{\rm loc}([0,\infty))$ to the solution $u$ of the limiting initial value problem. Since $u_k>0$, we have $u\ge0$. A zero at a positive radius
would also be a zero of $u'$ and hence contradict uniqueness
of the initial-value problem. Thus $u>0$. Passing to the limit
in the energy inequality, we obtain $E_\lambda(r)\ge0$
for every $r\ge0$. The decay argument above shows that $u$ is a positive radial solution of \eqref{eqonRNforg}.

To prove strong convergence in $H^1(\R^N)$, we establish uniform exponential decay. Since $g'(0)=0$ and $g_k\to g$ in $C^1_{\rm loc}(\R)$, there exists $\delta>0$ such that, for all sufficiently large $k$,
\[
|g_k'(t)|\le\frac{\lambda}{4} \qquad(0\le t\le\delta).
\]
Using $g_k(0)=0$, we obtain
\[
|h_k(t)|=\left|\frac{g_k(t)}t\right| \le\frac{\lambda}{4} \qquad(0<t\le\delta).
\]
Choose $R>0$ such that $u(R)<\delta/2$. By local convergence and the strict decrease of $u_k$, we have
\[
0<u_k(r)\le u_k(R)<\delta \qquad(r\ge R)
\]
for all sufficiently large $k$.
Since $\lambda_k\ge\lambda/2$ for large $k$,
it follows that
\[
h_k(u_k(r))\le\frac{\lambda_k}{2} \qquad(r\ge R).
\]
Applying the preceding comparison and derivative estimates with constants independent of $k$, we obtain
\[
|u_k(r)|+|u_k'(r)| \le Ce^{-cr} \qquad(r\ge R)
\]
for some $C,c>0$ independent of $k$.

Combining this uniform exponential bound with
local $C^1$ convergence and applying the dominated
convergence theorem, we conclude that
\[
\begin{aligned}
\|u_k-u\|_{H^1(\R^N)}^2
=|\mathbb S^{N-1}|\int_0^\infty
\bigl(|u_k-u|^2+|u_k'-u'|^2\bigr)
r^{N-1} dr
\rightarrow0.
\end{aligned}
\]
This completes the proof of the asserted compactness.

\vskip0.1in
\textit{Step 3: Construction of the exterior matching equation}

Let $u_* = u_{a_*,\la_*}$ be stated in (ii). To construct a matching equation near $(a_*,\lambda_*)$, we separate the radial initial value problem on $[0,R]$ from the exterior Dirichlet problem
\[
\begin{cases}
-v''-\dfrac {N-1} r v'+\lambda v=g(v), & r>R,\\
v(R)=b,\qquad \displaystyle\lim_{r\to\infty}v(r)=0,
\end{cases}
\]
where $R>0$ is sufficiently large and $(b,\lambda)$ is close to $(u_*(R),\lambda_*)$. We denote the solution of this equation by $v(r) = v(r;b,\la)$.

To eliminate the first-order radial term, we set
\[
\rho=r-R,\qquad y(\rho)=(R+\rho)^{(N-1)/2}v(R+\rho), \qquad c_N=\frac{(N-1)(N-3)}4.
\]
The transformed equation is
\[
-y''+\lambda y=\mathcal H_R(\rho,y),
\]
where
\[
\mathcal H_R(\rho,y) =(R+\rho)^{(N-1)/2}g\bigl((R+\rho)^{(1-N)/2}y\bigr)-\frac{c_N}{(R+\rho)^2}y.
\]
The boundary conditions become
\[
y(0)=R^{(N-1)/2}b,\qquad \lim_{\rho\to\infty}y(\rho)=0
\]
in the exponentially decaying class considered below. Let $\kappa=\sqrt{\lambda}$. The Dirichlet Green function of $-\frac{d^2}{d\rho^2}+\lambda$ on $(0,\infty)$ is given by
\[
G_\kappa(\rho,t) =\frac1{2\kappa} \left(e^{-\kappa|\rho-t|}-e^{-\kappa(\rho+t)}\right).
\]
Accordingly, we seek a solution of the integral equation
\begin{equation} \label{integralequation}
y(\rho)=R^{(N-1)/2}b e^{-\kappa\rho} +\int_0^\infty G_\kappa(\rho,t) \mathcal H_R(t,y(t)) dt.
\end{equation}

Fix $0<\beta<\sqrt{\lambda_*}/2$ and introduce the Banach space
\[
X_\beta :=\left\{y\in C([0,\infty)): \|y\|_\beta:=\sup_{\rho\ge0}e^{\beta\rho}|y(\rho)| <\infty\right\}.
\]
For $\lambda$ in a sufficiently small neighborhood of $\lambda_*$, we have $\kappa>\beta$. Denote the Green operator by
\[
(\mathcal G_\lambda h)(\rho) :=\int_0^\infty G_\kappa(\rho,t)h(t) dt.
\]
Since
\[
e^{\beta(\rho-t)}e^{-\kappa|\rho-t|} \le e^{-(\kappa-\beta)|\rho-t|},
\]
we obtain
\[
e^{\beta\rho}|(\mathcal G_\lambda h)(\rho)| \le\frac{\|h\|_\beta}{2\kappa}
\int_0^\infty e^{-(\kappa-\beta)|\rho-t|} dt \le\frac{\|h\|_\beta}
{\kappa(\kappa-\beta)}.
\]
Consequently, $\mathcal G_\lambda$ is bounded on $X_\beta$, uniformly for $\lambda$ close to $\lambda_*$.

Define
\[
\mathcal T_{b,\lambda}(y) =R^{(N-1)/2}b e^{-\kappa\rho} +\mathcal G_\lambda\bigl(\mathcal H_R(\cdot,y)\bigr).
\]
For $\eta>0$, consider the closed ball
\[
\mathcal B_{R,\eta} :=\{y\in X_\beta: \|y\|_\beta\le R^{(N-1)/2}\eta\}.
\]
For every $y\in\mathcal B_{R,\eta}$,
\[
|(R+\rho)^{(1-N)/2}y(\rho)| \le\eta \qquad(\rho\ge0).
\]
Moreover, since
\[
\partial_y\mathcal H_R(\rho,y) =g'\bigl((R+\rho)^{(1-N)/2}y\bigr)-\frac{c_N}{(R+\rho)^2},
\]
the mean value theorem yields
\[
\|\mathcal H_R(\cdot,y_1)-\mathcal H_R(\cdot,y_2)\|_\beta \le \left(\sup_{|t|\le\eta}|g'(t)|+\frac{|c_N|}{R^2}\right)\|y_1-y_2\|_\beta
\]
for all $y_1,y_2\in\mathcal B_{R,\eta}$. Since $g'(0)=0$, we may first choose $\eta>0$ sufficiently small and then $R>0$ sufficiently large so that
\[
\|\mathcal T_{b,\lambda}(y_1) -\mathcal T_{b,\lambda}(y_2)\|_\beta \le\frac12\|y_1-y_2\|_\beta.
\]
As $\mathcal H_R(\rho,0)=0$, it also follows that
\[
\|\mathcal T_{b,\lambda}(y)\|_\beta \le R^{(N-1)/2}|b|+\frac12\|y\|_\beta.
\]
Thus, for $|b|\le\eta/2$, $\mathcal T_{b,\lambda}$ maps $\mathcal B_{R,\eta}$ into itself.

The contraction mapping theorem then gives a unique fixed point in $\mathcal B_{R,\eta}$. By increasing $R$ if necessary, we may assume that $u_*(R)<\eta/2$ and that
\[
y_*(\rho):=(R+\rho)^{(N-1)/2}u_*(R+\rho)
\]
belongs to $\mathcal B_{R,\eta}$. Indeed, this follows from the exponential decay of $u_*$ established above and the choice of $\beta$. Hence the fixed point construction applies in a neighborhood of $(u_*(R),\lambda_*)$. By uniqueness of the fixed point, we have
\[
v(r;u_*(R),\lambda_*)=u_*(r) \qquad\text{for all }r\ge R.
\]

We next establish the regularity of the exterior solution with respect to $(b,\lambda)$. The map $y\mapsto\mathcal H_R(\cdot,y)$ is of class $C^1$ from $X_\beta$ into itself. Its Fr\'echet derivative at $y$ is the multiplication
operator
\[
h\longmapsto \left[g'\bigl((R+\rho)^{(1-N)/2}y(\rho)\bigr) -\frac{c_N}{(R+\rho)^2} \right]h(\rho).
\]
The continuity of this derivative follows from the uniform continuity of $g'$ on bounded intervals. Furthermore, differentiating the explicit Green kernel with respect to $\lambda$ shows that $\lambda\mapsto\mathcal G_\lambda$ is of class $C^1$ in the operator norm on $\mathcal L(X_\beta)$. Consequently, the map
\[
\mathcal F(y,b,\lambda) :=y-\mathcal T_{b,\lambda}(y)
\]
is of class $C^1$. At its fixed point,
\[
D_y\mathcal F =I-D_y\mathcal T_{b,\lambda}
\]
is invertible by the Neumann series, since
\[
\|D_y\mathcal T_{b,\lambda}\| \le\frac12.
\]
Then, the implicit function theorem implies that the fixed point $y=y(\cdot;b,\lambda)$ depends continuously differentiably on $(b,\lambda)$ as an $X_\beta$-valued function.

Differentiating the integral equation \eqref{integralequation} with respect
to $\rho$ at $\rho=0$, we obtain
\[
y'(0) =-\kappa R^{(N-1)/2}b +\int_0^\infty e^{-\kappa t} \mathcal H_R(t,y(t)) dt.
\]
Since
\[
v'(R)=R^{(1-N)/2}y'(0)-\frac {N-1}{2R}b,
\]
the exterior slope map
\[
T(b,\lambda):=v'(R;b,\lambda)
\]
is also of class $C^1$.

The same Green kernel estimates, applied to $\partial_\rho G_\kappa$ and its $\lambda$-derivative, yield exponential decay of $y'$ and the first
$\rho$-derivatives of the parameter derivatives of $y$. Returning to the original variable, we obtain exponential decay of the exterior solution $v(r;b,\la)$, $v'$ and the parameter derivatives of $v$.

Moreover, if $g_k\to g$ in $C^1_{\rm loc}(\R)$, the above contraction estimates hold uniformly for all sufficiently large $k$. The corresponding nonlinear maps and their first derivatives converge uniformly on the ball under consideration.
Using the fixed point equations and the formula
\[
D_{(b,\lambda)}y =(I-D_y\mathcal T_{b,\lambda})^{-1} D_{(b,\lambda)}\mathcal T_{b,\lambda},
\]
we conclude that the associated exterior slope maps converge in $C^1$ on a sufficiently small neighborhood of $(u_*(R),\lambda_*)$.

We now prove positivity and uniqueness of the exterior solution in the small decaying class
\[
\mathcal V_{R,\eta} :=\left\{ v\in C^2([R,\infty)): \|v\|_{L^\infty([R,\infty))}\le\eta,\  \lim_{r\to\infty}v(r)=0 \right\}.
\]
For $b>0$, write the exterior equation as
\[
-v''-\frac {N-1} r v'+c_v(r)v=0,
\]
where
\[
c_v(r)=
\begin{cases}
\lambda-\dfrac{g(v(r))}{v(r)},&v(r)\ne0,\\
\lambda,&v(r)=0.
\end{cases}
\]
By taking $\eta$ sufficiently small, we have $c_v(r)\ge c>0$ for all $r\ge R$. Since $v(R)=b>0$ and $v(r)\to0$ as $r\to\infty$, the maximum principle and uniqueness for the radial initial value problem imply that $v(r)>0$ for every $r\ge R$. Furthermore,
\[
(r^{N-1}v')'=r^{N-1}c_v(r)v(r)>0.
\]
Using the exponential decay of $v'$ and integrating from $r$ to infinity, we obtain
\[
-r^{N-1}v'(r) =\int_r^\infty t^{N-1}c_v(t)v(t) dt>0.
\]
Hence $v'(r)<0$ for all $r\ge R$. If $v_1$ and $v_2$ are two exterior solutions in $\mathcal V_{R,\eta}$ with the same boundary value at $R$, their difference $w=v_1-v_2$ satisfies
\[
-w''-\frac {N-1} r w'+c_{12}(r)w=0,
\]
where
\[
c_{12}(r) =\lambda-\int_0^1 g'\bigl(v_2(r)+t(v_1(r)-v_2(r))\bigr) dt.
\]
For $\eta$ sufficiently small, $c_{12}(r)\ge c>0$. Since $w(R)=0$ and $w(r)\to0$ as $r\to\infty$, the maximum principle shows $w\equiv0$. Thus the exterior solution is unique among all sufficiently small decaying solutions with the prescribed boundary value.

We redenote $u(\cdot;a,\lambda) = u_{a,\la}$ the solution of \eqref{eqofradialu}. By \eqref{eq:basic_ivp_integral} and standard parameter dependence for ODEs, the map $(a,\lambda)\mapsto u(\cdot;a,\lambda)$ is of class $C^1$ with values in $C^1([0,R])$. Since $u_*$ is positive on $[0,R]$, the same is true of $u(\cdot;a,\lambda)$ for $(a,\lambda)$ sufficiently close to $(a_*,\lambda_*)$.

Define the matching function by
\[
\widehat D(a,\lambda) :=T(u(R;a,\lambda),\lambda)-u'(R;a,\lambda).
\]
By construction, $\widehat D$ is of class $C^1$. If $\widehat D(a,\lambda)=0$, the inner solution and the exterior solution have the same value and radial derivative at $R$. Hence, they define a global positive classical solution belonging to $H^1_{\rm rad}(\R^N)$. Conversely, every positive radial solution with $(a,\lambda)$ sufficiently close to $(a_*,\lambda_*)$ is strictly decreasing in $r > 0$. Its exterior restriction on $[R,\infty)$ is consequently small and decays to zero. By the uniqueness of the exterior solution, it satisfies $\widehat D(a,\lambda)=0$. This shows that the zeros of $\widehat D$ characterize precisely the positive radial solutions near $(a_*,\lambda_*)$.

Finally, we study the sign of $\widehat D$. Fix $(a,\lambda)$ sufficiently close to $(a_*,\lambda_*)$, and write
\[
u(r)=u(r;a,\lambda),\qquad v(r)=v(r;u(R),\lambda).
\]
By reducing the parameter neighborhood, we may assume that
\[
0<u(R)<\eta,\qquad u'(R)<0.
\]
Whenever both $u$ and $v$ take values in
$(0,\eta)$, their difference, in either order,
satisfies
\[
(r^{N-1}w')'=r^{N-1}c(r)w,
\]
where
\[
c(r)=\lambda-\int_0^1 g'\bigl(v(r)+t(u(r)-v(r))\bigr) dt \ge c_0>0.
\]
Since $w(R)=0$, if $w'(R)>0$, integration of this equation shows that
\[
w(r)>0,\qquad w'(r)>0, \qquad (r > R)
\]
for as long as both profiles remain in $(0,\eta)$.

Suppose first that $\widehat D(a,\lambda)>0$. Taking $w=v-u$, we have
\[
w(R)=0,\qquad w'(R)=\widehat D(a,\lambda)>0.
\]
As long as $u$ remains positive, the comparison gives
\[
0<u(r)<v(r)\le v(R)<\eta.
\]
Thus the comparison remains valid throughout the positive interval of $u$. If $u$ is positive on $[R,\infty)$, then, for any fixed $r_1>R$,
\[
0<w(r_1)\le w(r)<v(r)
\qquad(r\ge r_1),
\]
contradicting $v(r)\to0$. Hence $u$ has a zero at a finite radius.

Suppose next that $\widehat D(a,\lambda)<0$.
Taking $w=u-v$, we have
\[
w(R)=0,\qquad w'(R)=-\widehat D(a,\lambda)>0.
\]
As long as $u$ remains decreasing, we have
\[
0<v(r)<u(r)\le u(R)<\eta.
\]
In particular, $u$ cannot reach zero on such an interval. We claim that $u'$ must vanish at a finite radius. Otherwise, $u$ would remain positive and strictly decreasing on $[R,\infty)$, and the comparison would hold on the whole interval. Fixing $r_1>R$ and using $w(r)\ge w(r_1)>0$ for $r\ge r_1$, we obtain
\[
\begin{aligned}
r^{N-1}w'(r) \ge r_1^{N-1}w'(r_1) +c_0w(r_1)\int_{r_1}^r t^{N-1} dt.
\end{aligned}
\]
Consequently, $w'(r)\ge Cr$ for all sufficiently large $r$, which contradicts the boundedness of $w=u-v$. Let $r_0>R$ be the first zero of $u'$. Then $0<u(r_0)<\eta$. Since $g'(0)=0$, by choosing $\eta$ sufficiently small we have
\[
g(t)<\lambda t,\qquad F_\lambda(t)<0 \qquad(0<t\le\eta)
\]
uniformly for $\lambda$ close to $\lambda_*$. It follows that
\[
u''(r_0)=-f_\lambda(u(r_0))>0,
\]
so that $r_0$ is a strict local minimum. Moreover,
\[
E_\lambda(r_0)=F_\lambda(u(r_0))<0.
\]
By the monotonicity of the energy, $u$ cannot have a zero after $r_0$, since the energy is nonnegative at every zero.

In summary, we have proved that, near $(a_*,\lambda_*)$, $\widehat D>0$ corresponds to solutions of \eqref{eqofradialu} having a finite first zero, whereas $\widehat D<0$ corresponds to positive solutions attaining a positive local minimum and having negative energy.

\vskip0.1in
\textit{Step 4: Analyticity of the matching equation}

In this step we establish the analyticity of the matching function under the additional analyticity and holomorphic extension assumptions stated in the proposition. We first normalize the frequency by introducing the radial variable
\[
x=\sqrt{\lambda}r.
\]
Indeed, if $v(r)$ solves the exterior equation at frequency $\lambda>0$, then
\[
V(x):=v(x/\sqrt{\lambda})
\]
satisfies
\[
-V''-\frac {N-1} x V'+V =\frac1\lambda g(V).
\]
The advantage of this normalization is that the leading exponential decay is independent of $\lambda$. This allows us to use the holomorphic extension of $h$ to a fixed sector when $\lambda$ is complexified.

Fix a sufficiently large radius $R_0>0$ in the
$x$-variable and consider the exterior problem
\[
\begin{cases}
-V''-\dfrac {N-1} x V'+V=\lambda^{-1}g(V),
& x>R_0,\\
V(R_0)=b,\qquad \displaystyle\lim_{x\to\infty}V(x)=0.
\end{cases}
\]
Set $\rho=x-R_0$ and write
\[
V(R_0+\rho) =b\left(\frac{R_0}{R_0+\rho}\right)^{(N-1)/2} e^{-\rho}(1+W(\rho)).
\]
Equivalently, setting
\[
Y(\rho)=(R_0+\rho)^{(N-1)/2}V(R_0+\rho),
\]
we have
\[
Y(\rho)=R_0^{(N-1)/2}b e^{-\rho}(1+W(\rho)).
\]
The equation for $Y$ is
\[
-Y''+Y =Y\left(\lambda^{-1}h(V(R_0+\rho))-\frac{c_N}{(R_0+\rho)^2}\right).
\]
By the Green representation formula,
\[
Y(\rho)= R_0^{(N-1)/2}b e^{-\rho} +\int_0^\infty G_1(\rho,t)Y(t)
\left(\lambda^{-1}h(V(R_0+t))-\frac{c_N}{(R_0+t)^2}\right) dt.
\]
Dividing by $R_0^{(N-1)/2}b e^{-\rho}$, we obtain
\begin{equation}\label{eq:analytic_W_integral}
W(\rho)=\int_0^\infty K_1(\rho,t)(1+W(t)) \left(\lambda^{-1}h(V(R_0+t))-\frac{c_N}{(R_0+t)^2}\right) dt,
\end{equation}
where
\[
K_1(\rho,t) =e^{\rho-t}G_1(\rho,t) =\frac{e^{-(|\rho-t|-\rho+t)}-e^{-2t}}{2}.
\]
In particular,
\[
0\le K_1(\rho,t)\le\frac12 \qquad(\rho,t\ge0).
\]

We work in the complex Banach space
\[
X=C_b([0,\infty);\mathbb C),
\qquad
\|W\|_\infty=\sup_{\rho\ge0}|W(\rho)|.
\]
Fix $0<\varepsilon<1/2$ sufficiently small and
consider the closed ball
\[
\mathcal B_\varepsilon
:=\{W\in X:\|W\|_\infty\le\varepsilon\}.
\]
For $W\in\mathcal B_\varepsilon$, the values of $1+W$ are uniformly separated from zero. Moreover, by choosing $\varepsilon$ sufficiently small and restricting $b$ to a sufficiently small complex neighborhood of a positive number $b_*$, we notice that
\[
V(R_0+t) =b\left(\frac{R_0}{R_0+t}\right)^{(N-1)/2}e^{-t}(1+W(t)) \in \Sigma_{\delta,\vartheta}, \qquad \forall t\ge0.
\]
In addition,
\[
|V(R_0+t)|\le C|b|e^{-t}.
\]
By the sector estimate \eqref{sectorestimate},
\[
|h(V(R_0+t))| \le C|b|^\alpha e^{-\alpha t}.
\]
Cauchy's estimate also yields
\[
|zh'(z)|\le C|z|^\alpha
\]
on a smaller sector.

Let $\mathcal A_{b,\lambda}(W)$ denote the
right-hand side of \eqref{eq:analytic_W_integral}.
Using the boundedness of $K_1$, we obtain
\[
\|\mathcal A_{b,\lambda}(W)\|_\infty \le C\int_0^\infty
\left(|b|^\alpha e^{-\alpha t}+\frac1{(R_0+t)^2}
\right) dt\le C\left(|b|^\alpha+R_0^{-1}\right).
\]
Furthermore, since
\[
D_W V(R_0+t)[h] =\frac{V(R_0+t)}{1+W(t)}h(t),
\]
we have
\[
D_W\mathcal A_{b,\lambda}(W)[h](\rho) =\int_0^\infty K_1(\rho,t)\bigg[\lambda^{-1}\bigl(h(V)+Vh'(V)\bigr)-\frac{c_N}{(R_0+t)^2}\bigg]h(t) dt,
\]
where $V=V(R_0+t)$. Consequently,
\[
\|D_W\mathcal A_{b,\lambda}(W)\|_{\mathcal L(X)}
\le C\left(|b|^\alpha+R_0^{-1}\right).
\]
All these estimates are uniform for $\lambda$ in a sufficiently small complex neighborhood of $\lambda_*>0$ and for $b$ in the chosen complex neighborhood of $b_*$. Taking $R_0$ sufficiently large and $b_*$ sufficiently small, we may get that
\[
\|\mathcal A_{b,\lambda}(W)\|_\infty \le\frac{\varepsilon}{2},
\qquad
\|D_W\mathcal A_{b,\lambda}(W)\| \le\frac12
\]
for all $W\in\mathcal B_\varepsilon$. It is straightforward to check that $(W,b,\lambda) \mapsto \mathcal A_{b,\lambda}(W)$ is holomorphic on a neighborhood of a fixed point in $X\times\mathbb C^2$. Then, the contraction mapping theorem gives a unique fixed point in $\mathcal B_\varepsilon$. Since $I-D_W\mathcal A_{b,\lambda}(W)$ is invertible by the Neumann series, the holomorphic implicit function theorem implies that $(b,\lambda)\longmapsto W(\cdot;b,\lambda)$ is holomorphic with values in $X$.

For real parameters with $b>0$, uniqueness and complex conjugation imply that $W$ is real-valued. Since $\|W\|_\infty\le\varepsilon<1/2$, the corresponding exterior solution $V$ is positive and decays exponentially. By the uniqueness of small decaying exterior solutions, it coincides with the exterior solution constructed in Step 3.

To establish analyticity of the exterior slope, observe that
\[
K_1(\rho,t)=
\begin{cases}
\dfrac12\left(e^{-2(t-\rho)}-e^{-2t}\right),
& 0\le\rho<t,\\[2mm]
\dfrac12(1-e^{-2t}),
& \rho\ge t.
\end{cases}
\]
In particular, $W(0)=0$, and differentiation of \eqref{eq:analytic_W_integral} at $\rho=0$ shows
\[
W'(0) = \int_0^\infty e^{-2t}(1+W(t))\left(\lambda^{-1}h(V(R_0+t))-\frac{c_N}{(R_0+t)^2}\right) dt.
\]
This enables us to check that $W'(0)$ depends holomorphically on $(b,\lambda)$. Consequently, the exterior slope
\[
\widetilde T(b,\lambda) := V'(R_0;b,\lambda) =b\left(-1-\frac{N-1}{2R_0}+W'(0)\right)
\]
is holomorphic in $(b,\lambda)$.

For every fixed $t\ge0$,
\[
K_1(\rho,t)\rightarrow \frac12(1-e^{-2t}) \qquad\text{as }\rho\to\infty.
\]
Applying dominated convergence theorem in \eqref{eq:analytic_W_integral}, there exists $W_\infty\in\R$ such that $W(\rho)\rightarrow W_\infty$. Since $\|W\|_\infty\le\varepsilon<1/2$, we have $1+W_\infty>0$. Moreover, differentiating
\eqref{eq:analytic_W_integral} with respect to $\rho$ yields
\[
W'(\rho)=\int_\rho^\infty e^{-2(t-\rho)}(1+W(t))
\left(
\lambda^{-1}h(V(R_0+t))-\frac{c_N}{(R_0+t)^2}
\right) dt.
\]
Hence
\[
|W'(\rho)|
\le C\left(
|b|^\alpha e^{-\alpha\rho}
+(R_0+\rho)^{-2}
\right)
\rightarrow0.
\]
Returning to the definition of $V$, we obtain
\[
V(x)\sim c_\infty x^{(1-N)/2}e^{-x},
\qquad
\frac{V'(x)}{V(x)}\rightarrow-1
\]
as $x\to\infty$, where
\[
c_\infty =bR_0^{(N-1)/2}e^{R_0}(1+W_\infty)>0.
\]

It remains to transfer the analyticity of the exterior slope to the fixed radius $R$ used in the definition of $\widehat D$.
Set
\[
R_0=\sqrt{\lambda_*}R.
\]
For real $\lambda$ close to $\lambda_*$, the normalized exterior solution determines a solution of the original radial equation at the radius
\[
r_\lambda=\frac{R_0}{\sqrt{\lambda}},
\]
with Cauchy data
\[
v(r_\lambda)=b,\qquad v'(r_\lambda)=\sqrt{\lambda}\widetilde T(b,\lambda).
\]
These data and the radius $r_\lambda$ depend analytically on $(b,\lambda)$. Since the reference exterior solution is positive at $R$ and $g$ is real analytic on $(0,\infty)$, the local analytic flow of the radial equation
transports these Cauchy data from $r_\lambda$ to $R$. Denote the transported data by
\[
B(b,\lambda)=v(R),\qquad P(b,\lambda)=v'(R).
\]
Both $B$ and $P$ are real analytic near $(b_*,\lambda_*)$, where $b_*=u_*(R)$.
At $\lambda=\lambda_*$, we have $r_{\lambda_*}=R$, and hence
\[
B(b,\lambda_*)=b,\qquad \partial_b B(b_*,\lambda_*)=1.
\]
By the analytic implicit function theorem we obtain a real analytic function $b=b(B,\lambda)$ such that
\[
B(b(B,\lambda),\lambda)=B.
\]
Consequently,
\[
T(B,\lambda) =P(b(B,\lambda),\lambda)
\]
is real analytic near $(u_*(R),\lambda_*)$. Here the identification with the previously constructed exterior slope map follows from the uniqueness of small decaying exterior solutions.

Finally, since $u_*(0)=a_*>0$ and $g$ is real analytic on $(0,\infty)$, the integral map associated with \eqref{eq:basic_ivp_integral} is real analytic
in a neighborhood of the reference solution and parameters. For sufficiently small $r_0>0$, the analytic implicit function theorem, together with the contraction estimates established above, implies that $(a,\lambda)\mapsto u(\cdot;a,\lambda)$ is real analytic with values in $C([0,r_0])$. The second identity in \eqref{eq:basic_ivp_integral} further yields analytic dependence with values in $C^1([0,r_0])$. Since $u_*$ is strictly positive on $[0,R]$,
the standard analytic dependence theorem for ODEs extends this conclusion to $C^1([0,R])$. In particular, the map $(a,\lambda)\mapsto (u(R;a,\lambda),u'(R;a,\lambda)$ is jointly real analytic in a neighborhood of $(a_*,\lambda_*)$. It follows that
\[
\widehat D(a,\lambda) =T(u(R;a,\lambda),\lambda)-u'(R;a,\lambda)
\]
is real analytic.

For a finite-dimensional family $h=h(t,\mu)$ satisfying the joint analytic assumptions as stated, the same argument applies with $\mu$ as
an additional parameter, since the sector estimates
are locally uniform in the complexified parameters.
Thus $\widehat D(a,\lambda,\mu)$ is jointly real
analytic in all its variables.

We record the parameter estimates for the matched profiles.
Write $\theta=(b,\lambda,\mu)$ and
$\gamma=(N-1)/2$. The holomorphic fixed point in
$C_b([0,\infty);\mathbb C)$ and Cauchy's inequalities
on a smaller parameter neighborhood imply
\[
 \sup_{\rho\ge0}|\partial_\theta^\beta W(\rho;\theta)|
 \le C_\beta
\]
for each multi-index $\beta$. The integral formula for $W'$
gives the same bound for $\partial_\theta^\beta W'$.
For the higher spatial derivatives, $W$ satisfies
\[
 W''-2W'=-(1+W)\left(\lambda^{-1}h(V,\mu)
                  -\frac{c_N}{(R_0+\rho)^2}\right).
\]
On a smaller sector and parameter neighborhood, Cauchy's
inequalities applied to \eqref{sectorestimate} yield
$|z^j\partial_z^j\partial_\mu^\beta h(z,\mu)|
\le C_{j,\beta}|z|^\alpha$.
Since $1+W$ is uniformly separated from zero, induction
in the last differential equation gives bounded mixed
spatial and parameter derivatives of $W$ of every fixed
finite order. It follows from the representation of $V$
that
\[
 |\partial_x^j\partial_\theta^\beta V(x;\theta)|
 \le C_{j,\beta}x^{-\gamma}e^{-x},
 \qquad x\ge R_0.
\]
The boundary parameter $b=b(B,\lambda,\mu)$ obtained
by transporting the Cauchy data is analytic. On the
matched solution set, $B=u(R;a,\lambda,\mu)$ is analytic
in the finite-dimensional parameters. Returning to the
original radial coordinate $x=\sqrt\lambda r$ and
differentiating in real parameters introduces at most
one factor of $r$ for each parameter derivative.
In particular, on any local analytic graph
$\lambda=\ell(a,\mu)$ of matched solutions, for every
multi-index $\beta$ in $(a,\mu)$ there are constants
$C_\beta,R_1>0$ such that
\begin{equation}\label{eq:profile-parameter-derivatives}
 |\partial_{(a,\mu)}^\beta u(r)|
 +|\partial_r\partial_{(a,\mu)}^\beta u(r)|
 \le C_\beta(1+r)^{|\beta|}u(r),
 \qquad r\ge R_1,
\end{equation}
locally uniformly in the parameters. Here we used
$V(x)\asymp x^{-\gamma}e^{-x}$, uniformly on the real
parameter neighborhood. On bounded radial intervals
the ordinary differential equation gives smooth parameter
dependence in $C^1$. In particular, all the derivatives
in \eqref{eq:profile-parameter-derivatives} belong to
$H^1_{\rm rad}(\R^N)$, and differentiation of the profile
equation along the graph is justified in $H^{-1}$ as well
as pointwise. This also justifies integrations by parts
involving these variations, including when nonintegral
powers have higher derivatives singular at zero.

\vskip0.1in
\textit{Step 5: The radial Morse index and the radial nullity}

At $\widehat D(a,\lambda) = 0$, let $u$ be the corresponding positive radial solution and the restriction of $L$ to radial functions be given by
\[
L_{\rm rad} =-\frac{d^2}{dr^2} -\frac{N-1}{r}\frac{d}{d r} +\lambda-g'(u).
\]
Differentiating \eqref{eqofradialu} with respect to $a$, we derive that
\[
\phi(r):=\partial_a u(r;a,\lambda)
\]
is the unique solution of
\[
\begin{cases}
L_{\rm rad}\phi=0,\\
\phi(0)=1,\qquad \phi'(0)=0.
\end{cases}
\]

On the exterior interval $[R,\infty)$, set
\[
\zeta(r):=\partial_b v(r;b,\lambda)
\big|_{b=u(R)}.
\]
Differentiating the exterior boundary value problem
with respect to $b$, we obtain
\[
L_{\rm rad}\zeta=0,\qquad
\zeta(R)=1,\qquad
\zeta'(R)=T_b(u(R),\lambda).
\]
Moreover, by the exponential estimates for the
parameter derivatives of the exterior solution,
both $\zeta$ and $\zeta'$ decay exponentially
at infinity.

By the choice of $R$, there exists $c_0>0$ such that
\[
\lambda-g'(u(r))\ge c_0 \qquad\text{for all }r\ge R.
\]
The maximum principle, together with $\zeta(R)=1$ and $\zeta(r)\to0$ as $r\to\infty$, implies that
\[
\zeta(r)>0\qquad\text{for all }r\ge R.
\]
Furthermore, if $\psi$ is a solution of $L_{\rm rad}\psi=0$ on $[R,\infty)$ satisfying $\psi(r)\to0$ as $r\to\infty$, then
\[
w:=\psi-\psi(R)\zeta
\]
satisfies
\[
L_{\rm rad}w=0 ~~ \text{on } [R,\infty),\qquad
w(R)=0,\qquad
\lim_{r\to\infty}w(r)=0.
\]
Applying the maximum principle to both $w$ and
$-w$, we obtain $w\equiv0$. Consequently, every
decaying solution of the linearized equation on
$[R,\infty)$ is a multiple of $\zeta$.

Recall that
\[
\widehat D(a,\lambda)
=T(u(R;a,\lambda),\lambda)
-u'(R;a,\lambda).
\]
Differentiating this identity with respect to $a$ at fixed $\lambda$ yields
\[
\widehat D_a =T_b(u(R),\lambda)\phi(R)-\phi'(R).
\]
Since $\phi$ and $\zeta$ solve the same linearized equation on $[R,\infty)$, we have
\[
\frac{d}{d r}\left[r^{N-1}(\phi'\zeta-\phi\zeta')\right]=0.
\]
Evaluating the value at $r=R$ and using $\zeta(R)=1$, $\zeta'(R)=T_b(u(R),\lambda)$, we obtain
\begin{equation} \label{wronskian}
r^{N-1}(\phi'\zeta-\phi\zeta') =-R^{N-1}\widehat D_a \qquad\text{for all }r\ge R.
\end{equation}
As $\zeta>0$ on $[R,\infty)$, it follows that
\[
\left(\frac{\phi}{\zeta}\right)' =-\frac{R^{N-1}\widehat D_a}{r^{N-1}\zeta^2}.
\]
Integrating from $R$ to $r$, we get
\begin{equation}\label{eq:linearized-ratio}
\frac{\phi(r)}{\zeta(r)}
=\phi(R)-R^{N-1}\widehat D_a
\int_R^r\frac{dt}{t^{N-1}\zeta(t)^2}.
\end{equation}

If $\widehat D_a=0$, then
\[
\phi(r)=\phi(R)\zeta(r)
\qquad\text{for all }r\ge R.
\]
Hence both $\phi$ and $\phi'$ decay exponentially
at infinity. Together with the regularity of
$\phi$ at the origin, this yields that
$\phi\in H^1_{\rm rad}(\R^N)$.
Since $\phi(0)=1$, $\phi$ is a
nontrivial radial kernel vector of $L$.

Conversely, suppose that
$\ker L\cap H^1_{\rm rad}(\R^N)\ne\{0\}$.
Every radial kernel vector is regular at the
origin and is a multiple of $\phi$,
by uniqueness for the radial initial
value problem. Moreover, it tends to zero at
infinity by the radial lemma.
By the exterior uniqueness established in Step 3,
$\phi$ must be a multiple of $\zeta$ on
$[R,\infty)$. By \eqref{wronskian} we obtain
$\widehat D_a=0$.

From above arguments we conclude that
\[
\nu(u)\le1,\qquad
\nu(u)=1\quad\Longleftrightarrow\quad
\widehat D_a=0.
\]

If $\widehat D_a\ne0$, the exponential decay of $\zeta$ implies that
\[
\int_R^\infty\frac{dt}{t^{N-1}\zeta(t)^2}
=\infty.
\]
Consequently, \eqref{eq:linearized-ratio} and
the positivity of $\zeta$ yield
\[
\operatorname{sgn}\phi(r)
=-\operatorname{sgn}\widehat D_a
\qquad\text{for all sufficiently large }r.
\]

Next we relate the zeros of $\phi$ to the radial
Morse index of $u$.
The potential $\lambda-g'(u)$ is bounded and
converges to $\lambda>0$ at infinity. The essential spectrum
of $L$ is $[\lambda,\infty)$ and its negative spectrum consists
of finitely many eigenvalues. By the radial Sturm oscillation theorem~\cite[Chapter~9]{Teschl2014}, the
number of zeros of the solution $\phi$
in $(0,\infty)$ equals $m_{\rm rad}(u)$. Moreover, every zero of $\phi$ in $(0,\infty)$ is simple.
Since $\phi(0)=1$, in the nondegenerate case we deduce that
\[
\operatorname{sgn}\phi(r)=(-1)^{m_{\rm rad}(u)}
\qquad\text{for all sufficiently large }r,
\]
implying
\[
\operatorname{sgn}\widehat D_a
=(-1)^{m_{\rm rad}(u)+1}
=(-1)^{m_{\rm rad}(u)-1}.
\]

Finally, we show that $m_{\rm rad}(u)\ge1$.
Set $z(r):=-u'(r)$. The regularity of $u$ at
the origin yields
\[
z(r)=O(r),\qquad z'(r)=O(1)
\qquad\text{as }r\to0.
\]
Moreover, the exponential decay of $u$ and $u'$,
together with the radial equation, implies the
exponential decay of both $z$ and $z'$ at infinity.
Hence, identifying $z$ with the radial function
$x\mapsto z(|x|)$, we have
\[
z\in H^1_{\rm rad}(\R^N).
\]
Differentiating the radial equation \eqref{eqofradialu} for $u$ shows
\[
L_{\rm rad}z=-\frac{N-1}{r^2}z
\qquad\text{on }(0,\infty).
\]
Multiplying this identity by $r^{N-1}z$ and integrating
over $(\varepsilon,M)$, we obtain
\[
\int_\varepsilon^M
\left(|z'|^2+(\lambda-g'(u))z^2\right)r^{N-1} dr =\left[r^{N-1}zz'\right]_\varepsilon^M -(N-1)\int_\varepsilon^M r^{N-3}z^2 dr.
\]
The boundary terms vanish as $\varepsilon\to0$
and $M\to\infty$, by the behavior of $z$ and $z'$
at the origin and infinity. Consequently,
\[
\langle Lz,z\rangle=\int_{\R^N} \left(|\nabla z|^2+(\lambda-g'(u))z^2\right) dx=-(N-1)|\mathbb S^{N-1}| \int_0^\infty r^{N-3}z(r)^2 dr <0,
\]
where the pairing is understood in the quadratic
form sense. Since $z\not\equiv0$, the variational
characterization of the radial Morse index yields
$m_{\rm rad}(u)\ge1$.

\vskip0.1in
\textit{Step 6: The pure-power limits and the local uniqueness}

Suppose that \eqref{eq:basic_rescaled} holds as
$a\to0$ or $a\to\infty$. Let $\{a_n\}$ be any sequence approaching the
indicated endpoint, and $u_n$ be positive radial
solutions at $\la= \la_n$ with $u_n(0)=a_n$. Set
\[
v_n(x)=\frac1{a_n} u_n\left(\frac{x}{\sqrt{h(a_n)}}\right),
\qquad
\Lambda_n=\frac{\lambda_n}{h(a_n)}.
\]
Then $v_n(0)=1$ and
\[
-\Delta v_n+\Lambda_n v_n=g_{a_n}(v_n)
\qquad\text{in }\R^N.
\]
The hypothesis $(H)$ is invariant under the positive amplitude
and spatial rescalings defining $g_a$; the limiting pure-power
nonlinearity satisfies $(H)$ by Lemma~\ref{lemcheckH}.
By the compactness established in Step 2, together with the uniqueness of the positive radial solution to the limiting equation, up to a subsequence $\Lambda_n\to\Lambda_*>0$ and
\[
v_n\to v_*
\quad\text{strongly in }H^1_{\rm rad}(\R^N)
\text{ and in }C^1_{\rm loc}([0,\infty)),
\]
where $v_*$ is a positive radial solution of
\[
-\Delta v_*+\Lambda_*v_*=v_*^{j-1},
\qquad v_*(0)=1.
\]
Note that 
\[
\Lambda_*=Q_j(0)^{2-j},
\qquad
v_*(x)=\Lambda_*^{1/(j-2)}
Q_j(\sqrt{\Lambda_*}x).
\]
By the pure-power spectral theory
\cite[Lemmas~2.1--2.2]{CGNT2008},
$m_{\rm rad}(v_*)=1$ and $\nu(v_*)=0$. The uniqueness for the limiting equation further yield
\[
v_a:= \frac1{a} u_a\left(\frac{x}{\sqrt{h(a)}}\right) \to v_*,
\qquad
\Lambda_a := \frac{\lambda_a}{h(a)} \to Q_j(0)^{2-j}.
\]

Let $\widehat D^{(j)}(A,\Lambda)$ denote the
local matching function associated the pure-power nonlinearity $|t|^{j-2}t$. For $\Lambda$ sufficiently close to $\Lambda_*$,
\[
\widehat D^{(j)}
\left(Q_j(0)\Lambda^{1/(j-2)},\Lambda\right)=0
\]
Differentiating this identity with respect
to $\Lambda$ and computing directly yields 
\[
\widehat D^{(j)}_\Lambda(1,\Lambda_*)
=-\frac{\widehat D^{(j)}_A(1,\Lambda_*)}
{(j-2)\Lambda_*}.
\]
Since $m_{\rm rad}(v_*)=1$ and $\nu(v_*)=0$,
by \eqref{eq:orient} we have
\[
\widehat D^{(j)}_A(1,\Lambda_*)>0.
\]
Consequently,
\[
\widehat D^{(j)}_\Lambda(1,\Lambda_*)<0.
\]
By continuity, there exist $\delta,c>0$,
with $\delta<\Lambda_*$, such that
\[
\widehat D^{(j)}_\Lambda(1,\Lambda)\le -c
\qquad\text{for }
|\Lambda-\Lambda_*|\le\delta.
\]
Let $\widehat D^{[a]}(A,\Lambda)$
denote the matching function associated with
the rescaled nonlinearity $g_a$, constructed
using the same matching radius as
$\widehat D^{(j)}$. Then $\widehat D^{[a]}\to\widehat D^{(j)}$ in $C^1$ on a sufficiently small closed neighborhood
of $(1,\Lambda_*)$.
After decreasing $\delta$ if necessary, we have
\[
\widehat D^{[a]}_\Lambda(1,\Lambda)
\le-\frac c2
\qquad\text{for }
|\Lambda-\Lambda_*|\le\delta,
\]
whenever $a$ is sufficiently close to the
indicated endpoint.
Thus the function $\Lambda\mapsto\widehat D^{[a]}(1,\Lambda)$
is strictly decreasing on this interval
and has at most one zero there.
Since existence at every positive initial
height has already been established, there exists a unique pair $(u_a,\lambda_a)$ consisting of a positive radial classical solution and a positive frequency, with $u_a(0)=a$ for all $a$
sufficiently close to the indicated endpoint.

Finally, let
\[
\mathcal L_a:=-\Delta+\Lambda_a-g_a'(v_a), \qquad \mathcal L_*:=-\Delta+\Lambda_*-(j-1)v_*^{j-2}.
\]
A direct computation yields
\[
\|\Lambda_a-g_a'(v_a)
-\Lambda_*+(j-1)v_*^{j-2}\|_{L^\infty(\R^N)}
\rightarrow0,
\]
implying that $\mathcal L_a-\mathcal L_*$
is a bounded self-adjoint perturbation
whose operator norm tends to zero.
Since $\mathcal L_*$ has exactly one negative
radial eigenvalue and no radial kernel,
by the min-max principle~\cite{Kato1995}, for $a$ sufficiently
close to the indicated endpoint,
$\mathcal L_a$ also has exactly one negative
radial eigenvalue and no radial kernel. Returning to the original problem, this proves
\[
m_{\rm rad}(u_a)=1,\qquad \nu(u_a)=0,
\]
completing the proof.
\end{proof}

\begin{lemma} \label{lemcheckH}
	Assume additionally in Proposition~\ref{lem:basic} that for some $2<j_0<2^*$ and $c_0>0$,
\begin{equation} \label{eq:basic_pohoz_condition}
 \begin{gathered}
 2^*G(t) \ge tg(t)  \quad(t>0), \\
 g(t)\ge c_0t^{j_0-1}\quad\text{for all sufficiently small }t>0.
 \end{gathered}
\end{equation}
Then the hypothesis $(H)$ holds.
\end{lemma}

\begin{proof}
Suppose that a solution of \eqref{eqofradialu} with
$\lambda=0$ remains positive on $[0,\infty)$.
Since $g>0$ on $(0,\infty)$, it is strictly decreasing
and its limit is zero, by \eqref{eq:basic_ivp_integral}.
Set $J=-r^{N-1}u'$. Then $J'=r^{N-1}g(u)>0$ and
\[
 u(r)=\int_r^\infty t^{1-N}J(t)\,dt
 \ge\frac{J(r)}{(N-2)r^{N-2}}.
\]
For large $r$, \eqref{eq:basic_pohoz_condition} also implies
$J(r)\ge\int_{r/2}^r t^{N-1}g(u(t))\,dt
\ge Cr^Nu(r)^{j_0-1}$. Thus
\[
 u(r)=O(r^{-2/(j_0-2)}),\qquad
 |u'(r)|\le (N-2)u(r)/r.
\]
The energy identity yields
$E_0(r)=(N-1)\int_r^\infty u'(t)^2/t\,dt
=O(r^{-2-4/(j_0-2)})$, where
$E_0=u'^2/2+G(u)$. Then, by radial Pohozaev identity
\cite{Pohozaev1965}, we obtain
\[
 \begin{aligned}
 \mathcal P&=r^NE_0+\frac{N-2}{2}r^{N-1}uu',\\
 \mathcal P'&=r^{N-1}\left(NG(u)-\frac{N-2}{2}ug(u)\right)
 \ge0.
 \end{aligned}
\]
Since $j_0<2^*$, the estimates imply
$\mathcal P(0)=\mathcal P(\infty)=0$. Hence
$\mathcal P\equiv0$, so $tG'(t)=2^*G(t)$ on $(0,a)$.
It follows that $g(t)=Ct^{2^*-1}$ there, contradicting
the lower bound in \eqref{eq:basic_pohoz_condition}.
\end{proof}

As a consequence of Proposition~\ref{lem:basic}, we have the following result.

\begin{lemma}\label{lem:pure-power-spectral-limit}
Let $g_k$ be nonlinearities satisfying $(g_1)$, with
$g_k(t)\to |t|^{j-2}t$ in $C^1_{\rm loc}(\R)$
for some $2<j<2^*$, where $N\ge3$. If $\Lambda_k>0$
and $v_k\in H^1_{\rm rad}(\R^N)\cap C^2(\R^N)$ satisfy
$-\Delta v_k+\Lambda_kv_k=g_k(v_k)$, $v_k>0$, $v_k(0)=1$,
then, for all sufficiently large $k$,
\[
 m_{\rm rad}(v_k)=1,\qquad \nu(v_k)=0.
\]
\end{lemma}

\begin{proof}
For any subsequence, Proposition~\ref{lem:basic} \textup{(i)}
and the pure-power
uniqueness theorem \cite{Kwong1989} imply convergence,
up to a subsequence, to the unique normalized-height
pure-power state $(v_*,\Lambda_*)$, with $\Lambda_*>0$.
Local uniform convergence and radial monotonicity imply
uniform convergence on $[0,\infty)$. Hence
\[
 \|\Lambda_k-g_k'(v_k)-\Lambda_*+
                   (j-1)v_*^{j-2}\|_\infty\to0.
\]
The limiting radial operator has exactly one negative
eigenvalue and trivial kernel by
\cite[Lemmas~2.1--2.2]{CGNT2008}, and its essential
spectrum is bounded away from zero. The min-max
principle \cite{Kato1995} gives the assertion, since the same
argument applies to every subsequence.
\end{proof}

\subsection{Proof of Theorem~\ref{th:graph}}

\begin{proof}[Proof of Theorem~\ref{th:graph}]

Let $u$ be a positive radial solution of \eqref{eqonRNforg}. Write
\[
a=u(0),\qquad
f(t)=g(t)-\lambda t=t(h(t)-\lambda).
\]
Next, the proof is divided into six steps.

\vskip0.1in
\textit{Step 1: Positivity of auxiliary functions}

Set
\[
z=-u'>0,\qquad
\omega=\frac{rz}{u},\qquad
H_0=N-\frac{rf(u)}{z}.
\]
We use a dot to denote differentiation with
respect to $\xi=\ln r$, so that
\[
\dot w=r\frac{\mathrm dw}{\mathrm dr}.
\]
Since
\[
z'=f(u)-\frac{N-1}{r}z,
\]
direct differentiation yields
\begin{equation}\label{eq:general-profile-system}
\dot\omega=\omega(2+\omega-H_0),
\qquad
\dot H_0=r^2f'(u)-H_0(N-H_0).
\end{equation}
Let
\[
D=\frac{N}{N-2}\omega-H_0, \qquad
K=r^2\frac{f(u)}u
-\frac{N}{N-2}\omega(N-2-\omega).
\]
Using
\[
r^2\frac{f(u)}u=\omega(N-H_0),
\]
we obtain $K=\omega D$. In this step we will prove 
\begin{equation} \label{KandD>0}
	K(r)>0,\qquad D(r)>0 \qquad\text{for all }r>0.
\end{equation}

The regularity of $u$ at the origin yields
\[
u(r)=a+O(r^2),\qquad z(r)=O(r),
\]
and hence
\[
\lim_{r\downarrow0}r^{N-2}u(r)^2K(r)=0.
\]
On the other hand, writing
\[
r^{N-2}u^2K =r^Nuf(u)-Nr^{N-1}uz+\frac{N}{N-2}r^Nz^2,
\]
the exponential decay of $u$ and $z$ implies
\[
\lim_{r\to\infty}r^{N-2}u(r)^2K(r)=0.
\]
Define
\[
F_0(t)=\frac4{N-2}(h(t)-\lambda)-B(t).
\]
Since
\[
f'(t)=h(t)-\lambda+B(t),
\]
it follows from \eqref{eq:general-profile-system}
that
\begin{equation}\label{eq:general-K-identity}
\frac{\mathrm d}{\mathrm d\xi}
\left(r^{N-2}u^2K\right)
=r^Nu^2\omega F_0(u).
\end{equation}
By $(h_1)$, $F_0$ is strictly increasing
on $(0,\infty)$. Since $u$ is strictly decreasing,
the function $r\mapsto F_0(u(r))$ is strictly
decreasing. Moreover, $g'(0)=0$ implies
\[
h(t)\to0,\qquad
B(t)=g'(t)-h(t)\to0
\qquad\text{as }t\downarrow0.
\]
Consequently,
\[
\lim_{r\to\infty}F_0(u(r))
=-\frac4{N-2}\lambda<0.
\]
The two limits of $r^{N-2}u^2K$,
together with \eqref{eq:general-K-identity},
yield that $F_0(u(r))$ must attain positive
values and changes sign exactly once from positive to negative. It follows that $r^{N-2}u^2K$ first increases and then decreases to zero. Therefore, $K(r)>0$ for all $r > 0$. Recalling $K=\omega D$, we get \eqref{KandD>0}.

\vskip0.1in
\textit{Step 2: Transformation of the linearized equation}

To estimate the number of zeros of the regular solution
of the linearized equation, we first derive an auxiliary
one-dimensional Schr\"odinger equation.

Let $\phi$ be the unique regular solution of
\[
 -\phi''-\frac{N-1}{r}\phi'-f'(u)\phi=0,
 \qquad \phi(0)=1,\quad \phi'(0)=0.
\]
Differentiating the radial equation for $u$
with respect to $r$, we obtain
\[
z''+\frac{N-1}{r}z'
+\left(f'(u)-\frac{N-1}{r^2}\right)z=0.
\]
Set
\[
w=\frac{\phi}{z},
\qquad
H=\ln\left(r^{(N-2)/2}z\right).
\]
A direct computation yields
\[
\ddot w+2\dot H\dot w+(N-1)w=0,
\qquad
\dot H=\frac N2-H_0.
\]
Consequently, the function
\[
W=-e^H\dot w
\]
satisfies
\[
\mathcal LW=0,
\]
where
\[
\mathcal L
=-\frac{\mathrm d^2}{\mathrm d\xi^2}
+\dot H^2-\ddot H-(N-1).
\]

Taking
\[
G=r^{(N-2)/2}u,
\]
we have
\begin{equation}\label{eq:general-LG}
\begin{aligned}
\frac{\mathcal LG}{G}
&=r^2\left(f'(u)+\frac{f(u)}u\right)
-2H_0(N-H_0)\\
&=2(N-H_0)D-r^2F_0(u).
\end{aligned}
\end{equation}
Furthermore, differentiating
$D=N\omega/(N-2)-H_0$ yields
\begin{equation}\label{eq:general-D-dot}
\dot D
=r^2F_0(u)-(N-H_0-\omega)D.
\end{equation}

\textit{Step 3: An upper bound for the sum of the radial Morse index
plus nullity}

Define
\[
\chi(r)=-ru'(r)-(N-2)u(r)
=(\omega(r)-(N-2))u(r).
\]
It follows from a direct computation that 
\[
\chi'(r)=rf(u(r)).
\]
Since $h$ is strictly increasing and $u$ is
strictly decreasing, $f(u(r))$ changes sign
at most once.
By the proof of Proposition~\ref{lem:basic}, $f(a)>0$, whereas
$f(u(r))<0$ for all sufficiently large $r$.
Hence there exists a unique radius $r_1>0$
such that
\[
f(u(r))>0\quad(0<r<r_1),
\qquad
f(u(r))<0\quad(r>r_1).
\]
Thus $\chi$ first increases and then decreases.
Moreover,
\[
\chi(0)=-(N-2)a<0,
\qquad
\lim_{r\to\infty}\chi(r)=0.
\]
Since $\chi$ is strictly decreasing on
$(r_1,\infty)$, it is positive there.
Consequently, there exists a unique $R>0$
such that $\chi(R)=0$
and
\begin{equation}\label{eq:general-omega-sign}
\begin{cases}
\omega(r)<N-2,&0<r<R,\\
\omega(r)>N-2,&r>R.
\end{cases}
\end{equation}
The radius $R$ used in this comparison may
differ from the matching radius introduced
in Proposition~\ref{lem:basic}.

Next we estimate the number of zeros of $\phi$
on $(0,R]$. Take
\[
G_*
=\frac{r^{N/2}u^{1+N/(N-2)}}{z}.
\]
Since
\[
\frac{\mathrm d}{\mathrm d\xi}
\ln\left(\frac{G_*}{G}\right)=-D,
\]
we deduce from \eqref{eq:general-LG} and
\eqref{eq:general-D-dot} that
\[
\begin{aligned}
\frac{\mathcal LG_*}{G_*}
={}&2(N-H_0)D-r^2F_0(u) +\dot D+(N-2-2\omega)D-D^2\\
={}&2(N-1)
\left(1-\frac{\omega}{N-2}\right)D.
\end{aligned}
\]
By \eqref{KandD>0} and
\eqref{eq:general-omega-sign}, we obtain
\[
\mathcal LG_*>0
\qquad\text{for }0<r<R.
\]

Near the origin, the radial equation yields
\[
z(r)=\frac{f(a)}N r+o(r),
\qquad
z'(r)=\frac{f(a)}N+o(1),
\]
while
\[
\phi(r)=1+O(r^2),
\qquad
\phi'(r)=O(r).
\]
Consequently,
\[
W(r)\sim r^{(N-2)/2},
\qquad
G_*(r)\sim C_*r^{(N-2)/2}
\]
for some $C_*>0$. Moreover,
\[
\dot W=O(r^{(N-2)/2}),
\qquad
\dot G_*=O(r^{(N-2)/2}).
\]
In particular,
\[
\lim_{\xi\to-\infty}
(G_*\dot W-\dot G_*W)=0.
\]

Since $\mathcal LW=0$, we have
\[
\frac{\mathrm d}{\mathrm d\xi}
(G_*\dot W-\dot G_*W)
=W\mathcal LG_*.
\]
As long as $W>0$ on $(0,R)$, it follows that
\[
\frac{\mathrm d}{\mathrm d\xi}
\left(\frac{W}{G_*}\right)
=\frac{G_*\dot W-\dot G_*W}{G_*^2}>0.
\]
Since $W/G_*$ has a strictly positive limit
at the origin, a first zero of $W$ in $(0,R]$
is impossible. Hence
\[
W>0\qquad\text{on }(0,R].
\]
Recalling that $W=-e^H\dot w$, we conclude
that $\phi/z$ is strictly decreasing on
$(0,R]$. Since $z>0$, the function $\phi$
has at most one zero in $(0,R]$.

Then we consider the exterior interval
$(R,\infty)$. A direct computation shows
\[
L_{\rm rad}\chi=(N-2)uB(u)-2f(u).
\]
Using $\chi'=rf(u)$, when $r > R$ we obtain
\[
\begin{aligned}
L_{\rm rad}\left(\frac{\chi}{r}\right)
&=\frac1rL_{\rm rad}\chi
+\frac2{r^2}\chi'
+\frac{N-3}{r^3}\chi\\
&=\frac ur\left(
(N-2)B(u)
+\frac{N-3}{r^2}(\omega-(N-2))
\right)>0,
\end{aligned}
\]
where the strict inequality follows from
$B(u)=uh'(u)>0$, $N\ge3$ and $\omega>N-2$.
Thus
\[
\zeta(r):=\frac{\chi(r)}r
\]
is a strictly positive supersolution of
$L_{\rm rad}\zeta=0$ on $(R,\infty)$.
By the ground state representation formula,
\[
\int_{\{|x|>R\}}
\left(|\nabla\eta|^2-f'(u)\eta^2\right) dx =
\int_{\{|x|>R\}}
\zeta^2\left|\nabla\left(\frac{\eta}{\zeta}\right)\right|^2
 dx
+\int_{\{|x|>R\}}\frac{L\zeta}{\zeta}\eta^2 dx
\]
for every $\eta\in C_c^\infty(\{|x|>R\})$.
By approximation and Fatou's lemma, the quadratic
form of $L$ is strictly positive on every nonzero
function in $H^1_0(\{|x|>R\})$. If $\phi$ had two zeros in $[R,\infty)$,
its restriction to the annulus between these
zeros, extended by zero, would contradict this
strict positivity. Hence $\phi$ has at most
one zero in $[R,\infty)$. Furthermore, if $\phi$ is a radial kernel vector, then it decays exponentially at infinity by
Proposition~\ref{lem:basic}. In this case even one
zero in $[R,\infty)$ would contradict the same
strict positivity, by restricting $\phi$ to
the exterior of that zero.

Combining the interior and exterior estimates,
we conclude that $\phi$ has at most two zeros
in $(0,\infty)$, and at most one zero if it is
a radial kernel vector. By the radial Sturm
oscillation theorem and Proposition~\ref{lem:basic},
\begin{equation}\label{eq:general-index-bound}
m_{\rm rad}(u)+\nu(u)\le2.
\end{equation}

\textit{Step 4: Transversality with respect to the frequency}

Let $\widehat D(a,\lambda)$ be the matching
function constructed in Proposition~\ref{lem:basic}.
Suppose by contradiction that
\[
\widehat D_\lambda(a,\lambda)=0.
\]

As in the proof of Proposition \ref{lem:basic}, the radial positive solution $u$ can be obtained by connecting the interior and exterior solutions with a matching condition $\widehat D(a,\lambda)=0$. The derivatives with respect to $\lambda$ at fixed initial height of the interior and exterior solutions agree in value at the matching radius, and the condition $\widehat D_\lambda=0$ ensures that their radial derivatives with respect to $r$ agree there
as well. This provides a global regular radial solution $\varpi$ of
\[
L_{\rm rad}\varpi=-u,\qquad \varpi(0)=\varpi'(0)=0.
\]
where both $\varpi$ and $\varpi'$ decay exponentially at
infinity.

On the other hand, the derivative with respect to $b$ at fixed frequency of the exterior solution and extending it to $(0,\infty)$ provide a nontrivial solution $\psi$ satisfying $L_{\rm rad}\psi=0$, which decays exponentially at infinity.

If $\psi$ is regular at the origin, we may
normalize it by $\psi(0)=1$, so that
$\psi=\phi$. In this case,
\[
\nu(u)=1,\qquad m_{\rm rad}(u)=1
\]
by \eqref{eq:general-index-bound} and
Proposition~\ref{lem:basic}. The radial Sturm
oscillation theorem implies that $\psi$
has exactly one zero.

If $\psi$ is singular at the origin, a standard argument of reduction of order from the regular solution $\phi$ near the origin allows us to normalize $\psi$ so that
\[
\psi(r)\sim r^{2-N},
\qquad
\psi'(r)\sim-(N-2)r^{1-N}
\qquad\text{as }r\downarrow0.
\]
In particular, $\psi$ is positive near the
origin. Using
\[
r^{N-1}(\psi'\phi-\psi\phi')=-(N-2),
\]
we obtain
\begin{equation}\label{eq:general-psi-ratio}
\left(\frac{\psi}{\phi}\right)'
=-\frac{N-2}{r^{N-1}\phi^2}
\end{equation}
on every interval on which $\phi$ does not vanish. Let $0<r_1<\cdots<r_k$ be the zeros of $\phi$. The quotient $\psi/\phi$ is strictly decreasing
on each nodal interval of $\phi$.
It tends to $+\infty$ at the origin and to
$-\infty$ as $r\uparrow r_1$. At each zero $r_i$, since
\[
\psi(r_i)\phi'(r_i)
=(N-2)r_i^{1-N}>0,
\]
the quotient $\psi/\phi$ decreases from $+\infty$
to $-\infty$ between consecutive zeros of $\phi$.
It follows that $\psi$ has exactly one zero
in $(0,r_1)$ and exactly one zero between
each pair of consecutive zeros of $\phi$.
On the last nodal interval, $\psi/\phi$ tends
to zero at infinity. Indeed, on a sufficiently
large exterior interval where $\psi$ has no zeros, since $\psi$ decays exponentially, the integral of
\[
\left(\frac{\phi}{\psi}\right)'
=\frac{N-2}{r^{N-1}\psi^2}.
\]
diverges at infinity.
Together with \eqref{eq:general-psi-ratio},
this shows that $\psi/\phi$ remains positive after the last zero of $\phi$.
Hence, $\psi$ and $\phi$ have the same number of zeros in $(0,\infty)$.

We have proved that $\psi$ has either one or two zeros. Moreover, if it has two zeros,
then $\psi$ is necessarily singular at the origin.

For every regular radial function $v$ for which
$v$ and $v'$ decay exponentially at infinity,
and for which the following integrals are
absolutely convergent, integration by parts yields
\[
\int_0^\infty\psi L_{\rm rad}v r^{N-1} dr =\left[r^{N-1}(v\psi'-v'\psi)\right]_0^\infty =c_0v(0),
\]
where
\[
c_0=
\begin{cases}
0,&\text{if $\psi$ is regular at the origin},\\
N-2,&\text{if $\psi$ is singular at the origin}.
\end{cases}
\]
Applying this identity with $v=\varpi$, and using
$L_{\rm rad}\varpi=-u$ and $\varpi(0)=0$, we obtain
\begin{equation}\label{eq:general-moment-1}
\int_0^\infty\psi u r^{N-1} dr=0.
\end{equation}
Similarly, since
\[
L_{\rm rad}(ru')=2f(u)=2u(h(u)-\lambda)
\]
and $(ru')(0)=0$, we deduce that
\begin{equation}\label{eq:general-moment-2}
\int_0^\infty\psi uh(u)r^{N-1} dr=0.
\end{equation}
Moreover, taking $v=u$ and using
\[
L_{\rm rad}u=f(u)-uf'(u)=-uB(u),
\]
we obtain that
\begin{equation}\label{eq:general-moment-3}
\int_0^\infty\psi uB(u)r^{N-1} dr
=-c_0u(0)\le0.
\end{equation}

Suppose first that $\psi$ has exactly one zero
$s_1>0$. Subtracting $h(u(s_1))$ times
\eqref{eq:general-moment-1} from
\eqref{eq:general-moment-2}, we obtain
\[
\int_0^\infty
\psi u\bigl(h(u)-h(u(s_1))\bigr)
r^{N-1} dr=0.
\]
However, $\psi$ is positive before $s_1$ and
negative after $s_1$, while $h(u(r))$ is
strictly decreasing. Hence the integrand is
strictly positive for $r\ne s_1$, a contradiction.

Suppose next that $\psi$ has exactly two zeros
$0<s_1<s_2$. In this case $\psi$ is singular
at the origin, so that $c_0=N-2>0$.
Set
\[
\mathcal B(t)=B(h^{-1}(t)),
\qquad
t_i=h(u(s_i)),\quad i=1,2.
\]
Since $h(u(r))$ is strictly decreasing,
$t_1>t_2$. Let $\mathcal P(t)=\alpha t+\beta$
be the affine function satisfying
\[
\mathcal P(t_i)=\mathcal B(t_i),
\qquad i=1,2.
\]
By the convexity of $\mathcal B$,
\[
\mathcal B(t)-\mathcal P(t)
\begin{cases}
\le0,&t_2\le t\le t_1,\\
\ge0,&t\notin[t_2,t_1],
\end{cases}
\]
for every $t\in h((0,\infty))$.
Since $\psi$ has the sign pattern $+,-,+$,
we obtain
\[
\psi(r)
\bigl(B(u(r))-\mathcal P(h(u(r)))\bigr)
\ge0
\qquad(r>0).
\]
Consequently, \eqref{eq:general-moment-1},
\eqref{eq:general-moment-2} and \eqref{eq:general-moment-3} imply
\[
\begin{aligned}
0
&\le\int_0^\infty
\psi u\bigl(B(u)-\mathcal P(h(u))\bigr)
r^{N-1} dr\\
&=\int_0^\infty\psi uB(u)r^{N-1} dr\\
&=-(N-2)u(0)<0.
\end{aligned}
\]
This is again a contradiction.

We conclude that
\begin{equation}\label{eq:general-transversality}
\widehat D_\lambda(a,\lambda)\ne0
\end{equation}
at every positive radial solution.

\vskip0.1in
\textit{Step 5: The global frequency curve}

By \eqref{eq:general-transversality} and the
implicit function theorem, the positive radial
solutions near any given solution form a local graph over the
initial height, with a $C^1$ frequency function.
Under the additional analytic assumptions of
Proposition~\ref{lem:basic}, the frequency function
is real analytic.

For each $a>0$, let
\[
\mathscr F(a)
=\left\{
\lambda>0: \text{there exists a positive radial solution of \eqref{eqonRNforg} with initial height }a
\right\}.
\]
By Proposition~\ref{lem:basic}, $\mathscr F(a)$ is
nonempty and compact. Moreover, every element
of $\mathscr F(a)$ is isolated by
\eqref{eq:general-transversality}.
Hence $\mathscr F(a)$ is finite.

We claim that $a\mapsto\#\mathscr F(a)$ is
locally constant. Fix $a_0>0$ and write
\[
\mathscr F(a_0)=\{\lambda_1,\ldots,\lambda_k\}.
\]
Choose pairwise disjoint open neighborhoods
of the $\lambda_i$ such that the implicit
function theorem gives exactly one local
graph in each neighborhood for $a$ close
to $a_0$. If additional solutions existed at heights
$a_n\to a_0$ with frequencies outside these
neighborhoods, the compactness established
in Proposition~\ref{lem:basic} would yield a
subsequence converging to a positive radial
solution with initial height $a_0$ and
frequency outside the chosen neighborhoods.
This contradicts the definition of
$\mathscr F(a_0)$.
Thus $\#\mathscr F(a)=k$ for all $a$ sufficiently
close to $a_0$.

By the assumed pure-power limit at zero \eqref{conditionato0} and
Proposition~\ref{lem:basic}, there exists exactly one
positive radial solution at each sufficiently
small initial height. Since $(0,\infty)$ is
connected and $a\mapsto\#\mathscr F(a)$ is
locally constant, we conclude that
\[
\#\mathscr F(a)=1
\qquad\text{for every }a>0.
\]
We denote the resulting frequency
curve by $\lambda=\ell(a)$.

We next determine the sign of
$\widehat D_\lambda$.
For fixed $a>0$, define
\[
\mathcal N_a
=\{\lambda>0:
u(\cdot;a,\lambda)
\text{ has a zero in }(0,\infty)\},
\]
where $u(\cdot;a,\lambda)$ is the solution of \eqref{eqofradialu}. As shown in Proposition~\ref{lem:basic}, this set is
open, bounded and contains an interval
$(0,\varepsilon)$.
Moreover, every positive boundary point of
$\mathcal N_a$ gives rise to a positive radial
solution of initial height $a$.
By uniqueness, $\ell(a)$ is its only positive
boundary point. Therefore,
\[
\mathcal N_a=(0,\ell(a)).
\]
The sign characterization of the matching
function in Proposition~\ref{lem:basic} now yields
\[
\widehat D(a,\lambda)>0
\quad\text{for }\lambda<\ell(a),
\]
and
\[
\widehat D(a,\lambda)<0
\quad\text{for }\lambda>\ell(a),
\]
whenever $\lambda$ is sufficiently close to
$\ell(a)$. Together with
\eqref{eq:general-transversality}, this proves
\[
\widehat D_\lambda(a,\ell(a))<0.
\]

Differentiating the identity $\widehat D(a,\ell(a))=0$ with respect to $a$, we obtain
\[
\ell'(a)
=-\frac{\widehat D_a(a,\ell(a))}
{\widehat D_\lambda(a,\ell(a))}.
\]
Hence
\[
\operatorname{sgn}\ell'(a)
=\operatorname{sgn}\widehat D_a(a,\ell(a)).
\]
Combining this identity with
\eqref{eq:orient},
\eqref{eq:general-index-bound} and
$m_{\rm rad}(u_a)\ge1$, we conclude that
\[
\begin{array}{c|ccc}
(m_{\rm rad}(u_a),\nu(u_a))&(1,0)&(1,1)&(2,0)\\ \hline
\operatorname{sgn}\ell'(a)&+&0&-
\end{array}
\]

\textit{Step 6: Endpoint behavior and counting the number $n_0(\la)$}

By the pure-power limit at zero \eqref{conditionato0} and
Proposition~\ref{lem:basic},
\[
\frac{\ell(a)}{h(a)}
\rightarrow Q_{j_-}(0)^{2-j_-}
\qquad\text{as }a\downarrow0.
\]
Since $h(a)\to0$ as $a\downarrow0$, it follows
that $\ell(a)\to0$.
Moreover, $m_{\rm rad}(u_a)=1$, $\nu(u_a)=0$ and $\ell'(a)>0$ for
all sufficiently small $a>0$.

Suppose now that the pure-power limit at
infinity \eqref{conditionatoinfty} also holds. By the same argument,
\[
\frac{\ell(a)}{h(a)}
\rightarrow Q_{j_+}(0)^{2-j_+}
\qquad\text{as }a\to\infty,
\]
and $\ell'(a)>0$ for all sufficiently large $a$.
The rescaled convergence at infinity implies
that, for every $t>0$,
\[
\frac{h(at)}{h(a)}\rightarrow t^{j_+-2}.
\]
Since $j_+>2$ and $h$ is strictly increasing,
we necessarily have $h(a)\to\infty$.
Consequently,
\[
\ell(a)\to\infty
\qquad\text{as }a\to\infty.
\]

Assume that the analytic hypotheses
of Proposition~\ref{lem:basic} hold.
Since $\ell'$ is positive near both endpoints,
all its zeros are contained in a compact
subinterval of $(0,\infty)$.
The real analyticity of $\ell$ and the fact
that $\ell'$ is not identically zero imply
that $\ell$ has only finitely many stationary
points.

The limits of $\ell(a)$ as $a \downarrow 0$ and $a \to \infty$ also yield that every $\la > 0$ is attained and that each level set
\[
\{a>0:\ell(a)=\lambda\}
\]
is compact. By analyticity, each such level
set is finite. At a regular value, all
intersections are transverse. Since
$\ell(a)-\lambda$ is negative near zero
and positive near infinity, the number of
intersections is odd.

Finally, strict monotonicity near both
endpoints, together with the positivity
and continuity of $\ell$ on compact height
intervals, implies that the number of
positive radial solutions is one for all
sufficiently small and all sufficiently
large positive frequencies.
\end{proof}

\begin{remark}\label{rem:general-power-superposition}
 Let $N = 3$ and
 \begin{equation*}
	g(t) = \sum_{i=1}^n b_i|t|^{p_i-2}t, \qquad 2 < p_1 < \cdots < p_n \le 6,  \qquad b_i > 0, \qquad n \ge 2.
 \end{equation*}
 One can see that $(g_1)$, $(h_1)$-$(h_2)$ and \eqref{eq:basic_pohoz_condition} hold. The analyticity and holomorphic extension assumptions are satisfied in this case. Moreover, \eqref{eq:basic_rescaled} holds with $j = p_1$ as $a \downarrow 0$. When $p_n < 6$, \eqref{eq:basic_rescaled} also holds with $j = p_n$ as $a \to \infty$.
\end{remark}

\subsection{A supersolution criterion}

Throughout this subsection we work under the hypotheses of
Theorem~\ref{th:graph}. Fix a positive radial solution $u$ with
$u(0)=a$ and $\lambda=\ell(a)$. By Theorem~\ref{th:graph},
$\ell'(a)>0$ if and only if $m_{\rm rad}(u)=1$ and $\nu(u)=0$.
In the proof of that theorem, the comparison function $G_*$
is a strict supersolution only where $\omega<N-2$.
We show that a positive supersolution on the entire interval
$0<r<\infty$, with the endpoint behavior specified below,
suffices to establish both spectral conclusions $m_{\rm rad}(u)=1$ and $\nu(u)=0$.

Recall that $g(t)=t h(t)$ for $t>0$ and that $\phi$ solves
\[
 -\phi''-\frac{N-1}{r}\phi'+(\lambda-g'(u))\phi=0,
 \qquad \phi(0)=1,\quad \phi'(0)=0.
\]
We use $\xi=\ln r$ and denote differentiation with respect
to $\xi$ by a dot. Set
\[
 z=-u'>0,\qquad H=\ln\bigl(r^{(N-2)/2}z\bigr),\qquad
 W=-e^H\frac{d}{d\xi}\left(\frac{\phi}{z}\right).
\]
As proved in Theorem~\ref{th:graph},
\[
 \mathcal L W=0,\qquad
 \mathcal L=-\frac{d^2}{d\xi^2}+\dot H^2-\ddot H-(N-1).
\]

\begin{lemma}\label{lem:wr}
Suppose that there exist a locally finite set
$\mathcal S\subset\mathbb R$ and a positive function
\[
 \widetilde G\in C(\mathbb R)
 \cap W^{2,1}_{\rm loc}(\mathbb R\setminus\mathcal S)
\]
satisfying the following conditions:
\begin{itemize}
\item[(i)]
$\widetilde G$ is a supersolution of $\mathcal L$ in
the sense that $ \mathcal L\widetilde G\ge0$ a.e. in $\mathbb R\setminus\mathcal S$ and $\mathcal L\widetilde G>0$ almost everywhere
on some nonempty open interval
$I\subset\mathbb R\setminus\mathcal S$.
\item[(ii)]
For every $\xi_0\in\mathcal S$, the derivative
$\dot{\widetilde G}$ admits finite one-sided limits
satisfying $\dot{\widetilde G}(\xi_0^+)
 \le \dot{\widetilde G}(\xi_0^-)$.
\item[(iii)]
There exists $\sigma>0$ such that
\[
 |\widetilde G(\xi)|+|\dot{\widetilde G}(\xi)|
 =
 \begin{cases}
 O(r^{(N-2)/2}),&\text{as }r\downarrow0,\\
 O(e^{-\sigma r}),&\text{as }r\to\infty,
 \end{cases}
 \qquad r=e^\xi.
\]
\end{itemize}
Then $\phi$ has exactly one zero in $(0,\infty)$.
Moreover,
\[
 m_{\rm rad}(u)=1,\qquad \nu(u)=0,
 \qquad \ell'(a)>0.
\]
\end{lemma}

\begin{proof}

\textit{Step 1: Positivity of $W$}

The definition of $W$ and the equation
\[
 \frac{d^2}{d\xi^2}\left(\frac{\phi}{z}\right)
 +2\dot H\frac{d}{d\xi}\left(\frac{\phi}{z}\right)
 +(N-1)\frac{\phi}{z}=0
\]
yield
\begin{equation}\label{eq:wr_W_identities}
 W =r^{(N-2)/2}\left(\frac{rz'}{z}\phi-r\phi'\right), \qquad
 \dot W =-\dot H W+(N-1)r^{(N-2)/2}\phi.
\end{equation}
Since $z(0)=0$ and $z'(0)=(g(a)-\lambda a)/N>0$,
we have $rz'/z\to1$ and $\dot H=(N-2)/2+rz'/z\to N/2$
as $r\downarrow0$. Using $\phi(0)=1$ and $\phi'(0)=0$ in
\eqref{eq:wr_W_identities}, we obtain
\begin{equation}\label{eq:wr_W_origin}
 W\sim r^{(N-2)/2},\qquad
 \dot W\sim\frac{N-2}{2}r^{(N-2)/2}
 \quad\text{as }r\downarrow0.
\end{equation}
In particular, $W$ is positive for all sufficiently negative $\xi$.

Define the Wronskian
\[
 J(\xi)=\widetilde G(\xi)\dot W(\xi)
 -\dot{\widetilde G}(\xi)W(\xi),
 \qquad \xi\in\mathbb R\setminus\mathcal S,
\]
and extend $J$ to $\mathbb R$ by setting
\[
 J(\xi_0):=J(\xi_0^+)
 \qquad\text{for every }\xi_0\in\mathcal S.
\]
By (iii) and \eqref{eq:wr_W_origin},
$J=O(r^{N-2})\to0$ as $\xi\to-\infty$ since $N\ge3$.
Between junctions $J$ is locally absolutely continuous, and
$\mathcal LW=0$ yields
\begin{equation}\label{eq:wr_J_derivative}
 \dot J=\widetilde G\ddot W-\ddot{\widetilde G}W
 =W\mathcal L\widetilde G
 \quad\text{a.e. on }\mathbb R\setminus\mathcal S.
\end{equation}
By continuity of $\widetilde G$, $W$ and $\dot W$,
at each $\xi_0\in\mathcal S$ we have
\begin{equation}\label{eq:wr_J_jump}
 J(\xi_0^+)-J(\xi_0^-)
 =W(\xi_0)\bigl(\dot{\widetilde G}(\xi_0^-)
                -\dot{\widetilde G}(\xi_0^+)\bigr).
\end{equation}

Suppose that $W$ has a first zero $\xi_*$. Then $W>0$
on $(-\infty,\xi_*)$. By \textup{(i)} and \textup{(ii)},
\eqref{eq:wr_J_derivative} and \eqref{eq:wr_J_jump} show
that $J$ is nondecreasing between junctions and has only
nonnegative jumps there. Since each compact interval contains
only finitely many junctions and $J(-\infty)=0$, we have
$J\ge0$ on $(-\infty,\xi_*)$. Thus
\[
 \frac{d}{d\xi}\left(\frac{W}{\widetilde G}\right)
 =\frac{J}{\widetilde G^2}\ge0
\]
between junctions. The quotient is continuous across the
junctions and hence nondecreasing on $(-\infty,\xi_*)$.
For any $\xi_1<\xi_*$ we obtain
\[
 0=\frac{W(\xi_*)}{\widetilde G(\xi_*)}
 \ge\frac{W(\xi_1)}{\widetilde G(\xi_1)}>0,
\]
a contradiction. Therefore $W>0$ on $\mathbb R$.

\vskip0.1in
\textit{Step 2: The radial Morse index}

Since
\[
 \frac{d}{d\xi}\left(\frac{\phi}{z}\right)=-e^{-H}W<0
\]
and $z>0$, the function $\phi$ has at most one zero in
$(0,\infty)$. By the proof of Proposition~\ref{lem:basic}, the number of
these zeros equals $m_{\rm rad}(u)$ and $m_{\rm rad}(u)\ge1$.
Hence $\phi$ has exactly one zero and $m_{\rm rad}(u)=1$.

\vskip0.1in
\textit{Step 3: Radial nondegeneracy}

By Step 1 and (i)-(ii), $J$ is nondecreasing
on $\mathbb R$ and strictly increasing on $I$. Since
$J(-\infty)=0$, there exist $c>0$ and $\xi_0$ such that
\begin{equation}\label{eq:wr_J_positive}
 J(\xi)\ge c\qquad(\xi\ge\xi_0).
\end{equation}
Suppose that $\nu(u)>0$. By the proof of Proposition~\ref{lem:basic}, the regular solution $\phi$ belongs to the radial kernel, and both
$\phi$ and $\phi'$ decay exponentially as $r\to\infty$.

To estimate $z'/z$, recall from the proof of Proposition~\ref{lem:basic} that
\[
 E_\lambda(r)=\tfrac12u'(r)^2+G(u(r))
 -\tfrac{\lambda}{2}u(r)^2\ge0,\qquad
 G(t)=\int_0^t g(s) ds.
\]
Since $g(0)=g'(0)=0$ and $u(r)\to0$, we have
$G(u(r))=o(u(r)^2)$. For all sufficiently large $r$,
\[
 z(r)^2\ge\lambda u(r)^2-2G(u(r))
 \ge\tfrac{\lambda}{2}u(r)^2.
\]
Then direct computations yield
\[
 \frac{z'}{z}=-\frac{N-1}{r}
 -(\lambda-h(u))\frac{u}{z}=O(1),
 \qquad \dot H=\frac{N-2}{2}+\frac{rz'}{z}=O(r).
\]
By \eqref{eq:wr_W_identities}, both $W$ and $\dot W$ decay
exponentially in $r$, possibly at a smaller rate. In view of
\textup{(iii)}, this implies $J(\xi)\to0$ as $\xi\to\infty$,
contradicting \eqref{eq:wr_J_positive}. Thus $\nu(u)=0$.
Theorem~\ref{th:graph} now yields $\ell'(a)>0$.
\end{proof}

The next estimate concerns the radial profile itself and
requires no assumption on the existence of a supersolution.

\begin{lemma}\label{lem:radial_profile_monotonicity}
Under the hypotheses of Theorem~\ref{th:graph}, let $u$ be
a positive radial solution \eqref{eqonRNforg} and set
\[
 z=-u',\qquad \omega =-\frac{ru'}u,\qquad
 H_0=N-\frac{r(g(u)-\lambda u)}{z}.
\]
Then
\begin{equation}\label{eq:strict_profile_monotonicity}
 \left(-\frac{u'(r)}{ru(r)}\right)'<0
 \qquad\text{for every }r>0.
\end{equation}
Equivalently,
\begin{equation}\label{eq:strict_C_positive}
 C(r):=H_0(r)- \omega(r)>0\qquad\text{for every }r>0.
\end{equation}
\end{lemma}

\begin{proof}
Let $a=u(0)$ and define
\[
 \rho(r)=-\frac{u'(r)}{ru(r)}
 =\frac{z(r)}{ru(r)}=\frac{\omega(r)}{r^2}>0.
\]
Since $r\omega'= \omega(2+\omega-H_0)$, we have
\begin{equation}\label{eq:rho_C}
 r\rho'=\frac{r\omega'-2\omega}{r^2}=-C\rho.
\end{equation}
This proves the equivalence of \eqref{eq:strict_profile_monotonicity}
and \eqref{eq:strict_C_positive}.

Let $B(t)=th'(t)=g'(t)-h(t)$. Since $g(0)=g'(0)=0$,
both $h(t)$ and $B(t)$ tend to zero as $t\downarrow0$.
The convex function $B\circ h^{-1}$ thus extends continuously
to zero with value zero. Applying convexity on $[0,h(t)]$
at $h(s)$ yields, for $0<s<t$,
\begin{equation}\label{eq:B_convex_estimate}
 0<B(s)\le\frac{h(s)}{h(t)}B(t)<B(t),
\end{equation}
where the strict inequalities follow from $h'>0$.
Differentiating the radial equation for $u$ shows
\[
 -z''-\frac{N-1}{r}z'
 +\left(\lambda-g'(u)+\frac{N-1}{r^2}\right)z=0.
\]
Substituting $z=ru\rho$ yields
\[
 0=-ru\rho''-\bigl((N+1)u+2ru'\bigr)\rho' +\bigl(-ru''-(N+1)u'+r(\lambda-g'(u))u\bigr)\rho.
\]
Using $u''+(N-1)u'/r=\lambda u-g(u)$ and $u'=-ru\rho$,
we obtain
\[
 \rho''+\left(\frac{N+1}{r}+2\frac{u'}u\right)\rho'
 =\rho\bigl(2\rho-B(u)\bigr).
\]
Multiplication by $r^{N+1}u^2$ shows
\begin{equation}\label{eq:rho_divergence}
 \bigl(r^{N+1}u^2\rho'\bigr)'
 =r^{N+1}u^2\rho\bigl(2\rho-B(u)\bigr).
\end{equation}

Since $z'(0)=(g(a)-\lambda a)/N>0$ and $z(0)=0$,
\[
 \rho(r)\to\frac{g(a)-\lambda a}{Na},\qquad
 \omega(r)\to0,\qquad
 H_0(r)\to N-\frac{g(a)-\lambda a}{z'(0)}=0
 \quad\text{as }r\downarrow0.
\]
It follows from \eqref{eq:rho_C} that
\begin{equation}\label{eq:rho_origin}
 \lim_{r\downarrow0}r^{N+1}u^2\rho'
 =-\lim_{r\downarrow0}r^Nu^2 C\rho=0.
\end{equation}
Choose $R>0$ so large that $0<h(u(r))\le\lambda/2$
for $r\ge R$. Then $-\Delta u+(\lambda/2)u\le0$ on this
exterior region. By the comparison argument in the proof of
Proposition~\ref{lem:basic}, applied with boundary radius $r\ge R$,
\begin{equation}\label{eq:rho_exterior_comparison}
 u(s)\le u(r)e^{-\sqrt{\lambda/2}(s-r)}
 \qquad(s\ge r\ge R).
\end{equation}
Integrating $(r^{N-1}z)'=-r^{N-1}(\lambda-h(u))u$
from $r$ to infinity and using the exponential decay of $z$,
we obtain
\[
\begin{aligned}
 z(r)&=\int_r^\infty
 \left(\frac{s}{r}\right)^{N-1}
 (\lambda-h(u(s)))u(s) ds\\
 &\le\lambda u(r)\int_0^\infty
 \left(1+\frac{t}{R}\right)^{N-1}
 e^{-\sqrt{\lambda/2}t} dt
 \le C_1u(r).
\end{aligned}
\]
Hence
\begin{equation}\label{eq:rho_infinity}
 0<\rho(r)\le C_1/r\rightarrow0
 \quad\text{as }r\to\infty.
\end{equation}

Suppose that $\rho'>0$ somewhere, and let $(r_1,r_2)$ be
a connected component of $\{r>0:\rho'(r)>0\}$. Since $\rho$
is positive and strictly increasing there, \eqref{eq:rho_infinity}
implies $r_2<\infty$. Define
\[
 P(r)=r^{N+1}u(r)^2\rho'(r).
\]
By maximality of the component and \eqref{eq:rho_origin},
$P(r_1)=P(r_2)=0$ and $P>0$ on $(r_1,r_2)$, where $P(0)$
is defined by continuity if $r_1=0$.
Fix $r_*\in(r_1,r_2)$. Applying the mean value theorem on
$[r_1,r_*]$ and $[r_*,r_2]$, we find $s_1<r_*<s_2$
in $(r_1,r_2)$ with $P'(s_1)>0$ and $P'(s_2)<0$.
By \eqref{eq:rho_divergence},
\[
 2\rho(s_1)-B(u(s_1))>0,\qquad
 2\rho(s_2)-B(u(s_2))<0.
\]
This contradicts the strict increase of $2\rho-B(u)$ on
$(r_1,r_2)$, since $\rho$ increases there, $u$ decreases
and $B$ is strictly increasing. We conclude that
\begin{equation}\label{eq:rho_nonincreasing}
 \rho'(r)\le0\qquad(r>0).
\end{equation}

Suppose $\rho'(r_0)=0$ for some $r_0>0$. Since $P\le0$
and $P(r_0)=0$, we have $P'(r_0)=0$. By
\eqref{eq:rho_divergence},
\begin{equation}\label{eq:rho_contact}
 2\rho(r_0)=B(u(r_0)).
\end{equation}
For $r>r_0$, inequality \eqref{eq:B_convex_estimate} yields
\[
 B(u(r_0))-B(u(r))
 \ge\frac{B(u(r_0))}{h(u(r_0))}
 \bigl(h(u(r_0))-h(u(r))\bigr).
\]
Since $h'(u(r_0))u'(r_0)<0$, there are $c_0,\delta>0$
such that
\begin{equation}\label{eq:B_strict_decrease}
 B(u(r_0))-B(u(r))\ge c_0(r-r_0)
 \qquad(r_0<r<r_0+\delta).
\end{equation}
On the other hand, $\rho(r)-\rho(r_0)=o(r-r_0)$ as
$r\downarrow r_0$. Thus \eqref{eq:rho_contact} and
\eqref{eq:B_strict_decrease} yield
\[
\begin{aligned}
 2\rho(r)-B(u(r))
 &=2\bigl(\rho(r)-\rho(r_0)\bigr)+B(u(r_0))-B(u(r))\\
 &\ge c_0(r-r_0)+o(r-r_0)>0
\end{aligned}
\]
for $r>r_0$ sufficiently close to $r_0$.
Equation \eqref{eq:rho_divergence} now shows $P'>0$ in a
right neighborhood of $r_0$, contradicting $P(r_0)=0$
and $P\le0$. Hence $\rho'(r)<0$ for every $r>0$,
and \eqref{eq:rho_C} yields $C(r)=-r\rho'(r)/\rho(r)>0$.
\end{proof}

\section{A uniqueness criterion} \label{sec:threecmp}

In contrast to uniqueness criteria based on the
monotonicity of $tf'(t)/f(t)$
(cf.~\cite{ST2000}), we use the supersolution criterion
in Lemma~\ref{lem:wr}. This permits a condition on
$h(t)=g(t)/t$ that also applies to finite sums of powers
in the regime of Theorem~\ref{thm:uniqueness}. We first give the criteria in dimension three and then extend it in higher dimensions.

\subsection{A uniqueness result in dimension three}

\begin{theorem}\label{th:free7}
Assume that $N=3$ and that the hypotheses of
Theorem~\ref{th:graph} hold. Suppose in addition that
\begin{equation}\label{eq:three-concavity}
 \Phi(x):=\frac{h(\sqrt{x})}{x}
 \quad\text{is concave on }(0,\infty).
\end{equation}
Then, for every $a>0$, the positive radial solution $u_a$
of \eqref{eqonRNforg} with $u_a(0)=a$ satisfies
\[
 m_{\rm rad}(u_a)=1,\qquad \nu(u_a)=0,\qquad \ell'(a)>0.
\]
Consequently, for each $\lambda>0$, equation \eqref{eqonRNforg}
admits at most one positive radial solution.
If \eqref{conditionatoinfty} also holds, then
$n_0(\lambda)=1$ for every $\lambda>0$.

In particular, the hypotheses of this theorem are satisfied
by the sum of powers in Remark~\ref{rem:general-power-superposition}
whenever $p_1\ge4$. If, in addition, $p_n<6$, then
\eqref{conditionatoinfty} holds with $j_+=p_n$, and hence
$n_0(\lambda)=1$ for every $\lambda>0$.
\end{theorem}

\begin{proof}
Fix $a>0$ and write $u=u_a$, $\lambda=\ell(a)$.
By Lemma~\ref{lem:wr}, it suffices to construct a positive
supersolution of $\mathcal L$ on the entire real line with
the prescribed behavior at the two ends. We first derive
bounds from the local Pohozaev identity. These bounds will
allow us to correct the comparison function on the intervals
where the positive decaying radial solution of the associated homogeneous linear equation alone does not give the desired sign.

\medskip
\textit{Step 1: Consequences of concavity}

Recall that $h(t)=g(t)/t$, $B(t)=t h'(t)$ and
$G(t)=\int_0^t g(s)\mathrm ds$. Set
\[
 L_h(t)=\frac{4h(t)-B(t)}2,\qquad t>0.
\]
By $(h_2)$, $B\circ h^{-1}$ is locally Lipschitz on its
domain. Hence $B$ is locally Lipschitz on $(0,\infty)$,
and so is $\Phi'$ since $h'(t)=B(t)/t$ there.
Since $\Phi$ is positive and concave on $(0,\infty)$,
\[
 0<\Phi(y)\le\Phi(x)+\Phi'(x)(y-x)
 \qquad\text{for all }x,y>0.
\]
Fixing $x>0$ and letting $y\to\infty$ and
$y\downarrow0$, respectively, we obtain
\[
 0\le x\Phi'(x)\le\Phi(x).
\]
Since $h(t)=t^2\Phi(t^2)$, we obtain
\[
 2h\le B\le4h,\qquad 0\le L_h\le h,\qquad
 t L_h'(t)-2L_h(t)=-2t^6\Phi''(t^2)\ge0
 \quad\text{a.e.}
\]
In particular, $L_h(t)/t^2$ is nondecreasing.
Integration by parts yields
\[
 6G(t)-t^2h(t)
 =2\int_0^t sL_h(s)ds
 \le \tfrac12t^2 L_h(t).
\]
Thus
\[
 \frac{2G(t)}{t^2}
 \le \frac{h(t)}3+\frac{L_h(t)}6.
\]
Moreover, a change of variables yields
\[
 \frac{3G(t)}{t^2}-\frac{h(t)}2
 =\int_0^1 sL_h(st) ds.
\]
Since $N=3$, assumption $(h_1)$ implies that
$L_h$ is strictly increasing on $(0,\infty)$.
Together with $\lim_{t\downarrow0}L_h(t)=0$,
this shows that the function
\[
 t\mapsto\frac{3G(t)}{t^2}-\frac{h(t)}2
\]
is strictly increasing on $(0,\infty)$ and tends
to zero as $t\downarrow0$.

\medskip
\textit{Step 2: Comparison with a positive decaying radial solution of the associated homogeneous linear equation}

We retain the notation of Theorem~\ref{th:graph} and
Lemma~\ref{lem:radial_profile_monotonicity}, that is,
\[
 z=-u',\qquad \omega=\frac{rz}{u},\qquad
 H_0=3-\frac{r(g(u)-\lambda u)}{z},\qquad D=3\omega-H_0>0,
\]
where the last inequality follows from \eqref{KandD>0}.
A dot denotes differentiation with respect to $\xi=\ln r$.
For comparison, consider the positive decaying solution
\[
 U_*(r)=\frac{e^{-\sqrt{\lambda}r}}{r}
\]
of the homogeneous radial equation
\[
 -U_*''-\frac{2}{r}U_*'+\lambda U_*=0
 \qquad\text{in }(0,\infty).
\]
Writing $y=\sqrt{\lambda}r$, we obtain
\[
 \omega_*(r):=-\frac{rU_*'(r)}{U_*(r)}=1+y.
\] 
Since the nonlinearity vanishes in the homogeneous
equation, the corresponding values of $H_0$ and $D$ become
\[
 H_{0,*}:=3+\frac{\lambda rU_*}{-U_*'}
        =3+\frac{y^2}{1+y}
\]
and
\[
 D_*:=3\omega_* -H_{0,*}
 =3y-\frac{y^2}{1+y}
 =2y+\frac{y}{1+y},
\]
respectively.
For convenience, set
\[
 A=\frac{y}{\omega_*},\qquad
 e=\omega_* -\omega,\qquad S=D_*-D.
\]
Also set $U=r^2h(u)$ and $Z=r^2L_h(u)$.
Since $v=ru$ satisfies $-v''+\lambda v=h(u)v$, we have
\[
 \left(e^{-\sqrt{\lambda}r}(v'+\sqrt{\lambda}v)\right)'
 =-e^{-\sqrt{\lambda}r}h(u)v .
\]
Integrating from $r$ to infinity and using the exponential
decay in established in the proof of Proposition~\ref{lem:basic} yields
\[
 e=\frac{r}{v(r)}\int_r^\infty
 e^{-\sqrt\lambda(\rho-r)}h(u(\rho))v(\rho)  d\rho>0.
\]
Since $v(\rho)/v(r)\le\rho/r$ for $\rho\ge r$ and
$h(t)=O(t^2)$ at zero by monotonicity of $\Phi$,
$e$ decays exponentially. Direct substitution shows
\begin{equation}\label{eq:threeU}
 U=\omega(3-3\omega+D)+y^2=(3\omega+yA)e-\omega S.
\end{equation}
Thus $S$ also decays exponentially, as $\omega=\omega_*-e\sim y$.
By \eqref{eq:general-profile-system} and \eqref{eq:general-D-dot},
\[
 \dot \omega=\omega(2-2\omega+D),\quad
 \dot D=2Z-4y^2+(4\omega-3-D)D,\quad
 \dot Z=(2-2\omega)Z-I,
\]
where $I=\omega r^2(uL_h'(u)-2L_h(u))\ge0$ almost everywhere.

\medskip
\textit{Step 3: Bounds from the local Pohozaev identity}

Let $F(t)=G(t)-\lambda t^2/2$.
The function $\mathcal P=r^3(u'^2/2+F(u))+r^2uu'/2$
vanishes as $r\downarrow0$ or $r\to\infty$ and satisfies
\[
 \mathcal P'=r^2u^2
 \left(\frac{3G(u)}{u^2}-\frac{h(u)}2-\lambda\right).
\]
The factor in parentheses decreases strictly to $-\lambda$.
It must change sign exactly once, so $\mathcal P>0$. Hence
\[
 0<\frac{2\mathcal P}{ru^2}
 =\omega^2-\omega+\frac{2r^2G(u)}{u^2}-y^2
 \le \frac{\omega D+Z/2-2y^2}{3}.
\]
In particular, $Z>4y^2-2\omega D$. Combining $Z\le U$
with \eqref{eq:threeU}, we obtain
\[
 D>\omega-1+\frac{y^2}{\omega}\ge2y-1.
\]
We next establish bounds on $S$ and $e$ in the region
where $S\ge0$. This restriction is motivated by the
construction of a supersolution below, since the region
where the initial comparison function may fail to be
a supersolution is contained in $\{S>0\}$.
Since $D>0$ and $D>2y-1$, we have
\[
 S=D_*-D<D_*,\qquad
 S=2y+A-D<1+A.
\]
Moreover, $e=\omega_*-\omega<\omega_*$ since $\omega>0$.
To obtain a lower bound for $e$, recall from
\eqref{eq:threeU} that
\[
 0<U=(3\omega+yA)e-\omega S.
\]
If $\omega\ge y$, then, using $e>0$, we obtain
\[
 S<\left(3+\frac{yA}{\omega}\right)e
 \le(3+A)e.
\]
If $\omega<y$, then
\[
 e=1+y-\omega>1>
 \frac{1+A}{3+A}>\frac{S}{3+A}.
\]
Consequently, whenever $S\ge0$, we have
\begin{equation}\label{eq:threebox}
 0\le S<\min\{D_*,1+A\},
 \qquad
 \frac{S}{3+A}<e<\omega_*.
\end{equation}

To combine the bounds $Z\ge0$ and $Z>4y^2-2\omega D$, set
\[
 \zeta=\frac{(1-8y)S-8eD+4Z}{3},\quad
 \zeta_0=\frac{(1-8y)S-8eD}{3},\quad
 \zeta_1=3S-8y.
\]
Since
\[
 \zeta_1=\zeta_0+\frac43(4y^2-2\omega D),
\]
we have
\begin{equation}\label{eq:threez}
 \zeta\ge\max\{\zeta_0,\zeta_1\}.
\end{equation}
Differentiating and using the equations for $\omega,D,Z$
yields
\begin{align}
 \dot S
 &=(3/2-2D_*+S)S-3\zeta/2=:P,
 \label{eq:threes}\\
 \dot\zeta
 &=(2\omega-5/2)\zeta+8Ae
 +(1/2-10y-6A+3S-2e)S-4I/3
 =:J-4I/3.
 \notag
\end{align}

\medskip
\textit{Step 4: Construction of the supersolution}

We seek a positive supersolution of $\mathcal L$ of the form
\[
 \widetilde G(\xi)=r^{1/2}u(r)
 \exp\left(\int_0^r\eta(\rho)
                  \frac{\mathrm d\rho}{\rho}\right),
 \qquad r=e^\xi,
\]
where $\eta$ is an auxiliary function to be determined.
Since
\[
 \frac{\dot{\widetilde G}}{\widetilde G}
 =\frac12-\omega+\eta,
\]
it follows from \eqref{eq:general-LG} that
\begin{align*}
 \mathcal Q(\eta)
 :=\frac{\mathcal L\widetilde G}{\widetilde G}
 =2(3-3\omega+D)D-2Z+4y^2-\dot\eta-(1-2\omega)\eta-\eta^2.
\end{align*}

Taking
\[
 \eta_0=2y-D=S-A
\]
and using $\dot\eta_0=2y-\dot D$, we obtain
\[
 \mathcal Q(\eta_0)=4e(D-y).
\]
Since $e=\omega_*-\omega>0$, it follows that
$\mathcal Q(\eta_0)>0$ wherever $D>y$.
In particular, this holds wherever $S\le0$, since
\[
 D=D_*-S\ge D_*=2y+A>y.
\]

We therefore modify $\eta_0$ only on those connected
components of $\{r>0:S(r)>0\}$ which contain a point
at which $D\le y$. Denote their union by $\Omega$.
We claim that $\Omega$ consists of finitely many
connected components.
Indeed, the regularity of $u$ at the origin and the
radial equation yield
\[
 D=O(r^2),\qquad S=3y+O(y^2)
 \qquad\text{as }r\downarrow0.
\]
Thus $\Omega$ contains an interval adjacent to the origin.
On the other hand, since $S\to0$ as $r\to\infty$,
\[
 D-y=y+A-S>0
\]
for all sufficiently large $r$.
Consequently, apart from the component adjacent to the
origin, every connected component of $\Omega$ contains
a point in a fixed compact subinterval of $(0,\infty)$
at which
\[
 S=D_*-D\ge y+A>0.
\]
If there were infinitely many such components, these
points would have an accumulation point at which
$S>0$. By continuity of $S$, a neighborhood of this
point would be contained in a single connected
component of $\{S>0\}$, a contradiction.
Hence $\Omega$ consists of finitely many connected
components.

On $\Omega$, we introduce a correction to $\eta_0$.
Set
\[
 \kappa=3+10y,\qquad
 \Lambda=\kappa-2S,\qquad
 b=-6A,
\]
and
\[
 M=3(\zeta-S)+bS+2S^2.
\]
The denominator $\Lambda$ is chosen so that the
terms quadratic in $\zeta$ cancel in the computation
of $\mathcal Q(\eta)$ below.
Since $S<D_*=2y+A<3y$ on $\Omega$, we have
\[
 \Lambda=3+10y-2S>3+4y>0.
\]
Define
\[
 \eta=
 \begin{cases}
 \displaystyle\eta_0+\frac{M}{\Lambda},
       & r\in\Omega,\\[2mm]
 \eta_0,
       & r\in(0,\infty)\setminus\Omega.
 \end{cases}
\]

We next verify the jump condition in
Lemma~\ref{lem:wr}.
At every finite positive boundary point $r_0$ of
$\Omega$, we have $S(r_0)=0$. By \eqref{eq:threes},
\[
 \left.\frac{M}{\Lambda}\right|_{r=r_0}
 =\frac{3\zeta(r_0)}{\kappa(r_0)}
 =-\frac{2\dot S(r_0)}{\kappa(r_0)}.
\]
If $r_0$ is a left endpoint of a connected component
of $\Omega$, then $\dot S(r_0)\ge0$.
If $r_0$ is a right endpoint, then
$\dot S(r_0)\le0$.
If two connected components share an endpoint $r_0$,
then $\dot S(r_0)=0$.
It follows that, at every junction
$\xi_0=\ln r_0$, the one-sided limits of $\eta$
satisfy
\[
 \eta(\xi_0^+)\le\eta(\xi_0^-).
\]
If $\dot S(r_0)=0$, the two one-sided values agree.
Let
\[
 \mathcal S
 :=\{\ln r_0:r_0\in\partial\Omega\cap(0,\infty)\}.
\]
Since $\Omega$ consists of finitely many connected
components, $\mathcal S$ is finite.
The local Lipschitz continuity of $L_h$ implies that
$Z$ and $\zeta$ are locally Lipschitz continuous on
$(0,\infty)$. Hence $\eta$ is locally Lipschitz
continuous away from the junctions, and
\[
 \widetilde G\in
 C(\mathbb R)\cap W_{\rm loc}^{2,1}
                  (\mathbb R\setminus\mathcal S).
\]
Moreover, since
\[
 \dot{\widetilde G}
 =\left(\frac12-\omega+\eta\right)\widetilde G
\]
and both $\omega$ and $\widetilde G$ are continuous,
we obtain
\[
 \dot{\widetilde G}(\xi_0^+)
 -\dot{\widetilde G}(\xi_0^-)
 =
 \widetilde G(\xi_0)
 \bigl(\eta(\xi_0^+)-\eta(\xi_0^-)\bigr)
 \le0
\]
for every $\xi_0\in\mathcal S$.

It remains to verify the behavior of $\widetilde G$
as $r\downarrow0$ and $r\to\infty$.
As $r\downarrow0$, we have
\[
 S=3y+O(y^2),\qquad
 \zeta=y+O(y^2),\qquad
 A=y+O(y^2).
\]
Consequently,
\[
 \frac{M}{\Lambda}=-2y+O(y^2),
 \qquad
 \eta_0=2y+O(y^2),
\]
and hence
\[
 \eta=O(r^2).
\]
Thus the integral defining $\widetilde G$ converges
at zero. Since $u(r)\to a$ and $\omega=O(r^2)$
as $r\downarrow0$, we obtain
\[
 \widetilde G=O(r^{1/2}),\qquad
 \dot{\widetilde G}=O(r^{1/2})
 \qquad\text{as }r\downarrow0.
\]

As $r\to\infty$, the functions $e$, $S$ and $Z$
decay exponentially. By the definitions of $\zeta$
and $M$, these two functions also decay exponentially,
possibly at a smaller rate.
Since $\Lambda>3$ on $\Omega$ and
$\eta_0=S-A$ is bounded, we have
\[
 \eta=O(1)
 \qquad\text{as }r\to\infty.
\]
It follows that, for some $C_1,C_2>0$,
\[
 \exp\left(\int_0^r\eta(\rho)
                   \frac{\mathrm d\rho}{\rho}\right)
 \le C_1r^{C_2}
\]
for all sufficiently large $r$.
Recalling that $u$ decays exponentially and that
\[
 \omega=\omega_*-e=1+y-e=O(r),
\]
we conclude that, for some $\sigma>0$,
\[
 |\widetilde G|+|\dot{\widetilde G}|
 =O(e^{-\sigma r})
 \qquad\text{as }r\to\infty.
\]
Thus $\widetilde G$ satisfies the regularity,
jump and endpoint conditions of Lemma~\ref{lem:wr}.

\medskip
\textit{Step 5: Reduction to three algebraic inequalities}

It remains to prove that $\mathcal Q(\eta)>0$ almost
everywhere on $\Omega$. With $P$ and $J$ as in
\eqref{eq:threes}, substituting $D=D_*-S$ and
$\omega=\omega_*-e$, we define
\begin{align*}
 \mathcal R(y,S,e,\zeta)
 ={}&4e(D-y)\Lambda^2
     +M(\dot\kappa-2P)-M^2\\
 &-\Lambda\bigl[
 3(J-P)+(b+4S)P+S\dot b +(1-2\omega+2\eta_0)M
 \bigr].
\end{align*}
Since
\[
 \dot\Lambda=\dot\kappa-2P,\qquad
 \dot M=3(J-P)+(b+4S)P+S\dot b-4I,
\]
direct computations yield
\[
 \Lambda^2\mathcal Q(\eta)
 =\mathcal R+4\Lambda I.
\]
Moreover, the terms quadratic in $\zeta$ arising
from $-2MP$ and $-M^2$ cancel. Using
$\dot\kappa=10y$ and $\dot b=-6A/\omega_*$,
we obtain
\begin{align*}
 \partial_\zeta\mathcal R
 &=3\dot\kappa-6P-3M+\frac32(4A+b)\Lambda\\
 &=3\dot\kappa+\frac32(4A+b)\kappa
   +12S\left(D_*-A-\frac b2-S\right)\\
 &=21A+12S(2y+3A-S)>0,
\end{align*}
where the last inequality follows from
$0<S<D_*=2y+A$.

For fixed $y$ and $S$, set
\[
 R_0(e)=\mathcal R(y,S,e,\zeta_0),\qquad
 R_1(e)=\mathcal R(y,S,e,\zeta_1).
\]
Since $\partial_\zeta\mathcal R$ is independent
of both $e$ and $\zeta$, while
$\mathcal R(y,S,e,0)$, $\zeta_0$ and $\zeta_1$
are affine in $e$, both $R_0$ and $R_1$ are affine.
By \eqref{eq:threez} and $I\ge0$, we have
\[
 \Lambda^2\mathcal Q(\eta)
 \ge\mathcal R(y,S,e,\zeta)
 \ge\max\{R_0(e),R_1(e)\}.
\]
In view of \eqref{eq:threebox}, let
\[
 e_1=\frac{S}{3+A},\qquad e_2=\omega_*.
\]
Recalling that $D=D_*-S>0$, we find
\[
 \zeta_1-\zeta_0
 =\frac83(\omega_*S-3y+eD).
\]
Thus the graphs of $R_0$ and $R_1$ intersect at
\[
 e_c=\frac{3y-\omega_*S}{D_*-S},
\]
and
\[
 R_1(e)-R_0(e)
 =\frac83D \partial_\zeta\mathcal R (e-e_c).
\]
Consequently,
\[
 \max\{R_0(e),R_1(e)\}
 =
 \begin{cases}
 R_0(e),&e\le e_c,\\
 R_1(e),&e\ge e_c.
 \end{cases}
\]
Since this function is continuous and piecewise
affine, its minimum on $[e_1,e_2]$ is attained
at an endpoint or at $e_c$ if $e_c\in[e_1,e_2]$.
Therefore, it suffices to prove
\begin{equation}\label{eq:three-algebraic}
 \begin{gathered}
 R_0(e_1)>0,\qquad R_1(e_2)>0,\\
 R_0(e_c)=R_1(e_c)>0
 \qquad\text{if }e_c\in[e_1,e_2].
 \end{gathered}
\end{equation}
Notice that $e_c\in[e_1,e_2]$ implies $e_c>0$
and hence $S<3y/\omega_*=3A$.

\medskip
\textit{Step 6: Verification of the algebraic inequalities}

Set
\[
 B_*=\min\{D_*,1+A\}
 =
 \begin{cases}
 D_*,&0<y\le1/2,\\
 1+A,&y\ge1/2.
 \end{cases}
\]
By \eqref{eq:threebox}, we have $0<S<B_*$ on $\Omega$.

\smallskip
\noindent\textit{(i) Positivity of $R_0(e_1)$.}
Define
\[
 F_1(y,S)
 =\frac{\omega_*^2(3\omega_*+y)}4 R_0(e_1).
\]
Substituting $e_1=S/(3+A)$ and the expression for
$\zeta_0$ into $\mathcal R$, we obtain
\[
 F_1(y,S)
 =\alpha_1S+\alpha_2S^2+\alpha_3S^3+\alpha_4S^4,
\]
where
\begin{align*}
 \alpha_1
 &=\frac y2
 (200y^5+440y^4-14y^3-36y^2+200y+87),\\
 \alpha_2
 &=-\frac{\omega_*}{2}
 (72y^4-12y^3+56y^2+17y+18),\\
 \alpha_3
 &=-\omega_*(6y^3-15y^2-22y+3),\\
 \alpha_4
 &=-2\omega_*^2(y+2).
\end{align*}
Clearly $\alpha_4<0$. Moreover, $\alpha_2<0$ since
\[
 72y^4-12y^3+56y^2
 =72y^2\left(y-\frac1{12}\right)^2
   +\frac{111}{2}y^2.
\]
Writing
\[
 \frac{F_1(y,S)}S
 =\alpha_1+\alpha_2S
  +(\alpha_3+\alpha_4B_*)S^2
  -\alpha_4S^2(B_*-S),
\]
we claim that it suffices to prove
\begin{equation}\label{eq:three-first-endpoint}
 \alpha_1+\alpha_2B_*>0,\qquad
 \frac{F_1(y,B_*)}{B_*}>0.
\end{equation}
Indeed, if $\alpha_3+\alpha_4B_*\ge0$, then
\[
 \frac{F_1(y,S)}S
 \ge\alpha_1+\alpha_2S
 \ge\alpha_1+\alpha_2B_*>0.
\]
Otherwise, the quadratic polynomial
\[
 S\longmapsto
 \alpha_1+\alpha_2S+(\alpha_3+\alpha_4B_*)S^2
\]
is concave and takes the positive values
$\alpha_1$ and $F_1(y,B_*)/B_*$ at $0$ and $B_*$,
respectively. This proves the claim.

If $0<y\le1/2$, then $B_*=D_*$, and
\begin{align*}
 \alpha_1+\alpha_2D_*
 &=\frac y2\bigl(
 56y^5+248y^4-90y^3-238y^2+113y+33
 \bigr)\\
 &\ge\frac y2\left(33-\frac{57}{2}y\right)>0.
\end{align*}
Similarly,
\begin{align*}
 \frac{F_1(y,D_*)}{D_*}
 &=\frac{y}{2\omega_*}\bigl(
 33+92y-17y^2-94y^3 +82y^4+72y^5-24y^6
 \bigr)\\
 &\ge\frac{y}{2\omega_*}
 \left(33+\frac{237}{4}y\right)>0.
\end{align*}

If $y\ge1/2$, then $B_*=1+A$.
Setting $x=y-1/2\ge0$, we obtain
\begin{align*}
 \alpha_1+\alpha_2(1+A)
 = 9+\frac{141}{2}x +x^2(100y^4+248y^3+192y^2+62y+69)>0
\end{align*}
and
\begin{align*}
 \frac{\omega_*F_1(y,1+A)}{1+A}
 = \frac{35}{2}
 +x\bigl(100y^6+298y^5+242y^4 +42y^3+94y^2+150y+67\bigr)>0.
\end{align*}
Thus \eqref{eq:three-first-endpoint} holds for
every $y>0$, proving $R_0(e_1)>0$.

\smallskip
\noindent\textit{(ii) Positivity of $R_1(e_2)$.}
Define
\[
 F_2(y,S)=\frac{\omega_*^2}{4}R_1(e_2).
\]
Putting $L=B_*-S$, we expand $F_2$ in powers of $L$
as
\[
 F_2(y,S)
 =\beta_0+\beta_1L+\beta_2L^2+\beta_3L^3+\beta_4L^4.
\]
Since $0<L<B_*$ and
\[
 \beta_1+\beta_2L
 =\left(1-\frac{L}{B_*}\right)\beta_1
 +\frac{L}{B_*}(\beta_1+B_*\beta_2),
\]
it suffices to show that
\begin{equation}\label{eq:three-second-endpoint}
 \beta_0>0,\qquad
 \beta_1>0,\qquad
 \beta_1+B_*\beta_2>0,\qquad
 \beta_3>0,\qquad
 \beta_4>0.
\end{equation}

If $0<y\le1/2$, then $B_*=D_*$.
Direct expansion yields
\begin{align*}
 \beta_0
 & =\frac{y^2}{2\omega_*^2}
 \bigl(27+28y-39y^2+30y^3 +10y^4-128y^5-72y^6\bigr)\\
 &\ge\frac{y^2}{2\omega_*^2}
 \left(27-\frac74y\right)>0,
\end{align*}
and
\begin{align*}
 \beta_1
 &=\frac{y}{2\omega_*}
 (152y^5+336y^4+246y^3+94y^2+33y+9)>0,\\
 \beta_2
 &=-\frac32y\omega_*(24y^2+8y-1),\\
 \beta_3
 &=4\omega_*(3y^2+5y+3)>0,\\
 \beta_4
 &=2\omega_*^2>0.
\end{align*}
Since $72y^4+84y^3\le60y^2$, we have
\begin{align*}
 \beta_1+D_*\beta_2
 &=\frac{y}{2\omega_*}
 \bigl(8y^5-72y^4-84y^3+37y^2+42y+9\bigr)\\
 &\ge\frac{y}{2\omega_*}(9+42y-23y^2)\\
 &\ge\frac{y}{2\omega_*}
 \left(9+\frac{61}{2}y\right)>0.
\end{align*}

If $y\ge1/2$, then $B_*=1+A$.
With $x=y-1/2\ge0$, we obtain
\begin{align*}
 \omega_*^2\beta_0
 = \frac{61}{16}+\frac{359}{4}x +\frac{x^2}{4}
 \bigl(400y^6+1920y^5+3680y^4+3424y^3 
 +1628y^2+632y+497\bigr)>0
\end{align*}
and
\begin{align*}
 2\omega_*\beta_1
 = \frac{211}{4}+\frac{495}{2}x +2x^2(140y^4+524y^3+774y^2+575y+254)>0.
\end{align*}
Moreover,
\[
 \beta_2=\frac32\omega_*
 (56y^3+48y^2-15y-16),
\]
and hence
\begin{align*}
 \omega_*\bigl(\beta_1+(1+A)\beta_2\bigr)
 = \frac{49}{8}
 +\frac{x}{4}\bigl(560y^5+2488y^4+3968y^3 +2732y^2+682y+17\bigr)>0.
\end{align*}
Finally,
\[
 \beta_3=4\omega_*(7y^2+7y+1)>0,\qquad
 \beta_4=2\omega_*^2>0.
\]
This proves \eqref{eq:three-second-endpoint} and
therefore $R_1(e_2)>0$.

\smallskip
\noindent\textit{(iii) Positivity at the intersection.}
Suppose that $e_c\in[e_1,e_2]$.
As observed in Step 5, we have $0<S<3A$.
Since $D_*-3A=2y^2/\omega_*>0$, define
\[
 F_c(y,S)
 =\frac{\omega_*^2(D_*-S)}4R_1(e_c).
\]
Set
\[
 t=1-\frac{S}{3A}\in(0,1).
\]
Substituting $e_c=(3y-\omega_*S)/(D_*-S)$ and
$\zeta_1=3S-8y$ into $\mathcal R$ and collecting
terms, we obtain
\begin{equation}\label{eq:three-intersection}
 \frac{2\omega_*^3}{3y^3}F_c(y,S)
 =\sum_{j=0}^5 C_j(y)t^j(1-t)^{5-j},
\end{equation}
where
\begin{align*}
 C_0(y)
 &=2y(84y^4+62y^3+33y^2+30y+11),\\
 C_1(y)
 &=200y^6+552y^5+270y^4
   -352y^3-3y^2+114y+27,\\
 C_2(y)
 &=800y^6+1968y^5+980y^4
   -832y^3-552y^2+299y+135,\\
 C_3(y)
 &=\omega_*
 (1200y^5+3072y^4+1936y^3+212y^2+217y+243),\\
 C_4(y)
 &=\omega_*
 (800y^5+3208y^4+4328y^3+2454y^2+828y+189),\\
 C_5(y)
 &=2\omega_*^3(100y^3+360y^2+301y+27).
\end{align*}
For completeness, the decomposition
\eqref{eq:three-intersection} follows by writing
\[
 F_c(y,S)=\sum_{j=0}^5 a_j(y)(3A-S)^j,
 \qquad
 a_j(y)=\frac{(-1)^j}{j!}
 \partial_S^jF_c(y,3A),
\]
and using the binomial expansion of
$(t+(1-t))^{5-j}$ to obtain
\[
 C_\ell(y)
 =\frac{2\omega_*^3}{3y^3}
 \sum_{j=0}^{\ell}
 \binom{5-j}{\ell-j}a_j(y)(3A)^j,
 \qquad 0\le\ell\le5.
\]

Clearly $C_0,C_3,C_4$ and $C_5$ are strictly positive
for $y>0$. If $0<y\le1/2$, then
\[
 352y^3+3y^2\le\frac{179}{2}y,\qquad
 832y^3+552y^2\le484y.
\]
Consequently,
\[
 C_1(y)\ge27+\frac{49}{2}y>0,\qquad
 C_2(y)\ge135-185y\ge\frac{85}{2}>0.
\]
If $y\ge1/2$, setting $x=y-1/2\ge0$, we have
\begin{align*}
 C_1(y)
 = \frac{153}{2}+192x +2x^2(100y^4+376y^3+486y^2+216y+93)>0
\end{align*}
and
\begin{align*}
 C_2(y)
 = \frac{711}{4}+378x +x^2(800y^4+2768y^3+3548y^2+2024y+585)>0.
\end{align*}
Thus all the coefficients $C_j(y)$ in
\eqref{eq:three-intersection} are strictly positive.
Since $0<t<1$, we conclude that $F_c(y,S)>0$,
and hence
\[
 R_0(e_c)=R_1(e_c)>0.
\]
This completes the verification of
\eqref{eq:three-algebraic}.

Thus $\mathcal Q(\eta)>0$ almost everywhere on
$\Omega$. Outside $\Omega$, the same conclusion
holds away from the junctions by Step 4.
Lemma~\ref{lem:wr} now yields
\[
 m_{\rm rad}(u_a)=1,\qquad
 \nu(u_a)=0,\qquad
 \ell'(a)>0.
\]
Since $a>0$ was arbitrary, $\ell(a)$ is strictly
increasing on $(0,\infty)$.
By Theorem~\ref{th:graph} (i), every
positive radial solution of \eqref{eqonRNforg}
is uniquely determined by its central value.
Thus at most one such solution can correspond
to a given frequency $\lambda>0$.
If \eqref{conditionatoinfty} holds, then
Theorem~\ref{th:graph} (iii)--(iv) yields
\[
 \lim_{a\downarrow0}\ell(a)=0,\qquad
 \lim_{a\to\infty}\ell(a)=\infty.
\]
By continuity, $\ell$ maps $(0,\infty)$ onto
$(0,\infty)$.
It follows that $n_0(\lambda)=1$ for every
$\lambda>0$.

Finally, consider the sum of powers in
Remark~\ref{rem:general-power-superposition}
with $p_1\ge4$.
By that remark, the hypotheses of
Theorem~\ref{th:graph} hold.
For $t,x>0$, we have
\[
 h(t)=\sum_{i=1}^n b_i t^{p_i-2},
 \qquad
 \Phi(x)=\sum_{i=1}^n b_i x^{(p_i-4)/2}.
\]
Since $4\le p_1<\cdots<p_n\le6$, each exponent
$(p_i-4)/2$ belongs to $[0,1]$.
Thus each summand is concave on $(0,\infty)$,
proving \eqref{eq:three-concavity}.
If $p_n<6$,
Remark~\ref{rem:general-power-superposition}
also gives \eqref{conditionatoinfty} with
$j_+=p_n$.
This completes the proof.
\end{proof}

\subsection{Verification of the non-power examples in the introduction} \label{secnonpowers}

For $t>0$, let
\[
 h(t)=\sum_i h_i(t),\qquad
 h_i(t)=b_it^{p_i-2}\prod_j(1+c_{ij}t^{\sigma_{ij}})^{\gamma_{ij}}.
\]
Set $x=\ln t$, $H_i(x)=h_i(e^x)$, and
$A_i=(\ln H_i)'$. The assumptions on the exponents shown in \eqref{conditionnonpower} imply
\[
 2\le A_i\le4,\quad
 0\le A_i'\le2\min\{A_i-2,4-A_i\},\quad A_i''\ge-2A_i'.
\]
Indeed, the contribution of the $j$th factor to $A_i$
is $\gamma_{ij}\sigma_{ij}v_{ij}$, where
$v_{ij}=c_{ij}e^{\sigma_{ij}x}/(1+c_{ij}e^{\sigma_{ij}x})$
satisfies $v_{ij}'=\sigma_{ij}v_{ij}(1-v_{ij})$.
The displayed inequalities follow from $0<\sigma_{ij}\le2$
and the restrictions on the total exponents.

Since
\[
 (4H_i-H_i')'
 =H_i\bigl(A_i(4-A_i)-A_i'\bigr)\ge0,
\]
with strict inequality for each summand with $p_i<6$,
condition $(h_1)$ holds. Furthermore,
\[
 \begin{aligned}
 (\ln H_i')''
 &=A_i'+\frac{A_i''}{A_i}-\frac{(A_i')^2}{A_i^2}\\
 &\ge A_i'\left(1-\frac2{A_i}
                   -\frac{2(A_i-2)}{A_i^2}\right)
 =A_i'\frac{(A_i-2)^2}{A_i^2}\ge0.
 \end{aligned}
\]
Thus each $H_i'$ is log-convex, and so is their sum
$H'=\sum_iH_i'$, where $H(x)=h(e^x)$.
Since $(B\circ h^{-1})'(h(e^x))=H''(x)/H'(x)$,
condition $(h_2)$ follows. The strict increase of $h$
gives $(g_1)$, and $(6G-tg)'=t(4h-B)\ge0$ proves the
first inequality in \eqref{eq:basic_pohoz_condition}.
The lower bound near zero and \eqref{conditionato0}
follow with $j_-=\min_i p_i<6$.
If $j_+:=\max_i(p_i+\sum_j\sigma_{ij}\gamma_{ij})<6$,
then \eqref{conditionatoinfty} holds with this $j_+$.
The local $C^1$ convergence in the two scaling limits
follows from the power asymptotics of the factors and
their logarithmic derivatives away from zero. Near zero,
the bounds $2\le A_i\le4$ yield uniformly, for $0<|t|\le1$,
$|g(at)/g(a)|\le |t|^3$ and
$|ag'(at)/g(a)|\le5|t|^2$.

Finally,
\[
 \frac{h_i(\sqrt{x})}{x}
 =b_i x^{(p_i-4)/2}
        \prod_j(1+c_{ij}x^{\sigma_{ij}/2})^{\gamma_{ij}}.
\]
For $0<s\le1$ and $c>0$, the function
$(1+cx^s)^{1/s}$ is positive and concave, as is seen by
direct differentiation. The displayed summand is therefore
a weighted geometric mean of $x$, the functions
$(1+c_{ij}x^{\sigma_{ij}/2})^{2/\sigma_{ij}}$, and the
constant function $1$, with respective weights
\[
 \frac{p_i-4}{2},\qquad
 \frac{\sigma_{ij}\gamma_{ij}}2,\qquad
 1-\frac{p_i-4+\sum_j\sigma_{ij}\gamma_{ij}}2.
\]
The weights are nonnegative and sum to one. The weighted
geometric mean is concave and nondecreasing in each positive
argument, so $h_i(\sqrt{x})/x$ is concave. Summation proves
\eqref{eq:three-concavity}. This proves the assertions
about these nonlinearities in the introduction.

\subsection{Extension to higher dimensions}

In dimensions $N\ge4$, the supersolution criterion in
Lemma~\ref{lem:wr} yields a simpler condition on the
nonlinearity. Set
\[
 J(t)=\frac{4}{N-2}h(t)-B(t),
 \qquad
 \gamma_N=\max\left\{0,\frac{6-N}{N-2}\right\}.
\]

\begin{theorem}\label{th:uniqueness-higher-dimensions}
Assume that $N\ge4$ and that the hypotheses of
Theorem~\ref{th:graph} hold. Suppose in addition that
\begin{equation}\label{eq:higher-dimensional-monotonicity}
 t\mapsto\frac{J(t)}{t^{\gamma_N}}
 \quad\text{is nondecreasing on }(0,\infty).
\end{equation}
Then, for every $a>0$,
\[
 m_{\rm rad}(u_a)=1,\qquad
 \nu(u_a)=0,\qquad
 \ell'(a)>0.
\]
Consequently, for every $\lambda>0$,
equation~\eqref{eqonRNforg} admits at most one
positive radial solution. If, in addition,
\eqref{conditionatoinfty} holds, then
$n_0(\lambda)=1$ for every $\lambda>0$.

In particular, \eqref{eq:higher-dimensional-monotonicity}
holds if
\begin{equation}\label{eq:higher-dimensional-concavity}
 \Phi_N(x):=\frac{h(x^{(N-2)/2})}{x}
 \quad\text{is concave on }(0,\infty).
\end{equation}
When $N\ge6$, \eqref{eq:higher-dimensional-monotonicity}
is already contained in $(h_1)$.
\end{theorem}

\begin{proof}
Fix $a>0$ and write $u=u_a$, $\lambda=\ell(a)$.
Retain the notation of Theorem~\ref{th:graph} and
Lemma~\ref{lem:radial_profile_monotonicity}. Set
\[
 \delta=\frac{2}{N-2},\qquad
 Y=N-H_0,\qquad
 F_0(t)=J(t)-\frac{4}{N-2}\lambda,
 \qquad T=r^2F_0(u).
\]
By \eqref{KandD>0} and \eqref{eq:strict_C_positive},
\begin{equation}\label{eq:higher-CD-positive}
 C>0,\qquad D=\delta\omega-C>0.
\end{equation}

Consider
\[
 \widetilde G=r^{(N-2)/2}u.
\]
By \eqref{eq:general-LG} and
$r^2f(u)/u=\omega Y$,
\begin{equation}\label{eq:higher-supersolution-M}
 M:=\frac{\mathcal L\widetilde G}{\widetilde G}
 =2YD-T=r^2B(u)-2CY.
\end{equation}
Hence $M>0$ whenever $Y\le0$ or $Y>0\ge T$.

By \eqref{eq:general-K-identity} and $(h_1)$,
there exists a unique $R_0>0$ such that
\[
 T>0\quad\text{on }(0,R_0),
 \qquad
 T<0\quad\text{on }(R_0,\infty).
\]
On $(0,R_0)$, the identity
\[
 T=2\delta\omega Y-r^2B(u)
\]
implies $Y>0$. Together with
\eqref{eq:higher-CD-positive}, this yields
\[
 0<C<\min\{\delta\omega,N-\omega\}\le2.
\]
It remains to prove
\[
 \Gamma:=\frac{T}{YD}<2
 \qquad\text{on }(0,R_0).
\]

Since $\omega=O(r^2)$ and $Y\to N$ as $r\downarrow0$,
integration of \eqref{eq:general-K-identity} yields
\[
 D(r)\sim\frac{F_0(a)}{N+2}r^2,
 \qquad
 \lim_{r\downarrow0}\Gamma(r)=\frac{N+2}{N}<2.
\]
By \eqref{eq:general-profile-system} and
\eqref{eq:general-D-dot},
\[
 \dot Y=CY-r^2B(u),
 \qquad
 \dot D=T+(\omega-Y)D.
\]
Consequently,
\[
 \frac{\dot Y}{Y}
 =-\delta\omega+(\Gamma-1)D,
 \qquad
 \frac{\dot D}{D}
 =\omega+(\Gamma-1)Y.
\]
Using $D+Y=N+(\delta-1)\omega-2C$, we obtain
\begin{equation}\label{eq:higher-Gamma-equation}
 \frac{\dot\Gamma}{\Gamma}
 =2-N+2C
 -\omega\frac{uJ'(u)}{F_0(u)}
 +(2-\Gamma)(Y+D)
 \quad\text{a.e. on }(0,R_0).
\end{equation}
Here $J$ is locally Lipschitz by $(h_2)$.

By \eqref{eq:higher-dimensional-monotonicity},
\[
 \frac{uJ'(u)}{F_0(u)}
 \ge\gamma_N\frac{J(u)}{F_0(u)}
 \ge\gamma_N
 \quad\text{a.e. on }(0,R_0).
\]
Since $C<\delta\omega$, $C<2$, and
$0\le\gamma_N\le\delta$,
\[
 \begin{aligned}
 2-N+2C-\gamma_N\omega
 &\le 2-N+
      \left(2-\frac{\gamma_N}{\delta}\right)C\\
 &<6-N-(N-2)\gamma_N
 \le0.
 \end{aligned}
\]
If $\Gamma$ first attains the value $2$ at some
$r_*\in(0,R_0)$, then
\eqref{eq:higher-Gamma-equation} and the preceding
strict inequality imply $\dot\Gamma<0$ almost
everywhere in a sufficiently small left neighborhood
of $r_*$, a contradiction.
Thus $\Gamma<2$ on $(0,R_0)$.

By \eqref{eq:higher-supersolution-M}, $M>0$ on
$(0,\infty)$. The regularity at the origin and the
exponential decay of $u$ and $u'$ imply that
$\widetilde G$ satisfies the endpoint conditions in
Lemma~\ref{lem:wr}. Hence
\[
 m_{\rm rad}(u)=1,\qquad
 \nu(u)=0,\qquad
 \ell'(a)>0.
\]
The assertions concerning $n_0(\lambda)$ follow
from Theorem~\ref{th:graph}.

Finally, suppose that
\eqref{eq:higher-dimensional-concavity} holds.
Writing $x=t^\delta$, we have
\[
 h(t)=t^\delta\Phi_N(t^\delta),
 \qquad
 \frac{J(t)}{t^\delta}
 =\delta\bigl(\Phi_N(x)-x\Phi_N'(x)\bigr).
\]
By concavity, the function
$x\mapsto\Phi_N(x)-x\Phi_N'(x)$ is nondecreasing.
Since $J>0$ and $\delta\ge\gamma_N$,
\eqref{eq:higher-dimensional-monotonicity} follows.
\end{proof}

\begin{remark}\label{rem:higher-dimensional-powers}
For
\[
 g(t)=\sum_{i=1}^n b_i|t|^{p_i-2}t,
 \qquad
 b_i>0,\qquad
 2<p_1<\cdots<p_n\le2^*,\qquad n\ge2,
\]
the hypotheses of Theorem~\ref{th:graph} follow
as in Remark~\ref{rem:general-power-superposition}.
Moreover,
\[
 \frac{J(t)}{t^{\gamma_N}}
 =\sum_{i=1}^n
 \left(\frac{4}{N-2}-(p_i-2)\right)
 b_i t^{p_i-2-\gamma_N}.
\]
Thus Theorem~\ref{th:uniqueness-higher-dimensions}
applies whenever $p_1\ge2+\gamma_N$, namely,
\[
 \begin{cases}
 3\le p_1<\cdots<p_n\le4,&N=4,\\[1mm]
 \displaystyle
 \frac73\le p_1<\cdots<p_n\le\frac{10}3,&N=5,\\[2mm]
 2<p_1<\cdots<p_n\le2^*,&N\ge6.
 \end{cases}
\]
If $p_n<2^*$, then $n_0(\lambda)=1$ for every
$\lambda>0$.

In dimension five, the positivity of the corresponding
comparison quantity throughout the critical
power-sum range was established in~\cite{LLSZ2026},
while the subcritical double-power case was treated
in~\cite[Proposition~4.1]{SZ2026}.
The latter construction extends to finite positive
sums by the weighted-average argument used
in~\cite{LLSZ2026}. Thus the restriction $p_1\ge7/3$ is specific to
the general criterion above and does not constitute
a threshold for uniqueness. The same observation
applies to the restriction $p_1\ge3$ in dimension four,
where uniqueness throughout the remaining range
$2<p_1<3$ remains open.
\end{remark}

\section{Asymptotic behavior of the frequency in the critical case}

In the subcritical case, the asymptotic behavior of the
frequency function $\ell$ as $a\to\infty$ has been determined
in Theorem~\ref{th:graph} (iv).
We now consider general nonlinearities with critical growth
at infinity.

For asymptotic profiles of critical double-power
ground states and the perturbation of the critical
solitary wave, see~\cite{AIIKN2019,CG2020,AM2022,MM2023}.
Here we work with the central value as the independent
parameter and require the asymptotic behavior of the
frequency along the entire positive radial solution
curve, including the cases in which the frequency
remains bounded or tends to zero as $a\to\infty$.

\subsection{The asymptotic analysis: case 1}

\begin{theorem}\label{th:critical-frequency}
Assume that $N=3$ and that the hypotheses of
Theorem~\ref{th:graph} hold. Suppose further that
\begin{equation}\label{eq:critical-growth-zero}
 g(t)=O(t^3)\qquad\text{as }t\downarrow0
\end{equation}
and that, for some $b,c>0$ and $4\le p<6$,
\begin{equation}\label{eq:critical-growth-infty}
 g(t)=bt^5+ct^{p-1}+o(t^{p-1})
 \qquad\text{as }t\to\infty.
\end{equation}
Let $(u_a,\ell(a))$ be the unique pair given by
Theorem~\ref{th:graph} such that $u_a$ is a positive radial
solution of \eqref{eqonRNforg} with $u_a(0)=a$ and
$\lambda=\ell(a)$.
Then
\begin{equation}\label{eq:critical-frequency-asymptotic}
 \sqrt{\ell(a)}
 \sim\frac{c}{\sqrt b} c_pa^{p-4}
 \qquad\text{as }a\to\infty,
\end{equation}
where
\[
 c_p=\frac{6-p}{3p}
 \int_0^\infty s^2
 \left(1+\frac{s^2}{3}\right)^{-p/2}  ds.
\]
In particular,
\[
 \lim_{a\to\infty}\ell(a)
 =
 \begin{cases}
 +\infty,&4<p<6,\\[2mm]
 \displaystyle\frac{3\pi^2c^2}{64b},&p=4.
 \end{cases}
\]
\end{theorem}

\begin{proof}
Recall that $G(t)=\int_0^t g(\xi)  d\xi$.
Define
\[
 k(t)=g(t)-bt^5,\qquad
 \mathcal D(t)=3G(t)-\frac12tg(t).
\]
By \eqref{eq:critical-growth-zero} and
\eqref{eq:critical-growth-infty}, we have
\[
 k(t)=O(t^3)\quad\text{as }t\downarrow0,
 \qquad
 k(t)\sim ct^{p-1}\quad\text{as }t\to\infty.
\]
Moreover, integrating \eqref{eq:critical-growth-infty}
yields
\[
 G(t)=\frac b6t^6+\frac cp t^p+o(t^p)
 \qquad\text{as }t\to\infty.
\]
Consequently,
\begin{equation}\label{eq:critical-defect-asymptotic}
 \mathcal D(t)\sim
 \frac{6-p}{2p}ct^p
 \qquad\text{as }t\to\infty.
\end{equation}
By the continuity and the above asymptotic behavior of $k$,
we have
\[
 |k(t)|\le C(t^3+t^{p-1})
 \qquad(t>0).
\]
Since
\[
 \mathcal D(t)
 =3\int_0^t k(\xi)  d\xi-\frac12tk(t),
\]
we obtain the global estimates
\begin{equation}\label{eq:critical-remainder-bound}
 |k(t)|\le C(t^3+t^{p-1}),
 \qquad
 |\mathcal D(t)|\le C(t^4+t^p)
 \qquad(t>0).
\end{equation}

For simplicity, write $u=u_a$ and $\lambda=\ell(a)$.
Introduce the rescaled variables
\[
 s=\sqrt b a^2r,\qquad
 v_a(s)=\frac{u(r)}a,\qquad
 \tau_a=\frac{\sqrt{\lambda}}{\sqrt b a^2},
 \qquad
 \varepsilon_a=\frac cb a^{p-6}.
\]
Set
\[
 k_a(t)=\frac{k(at)}{ba^5},
 \qquad
 \mathcal D_a(t)=\frac{\mathcal D(at)}{ba^6}.
\]
Then $v_a$ satisfies
\begin{equation}\label{eq:critical-rescaled}
 \begin{cases}
 \displaystyle
 -v_a''-\frac2s v_a'+\tau_a^2v_a
 =v_a^5+k_a(v_a),&s>0,\\[2mm]
 v_a(0)=1,\qquad v_a'(0)=0,\\
 v_a(s)>0,\qquad v_a(s)\to0
 &\text{as }s\to\infty.
 \end{cases}
\end{equation}
By Proposition~\ref{lem:basic}, $v_a$ is strictly decreasing.
In particular, $0<v_a\le1$.

Since $p\ge4$, we have $a^{-2}\le a^{p-6}$ for $a\ge1$.
It follows from \eqref{eq:critical-remainder-bound} that
\begin{align*}
 |k_a(t)|
 &\le C\bigl(a^{-2}t^3+a^{p-6}t^{p-1}\bigr)
 \le C\varepsilon_a(t^3+t^{p-1}),\\
 |\mathcal D_a(t)|
 &\le C\bigl(a^{-2}t^4+a^{p-6}t^p\bigr)
 \le C\varepsilon_a(t^4+t^p).
\end{align*}
In particular,
\begin{equation}\label{eq:critical-scaled-remainder}
 |k_a(t)|\le C\varepsilon_a t^3,
 \qquad
 |\mathcal D_a(t)|\le C\varepsilon_a t^4
 \qquad(0\le t\le1).
\end{equation}

Throughout the proof, $C$ denotes a positive constant
independent of $a$, which may vary from line to line.
Unless otherwise indicated, it is also independent of
the radial variable $s$ and the auxiliary radius $R\ge1$.

\medskip
\textit{Step 1: Convergence and uniform bounds
for the rescaled profiles}

Combining the identity obtained by testing
\eqref{eq:critical-rescaled} against $v_a$ with the
Pohozaev identity, we obtain
\begin{equation}\label{eq:critical-pohozaev}
 \tau_a^2\int_0^\infty s^2v_a^2  ds
 =
 \int_0^\infty s^2\mathcal D_a(v_a)  ds.
\end{equation}
Since $0<v_a\le1$, it follows from
\eqref{eq:critical-scaled-remainder} that
\[
 0<\tau_a^2\int_0^\infty s^2v_a^2  ds
 \le C\varepsilon_a
 \int_0^\infty s^2v_a^4  ds
 \le C\varepsilon_a
 \int_0^\infty s^2v_a^2  ds.
\]
Therefore,
\[
 0<\tau_a^2\le C\varepsilon_a\rightarrow0
 \qquad\text{as }a\to\infty.
\]

Let
\[
 v_0(s)=\left(1+\frac{s^2}{3}\right)^{-1/2},
\]
which is the unique regular solution of
\[
 -v_0''-\frac2s v_0'=v_0^5,\qquad
 v_0(0)=1,\qquad v_0'(0)=0.
\]
We claim that
\begin{equation}\label{eq:critical-local-convergence}
 v_a\rightarrow v_0
 \quad\text{in }C^1_{\rm loc}([0,\infty))
 \qquad\text{as }a\to\infty.
\end{equation}
Indeed, the radial integral equations for $v_a$ and $v_0$
yield
\begin{align*}
 v_a(s)-v_0(s)
 =-\int_0^s t\left(1-\frac ts\right)
 \bigl(v_a(t)^5-v_0(t)^5
 +k_a(v_a(t))-\tau_a^2v_a(t)\bigr)  dt.
\end{align*}
Using $0<v_a,v_0\le1$,
\eqref{eq:critical-scaled-remainder} and
$\tau_a^2=O(\varepsilon_a)$, we obtain
\[
 |v_a(s)-v_0(s)|
 \le C\int_0^s t|v_a(t)-v_0(t)|  dt
 +C\varepsilon_a s^2.
\]
For every fixed $L>0$, Gronwall's inequality yields
\[
 \sup_{0\le s\le L}|v_a(s)-v_0(s)|
 \le C_L\varepsilon_a,
\]
where $C_L$ is independent of $a$.
Moreover, the identity
\[
 s^2(v_a'(s)-v_0'(s))
 =-\int_0^s t^2
 \bigl(v_a(t)^5-v_0(t)^5
 +k_a(v_a(t))-\tau_a^2v_a(t)\bigr)  dt
\]
implies that
\[
 |v_a'(s)-v_0'(s)|
 \le C_L\varepsilon_a s
 \qquad(0<s\le L).
\]
Since $v_a'(0)=v_0'(0)=0$, we conclude that
\[
 \|v_a-v_0\|_{C^1([0,L])}\le C_L\varepsilon_a.
\]
This proves \eqref{eq:critical-local-convergence}.

We next establish a global uniform bound on $v_a$.
Set
\[
 \omega_a=-\frac{sv_a'}{v_a}
\]
and
\[
 K_a(s)=
 s^2\left(v_a^4+\frac{k_a(v_a)}{v_a}-\tau_a^2\right)
 -3\omega_a(1-\omega_a).
\]
Recall from the proof of Theorem~\ref{th:graph} that
\[
 \omega(r)=-\frac{ru'(r)}{u(r)},\qquad
 K(r)=r^2(h(u(r))-\lambda)
      -3\omega(r)(1-\omega(r)).
\]
Under the above rescaling, we have
$\omega_a(s)=\omega(r)$ and
\[
 s^2\left(v_a^4+\frac{k_a(v_a)}{v_a}-\tau_a^2\right)
 =r^2(h(u(r))-\lambda).
\]
Consequently, $K_a(s)=K(r)$, and
\eqref{KandD>0} yields
\[
 K_a(s)>0\qquad\text{for all }s>0.
\]
Setting $x=s^2$ and $\Psi_a(x)=v_a(\sqrt{x})^{-2}$,
we obtain
\[
 \Psi_a'(x)=\frac{\omega_a}{s^2v_a^2}.
\]
Since \eqref{eq:critical-rescaled} yields
\[
 s\omega_a'
 =\omega_a^2-\omega_a+
 s^2\left(v_a^4+\frac{k_a(v_a)}{v_a}-\tau_a^2\right),
\]
we deduce that
\[
 \Psi_a''(x)
 =\frac{s\omega_a'-2\omega_a+2\omega_a^2}
 {2s^4v_a^2}
 =\frac{K_a(s)}{2s^4v_a^2}>0.
\]
Thus $v_a^{-2}$ is strictly convex as a function of $s^2$.
Moreover, by \eqref{eq:critical-rescaled},
\[
 v_a''(0)
 =-\frac13\bigl(1+k_a(1)-\tau_a^2\bigr).
\]
Consequently,
\[
 \Psi_a'(0^+)
 =-v_a''(0)
 =\frac13\bigl(1+k_a(1)-\tau_a^2\bigr).
\]
The tangent line inequality at the origin therefore gives
\[
 v_a(s)^{-2}
 \ge1+\frac13
 \bigl(1+k_a(1)-\tau_a^2\bigr)s^2.
\]
Since $k_a(1)\to0$ and $\tau_a^2\to0$, we conclude
that, for all sufficiently large $a$,
\begin{equation}\label{eq:critical-uniform-bound}
 0<v_a(s)\le
 \left(1+\frac{s^2}{6}\right)^{-1/2}
 \le\frac{C}{1+s}
 \qquad(s\ge0).
\end{equation}

For each fixed $s\ge0$,
\eqref{eq:critical-local-convergence} implies
$av_a(s)\to\infty$. Hence, by
\eqref{eq:critical-defect-asymptotic},
\begin{align*}
 \frac{\mathcal D_a(v_a(s))}{\varepsilon_a} =\frac{\mathcal D(av_a(s))}{ca^p} =\frac{\mathcal D(av_a(s))}
 {c(av_a(s))^p}v_a(s)^p \rightarrow\frac{6-p}{2p}v_0(s)^p.
\end{align*}
On the other hand, by
\eqref{eq:critical-scaled-remainder} and
\eqref{eq:critical-uniform-bound},
\[
 s^2\frac{|\mathcal D_a(v_a(s))|}{\varepsilon_a}
 \le Cs^2v_a(s)^4
 \le C\frac{s^2}{(1+s)^4}.
\]
Since the right-hand side belongs to $L^1(0,\infty)$,
the dominated convergence theorem proves
\begin{equation}\label{eq:critical-defect-convergence}
 \frac1{\varepsilon_a}
 \int_0^\infty s^2\mathcal D_a(v_a)  ds
 \rightarrow
 \frac{6-p}{2p}
 \int_0^\infty s^2v_0^p  ds>0.
\end{equation}

\medskip
\textit{Step 2: A uniform estimate for the rescaled mass}

Set
\[
 V_a(s)=sv_a(s),\qquad V_0(s)=sv_0(s).
\]
Then
\[
 V_0(s)\rightarrow\sqrt3
 \qquad\text{as }s\to\infty,
\]
and \eqref{eq:critical-uniform-bound} shows
\begin{equation}\label{eq:critical-V-bound}
 0<V_a(s)\le\sqrt6
 \qquad(s>0).
\end{equation}
Moreover, \eqref{eq:critical-rescaled} becomes
\begin{equation}\label{eq:critical-V-equation}
 -V_a''+\tau_a^2V_a
 =s^{-4}V_a^5+sk_a(v_a).
\end{equation}

We first prove that
\begin{equation}\label{eq:critical-mass-upper}
 \int_0^\infty V_a^2  ds
 \le\frac{C}{\tau_a}.
\end{equation}
Indeed, by \eqref{eq:critical-scaled-remainder}
and \eqref{eq:critical-uniform-bound}, for
$s\ge\tau_a^{-1}$ we have
\begin{align*}
 v_a^4+\frac{k_a(v_a)}{v_a}
 \le v_a^4+C\varepsilon_av_a^2 \le C(s^{-4}+\varepsilon_as^{-2}) \le C\tau_a^2(\tau_a^2+\varepsilon_a) \le\frac{\tau_a^2}{2}
\end{align*}
for all sufficiently large $a$, since
$\tau_a\to0$ and $\varepsilon_a\to0$.
Consequently,
\[
 -V_a''+\frac{\tau_a^2}{2}V_a\le0
 \qquad\text{on }[\tau_a^{-1},\infty).
\]
The function
\[
 W_a(s)=\sqrt6
 \exp\left(-\frac{\tau_as-1}{\sqrt2}\right)
\]
satisfies
\[
 -W_a''+\frac{\tau_a^2}{2}W_a=0,
 \qquad W_a(\tau_a^{-1})=\sqrt6
 \ge V_a(\tau_a^{-1}).
\]
By the exponential decay established in
Proposition~\ref{lem:basic}, $V_a(s)\to0$ as
$s\to\infty$ for every fixed $a$.
Since $W_a$ also tends to zero at infinity,
the comparison principle yields
\begin{equation}\label{eq:critical-V-exponential}
 V_a(s)\le
 \sqrt6\exp\left(-\frac{\tau_as-1}{\sqrt2}\right)
 \qquad(s\ge\tau_a^{-1}).
\end{equation}
Combining this estimate with \eqref{eq:critical-V-bound},
we obtain
\begin{align*}
 \int_0^\infty V_a^2  ds \le\frac6{\tau_a}
 +6\int_{\tau_a^{-1}}^\infty
 e^{-\sqrt2(\tau_as-1)}  ds \le\frac{C}{\tau_a},
\end{align*}
which proves \eqref{eq:critical-mass-upper}.

On the other hand, by
\eqref{eq:critical-defect-convergence}, there exists
a constant $c_0>0$, independent of $a$, such that
\[
 \int_0^\infty s^2\mathcal D_a(v_a)  ds
 \ge c_0\varepsilon_a
\]
for all sufficiently large $a$.
Together with \eqref{eq:critical-pohozaev} and
\eqref{eq:critical-mass-upper}, this gives
\[
 C\tau_a
 \ge\tau_a^2\int_0^\infty V_a^2  ds
 =\int_0^\infty s^2\mathcal D_a(v_a)  ds
 \ge c_0\varepsilon_a.
\]
Therefore,
\begin{equation}\label{eq:critical-tau-lower}
 \varepsilon_a=O(\tau_a)
 \qquad\text{as }a\to\infty.
\end{equation}

\medskip
\textit{Step 3: Asymptotic behavior of the rescaled profiles
on the exterior region}

We claim that, for every $x>0$,
\begin{equation}\label{eq:critical-outer-limit}
 V_a\left(\frac{x}{\tau_a}\right)
 \rightarrow\sqrt3 e^{-x}
 \qquad\text{as }a\to\infty.
\end{equation}
To prove this, fix $R\ge1$ and write
\[
 F_a(s)=s^{-4}V_a(s)^5+sk_a(v_a(s)).
\]
By \eqref{eq:critical-scaled-remainder}
and \eqref{eq:critical-V-bound},
\[
 |sk_a(v_a)|
 \le C\varepsilon_a sv_a^3
 =C\varepsilon_a s^{-2}V_a^3
 \le C\varepsilon_a s^{-2}.
\]
Consequently,
\begin{equation}\label{eq:critical-F-bound}
 |F_a(s)|\le C(s^{-4}+\varepsilon_a s^{-2})
 \qquad(s\ge R).
\end{equation}
In particular, $F_a\in L^1(R,\infty)$.

The function $V_a(s)-V_a(R)e^{-\tau_a(s-R)}$ satisfies
\[
 \bigl(-\partial_s^2+\tau_a^2\bigr)
 \bigl(V_a(s)-V_a(R)e^{-\tau_a(s-R)}\bigr)
 =F_a(s)
\]
on $[R,\infty)$, vanishes at $s=R$ and tends to zero
as $s\to\infty$.
The Green function of $-\frac{d^2}{ds^2}+\tau^2$ on
$[R,\infty)$ with zero boundary value at $R$ and decay
at infinity is
\[
 G_{\tau,R}(s,t)
 =\frac{e^{-\tau|s-t|}
 -e^{-\tau(s+t-2R)}}{2\tau}.
\]
Since $F_a\in L^1(R,\infty)$, the corresponding Green
integral is well defined and satisfies the same boundary
conditions. Indeed, for fixed $\tau_a>0$,
\[
 0\le G_{\tau_a,R}(s,t)\le\frac1{2\tau_a},
 \qquad
 G_{\tau_a,R}(s,t)\to0
 \quad\text{as }s\to\infty
\]
for every fixed $t\ge R$. The decay of the Green integral
therefore follows from the dominated convergence theorem.
By uniqueness for the homogeneous Dirichlet problem,
we obtain
\begin{equation}\label{eq:critical-green}
 V_a(s)=V_a(R)e^{-\tau_a(s-R)}
 +\int_R^\infty G_{\tau_a,R}(s,t)F_a(t)  dt.
\end{equation}

Since
\[
 G_{\tau,R}(s,t)
 =e^{-\tau|s-t|}
 \frac{1-e^{-2\tau(\min\{s,t\}-R)}}{2\tau},
\]
the inequality $0\le1-e^{-x}\le\min\{x,1\}$ for $x\ge0$
implies that
\[
 0\le G_{\tau,R}(s,t)
 \le\min\{t,\tau^{-1}\}
 \qquad(s,t\ge R).
\]
It follows from \eqref{eq:critical-green} and
\eqref{eq:critical-F-bound} that
\begin{align*}
 \left|V_a(s)-V_a(R)e^{-\tau_a(s-R)}\right| \le C\int_R^\infty t^{-3}  dt +C\varepsilon_a\int_R^\infty
 \min\{t,\tau_a^{-1}\}t^{-2}  dt.
\end{align*}
Since $R\ge1$ and $\tau_a<1$ for all sufficiently
large $a$, we have
\begin{align*}
 \int_R^\infty
 \min\{t,\tau_a^{-1}\}t^{-2}  dt
 \le\int_1^{\tau_a^{-1}}\frac{\mathrm dt}{t}
 +\frac1{\tau_a}
 \int_{\tau_a^{-1}}^\infty\frac{\mathrm dt}{t^2} =1+|\ln\tau_a|.
\end{align*}
Consequently, by \eqref{eq:critical-tau-lower},
\begin{equation}\label{eq:critical-outer-estimate}
 \left|V_a(s)-V_a(R)e^{-\tau_a(s-R)}\right|
 \le\frac{C}{R^2}
 +C\tau_a(1+|\ln\tau_a|)
\end{equation}
uniformly for $s\ge R\ge1$ and all sufficiently large $a$.

Fix $x>0$. For every fixed $R\ge1$, we have
$x/\tau_a\ge R$ for all sufficiently large $a$.
Taking $s=x/\tau_a$ in
\eqref{eq:critical-outer-estimate} yields
\[
 \left|V_a\left(\frac{x}{\tau_a}\right)
 -V_a(R)e^{-x+\tau_aR}\right|
 \le\frac{C}{R^2}
 +C\tau_a(1+|\ln\tau_a|).
\]
Since $V_a(R)\to V_0(R)$ by
\eqref{eq:critical-local-convergence} and
$\tau_a\to0$, we obtain
\[
 \limsup_{a\to\infty}
 \left|V_a\left(\frac{x}{\tau_a}\right)
 -V_0(R)e^{-x}\right|
 \le\frac{C}{R^2}.
\]
Hence
\[
 \limsup_{a\to\infty}
 \left|V_a\left(\frac{x}{\tau_a}\right)
 -\sqrt3 e^{-x}\right|
 \le\frac{C}{R^2}
 +e^{-x}|V_0(R)-\sqrt3|.
\]
Letting $R\to\infty$ and recalling that
$V_0(R)\to\sqrt3$ proves
\eqref{eq:critical-outer-limit}.

Furthermore, by \eqref{eq:critical-V-bound} and
\eqref{eq:critical-V-exponential} we have
\[
 0<V_a\left(\frac{x}{\tau_a}\right)
 \le
 \begin{cases}
 \sqrt6,&0<x\le1,\\
 \sqrt6 e^{-(x-1)/\sqrt2},&x\ge1.
 \end{cases}
\]
The square of the right-hand side belongs to
$L^1(0,\infty)$.
Thus, by \eqref{eq:critical-outer-limit} and the
dominated convergence theorem,
\begin{equation}\label{eq:critical-mass-limit}
 \begin{aligned}
 \tau_a\int_0^\infty s^2v_a^2  ds
 &=\tau_a\int_0^\infty V_a(s)^2  ds\\
 &=\int_0^\infty
 V_a\left(\frac{x}{\tau_a}\right)^2  dx\\
 &\rightarrow
 3\int_0^\infty e^{-2x}  dx
 =\frac32.
 \end{aligned}
\end{equation}

\medskip
\textit{Step 4: Asymptotic behavior of the frequency}

Rewriting \eqref{eq:critical-pohozaev}, we obtain
\[
 \frac{\tau_a}{\varepsilon_a}
 =
 \frac{
 \displaystyle\frac1{\varepsilon_a}
 \int_0^\infty s^2\mathcal D_a(v_a)  ds
 }{
 \displaystyle\tau_a
 \int_0^\infty s^2v_a^2  ds
 }.
\]
It follows from
\eqref{eq:critical-defect-convergence} and
\eqref{eq:critical-mass-limit} that
\[
 \lim_{a\to\infty}\frac{\tau_a}{\varepsilon_a}
 =
 \frac{6-p}{3p}
 \int_0^\infty s^2v_0(s)^p  ds
 =c_p.
\]
Consequently,
\[
 \tau_a\sim c_p\varepsilon_a
 \qquad\text{as }a\to\infty.
\]
Returning to the original variables yields
\[
 \sqrt{\ell(a)}
 =\sqrt b a^2\tau_a
 \sim\frac{c}{\sqrt b} c_pa^{p-4},
\]
which proves \eqref{eq:critical-frequency-asymptotic}.

If $p>4$, it follows immediately that
$\ell(a)\to\infty$ as $a\to\infty$.
If $p=4$, we have
\[
 c_4=\frac16\int_0^\infty
 \frac{s^2}{(1+s^2/3)^2}  ds
 =\frac{\sqrt3}{2}\int_0^\infty
 \frac{t^2}{(1+t^2)^2}  dt
 =\frac{\sqrt3\pi}{8}.
\]
Therefore,
\[
 \lim_{a\to\infty}\ell(a)
 =\frac{c^2}{b}c_4^2
 =\frac{3\pi^2c^2}{64b}.
\]
This completes the proof.
\end{proof}

\begin{remark}
Under the hypotheses of Theorem~\ref{th:free7},
condition \eqref{eq:critical-growth-zero} is automatically
satisfied. Indeed, the positivity and concavity of
\[
 \Phi(x)=\frac{h(\sqrt{x})}{x}
\]
imply that $\Phi$ is nondecreasing on $(0,\infty)$.
Hence, for $0<t\le1$,
\[
 0<g(t)=t^3\Phi(t^2)\le\Phi(1)t^3.
\]
Thus, under the hypotheses of Theorem~\ref{th:free7},
only the additional asymptotic condition
\eqref{eq:critical-growth-infty} is required to apply
Theorem~\ref{th:critical-frequency}.

Combining Theorems~\ref{th:free7} and
\ref{th:critical-frequency} with
$\lim_{a\downarrow0}\ell(a)=0$, which follows from
Theorem~\ref{th:graph} (iii), we obtain
\[
 \ell((0,\infty))=
 \begin{cases}
 (0,\infty),&4<p<6,\\[1mm]
 (0,\lambda_b),&p=4,
 \end{cases}
 \qquad
 \lambda_b=\frac{3\pi^2c^2}{64b}.
\]
Since $\ell'(a)>0$ for every $a>0$, the number of positive
radial solutions is given by
\[
 n_0(\lambda)=
 \begin{cases}
 1,&4<p<6,\quad \lambda>0,\\
 1,&p=4,\quad 0<\lambda<\lambda_b,\\
 0,&p=4,\quad \lambda\ge\lambda_b.
 \end{cases}
\]
Moreover, every such solution has radial Morse index one
and is radially nondegenerate.
\end{remark}

\begin{corollary}\label{cor:critical-frequency-powers}
Assume that
\[
 g(t)=\sum_{i=1}^n b_i|t|^{p_i-2}t,
 \qquad
 4\le p_1<\cdots<p_{n-1}<p_n=6,
 \qquad b_i>0,\quad n\ge2.
\]
Then
\[
 \sqrt{\ell(a)}
 \sim\frac{b_{n-1}}{\sqrt{b_n}} 
 c_{p_{n-1}}a^{p_{n-1}-4}
 \qquad\text{as }a\to\infty.
\]
In particular, if $p_{n-1}>4$, then $n_0(\lambda)=1$
for every $\lambda>0$.
If $n=2$ and $p_1=4$, then, setting
\[
 \lambda_b=\frac{3\pi^2b_1^2}{64b_2},
\]
we have
\[
 n_0(\lambda)=
 \begin{cases}
 1,&0<\lambda<\lambda_b,\\
 0,&\lambda\ge\lambda_b.
 \end{cases}
\]
\end{corollary}

\begin{proof}
By Remark~\ref{rem:general-power-superposition},
the hypotheses of Theorem~\ref{th:graph} are satisfied.
Moreover, as $t\to\infty$,
\[
 g(t)=b_nt^5+b_{n-1}t^{p_{n-1}-1}
 +o(t^{p_{n-1}-1}).
\]
Since $p_1\ge4$, condition
\eqref{eq:critical-growth-zero} also holds.
Theorem~\ref{th:critical-frequency} therefore applies
with
\[
 b=b_n,\qquad c=b_{n-1},\qquad p=p_{n-1},
\]
and yields the stated asymptotic formula.

The hypotheses of Theorem~\ref{th:free7} are also
satisfied, since $p_1\ge4$. Hence $\ell$ is strictly
increasing on $(0,\infty)$.
Combining this property with
$\lim_{a\downarrow0}\ell(a)=0$ and the limiting
behavior of $\ell$ at infinity proves the assertions
concerning $n_0(\lambda)$.
\end{proof}

\subsection{Proof of Theorem~\ref{thm:uniqueness}}

\begin{proof}[Proof of Theorem~\ref{thm:uniqueness}]
By Remark~\ref{rem:general-power-superposition}, the
hypotheses of Theorem~\ref{th:graph} are satisfied.
Thus, for every $a>0$, there exists a unique pair
$(u_a,\ell(a))$ consisting of a positive radial solution
of \eqref{eq:p} and a positive frequency, with $u_a(0)=a$.
Moreover, $\ell\in C^1((0,\infty))$ and
\[
 \lim_{a\downarrow0}\ell(a)=0.
\]
Since $4\le p_1<\cdots<p_n\le6$, the hypotheses of
Theorem~\ref{th:free7} are satisfied. Consequently,
for every $a>0$,
\[
 m_{\rm rad}(u_a)=1,\qquad
 \nu(u_a)=0,\qquad
 \ell'(a)>0.
\]
In particular, $\ell$ is strictly increasing on $(0,\infty)$.

If $p_n<6$, then Theorem~\ref{th:graph} (iv)
yields
\[
 \lim_{a\to\infty}\ell(a)=\infty.
\]
If $p_n=6$ and $p_{n-1}>4$, the same conclusion follows
from Theorem~\ref{th:critical-frequency}, applied with
$b=b_n$, $c=b_{n-1}$ and $p=p_{n-1}$.
Hence, in both cases, $\ell$ maps $(0,\infty)$ bijectively
onto $(0,\infty)$. This proves the existence and uniqueness
assertions in \textup{(i)} and \textup{(ii)}.

If $n=2$, $p_1=4$ and $p_2=6$, then
Theorem~\ref{th:critical-frequency} shows
\[
 \lim_{a\to\infty}\ell(a)
 =\frac{3\pi^2b_1^2}{64b_2}
 =:\lambda_b.
\]
By the strict monotonicity of $\ell$, we have
\[
 \ell((0,\infty))=(0,\lambda_b).
\]
Therefore, \eqref{eq:p} admits a unique positive radial
solution for every $\lambda\in(0,\lambda_b)$ and no
positive radial solution for $\lambda\ge\lambda_b$.

Finally, since $u_a$ is strictly decreasing in the radial
variable, the spherical harmonic decomposition of the
linearized operator, together with the radial
nondegeneracy of $u_a$, yields
\[
 m(u_a)=m_{\rm rad}(u_a)=1,\qquad
 \ker L
 =\operatorname{span}
 \{\partial_{x_1}u_a,\partial_{x_2}u_a,\partial_{x_3}u_a\}.
\]
Thus every positive radial solution is nondegenerate
up to translations and has Morse index one.

The implicit function theorem applied to
\[
 \mathcal F(u,\lambda)=-\Delta u+\lambda u-g(u)
\]
as a mapping from
$H^1_{\rm rad}(\mathbb R^3)\times(0,\infty)$ into
$H^{-1}_{\rm rad}(\mathbb R^3)$ shows that the positive
radial solutions form a $C^1$ curve in
$H^1_{\rm rad}(\mathbb R^3)$, parameterized by $\lambda$.
Writing $a(\lambda)=\ell^{-1}(\lambda)$, we obtain
\[
 \frac{\mathrm d}{\mathrm d\lambda}u_\lambda(0)
 =a'(\lambda)
 =\frac{1}{\ell'(a(\lambda))}>0.
\]
This completes the proof.
\end{proof}

\subsection{The asymptotic analysis: case 2}

\begin{theorem}\label{th:critical-frequency-subquartic}
Assume that $N=3$ and
\[
 g(t)=\sum_{i=1}^n b_i|t|^{p_i-2}t,
 \qquad
 2<p_1<\cdots<p_{n-1}\le4<p_n=6,
 \qquad b_i>0.
\]
Suppose that $p_1<4$, and let $\ell$ be the frequency
function given by Theorem~\ref{th:graph}.

\begin{itemize}
\item[\textup{(i)}]
If $p_{n-1}<4$, then
\[
 \lim_{a\to\infty}\ell(a)=0.
\]

\item[\textup{(ii)}]
If $p_{n-1}=4$, set
\[
 k=\frac{b_{n-1}}{b_n}c_4,
 \qquad
 \lambda_b=b_nk^2=\frac{3\pi^2b_{n-1}^2}{64b_n},
\]
where $c_4=\sqrt3\pi/8$.
For $3<j<6$, let
\[
 c_j=\frac{6-j}{3j}
 \int_0^\infty s^2
 \left(1+\frac{s^2}{3}\right)^{-j/2}  ds.
\]
For $2<j<4$, define
\[
 P_j(a)=
 \begin{cases}
 \displaystyle
 3^{(j-2)/2}\Gamma(3-j)(jk)^{j-3}a^{2-j},
 &2<j<3,\\[2mm]
 \displaystyle
 2\sqrt3 a^{-1}\ln a,
 &j=3,\\[2mm]
 \displaystyle
 c_ja^{j-4},
 &3<j<4,
 \end{cases}
\]
where $\Gamma$ denotes the Gamma function.
Then
\begin{equation}\label{eq:subquartic-frequency-expansion}
 \sqrt{\ell(a)}
 =
 \sqrt{\lambda_b}
 +\frac1{\sqrt{b_n}}
 \sum_{i=1}^{n-2}b_iP_{p_i}(a)
 +o\left(\sum_{i=1}^{n-2}P_{p_i}(a)\right)
 \qquad\text{as }a\to\infty.
\end{equation}
Equivalently,
\[
 \ell(a)-\lambda_b
 \sim 2k\sum_{i=1}^{n-2}b_iP_{p_i}(a)
 \qquad\text{as }a\to\infty.
\]
In particular,
\[
 \lim_{a\to\infty}\ell(a)=\lambda_b,
 \qquad
 \ell(a)>\lambda_b
 \quad\text{for all sufficiently large }a.
\]
\end{itemize}
\end{theorem}

\begin{proof}
We retain the notation and rescaling used in the proof
of Theorem~\ref{th:critical-frequency}, with $b=b_n$.
More precisely, writing $u=u_a$ and $\lambda=\ell(a)$,
we set
\[
 s=\sqrt{b_n} a^2r,\qquad
 v_a(s)=\frac{u(r)}a,\qquad
 \tau_a=\frac{\sqrt{\lambda}}{\sqrt{b_n} a^2},
 \qquad
 \varepsilon_{i,a}=\frac{b_i}{b_n}a^{p_i-6}.
\]
Then
\begin{equation}\label{eq:subquartic-rescaled}
 -v_a''-\frac2s v_a'+\tau_a^2v_a
 =v_a^5+\sum_{i=1}^{n-1}
 \varepsilon_{i,a}v_a^{p_i-1},
\end{equation}
with $v_a(0)=1$, $v_a'(0)=0$ and $0<v_a\le1$.

For $j>2$, write
\[
 I_{j,a}=\int_0^\infty s^2v_a(s)^j  ds.
\]
The Pohozaev identity yields
\begin{equation}\label{eq:subquartic-pohozaev}
 \tau_a^2 I_{2,a}
 =
 \sum_{i=1}^{n-1}
 \frac{6-p_i}{2p_i}\varepsilon_{i,a}I_{p_i,a}.
\end{equation}
Since $0<v_a\le1$, it follows that
\[
 0<\tau_a^2
 \le\sum_{i=1}^{n-1}
 \frac{6-p_i}{2p_i}\varepsilon_{i,a}
 \rightarrow0.
\]
The arguments in Step~1 of the proof of
Theorem~\ref{th:critical-frequency}, based on the
radial integral equation and the positivity of $K$
in \eqref{KandD>0}, remain valid in the present setting.
Thus
\begin{equation}\label{eq:subquartic-local-convergence}
 v_a\rightarrow v_0
 \quad\text{in }C^1_{\rm loc}([0,\infty)),
 \qquad
 v_0(s)=\left(1+\frac{s^2}{3}\right)^{-1/2},
\end{equation}
and, for all sufficiently large $a$,
\begin{equation}\label{eq:subquartic-uniform-bound}
 0<v_a(s)\le
 \left(1+\frac{s^2}{6}\right)^{-1/2}
 \le\frac{C}{1+s}
 \qquad(s\ge0).
\end{equation}

Set
\[
 V_a(s)=sv_a(s),\qquad V_0(s)=sv_0(s).
\]
Then $V_0(s)\to\sqrt3$ as $s\to\infty$, and
\begin{equation}\label{eq:subquartic-V-bound}
 0<V_a(s)\le\sqrt6
 \qquad(s>0).
\end{equation}
Moreover,
\begin{equation}\label{eq:subquartic-V-equation}
 -V_a''+\tau_a^2V_a=F_a,
 \qquad
 F_a(s)=s^{-4}V_a(s)^5+
 \sum_{i=1}^{n-1}
 \varepsilon_{i,a}s^{2-p_i}V_a(s)^{p_i-1}.
\end{equation}
Throughout the proof, $C$ denotes a positive constant
independent of $a$, which may vary from line to line.
The notation $C_R$ allows dependence on a fixed radius $R$.
All exponents and coefficients in $g$ are fixed.

\medskip
\textit{Step 1: Exterior estimates when the frequency
is bounded away from zero}

Suppose that, along a sequence $a\to\infty$,
$\ell(a)\ge\lambda_0$ for some $\lambda_0>0$.
Then
\begin{equation}\label{eq:subquartic-tau-lower}
 \tau_a\ge\frac{\sqrt{\lambda_0}}{\sqrt{b_n} a^2}.
\end{equation}
Since $p_i\le4$, we have
\[
 \varepsilon_{i,a}\tau_a^{p_i-4}
 \le Ca^{2-p_i}\rightarrow0.
\]
Hence, by \eqref{eq:subquartic-uniform-bound}, for
$s\ge\tau_a^{-1}$ and all sufficiently large $a$,
\begin{align*}
 v_a^4+\sum_{i=1}^{n-1}
 \varepsilon_{i,a}v_a^{p_i-2} \le C\tau_a^2
 \left(\tau_a^2+
 \sum_{i=1}^{n-1}
 \varepsilon_{i,a}\tau_a^{p_i-4}\right) \le\frac{\tau_a^2}{2}.
\end{align*}
Arguing as in Step~2 of the proof of
Theorem~\ref{th:critical-frequency}, we obtain
\begin{equation}\label{eq:subquartic-exponential-bound}
 V_a(s)\le
 \sqrt6\exp\left(-\frac{\tau_as-1}{\sqrt2}\right)
 \qquad(s\ge\tau_a^{-1}).
\end{equation}
On the other hand, since $F_a>0$ in
\eqref{eq:subquartic-V-equation}, the comparison principle
yields
\[
 V_a(s)\ge V_a(R)e^{-\tau_a(s-R)}
 \qquad(s\ge R)
\]
for every fixed $R\ge1$. Consequently,
\[
 \tau_a I_{2,a}
 =\tau_a\int_0^\infty V_a^2  ds
 \ge\frac12V_a(R)^2.
\]
By \eqref{eq:subquartic-local-convergence}, we obtain
\begin{equation}\label{eq:subquartic-mass-lower}
 \tau_a I_{2,a}\ge c_0>0
\end{equation}
for all sufficiently large $a$.

Splitting the integral defining $I_{j,a}$ at
$s=\tau_a^{-1}$ and using
\eqref{eq:subquartic-uniform-bound} and
\eqref{eq:subquartic-exponential-bound}, we obtain
\begin{equation}\label{eq:subquartic-power-bound}
 I_{j,a}\le
 \begin{cases}
 C\tau_a^{j-3},&2<j<3,\\
 C(1+|\ln\tau_a|),&j=3,\\
 C,&3<j\le4.
 \end{cases}
\end{equation}
Indeed,
\[
 \int_0^{\tau_a^{-1}}s^2v_a^j  ds
 \le C\int_0^{\tau_a^{-1}}
 \frac{s^2}{(1+s)^j}  ds,
\]
while
\[
 \int_{\tau_a^{-1}}^\infty s^2v_a^j  ds
 \le C\tau_a^{j-3}
 \int_1^\infty x^{2-j}e^{-j(x-1)/\sqrt2}  dx.
\]

Combining \eqref{eq:subquartic-power-bound} with
\eqref{eq:subquartic-tau-lower} proves, for $p_i<4$,
\[
 \frac{\varepsilon_{i,a}}{\tau_a}I_{p_i,a}
 \le
 \begin{cases}
 Ca^{2-p_i},&2<p_i<3,\\
 Ca^{-1}(1+\ln a),&p_i=3,\\
 Ca^{p_i-4},&3<p_i<4.
 \end{cases}
\]
In particular,
\begin{equation}\label{eq:subquartic-lower-power-vanishing}
 \frac{\varepsilon_{i,a}}{\tau_a}I_{p_i,a}
 \rightarrow0
 \qquad(p_i<4).
\end{equation}

\medskip
\textit{Step 2: The case $p_{n-1}<4$ and a positive
lower bound when $p_{n-1}=4$}

If $p_{n-1}<4$, suppose by contradiction that
$\ell(a)\ge\lambda_0>0$ along a sequence $a\to\infty$.
Dividing \eqref{eq:subquartic-pohozaev} by $\tau_a$
and applying \eqref{eq:subquartic-mass-lower}
and \eqref{eq:subquartic-lower-power-vanishing}, we obtain
\begin{equation}\label{eq:subquartic-contradiction}
 0<c_0\le
 \sum_{i=1}^{n-1}
 \frac{6-p_i}{2p_i}
 \frac{\varepsilon_{i,a}}{\tau_a}I_{p_i,a}
 \rightarrow0,
\end{equation}
a contradiction. This proves \textup{(i)}.

In the remainder of the proof, assume that $p_{n-1}=4$.
We claim that
\begin{equation}\label{eq:subquartic-frequency-positive}
 \liminf_{a\to\infty}\ell(a)>0.
\end{equation}
Suppose otherwise. Then, along a sequence $a\to\infty$,
we have $a^2\tau_a\to0$.

Define
\[
 G_a(t)=\frac16t^6+
 \sum_{i=1}^{n-1}
 \frac{\varepsilon_{i,a}}{p_i}t^{p_i}
\]
and the local Pohozaev function
\[
 \mathcal P_a(s)
 =s^3\left(\frac12v_a'(s)^2+G_a(v_a(s))
 -\frac{\tau_a^2}{2}v_a(s)^2\right)
 +\frac12s^2v_a(s)v_a'(s).
\]
By \eqref{eq:subquartic-rescaled},
\begin{equation}\label{eq:subquartic-local-pohozaev}
 \mathcal P_a'(s)
 =s^2\left(
 \sum_{i=1}^{n-1}
 \frac{6-p_i}{2p_i}\varepsilon_{i,a}v_a^{p_i}
 -\tau_a^2v_a^2\right).
\end{equation}
Integrating from zero to $s$, and using
$\varepsilon_{n-1,a}=b_{n-1}a^{-2}/b_n$,
\eqref{eq:subquartic-local-convergence} and
\eqref{eq:subquartic-V-bound}, we obtain
\begin{equation}\label{eq:subquartic-local-pohozaev-lower}
 \mathcal P_a(s) \ge\frac14\varepsilon_{n-1,a}
 \int_0^1t^2v_a(t)^4 dt-6\tau_a^2s
 \ge c_1a^{-2}-6\tau_a^2s
 \qquad(s\ge1)
\end{equation}
for some $c_1>0$ independent of $a$.

On the other hand, integrating
\[
 \left(e^{-\tau_as}(V_a'+\tau_aV_a)\right)'
 =-e^{-\tau_as}F_a
\]
from $s$ to infinity yields
\[
 V_a'(s)+\tau_aV_a(s)
 =\int_s^\infty e^{-\tau_a(t-s)}F_a(t)  dt>0.
\]
Since $\omega_a=-sv_a'/v_a=1-sV_a'/V_a$, it follows that
\begin{equation}\label{eq:subquartic-omega-bound}
 0<\omega_a(s)<1+\tau_as.
\end{equation}
Rewriting $\mathcal P_a$ in terms of $V_a$ and $\omega_a$,
we have
\[
 \mathcal P_a(s)
 =\frac{V_a(s)^2}{2s}
 \bigl(\omega_a(s)^2-\omega_a(s)-\tau_a^2s^2\bigr)
 +s^3G_a(v_a(s)).
\]
By the convexity of $x\mapsto x^2-x$,
\eqref{eq:subquartic-omega-bound} implies
\[
 \omega_a^2-\omega_a-\tau_a^2s^2\le\tau_as.
\]
Thus, by \eqref{eq:subquartic-uniform-bound},
\[
 \mathcal P_a(s)\le
 C\tau_a+Cs^{-3}
 +C\sum_{i=1}^{n-1}\varepsilon_{i,a}s^{3-p_i}
 \qquad(s\ge1).
\]
Taking $s=a^2$ in this estimate and in
\eqref{eq:subquartic-local-pohozaev-lower}, we obtain
\[
 c_1-6(a^2\tau_a)^2
 \le a^2\mathcal P_a(a^2)
 \le Ca^2\tau_a+Ca^{-4}
 +C\sum_{i=1}^{n-1}a^{2-p_i}.
\]
Since $a^2\tau_a\to0$ and $p_i>2$, this is a contradiction.
Thus \eqref{eq:subquartic-frequency-positive} holds.

Consequently, all the estimates established in Step~1
are valid for every sufficiently large $a$.

\medskip
\textit{Step 3: Leading-order asymptotics when
$p_{n-1}=4$}

We use the Green representation
\begin{equation}\label{eq:subquartic-green}
 V_a(s)=V_a(R)e^{-\tau_a(s-R)}
 +\int_R^\infty G_{\tau_a,R}(s,t)F_a(t)  dt,
 \qquad s\ge R\ge1,
\end{equation}
where
\[
 G_{\tau,R}(s,t)
 =\frac{e^{-\tau|s-t|}-e^{-\tau(s+t-2R)}}{2\tau}.
\]
Recall that
\[
 0\le G_{\tau,R}(s,t)\le\min\{t,\tau^{-1}\}.
\]
As in Step~3 of the proof of
Theorem~\ref{th:critical-frequency}, the contribution of
the critical term is bounded by $CR^{-2}$.

For each lower power, setting
\[
 J_{i,a}(R)=\varepsilon_{i,a}\int_R^\infty
 \min\{t,\tau_a^{-1}\}
 t^{2-p_i}V_a(t)^{p_i-1}  dt,
\]
and splitting the integral at $\tau_a^{-1}$, we obtain
from \eqref{eq:subquartic-V-bound} and
\eqref{eq:subquartic-exponential-bound} that
\begin{equation}\label{eq:subquartic-green-power-bound}
 J_{i,a}(R)\le
 \begin{cases}
 C\varepsilon_{i,a}\tau_a^{p_i-4},&p_i<4,\\
 C\varepsilon_{i,a}(1+|\ln\tau_a|),&p_i=4.
 \end{cases}
\end{equation}
The estimate is uniform for $R\ge1$.
Since $\tau_a\ge Ca^{-2}$, we conclude that
\begin{equation}\label{eq:subquartic-outer-estimate}
 0\le V_a(s)-V_a(R)e^{-\tau_a(s-R)}
 \le \frac{C}{R^2}
 +C\sum_{i=1}^{n-2}a^{2-p_i}
 +Ca^{-2}(1+\ln a)
 \end{equation}
uniformly for $s\ge R\ge1$.

The same limiting argument as in the proof of
Theorem~\ref{th:critical-frequency} therefore yields
\begin{equation}\label{eq:subquartic-outer-limit}
 V_a\left(\frac{x}{\tau_a}\right)
 \rightarrow\sqrt3 e^{-x}
 \qquad(x>0).
\end{equation}
Moreover, by \eqref{eq:subquartic-V-bound} and
\eqref{eq:subquartic-exponential-bound},
\begin{equation}\label{eq:subquartic-outer-majorant}
 0<V_a\left(\frac{x}{\tau_a}\right)\le
 \begin{cases}
 \sqrt6,&0<x\le1,\\
 \sqrt6e^{-(x-1)/\sqrt2},&x\ge1.
 \end{cases}
\end{equation}
Hence, by the dominated convergence theorem, we deduce that
\begin{equation}\label{eq:subquartic-mass-limit}
 \tau_a I_{2,a}
 =\int_0^\infty
 V_a\left(\frac{x}{\tau_a}\right)^2  dx
 \rightarrow\frac32.
\end{equation}
Similarly,
\begin{equation}\label{eq:subquartic-quartic-convergence}
 I_{4,a}\rightarrow
 \int_0^\infty s^2v_0^4  ds.
\end{equation}

Dividing \eqref{eq:subquartic-pohozaev} by $\tau_a$
and using \eqref{eq:subquartic-lower-power-vanishing},
\eqref{eq:subquartic-mass-limit} and
\eqref{eq:subquartic-quartic-convergence}, we obtain
\[
 \frac{\tau_a}{\varepsilon_{n-1,a}}
 \rightarrow\frac16
 \int_0^\infty s^2v_0^4  ds=c_4.
\]
Consequently,
\begin{equation}\label{eq:subquartic-leading-frequency}
 \tau_a\sim ka^{-2},
 \qquad
 k=\frac{b_{n-1}}{b_n}c_4.
\end{equation}
In particular,
\[
 \sqrt{\ell(a)}=\sqrt{b_n} a^2\tau_a
 \rightarrow\sqrt{b_n} k=\sqrt{\lambda_b}.
\]

\medskip
\textit{Step 4: A uniform estimate for the profile
difference}

We prove that
\begin{equation}\label{eq:subquartic-profile-error}
 |V_a(s)-V_0(s)|
 \le C\min\{1,\tau_a(1+s)\}
 \qquad(s\ge0).
\end{equation}
For simplicity, write $\tau=\tau_a$ and
$\varepsilon_i=\varepsilon_{i,a}$.
By \eqref{eq:subquartic-leading-frequency}, we have
\[
 \varepsilon_{n-1}=O(\tau),\qquad
 \varepsilon_i=O\left(\tau^{(6-p_i)/2}\right)
 \quad(i<n-1).
\]
Thus $\tau^2+\sum_i\varepsilon_i=O(\tau)$.
The local comparison estimate obtained from the radial
integral equation in the proof of
Theorem~\ref{th:critical-frequency} yields
\[
 \|v_a-v_0\|_{C^1([0,R])}\le C_R\tau
\]
for every fixed $R>0$. Consequently,
\begin{equation}\label{eq:subquartic-inner-error}
 |V_a(s)-V_0(s)|\le C_R\tau s
 \qquad(0\le s\le R).
\end{equation}

Set $E_a=V_a-V_0$ and
\[
 \|E_a\|_{*,R}
 :=\sup_{s\ge R}\frac{|E_a(s)|}{1+s}.
\]
Since $V_a$ and $V_0$ are uniformly bounded, this norm
is finite.
The integral representation of the limiting profile is
\[
 V_0(s)=V_0(R)
 +\int_R^\infty G_{0,R}(s,t)t^{-4}V_0(t)^5  dt,
 \qquad
 G_{0,R}(s,t)=\min\{s,t\}-R.
\]
Subtracting this identity from \eqref{eq:subquartic-green}
shows
\begin{align*}
 E_a(s)
 ={}&V_a(R)e^{-\tau(s-R)}-V_0(R)\\
 &+\int_R^\infty G_{\tau,R}(s,t)t^{-4}
 \bigl(V_a^5-V_0^5\bigr)  dt\\
 &+\int_R^\infty
 \bigl(G_{\tau,R}(s,t)-G_{0,R}(s,t)\bigr)
 t^{-4}V_0^5  dt\\
 &+\sum_{i=1}^{n-1}\varepsilon_i
 \int_R^\infty G_{\tau,R}(s,t)
 t^{2-p_i}V_a^{p_i-1}  dt.
\end{align*}
We estimate the right-hand side in the norm
$\|\cdot\|_{*,R}$.

By \eqref{eq:subquartic-inner-error}, the boundary term
is bounded by $C_R\tau$.
Since $G_{\tau,R}(s,t)\le s$ and $V_a,V_0$ are uniformly
bounded, the second term is bounded by
\[
 C\|E_a\|_{*,R}\int_R^\infty t^{-4}(1+t)  dt
 \le CR^{-2}\|E_a\|_{*,R}.
\]
Moreover, the representation
\[
 G_{\tau,R}(s,t)
 =\int_0^{\min\{s,t\}-R}
 e^{-\tau(|s-t|+2z)}  dz
\]
shows
\[
 0\le G_{0,R}(s,t)-G_{\tau,R}(s,t)
 \le2\tau st.
\]
Hence the third term is bounded by
\[
 C\tau\int_R^\infty t^{-3}  dt\le C_R\tau.
\]

Finally, by $G_{\tau,R}(s,t)\le s$ and
\eqref{eq:subquartic-exponential-bound}, the contribution
of the $i$th lower power is bounded by
\begin{align*}
 C\varepsilon_i
 \int_R^\infty t^{2-p_i}V_a(t)^{p_i-1}  dt
 \le
 \begin{cases}
 C\varepsilon_i\tau^{p_i-3},&2<p_i<3,\\
 C\varepsilon_i(1+|\ln\tau|),&p_i=3,\\
 C\varepsilon_i,&3<p_i\le4.
 \end{cases}
\end{align*}
These quantities are all $O(\tau)$, because
\[
 \varepsilon_i\tau^{p_i-3}
 =O(\tau^{p_i/2})=o(\tau)
 \qquad(2<p_i<3),
\]
and
\[
 \varepsilon_i(1+|\ln\tau|)
 =O\bigl(\tau^{3/2}(1+|\ln\tau|)\bigr)=o(\tau)
 \qquad(p_i=3).
\]
Consequently,
\[
 \|E_a\|_{*,R}\le C_R\tau+CR^{-2}\|E_a\|_{*,R}.
\]
Fixing $R$ sufficiently large and absorbing the last term,
we obtain $\|E_a\|_{*,R}\le C_R\tau$.
Together with \eqref{eq:subquartic-inner-error} and the
uniform boundedness of $V_a,V_0$, this proves
\eqref{eq:subquartic-profile-error}.

\medskip
\noindent\textit{Step 5: Refined asymptotics of the Pohozaev
defect integral.}

First, \eqref{eq:subquartic-inner-error}
and \eqref{eq:subquartic-profile-error} imply
\begin{equation}\label{eq:subquartic-quartic-error}
 I_{4,a}
 =\int_0^\infty s^2v_0^4  ds
 +O\bigl(\tau_a(1+|\ln\tau_a|)\bigr).
\end{equation}
Indeed, using \eqref{eq:subquartic-inner-error} on $[0,1]$
and \eqref{eq:subquartic-profile-error} on $[1,\infty)$,
we have
\begin{align*}
 \left|I_{4,a}-\int_0^\infty s^2v_0^4  ds\right|
 &\le\int_0^\infty s^{-2}|V_a^4-V_0^4|  ds\\
 &\le C\tau_a+
 C\int_1^\infty s^{-2}
 \min\{1,\tau_a(1+s)\}  ds\\
 &\le C\tau_a(1+|\ln\tau_a|).
\end{align*}

We next determine the leading term of $I_{j,a}$
for $2<j<4$.

For $3<j<4$, the same dominated convergence argument
as in Theorem~\ref{th:critical-frequency} yields
\begin{equation}\label{eq:subquartic-I-superthree}
 I_{j,a}\rightarrow
 \int_0^\infty s^2v_0^j  ds.
\end{equation}

For $j=3$, using
\[
 V_0(s)=\sqrt3+O(s^{-2})
 \qquad(s\to\infty)
\]
and \eqref{eq:subquartic-profile-error}, we obtain
\[
 |V_a(s)^3-3\sqrt3|
 \le C\bigl(\tau_a(1+s)+s^{-2}\bigr)
 \qquad(1\le s\le\tau_a^{-1}).
\]
It follows that
\[
 \int_1^{\tau_a^{-1}}
 s^{-1}|V_a(s)^3-3\sqrt3|  ds\le C.
\]
The integrals over $[0,1]$ and $[\tau_a^{-1},\infty)$
are uniformly bounded by $V_a(s)\le s$ and
\eqref{eq:subquartic-exponential-bound}, respectively.
Therefore,
\begin{equation}\label{eq:subquartic-I-three}
 I_{3,a}=3\sqrt3\ln\frac1{\tau_a}+O(1).
\end{equation}

For $2<j<3$, changing variables $x=\tau_as$ and using
\eqref{eq:subquartic-outer-limit},
\eqref{eq:subquartic-outer-majorant}, we obtain
\begin{align*}
 \tau_a^{3-j}I_{j,a}
 &=\int_0^\infty x^{2-j}
 V_a\left(\frac{x}{\tau_a}\right)^j  dx\\
 &\rightarrow
 3^{j/2}\int_0^\infty x^{2-j}e^{-jx}  dx\\
 &=3^{j/2}\Gamma(3-j)j^{j-3}.
\end{align*}
Here the integrability at zero follows from $j<3$.
Thus
\begin{equation}\label{eq:subquartic-I-subthree}
 I_{j,a}\sim
 3^{j/2}\Gamma(3-j)(j\tau_a)^{j-3}.
\end{equation}

For convenience, write
\[
 \mathcal I_j(\tau)=
 \begin{cases}
 3^{j/2}\Gamma(3-j)(j\tau)^{j-3},&2<j<3,\\[1mm]
 3\sqrt3\ln(1/\tau),&j=3,\\[1mm]
 \displaystyle\int_0^\infty s^2v_0^j  ds,
 &3<j<4.
 \end{cases}
\]
Then $I_{j,a}\sim \mathcal I_j(\tau_a)$ for $2<j<4$.

Retaining the notation $\mathcal D_a$ for the rescaled
Pohozaev defect function, we have
\[
 \mathcal D_a(t)
 =\sum_{i=1}^{n-1}
 \frac{6-p_i}{2p_i}\varepsilon_{i,a}t^{p_i}.
\]
Consequently, \eqref{eq:subquartic-quartic-error}
and the preceding asymptotic formulas prove
\begin{align}
 \int_0^\infty s^2\mathcal D_a(v_a)  ds
 ={}&
 \frac14\varepsilon_{n-1,a}
 \int_0^\infty s^2v_0^4  ds
 \notag\\
 &+\sum_{i=1}^{n-2}
 \frac{6-p_i}{2p_i}\varepsilon_{i,a}\mathcal I_{p_i}(\tau_a)
 \notag\\
 &+o\left(\sum_{i=1}^{n-2}
 \varepsilon_{i,a}\mathcal I_{p_i}(\tau_a)\right)
 +O\bigl(\tau_a^2(1+|\ln\tau_a|)\bigr).
 \label{eq:subquartic-defect-expansion}
\end{align}

\medskip
\textit{Step 6: Asymptotic expansion of the rescaled mass}

For $i=1,\ldots,n-2$, set
\[
 d_{i,a}=\varepsilon_{i,a}\tau_a^{p_i-4},
 \qquad
 d_a=\sum_{i=1}^{n-2}d_{i,a}.
\]
By \eqref{eq:subquartic-leading-frequency},
\[
 d_{i,a}\sim\frac{b_i}{b_n}k^{p_i-4}a^{2-p_i}.
\]
Since $2<p_i<4$, it follows that
\begin{equation}\label{eq:subquartic-mass-error-scale}
 d_a\to0,
 \qquad
 \tau_a(1+|\ln\tau_a|)=o(d_a).
\end{equation}
We claim that
\begin{equation}\label{eq:subquartic-mass-expansion}
 \tau_a\int_0^\infty V_a^2  ds
 =
 \frac32+
 \sum_{i=1}^{n-2}
 3^{p_i/2}\Gamma(4-p_i)p_i^{p_i-4}d_{i,a}
 +o(d_a).
\end{equation}

Since $V_a(0)=0$, the Green representation on the
entire half-line yields
\begin{align}
 V_a(s)
 = \int_0^\infty G_{\tau_a,0}(s,t)
 t^{-4}V_a(t)^5  dt +\sum_{i=1}^{n-1}\varepsilon_{i,a}
 \int_0^\infty G_{\tau_a,0}(s,t)
 t^{2-p_i}V_a(t)^{p_i-1}  dt.
 \label{eq:subquartic-global-green}
\end{align}
All integrals are well defined, since $V_a(t)\le t$
near zero and $V_a$ decays exponentially at infinity.

The corresponding representation of $V_0$ shows
\[
 V_0(s)=\int_0^\infty\min\{s,t\}
 t^{-4}V_0(t)^5  dt.
\]
Letting $s\to\infty$, we obtain
\begin{equation}\label{eq:subquartic-bubble-D}
 \sqrt3=\int_0^\infty t^{-3}V_0(t)^5  dt.
\end{equation}

Using $G_{\tau_a,0}(s,t)\le t$,
\eqref{eq:subquartic-inner-error} and
\eqref{eq:subquartic-profile-error}, we obtain
\begin{align*}
 \left|\int_0^\infty G_{\tau_a,0}(s,t)t^{-4}
 \bigl(V_a(t)^5-V_0(t)^5\bigr)  dt\right| \le
 \int_0^\infty t^{-3}|V_a(t)^5-V_0(t)^5|  dt
 \le C\tau_a.
\end{align*}
Indeed, on $[0,1]$ we use
$|V_a^5-V_0^5|\le C\tau_at^5$, and on $[1,\infty)$
we use
$|V_a^5-V_0^5|\le C\min\{1,\tau_a(1+t)\}$.

For $0<t\le s$, the identity
\[
 G_{\tau,0}(s,t)
 =e^{-\tau s}\frac{\sinh(\tau t)}{\tau}
\]
implies
\[
 |G_{\tau,0}(s,t)-te^{-\tau s}|\le C\tau t^2.
\]
For $t>s$, we simply use
$|G_{\tau,0}(s,t)-te^{-\tau s}|\le2t$.
Hence, by \eqref{eq:subquartic-bubble-D},
\begin{align*}
 &\left|\int_0^\infty G_{\tau_a,0}(s,t)
 t^{-4}V_0(t)^5  dt-\sqrt3e^{-\tau_as}\right|\\
 &\qquad\le
 C\tau_a\int_0^s t^{-2}V_0(t)^5  dt
 +C\int_s^\infty t^{-3}V_0(t)^5  dt\\
 &\qquad\le C\tau_a+\frac{C}{(1+s)^2}.
\end{align*}
Combining these estimates we deduce that
\begin{equation}\label{eq:subquartic-critical-outer-error}
 \left|\int_0^\infty G_{\tau_a,0}(s,t)
 t^{-4}V_a(t)^5  dt
 -\sqrt3e^{-\tau_as}\right|
 \le C\tau_a+\frac{C}{(1+s)^2}.
\end{equation}

As in \eqref{eq:subquartic-green-power-bound}, the quartic
contribution in \eqref{eq:subquartic-global-green} is
bounded uniformly in $s$ by
\[
 C\varepsilon_{n-1,a}(1+|\ln\tau_a|)
 \le C\tau_a(1+|\ln\tau_a|).
\]
Here the integral over $[0,1]$ is bounded using
$V_a(t)\le t$.

For the remaining powers, set
\[
 U_a(x)=V_a\left(\frac{x}{\tau_a}\right),
 \qquad
 H_{j,a}(x)=
 \int_0^\infty G_{1,0}(x,y)
 y^{2-j}U_a(y)^{j-1}  dy
 \quad(2<j<4).
\]
Changing variables in \eqref{eq:subquartic-global-green}
and using
\[
 G_{\tau_a,0}\left(\frac{x}{\tau_a},
 \frac{y}{\tau_a}\right)=\tau_a^{-1}G_{1,0}(x,y),
\]
we obtain
\begin{equation}\label{eq:subquartic-outer-first-expansion}
 U_a(x)=\sqrt3e^{-x}
 +\sum_{i=1}^{n-2}d_{i,a}H_{p_i,a}(x)
 +\mathcal E_a(x),
\end{equation}
where
\begin{equation}\label{eq:subquartic-outer-first-error}
 |\mathcal E_a(x)|
 \le C\tau_a(1+|\ln\tau_a|)
 +\frac{C}{(1+x/\tau_a)^2}.
\end{equation}

By $G_{1,0}(x,y)\le\min\{y,1\}$ and
\eqref{eq:subquartic-outer-majorant}, the functions
$H_{j,a}$ are uniformly bounded on $[0,\infty)$.
Indeed, the integrand is bounded near zero by
$Cy^{3-j}$, which is integrable since $j<4$, and is
exponentially bounded at infinity.
By the dominated convergence theorem and
\eqref{eq:subquartic-outer-limit} we get
\begin{equation}\label{eq:subquartic-outer-correction}
 \begin{aligned}
 H_{j,a}(x)&\rightarrow H_j(x),\\
 H_j(x)&=3^{(j-1)/2}
 \int_0^\infty G_{1,0}(x,y)
 y^{2-j}e^{-(j-1)y}  dy.
 \end{aligned}
\end{equation}

Using \eqref{eq:subquartic-outer-first-expansion},
we write
\begin{align*}
 \tau_a\int_0^\infty V_a^2  ds-\frac32 =
 \sum_{i=1}^{n-2}d_{i,a}
 \int_0^\infty H_{p_i,a}(x)
 \bigl(U_a(x)+\sqrt3e^{-x}\bigr)  dx +
 \int_0^\infty\mathcal E_a(x)
 \bigl(U_a(x)+\sqrt3e^{-x}\bigr)  dx.
\end{align*}
By \eqref{eq:subquartic-outer-majorant},
\eqref{eq:subquartic-outer-first-error} and
\eqref{eq:subquartic-mass-error-scale}, the last integral
is bounded in absolute value by
\[
 C\tau_a(1+|\ln\tau_a|)
 +C\int_0^\infty(1+x/\tau_a)^{-2}  dx
 =o(d_a).
\]
Moreover, by the dominated convergence theorem,
\[
 \int_0^\infty H_{j,a}(x)
 \bigl(U_a(x)+\sqrt3e^{-x}\bigr)  dx
 \rightarrow
 2\sqrt3\int_0^\infty e^{-x}H_j(x)  dx.
\]

The identity
\[
 \left(-\frac{\mathrm d^2}{\mathrm dy^2}+1\right)
 \left(\frac12ye^{-y}\right)=e^{-y}
\]
and the symmetry of the Green kernel yield
\[
 \int_0^\infty e^{-x}G_{1,0}(x,y)  dx
 =\frac12ye^{-y}.
\]
Consequently, by \eqref{eq:subquartic-outer-correction}
and Tonelli's theorem,
\begin{align*}
 2\sqrt3\int_0^\infty e^{-x}H_j(x)  dx =3^{j/2}\int_0^\infty y^{3-j}e^{-jy}  dy =3^{j/2}\Gamma(4-j)j^{j-4}.
\end{align*}
This proves \eqref{eq:subquartic-mass-expansion}.

\medskip
\textit{Step 7: Higher-order asymptotics of the
frequency}

Set
\[
 q_j=\frac{6-j}{2j},\qquad
 B_j=3^{j/2}\Gamma(4-j)j^{j-4}
 \quad(2<j<4),
\]
and
\[
 T_a=\sum_{i=1}^{n-2}
 \frac{\varepsilon_{i,a}}{\tau_a}\mathcal I_{p_i}(\tau_a).
\]
By the definitions of $\mathcal I_j$ and $d_{i,a}$,
\[
 \frac{d_{i,a}}
 {\varepsilon_{i,a}\mathcal I_{p_i}(\tau_a)/\tau_a}
 =
 \begin{cases}
 \displaystyle
 \frac1{3^{p_i/2}\Gamma(3-p_i)p_i^{p_i-3}},
 &2<p_i<3,\\[2mm]
 \displaystyle
 \frac1{3\sqrt3\ln(1/\tau_a)},&p_i=3,\\[2mm]
 \displaystyle
 \frac{\tau_a^{p_i-3}}{\mathcal I_{p_i}(\tau_a)},&3<p_i<4.
 \end{cases}
\]
In particular, $d_a=O(T_a)$, and
by \eqref{eq:subquartic-mass-error-scale} we have
\begin{equation}\label{eq:subquartic-remainder-comparison}
 \tau_a(1+|\ln\tau_a|)=o(T_a).
\end{equation}

Substituting \eqref{eq:subquartic-defect-expansion}
and \eqref{eq:subquartic-mass-expansion} into the
Pohozaev identity \eqref{eq:subquartic-pohozaev},
and recalling that
\[
 \frac14\int_0^\infty s^2v_0^4  ds
 =\frac32c_4,
\]
we obtain
\begin{equation}\label{eq:subquartic-frequency-correction-identity}
 \begin{aligned}
 \frac32\bigl(\tau_a-c_4\varepsilon_{n-1,a}\bigr)
 = \sum_{i=1}^{n-2}\left(
 q_{p_i}\varepsilon_{i,a}\mathcal I_{p_i}(\tau_a)
 -\tau_aB_{p_i}d_{i,a}\right) +o(\tau_aT_a).
 \end{aligned}
\end{equation}

We now evaluate the contribution of each lower power.

If $2<p_i<3$, writing $j=p_i$ and using
$\Gamma(4-j)=(3-j)\Gamma(3-j)$, we obtain
\begin{align}
 q_j\varepsilon_{i,a}\mathcal I_j(\tau_a)
 -\tau_aB_jd_{i,a}
 &=
 3^{j/2}\Gamma(3-j)(j\tau_a)^{j-3}
 \varepsilon_{i,a}
 \left(\frac{6-j}{2j}-\frac{3-j}{j}\right)
 \notag\\
 &=
 \frac12 3^{j/2}\Gamma(3-j)
 (j\tau_a)^{j-3}\varepsilon_{i,a}.
 \label{eq:subquartic-correction-below-three}
\end{align}

If $p_i=3$, then
\begin{align}
 q_3\varepsilon_{i,a}\mathcal I_3(\tau_a)
 -\tau_aB_3d_{i,a} =3\sqrt3 \varepsilon_{i,a}
 \left(\frac12\ln\frac1{\tau_a}-\frac13\right)
 \sim\frac{3\sqrt3}{2}\varepsilon_{i,a}
 \ln\frac1{\tau_a}.
 \label{eq:subquartic-correction-three}
\end{align}

If $3<p_i<4$, since
$\tau_ad_{i,a}/\varepsilon_{i,a}
=\tau_a^{p_i-3}\to0$, we obtain
\begin{align}
 q_{p_i}\varepsilon_{i,a}\mathcal I_{p_i}(\tau_a)
 -\tau_aB_{p_i}d_{i,a} \sim q_{p_i}\varepsilon_{i,a}
 \int_0^\infty s^2v_0^{p_i}  ds =\frac32c_{p_i}\varepsilon_{i,a}.
 \label{eq:subquartic-correction-above-three}
\end{align}

For $2<j<4$, define
\[
 L_j(\tau)=
 \begin{cases}
 3^{(j-2)/2}\Gamma(3-j)(j\tau)^{j-3},
 &2<j<3,\\[1mm]
 \sqrt3\ln(1/\tau),&j=3,\\[1mm]
 c_j,&3<j<4.
 \end{cases}
\]
It follows from
\eqref{eq:subquartic-correction-below-three}-\eqref{eq:subquartic-correction-above-three} that
\[
 \frac23\left(
 q_{p_i}\varepsilon_{i,a}\mathcal I_{p_i}(\tau_a)
 -\tau_aB_{p_i}d_{i,a}\right)
 \sim\varepsilon_{i,a}L_{p_i}(\tau_a)
\]
for every $i=1,\ldots,n-2$.

Since all these leading terms are positive and
\[
 \tau_aT_a\asymp
 \sum_{i=1}^{n-2}\varepsilon_{i,a}L_{p_i}(\tau_a),
\]
the identity \eqref{eq:subquartic-frequency-correction-identity}
yields
\begin{equation}\label{eq:subquartic-tau-expansion}
 \tau_a
 =
 c_4\varepsilon_{n-1,a}
 +\sum_{i=1}^{n-2}\varepsilon_{i,a}L_{p_i}(\tau_a)
 +o\left(\sum_{i=1}^{n-2}
 \varepsilon_{i,a}L_{p_i}(\tau_a)\right).
\end{equation}

By \eqref{eq:subquartic-leading-frequency},
$\tau_a\sim ka^{-2}$.
Consequently,
\[
 a^{j-4}L_j(\tau_a)\sim P_j(a)
 \qquad(2<j<4).
\]
Indeed, for $2<j<3$,
\[
 a^{j-4}(j\tau_a)^{j-3}
 \sim(jk)^{j-3}a^{2-j},
\]
while for $j=3$,
\[
 \ln\frac1{\tau_a}=2\ln a-\ln k+o(1).
\]
The case $3<j<4$ follows directly from the definition
of $L_j$.

Finally, multiplying \eqref{eq:subquartic-tau-expansion}
by $\sqrt{b_n} a^2$ yields
\begin{align*}
 \sqrt{\ell(a)}
 &=\sqrt{\lambda_b}
 +\frac1{\sqrt{b_n}}
 \sum_{i=1}^{n-2}b_ia^{p_i-4}L_{p_i}(\tau_a)
 +o\left(\sum_{i=1}^{n-2}
 a^{p_i-4}L_{p_i}(\tau_a)\right)\\
 &=\sqrt{\lambda_b}
 +\frac1{\sqrt{b_n}}
 \sum_{i=1}^{n-2}b_iP_{p_i}(a)
 +o\left(\sum_{i=1}^{n-2}P_{p_i}(a)\right).
\end{align*}
This proves \eqref{eq:subquartic-frequency-expansion}.
Since $p_1<4=p_{n-1}$, we have $n\ge3$, so the sum
is nonempty. The positivity of each $b_iP_{p_i}(a)$
therefore implies
\[
 \sqrt{\ell(a)}-\sqrt{\lambda_b}
 \sim\frac1{\sqrt{b_n}}
 \sum_{i=1}^{n-2}b_iP_{p_i}(a)>0
\]
for all sufficiently large $a$.
Since $\ell(a)\to\lambda_b$, we also obtain
\[
 \ell(a)-\lambda_b
 \sim2k\sum_{i=1}^{n-2}b_iP_{p_i}(a).
\]
This completes the proof.
\end{proof}

\section{Multiplicity and nondegeneracy in the critical case}
\label{sec:critical-multiplicity}

In this section, we prove Theorem~\ref{thm:nonuniqueness}.
For critical double-power nonlinearities, the variational
and perturbative results in~\cite{AIKN2012,AIKN2022,WW2023}
provide the relevant existence and multiplicity background.
The spectral analysis below concerns all positive radial
solutions and requires estimates uniform in the exponents,
as opposed to high-frequency ground-state estimates
for fixed nonlinearities (cf.~\cite{AIK2020,AM2023}).

Throughout, unless otherwise stated, we assume that
\[
 n\ge2,\qquad b_i>0,\qquad
 2<p_1<\cdots<p_{n-1}\le4,\qquad p_n=6,
\]
and write
\[
 g(t)=\sum_{i=1}^n b_i|t|^{p_i-2}t,
 \qquad
 h(t)=\sum_{i=1}^n b_i t^{p_i-2}\quad(t>0).
\]
By Remark~\ref{rem:general-power-superposition} and
Theorem~\ref{th:graph}, the positive radial solutions of
\eqref{eq:p} are globally parametrized by the central value
$a=u_a(0)$:
\[
 a\mapsto (u_a,\ell(a)),\qquad a>0.
\]
The frequency function $\ell$ is real analytic and
\begin{equation}\label{eq:critical-index-classification}
\begin{array}{c|ccc}
 \operatorname{sgn}\ell'(a)&+&0&-\\ \hline
 (m_{\rm rad}(u_a),\nu(u_a))&(1,0)&(1,1)&(2,0)
\end{array}.
\end{equation}
Using the spherical harmonic decomposition of the linearized operator, together with the positivity of $-u_a'$ in the first angular sector, we have
$m(u_a)=m_{\rm rad}(u_a)$. Moreover, by Theorem~\ref{th:graph} (iii),
\begin{equation}\label{eq:critical-small-height-endpoint}
 \lim_{a\downarrow0}\ell(a)=0,\qquad
 \ell'(a)>0
 \quad\text{for all sufficiently small }a>0,
\end{equation}
and by Theorem~\ref{th:critical-frequency-subquartic},
\begin{equation}\label{eq:critical-large-height-endpoint}
 \begin{cases}
 \displaystyle\lim_{a\to\infty}\ell(a)=0,
 &p_{n-1}<4,\\[2mm]
 \displaystyle\lim_{a\to\infty}\ell(a)=\lambda_b,\qquad
 \ell(a)>\lambda_b\ \text{for all sufficiently large }a,
 &p_{n-1}=4,\ n\ge3,
 \end{cases}
\end{equation}
where
\[
 \lambda_b=\frac{3\pi^2b_{n-1}^2}{64b_n}.
\]
To complete the proof, we first establish uniform estimates with respect to the
exponents, and then examine the possible degeneracies of the frequency curve.

\subsection{Uniform estimates at bounded central values}

\begin{lemma}\label{lem:uniform-small-height}
There exist $a_0,\lambda_*>0$, depending only on $n$ and
the coefficients $b_i$, such that
\[
 0<a<a_0,\qquad \ell(a)<\lambda_*
 \quad\Rightarrow\quad \ell'(a)>0
\]
for all admissible exponents.
Moreover, for every $0<a_-<a_+<\infty$,
\begin{equation}\label{eq:uniform-middle-frequency}
 \inf_{\substack{a_-\le a\le a_+\\
 2<p_1<\cdots<p_{n-1}\le4,\ p_n=6}}
 \ell(a)>0.
\end{equation}
\end{lemma}

\begin{proof}
Suppose by contradiction that there exist exponents
$p_{i,k}$ and central values $a_k$ such that
\[
 a_k\to0,\qquad
 \lambda_k=\ell_k(a_k)\to0,\qquad
 \ell_k'(a_k)\le0.
\]
After passing to a subsequence, we may assume that all
$p_{i,k}$ converge as $k \to \infty$. Set
\[
 g_k(t)=\sum_{i=1}^n b_i |t|^{p_{i,k}-2}t, \qquad
 h_k(t)=\sum_{i=1}^n b_i t^{p_{i,k}-2} ~~ (t > 0),
 \]
 and
 \[
 H_k=h_k(a_k),
 \qquad
 \delta_{i,k}=p_{i,k}-2,
 \qquad
 \theta_{i,k}=\frac{b_i a_k^{\delta_{i,k}}}{H_k}.
\]
Then $\theta_{i,k}>0$ and $\sum_i\theta_{i,k}=1$. For each $k$ and $b>0$, let $u_{k,b}$ be the
positive radial solution of
\begin{equation} \label{scalingequation}
 -\Delta u_{k,b}+\ell_k(a_kb)u_{k,b}
 =g_k(u_{k,b})
 \quad\text{in }\R^3,
 \qquad u_{k,b}\in H^1_{\rm rad}(\R^3),
\end{equation}
with $u_{k,b}(0)=a_kb$.
For brevity, write
\[
 u_k=u_{k,1},\qquad \lambda_k=\ell_k(a_k).
\]
According to whether $p_{1,k}$ tends to $2$ or not, we search for a contraction in two cases.

\medskip
\noindent\textit{Case 1: $p_{1,k}\to j>2$.}
In this case $j\le4$, and the weights $\theta_{i,k}$
concentrate on the indices for which $p_{i,k}\to j$.
Set
\[
 u_{k,b}(r)= a_k v_{k,b}\left(\sqrt{H_k}r\right).
\]
Then $v_{k,b}(0)=b$ and
\[
 -\Delta v_{k,b}+\frac{\ell_k(a_kb)}{H_k}v_{k,b}
 =\sum_i\theta_{i,k}|v_{k,b}|^{p_{i,k}-2}v_{k,b}.
\]
By the preceding convergence of the rescaled nonlinearities,
\[
 \sum_i\theta_{i,k}|t|^{p_{i,k}-2}t
 \rightarrow |t|^{j-2}t
 \quad\text{in }C^1_{\rm loc}(\R).
\]
By Lemma~\ref{lem:pure-power-spectral-limit},
$v_{k,1}$ has radial Morse index one and trivial radial
kernel for large $k$. Theorem~\ref{th:graph} \textup{(ii)}
and invariance under scaling imply $\ell_k'(a_k)>0$,
a contradiction.

\medskip
\noindent\textit{Case 2: $p_{1,k}\to2$.}
We first introduce the rescaling
\[
 u_k(r)=a_kv_k(\sqrt{H_k}r).
\]
Then $v_k(0)=1$ and
\[
 -\Delta v_k+\frac{\lambda_k}{H_k}v_k
 =\sum_i\theta_{i,k}v_k^{1+\delta_{i,k}}.
\]
Using the energy monotonicity and the decay of $u_k$ and $u_k'$, one can check that
\[
 0<\frac{\lambda_k}{H_k}
 \le\sum_i\frac{2\theta_{i,k}}{p_{i,k}}\le1.
\]
Since
\[
 \theta_{i,k}
 \le\frac{b_i}{b_1}
 a_k^{\delta_{i,k}-\delta_{1,k}},
\]
and $\delta_{1,k}\to0$, for every $\epsilon>0$
and all sufficiently large $k$, we have
\[
 \sum_{\delta_{i,k}\ge\epsilon}\theta_{i,k}
 \le Ca_k^{\epsilon/2}\rightarrow0.
\]
Consequently,
\[
 \sum_i\theta_{i,k}|t|^{\delta_{i,k}}t
 \rightarrow t
 \quad\text{locally uniformly on }\R.
\]
If, along a subsequence,
\[
 \frac{\lambda_k}{H_k}\rightarrow\Lambda<1,
\]
continuous dependence for the radial
integral equation implies that $v_k$ converges
locally to the solution of
\[
 -v''-\frac2r v'=(1-\Lambda)v,
 \qquad v(0)=1,\quad v'(0)=0.
\]
This solution is explicitly given by
\[
 v(r)=\frac{\sin(\sqrt{1-\Lambda} r)}
            {\sqrt{1-\Lambda} r}.
\]
Its first positive zero is transverse, contradicting
the positivity of $v_k$ for all sufficiently large $k$.
Therefore
\[
 \frac{\lambda_k}{H_k}\rightarrow1.
\]
Since $\lambda_k\to0$, it follows that $H_k\to0$.
Moreover, using $H_k\ge b_1a_k^{\delta_{1,k}}$ we obtain
\begin{equation}\label{eq:small-height-log-gap}
 \delta_{1,k}|\ln a_k|\rightarrow\infty.
\end{equation}

Set
\[
 \gamma_k
 =\sum_i\theta_{i,k}\delta_{i,k}
 =\frac{a_kh_k'(a_k)}{H_k},
 \qquad
 d_{i,k}=\frac{\theta_{i,k}\delta_{i,k}}{\gamma_k}.
\]
By the concentration property of $\theta_{i,k}$
and the uniform boundedness of $\delta_{i,k}$,
we have $\gamma_k\to0$. Moreover,
\[
 \sum_i d_{i,k}=1,\qquad
 \gamma_k\ge\delta_{1,k}.
\]
It follows from \eqref{eq:small-height-log-gap} that,
for every $\epsilon>0$,
\[
 \sum_{\delta_{i,k}\ge\epsilon}d_{i,k}
 \le C\frac{a_k^{\epsilon/2}}{\delta_{1,k}}
 \rightarrow0.
\]

We now perform a further rescaling at the spatial
scale $\sqrt{\gamma_kH_k}$. For $b$ in a neighborhood
of one, let
\[
 u_{k,b}(r)
 =a_kw_{k,b}(\sqrt{\gamma_kH_k} r),
 \qquad
 \ell_k(a_kb)
 =H_k-\gamma_kH_k\Lambda_k(b).
\]
In particular, at $b=1$, we have $u_{k,1}=u_k$ and
\[
 w_{k,1}(r)
 =v_k\left(\frac r{\sqrt{\gamma_k}}\right).
\]
The rescaled equation takes the form
\begin{equation}\label{eq:logarithmic-rescaled}
 -\Delta w=f_k(w;\Lambda),\qquad w(0)=b,
\end{equation}
where
\[
 f_k(t;\Lambda)
 =
 t\left[
 \Lambda+\sum_i d_{i,k}
 \frac{t^{\delta_{i,k}}-1}{\delta_{i,k}}
 \right].
\]
By the concentration property of $d_{i,k}$ and
the identities
\[
 \lim_{\delta\downarrow0}
 \frac{t^\delta-1}{\delta}=\ln t,
 \qquad
 \lim_{\delta\downarrow0}t^{\delta-1}=\frac1t,
\]
we obtain
\[
 f_k(t;\Lambda)\rightarrow
 f_*(t;\Lambda):=t(\Lambda+\ln t)
\]
in $C^1_{\rm loc}((0,\infty)\times\R)$. The limiting equation
\[
 -\Delta w=w(\Lambda+\ln w),\qquad w(0)=b,
\]
admits the explicit positive radial solution
\[
 w_b(r)=be^{-r^2/4}
\]
at the frequency
\[
 \Lambda_*(b)=\frac32-\ln b.
\]
In particular, setting $w_*=w_1$, we have
\[
 w_*(r)=e^{-r^2/4},\qquad
 \Lambda_*(1)=\frac32,\qquad
 \Lambda_*'(1)=-1.
\]

Since the convergence of $f_k$ in $C^1$ does not extend
to the origin, we verify separately the convergence
of the exterior matching functions near $w_*$. Choose $\eta>0$ sufficiently small. Since
$\partial_t f_k(t;\Lambda)$ is increasing in $t>0$
and
\[
 \partial_t f_k(t;\Lambda)
 \rightarrow\Lambda+1+\ln t,
\]
there exists $\eta > 0$ such that
\begin{equation}\label{eq:logarithmic-exterior-coercivity}
 \partial_t f_k(t;\Lambda)\le-1,
 \qquad 0<t\le\eta,
\end{equation}
uniformly for $\Lambda$ in a neighborhood of $3/2$
and for all sufficiently large $k$.
The same estimate holds for $f_*$.
Fix $R>0$ sufficiently large that $w_*(R)<\eta/2$.
For boundary values $\xi$ in a sufficiently small
neighborhood of $w_*(R)$, consider the exterior problem
\begin{equation}\label{eq:logarithmic-exterior}
 \begin{cases}
 -w''-\dfrac2r w'=f_k(w;\Lambda),&r>R,\\
 w(R)=\xi,\qquad w(r)\to0,&r\to\infty.
 \end{cases}
\end{equation}
By \eqref{eq:logarithmic-exterior-coercivity},
$-f_k(\cdot;\Lambda)$ is strictly increasing on
$[0,\eta]$. Existence of a solution with $0<w\le\eta$
follows by minimizing the associated energy on
finite intervals with zero boundary value at the
right endpoint, and then passage to the limit.
Uniqueness in this class follows from the
maximum principle.
Since $f_k(0;\Lambda)=0$,
\eqref{eq:logarithmic-exterior-coercivity} also yields
\[
 f_k(t;\Lambda)\le-t
 \qquad(0<t\le\eta).
\]
Comparison with the decaying radial solution of
$-\Delta w+w=0$ proves
\begin{equation}\label{eq:logarithmic-exterior-upper}
 0<w(r)\le\xi\frac Rr e^{-(r-R)},
 \qquad r\ge R.
\end{equation}

On the other hand, the inequality
\[
 \left|\frac{t^\delta-1}{\delta}\right|
 \le|\ln t|,
 \qquad 0<t\le1,\quad\delta>0,
\]
together with $\sum_i d_{i,k}=1$, implies
\[
 |f_k(t;\Lambda)|
 \le Ct(1+|\ln t|),
 \qquad 0<t\le\eta.
\]
For sufficiently large fixed $K$, the function
\[
 \underline w(r)
 =
 \xi\exp\bigl(-K((r-R)+(r-R)^2)\bigr)
\]
satisfies
\[
 -\underline w''-\frac2r\underline w'
 \le f_k(\underline w;\Lambda)
 \qquad(r\ge R).
\]
Indeed,
\[
 \frac{-\underline w''-2\underline w'/r}
      {\underline w}
 =
 -K^2(1+2(r-R))^2
 +2K+\frac{2K}{r}(1+2(r-R)),
\]
whereas
\[
 \frac{f_k(\underline w;\Lambda)}{\underline w}
 \ge-C(1+|\ln\underline w|).
\]
The desired inequality follows by taking $K$
sufficiently large, uniformly for the boundary
values and frequencies under consideration.
By the maximum principle,
\begin{equation}\label{eq:logarithmic-exterior-lower}
 \underline w(r)\le w(r)
 \qquad(r\ge R).
\end{equation}
Consequently, the exterior solutions are uniformly
bounded away from zero on compact subintervals of
$[R,\infty)$.

Denote the exterior solution of
\eqref{eq:logarithmic-exterior} by
$w_k^{\rm ext}(r;\xi,\Lambda)$ and define
\[
 T_k(\xi,\Lambda)
 =\partial_r w_k^{\rm ext}(R;\xi,\Lambda).
\]
For each fixed sufficiently large $k$, the exterior
solution depends continuously differentiably on
$(\xi,\Lambda)$ by the exterior matching construction
in Proposition~\ref{lem:basic}.

The linearized exterior operator
\[
 L_{k,\rm ext}
 =
 -\frac{d^2}{dr^2}-\frac2r\frac{d}{dr}
 -\partial_t f_k(w_k^{\rm ext};\Lambda)
\]
has a uniform positive zeroth-order lower bound by
\eqref{eq:logarithmic-exterior-coercivity}.
The parameter derivatives satisfy
\[
 \begin{cases}
 L_{k,\rm ext}\partial_\xi w_k^{\rm ext}=0,\\
 \partial_\xi w_k^{\rm ext}(R)=1,\\
 \partial_\xi w_k^{\rm ext}(r)\to0
       \quad\text{as }r\to\infty,
 \end{cases}
\]
and
\[
 \begin{cases}
 L_{k,\rm ext}\partial_\Lambda w_k^{\rm ext}
       =w_k^{\rm ext},\\
 \partial_\Lambda w_k^{\rm ext}(R)=0,\\
 \partial_\Lambda w_k^{\rm ext}(r)\to0
       \quad\text{as }r\to\infty.
 \end{cases}
\]
Fix $\sigma\in(0,1)$ and set
\[
 \Psi(r)=Ae^{-\sigma(r-R)}.
\]
By \eqref{eq:logarithmic-exterior-coercivity},
\[
 L_{k,\rm ext}\Psi
 \ge(1-\sigma^2)\Psi.
\]
In view of \eqref{eq:logarithmic-exterior-upper},
taking $A>0$ sufficiently large, independently of $k$,
we have
\[
 L_{k,\rm ext}\Psi\ge w_k^{\rm ext},
 \qquad \Psi(R)\ge1.
\]
The maximum principle applied to the two linearized
exterior problems yields
\[
 |\partial_\xi w_k^{\rm ext}(r)|
 +|\partial_\Lambda w_k^{\rm ext}(r)|
 \le Ce^{-\sigma(r-R)},
 \qquad r\ge R,
\]
where $C$ is independent of $k$.

For every fixed $M>R$, 
\eqref{eq:logarithmic-exterior-lower} implies that
$w_k^{\rm ext}$ is uniformly bounded away from zero
on $[R,M]$. The local $C^1$ convergence of $f_k$
therefore gives
\[
 \sup_{r\in[R,M]}
 \left(
 |f_k(w_k^{\rm ext};\Lambda)|
 +|\partial_s f_k(w_k^{\rm ext};\Lambda)|
 \right)\le C_M.
\]
Together with the preceding uniform exponential bounds,
the exterior equation and its linearized equations yield
\[
 \|w_k^{\rm ext}\|_{C^2([R,M])}
 +\|\partial_\xi w_k^{\rm ext}\|_{C^2([R,M])}
 +\|\partial_\Lambda w_k^{\rm ext}\|_{C^2([R,M])}
 \le C_M.
\]
Hence the exterior solutions and their first parameter
derivatives are relatively compact in
$C^1_{\rm loc}([R,\infty))$ by the Arzel\`a--Ascoli theorem.
Passing to the limit in the corresponding equations,
we obtain the exterior solution and its linearized
variations for $f_*$.
The uniform exponential bounds ensure that their limits
vanish at infinity.
By \eqref{eq:logarithmic-exterior-coercivity}, the maximum
principle yields uniqueness of the limiting exterior
solution and of its linearized variations.
Consequently, the convergence holds for the entire sequence.

The same compactness and uniqueness arguments apply
to any convergent sequence of parameters
$(\xi_k,\Lambda_k)$ in a sufficiently small closed
neighborhood of $(w_*(R),3/2)$.
Consequently, the exterior solutions and their
first parameter derivatives converge locally
uniformly in the parameters.
It follows that the limiting exterior slope map
$T_*$ is continuously differentiable and
\[
 T_k\rightarrow T_*
 \quad\text{in }C^1
\]
on a fixed neighborhood of $(w_*(R),3/2)$.

On $[0,R]$, let $w_k^{\rm in}(r;b,\Lambda)$ be
the regular solution of \eqref{eq:logarithmic-rescaled}
with initial data
\[
 w_k^{\rm in}(0;b,\Lambda)=b,\qquad
 \partial_r w_k^{\rm in}(0;b,\Lambda)=0.
\]
Since
\[
 \min_{r\in[0,R]}w_*(r)=e^{-R^2/4}>0,
\]
continuous dependence for the regular radial integral
equation
\[
 w_k^{\rm in}(r)
 =b-\int_0^r t\left(1-\frac tr\right)
 f_k(w_k^{\rm in}(t);\Lambda) dt
\]
ensures that the interior solutions remain uniformly
bounded away from zero on $[0,R]$ for $(b,\Lambda)$
near $(1,3/2)$ and all sufficiently large $k$.
On this positive range, the nonlinearities $f_k$
converge to $f_*$ in $C^1$. Differentiating the integral
equation with respect to $b$ and $\Lambda$, respectively,
gives the regular linearized initial value problems
\[
 \begin{cases}
 L_{k,\rm in}\partial_b w_k^{\rm in}=0,\\
 \partial_b w_k^{\rm in}(0)=1,\qquad
 \partial_r\partial_b w_k^{\rm in}(0)=0,
 \end{cases}
\]
and
\[
 \begin{cases}
 L_{k,\rm in}\partial_\Lambda w_k^{\rm in}
 =w_k^{\rm in},\\
 \partial_\Lambda w_k^{\rm in}(0)=0,\qquad
 \partial_r\partial_\Lambda w_k^{\rm in}(0)=0,
 \end{cases}
\]
where
\[
 L_{k,\rm in}
 =-\frac{d^2}{dr^2}-\frac2r\frac{d}{dr}
 -\partial_t f_k(w_k^{\rm in};\Lambda).
\]
Continuous dependence for these integral equations
yields
\[
 w_k^{\rm in}\to w_*^{\rm in},\qquad
 \partial_b w_k^{\rm in}\to\partial_b w_*^{\rm in},
 \qquad
 \partial_\Lambda w_k^{\rm in}
 \to\partial_\Lambda w_*^{\rm in}
\]
in $C^1([0,R])$, locally uniformly with respect to
$(b,\Lambda)$.

Define the matching functions by
\begin{align*}
 \widehat D_k(b,\Lambda)
 &=
 T_k(w_k^{\rm in}(R;b,\Lambda),\Lambda)
 -\partial_r w_k^{\rm in}(R;b,\Lambda),\\
 \widehat D_*(b,\Lambda)
 &=
 T_*(w_*^{\rm in}(R;b,\Lambda),\Lambda)
 -\partial_r w_*^{\rm in}(R;b,\Lambda).
\end{align*}
By the preceding $C^1$ convergence of the exterior
slope maps and the interior Cauchy data, we obtain
\[
 \widehat D_k\rightarrow\widehat D_*
 \quad\text{in }C^1
\]
on a neighborhood of $(1,3/2)$.
Moreover, the explicit Gaussian solution
\[
 w_b(r)=be^{-r^2/4},
 \qquad \Lambda_*(b)=\frac32-\log b,
\]
together with the uniqueness of the exterior solution,
implies
\[
 \widehat D_*(b,\Lambda_*(b))=0.
\]
In particular,
\[
 \widehat D_*(1,3/2)=0.
\]
The linearized operator at $w_*$ is
\[
 L_*=-\Delta+\frac{r^2}{4}-\frac52.
\]
By the spectral decomposition of the harmonic
oscillator,
\[
 \ker L_*
 =
 \operatorname{span}\{x_jw_*:j=1,2,3\},
\]
and hence its radial kernel is trivial.
Moreover,
\[
 L_*w_*=-w_*.
\]

We claim that
\[
 \partial_\Lambda\widehat D_*(1,3/2)\ne0.
\]
Otherwise, differentiating the interior and exterior
solutions with respect to $\Lambda$ at fixed central
value and matching their values at $R$ would give
a global regular decaying radial solution $\psi$ of
\[
 L_*\psi=w_*,
 \qquad \psi(0)=\psi'(0)=0.
\]
Here the derivatives with respect to $r$ agree
at $R$ because
$\partial_\Lambda\widehat D_*(1,3/2)=0$.
Since $L_*w_*=-w_*$ and the radial kernel of $L_*$
is trivial, we have $\psi=-w_*$, contradicting $\psi(0)=0$.

By the implicit function theorem we obtain
local matched frequency curves
$\widetilde\Lambda_k(b)$ satisfying
\[
 \widehat D_k(b,\widetilde\Lambda_k(b))=0
\]
and
\[
 \widetilde\Lambda_k\rightarrow\Lambda_*
 \quad\text{in }C^1
\]
on a fixed neighborhood of $b=1$.
In particular,
\[
 \widetilde\Lambda_k(1)\rightarrow\frac32,
 \qquad
 \widetilde\Lambda_k'(1)\rightarrow-1.
\]
For all sufficiently large $k$, the matched profiles
give positive radial solutions of the original
equation \eqref{scalingequation}, with central value $a_kb$ and positive
frequency
\[
H_k-\gamma_kH_k\widetilde\Lambda_k(b).
\]
By uniqueness at fixed central value,
\[
 \ell_k(a_kb)
 =
 H_k-\gamma_kH_k\widetilde\Lambda_k(b).
\]
Therefore
$\widetilde\Lambda_k(b)=\Lambda_k(b)$, and differentiating
at $b=1$ yields
\[
 a_k\ell_k'(a_k)
 =-\gamma_kH_k\widetilde\Lambda_k'(1).
\]
Recalling that $\gamma_kH_k=a_kh_k'(a_k)$, we obtain
\[
 \frac{a_k\ell_k'(a_k)}{a_kh_k'(a_k)}
 =-\widetilde\Lambda_k'(1)
 \rightarrow1,
\]
again a contradiction.

It remains to prove \eqref{eq:uniform-middle-frequency}.
Otherwise, there exist positive radial solutions with
$a_k\to a_*\in[a_-,a_+]$ and $\lambda_k\to0$.
Passing to a subsequence, we may assume that
$p_{i,k}\to p_{i,*}\in[2,6]$ for each $i$.
Then
\[
 g_k\rightarrow g_*,
 \qquad
 g_*(t)=\sum_{i=1}^n b_i|t|^{p_{i,*}-2}t,
\]
locally uniformly on $\R$, and the functions $g_k$
are uniformly Lipschitz continuous on bounded
intervals.
Consider the limiting zero-frequency initial value
problem
\[
 -u''-\frac2r u'=g_*(u),
 \qquad u(0)=a_*>0,\quad u'(0)=0.
\]
If $g_*$ contains a linear term with coefficient
$c>0$, then $g_*(t)\ge ct$ for $t>0$.
Suppose that $u$ remains positive on $[0,\infty)$.
Setting $V(r)=ru(r)$, we obtain
\[
 V''+cV\le0,\qquad
 V(0)=0,\quad V'(0)=a_*.
\]
Comparison with $S(r)=\sin(\sqrt c r)$ yields
\[
 (V'S-VS')'=(V''+cV)S\le0
 \quad\text{on }(0,\pi/\sqrt c).
\]
Since $(V'S-VS')(0)=0$, this contradicts
\[
 (V'S-VS')(\pi/\sqrt c)
 =\sqrt c V(\pi/\sqrt c)>0.
\]
Thus the limiting solution has a zero at a finite radius.
If $g_*$ has no linear term, then
$2<p_{i,*}\le6$ for every $i$. Setting
\[
 G_*(t)=\int_0^t g_*(s) ds,
\]
we have
\[
 3G_*(t)-\frac12tg_*(t)
 =
 \sum_{i=1}^n
 \frac{6-p_{i,*}}{2p_{i,*}}b_it^{p_{i,*}}
 \ge0,\qquad t>0.
\]
Moreover, since at least one limiting exponent
$p_{j,*}$ lies in $(2,6)$,
\[
 g_*(t)\ge b_jt^{p_{j,*}-1},\qquad t>0.
\]
Consequently, \eqref{eq:basic_pohoz_condition} holds,
and Lemma~\ref{lemcheckH} implies
that the limiting solution has a zero at a finite radius. In both cases, it is clear that the first zero is transverse. Then, continuous dependence
implies that the original solution also cross zero
for all sufficiently large $k$, contradicting
their positivity.
\end{proof}

\subsection{Uniform estimates at large central values}

In this subsection we consider positive radial solutions with $a\to\infty$ and bounded
frequency. We use the critical rescaling
\begin{equation}\label{eq:multiplicity-critical-rescaling}
 s=\sqrt{b_n}a^2r,\qquad
 v(s)=\frac{u(r)}a,\qquad V(s)=sv(s),
 \qquad
 \tau=\frac{\sqrt{\lambda}}{\sqrt{b_n}a^2},
 \qquad
 \varepsilon_i=\frac{b_i}{b_n}a^{p_i-6}.
\end{equation}
Then
\begin{equation}\label{eq:multiplicity-critical-equation}
 -V''+\tau^2V
 =s^{-4}V^5+
 \sum_{i<n}\varepsilon_i s^{2-p_i}V^{p_i-1},
 \qquad V(0)=0,\quad V'(0)=1.
\end{equation}
As in the proof of Theorem~\ref{th:critical-frequency},
the positivity of $K$ and the local convergence to
the critical bubble yield
\begin{equation}\label{eq:multiplicity-critical-bound}
 0<V(s)\le\sqrt6,\qquad
 V\rightarrow V_0
 \quad\text{in }C^1_{\rm loc}([0,\infty)),
 \qquad
 V_0(s)=\frac{s}{\sqrt{1+s^2/3}}.
\end{equation}
These estimates hold uniformly over the admissible
exponents.

\begin{lemma}\label{lem:critical-uniform-endpoint-gaps}
Suppose a sequence of positive radial solutions of
\eqref{eq:p} satisfies $a\to\infty$ and $\lambda=\ell(a)\to0$, with the
coefficients $b_i$ fixed and the exponents $p_i$ varying in
the admissible range. Then
\[
 a^{2-p_i}\rightarrow0,\qquad
 a^{p_i-4}\rightarrow0,\qquad i<n.
\]
In particular, such a sequence cannot exist if
$p_{n-1}=4$. If $p_{n-1}<4$, then
\begin{equation}\label{eq:critical-uniform-log-gap}
 \min\{p_1-2,4-p_{n-1}\}\ln a\rightarrow\infty.
\end{equation}
\end{lemma}

\begin{proof}
By the positive Green representation of
\eqref{eq:multiplicity-critical-equation} on $[1,\infty)$,
\[
 V(s)\ge V(1)e^{-\tau(s-1)},\qquad s\ge1.
\]
Evaluating the same representation at $s=1/\tau$ and
restricting the nonlinear integral to
$[1/\tau,2/\tau]$, we obtain
\begin{equation}\label{eq:critical-uniform-outer-coefficients}
 \varepsilon_i\tau^{p_i-4}\le C,\qquad i<n.
\end{equation}
Since
\[
 a^{2-p_i}
 =\frac{b_n}{b_i}
 \varepsilon_i\tau^{p_i-4}(a^2\tau)^{4-p_i},
 \qquad
 a^2\tau=\sqrt{\lambda/b_n}\rightarrow0,
\]
for $p_i\le3$ it follows directly from the identity, whereas for
$p_i>3$ it follows from $a^{2-p_i}\le a^{-1}$, that $a^{2-p_i}\to0$.

Define the rescaled Pohozaev function
\[
 \mathcal P(s)
 =s^3\left(
 \frac12v'^2+\frac16v^6
 +\sum_{i<n}\frac{\varepsilon_i}{p_i}v^{p_i}
 -\frac{\tau^2}{2}v^2\right)
 +\frac12s^2vv'.
\]
Then
\[
 \mathcal P'(s)
 =\sum_{i<n}\frac{6-p_i}{2p_i}
 \varepsilon_i s^2v^{p_i}-\tau^2V^2.
\]
Using \eqref{eq:multiplicity-critical-bound}, we obtain
\[
 \mathcal P(s)\ge c\varepsilon_j-6\tau^2s,
 \qquad s\ge1,\quad j<n.
\]
Since $V=sv$ and $v'<0$, we have $V'<V/s$.
On the other hand, the equation for $V$ yields
\[
 \bigl(e^{-\tau s}(V'+\tau V)\bigr)'
 =e^{-\tau s}(V''-\tau^2V)<0.
\]
Together with the decay at infinity, this implies
$V'+\tau V>0$. Thus
\[
 -\tau V<V'<\frac Vs.
\]
If $V'\ge0$, then
\[
 \frac{s}{2}(V'^2-\tau^2V^2)-\frac12VV'
 =\frac12V'(sV'-V)-\frac{s}{2}\tau^2V^2
 \le0.
\]
If $V'<0$, then $|V'|\le\tau V$, and hence
\[
 \frac{s}{2}(V'^2-\tau^2V^2)-\frac12VV'
 \le-\frac12VV'
 \le\frac{\tau}{2}V^2.
\]
Combining these estimates with the uniform boundedness
of $V$ and $2<p_i<6$, we obtain
\[
\begin{aligned}
 \mathcal P(s)
 ={}&\frac{s}{2}(V'^2-\tau^2V^2)-\frac12VV'
 +\frac{V^6}{6s^3}
 +\sum_{i<n}\frac{\varepsilon_i}{p_i}s^{3-p_i}V^{p_i}\\
 \le{}&C\tau+Cs^{-3}
 +C\sum_{i<n}\varepsilon_i s^{3-p_i}.
\end{aligned}
\]
Taking $s=a^2$ and multiplying the preceding estimates
by $a^2$, we obtain
\[
 c\frac{b_j}{b_n}a^{p_j-4}
 \le C(a^2\tau)+6(a^2\tau)^2
 +Ca^{-4}+C\sum_{i<n}a^{2-p_i}\rightarrow0.
\]
This proves the lemma.
\end{proof}

\subsection{Nondegeneracy at large central values}

To exclude radial degeneracy at large central values,
we first establish a sign property of the Wronskian
associated with a radially degenerate solution.
Suppose that $u_a$ is radially degenerate.
Let $\phi$ be its regular radial kernel function
satisfying $\phi(0)=1$ and $\phi'(0)=0$.
Using the rescaled radial variable
$s=\sqrt{b_n}a^2r$, we set
\[
 \Phi(s)=s\phi\left(\frac{s}{\sqrt{b_n}a^2}\right).
\]
Then $\Phi(0)=0$, $\Phi'(0)=1$, and the radial
linearized equation becomes
\begin{equation}\label{eq:critical-rescaled-linearized}
 -\Phi''+\tau^2\Phi
 =
 \left(
 5s^{-4}V^4
 +\sum_{i<n}(p_i-1)\varepsilon_i
 s^{2-p_i}V^{p_i-2}
 \right)\Phi.
\end{equation}
By Theorem~\ref{th:graph} and the radial Sturm
oscillation theorem, $\phi$ has exactly one zero
in $(0,\infty)$, and so does $\Phi$.

Along sequences of radially degenerate solutions
with $a\to\infty$ and bounded frequencies, the
preceding convergence of $V$ to $V_0$, together with
$\tau\to0$ and $\varepsilon_i\to0$, implies
\[
 \Phi\rightarrow Z_0:=2sV_0'-V_0
 \quad\text{in }C^1_{\rm loc}([0,\infty))
\]
by continuous dependence for the linearized initial
value problem.
Since
\[
 Z_0(s)=\frac{s(1-s^2/3)}{(1+s^2/3)^{3/2}}
\]
has exactly one positive zero, which is simple,
the unique zero of $\Phi$ converges to $\sqrt3$.

Define
\[
 \mathscr W(s)=V(s)\Phi'(s)-V'(s)\Phi(s).
\]
By \eqref{eq:multiplicity-critical-equation} and
\eqref{eq:critical-rescaled-linearized},
\[
 \mathscr W'
 =-4s^{-4}V^5\Phi
 -\sum_{i<n}(p_i-2)\varepsilon_i
 s^{2-p_i}V^{p_i-1}\Phi.
\]
Since $\Phi$ is strictly negative after its unique
zero, $\mathscr W'$ is strictly positive there.
Moreover, the exponential decay of $V$, $\Phi$
and their derivatives shows
\[
 \lim_{s\to\infty}\mathscr W(s)=0.
\]
Consequently,
\begin{equation}\label{eq:critical-kernel-wronskian-negative}
 \mathscr W(s)<0
 \quad\text{after the unique zero of }\Phi.
\end{equation}

To obtain an asymptotic expansion of $\mathscr W$,
we set $J=V+\Phi$.
The leading terms of $V$ and $\Phi$ cancel in $J$,
since
\[
 V_0+Z_0=2sV_0'=O(s^{-2})
 \qquad\text{as }s\to\infty.
\]
Moreover,
\begin{equation}\label{eq:critical-wronskian-J}
 \mathscr W=VJ'-V'J.
\end{equation}
Thus the asymptotic behavior of $\mathscr W$
can be determined from estimates on $V$, $J$
and their derivatives. We next derive the
required interior expansions.

For $S\ge1$, set
\[
 J_p(S)=\int_1^S s^{2-p} ds,\qquad
 D_a(S)=\sum_{i<n}\varepsilon_i(1+J_{p_i}(S)),
 \qquad
 M_a(S)=D_a(S)+\tau^2S.
\]

\begin{lemma}\label{lem:critical-interior-response}
Suppose that $a\to\infty$, the corresponding frequencies
remain bounded, and $S=S(a)\to\infty$ satisfies
\[
 SM_a(S)=o(1).
\]
Set
\[
 \mathscr L_c=-\frac{d^2}{ds^2}-5s^{-4}V_0^4,
\]
and let $E_p$ and $E_{\rm m}$ be the solutions of
\[
 \mathscr L_cE_p=s^{2-p}V_0^{p-1},
 \qquad
 \mathscr L_cE_{\rm m}=-V_0,
\]
subject to the initial conditions
\[
 E_p(0)=E_p'(0)=E_{\rm m}(0)=E_{\rm m}'(0)=0.
\]

Let $u_t$ be the regular solution of
\eqref{eqofradialu} with initial data
$u_t(0)=ae^t$ and $u_t'(0)=0$, at fixed frequency
$\lambda$. Set
\[
 V(t,s)=\frac{s}{ae^t}
 u_t\left(\frac{s}{\sqrt{b_n}(ae^t)^2}\right),
 \qquad
 Y(s)=\left.\partial_tV(t,s)\right|_{t=0},
\]
so that $V(0,s)=V(s)$. Then, on $[0,S]$,
\[
\begin{aligned}
 V&=V_0+\tau^2E_{\rm m}
       +\sum_{i<n}\varepsilon_iE_{p_i}+\mathcal E,\\
 Y&=-4\tau^2E_{\rm m}
       +\sum_{i<n}(p_i-6)\varepsilon_iE_{p_i}
       +\mathcal E_1.
\end{aligned}
\]
The remainder terms satisfy
\begin{equation}\label{eq:critical-interior-remainders}
 \sup_{0\le s\le S}
 \left(
 |\mathcal E'|+\frac{|\mathcal E|}{1+s}
 +|\mathcal E_1'|+\frac{|\mathcal E_1|}{1+s}
 \right)
 +S|\mathcal E''(S)|
 \le C\rho_a,
\end{equation}
where, writing $M_a=M_a(S)$,
\[
 \rho_a
 =M_a^2+\tau^2M_aS^2
 +M_a\sum_{i<n}\varepsilon_i
 \left(1+\int_1^S(1+s)s^{2-p_i} ds\right).
\]

If, in addition, $u_a$ is radially degenerate, then
\begin{equation}\label{eq:critical-kernel-response}
 J'(S)
 =\sum_{i<n}\varepsilon_i\mathcal H_{p_i}(S)
 +O\bigl(S^{-3}+\tau^2+S^{-2}D_a(S)+\rho_a\bigr),
\end{equation}
where
\[
 \mathcal H_p(S)
 =
 \frac{(4-p)(6-p)I_p(S)-8S^3v_0(S)^p}{p\sqrt3},
\]
with
\[
 I_p(S)=\int_0^S s^2v_0(s)^p ds,
 \qquad
 v_0(s)=\left(1+\frac{s^2}{3}\right)^{-1/2}.
\]
All the estimates are uniform with respect to the
exponents in the admissible range.
\end{lemma}

\begin{proof}
We first provide a uniform estimate for the inhomogeneous
equation
\[
 \mathscr L_c E=F,\qquad E(0)=E'(0)=0.
\]
Since
\[
 s^{-4}V_0^4
 =\left(1+\frac{s^2}{3}\right)^{-2}
 \le C(1+s)^{-4},
\]
we have
\[
 \int_0^\infty(1+s)s^{-4}V_0(s)^4 ds<\infty.
\]
The corresponding Volterra integral equation is
\[
 E(s)=-\int_0^s(s-r)
 \bigl(5r^{-4}V_0(r)^4E(r)+F(r)\bigr) dr.
\]
Consequently,
\[
 |E'(s)|+\frac{|E(s)|}{1+s}
 \le
 2\int_0^s|F(r)| dr
 +C\int_0^s(1+r)^{-3}
       \frac{|E(r)|}{1+r} dr.
\]
Gronwall's inequality therefore yields
\[
 \sup_{0\le r\le s}
 \left(|E'(r)|+\frac{|E(r)|}{1+r}\right)
 \le C\int_0^s|F(r)| dr,
\]
where $C$ is independent of $s$.

Applying this estimate to the equations for $E_p$
and $E_{\rm m}$, and using
$V_0(s)\le C\min(s,1)$, we obtain
\[
 |E_p'(s)|+\frac{|E_p(s)|}{1+s}
 \le C(1+J_p(s)),
 \qquad
 |E_{\rm m}'(s)|+\frac{|E_{\rm m}(s)|}{1+s}
 \le C(1+s)
\]
for $s\ge1$, uniformly for $2<p\le4$.

Subtracting the equation for $V_0$ from
\eqref{eq:multiplicity-critical-equation}, we obtain
\[
 (V-V_0)''
 =\tau^2V-s^{-4}(V^5-V_0^5)
 -\sum_{i<n}\varepsilon_i s^{2-p_i}V^{p_i-1},
\]
with
\[
 (V-V_0)(0)=(V-V_0)'(0)=0.
\]
By the uniform bounds on $V$ and $V_0$,
\[
 V+V_0\le C\min(s,1),
\]
and hence
\[
 s^{-4}|V^5-V_0^5|
 \le C(1+s)^{-4}|V-V_0|.
\]
Moreover,
\[
 \int_0^S
 \left(
 \tau^2V+
 \sum_{i<n}\varepsilon_i s^{2-p_i}V^{p_i-1}
 \right) ds
 \le CM_a.
\]
Integrating the equation for $V-V_0$ twice and applying
Gronwall's inequality yields
\[
 |(V-V_0)'|+\frac{|V-V_0|}{1+s}
 \le CM_a
 \qquad(0\le s\le S).
\]

When the central value varies from $a$ to $ae^t$
at fixed frequency $\lambda$, the parameters in
\eqref{eq:multiplicity-critical-equation} become
\[
 \varepsilon_i(t)
 =\frac{b_i}{b_n}(ae^t)^{p_i-6}
 =\varepsilon_i e^{(p_i-6)t},
 \qquad
 \tau(t)^2
 =\frac{\lambda}{b_n(ae^t)^4}
 =\tau^2e^{-4t}.
\]
Differentiating the rescaled equation with respect
to $t$ at $t=0$, we obtain
\begin{align*}
 -Y''+\tau^2Y-5s^{-4}V^4Y
 &-\sum_{i<n}(p_i-1)\varepsilon_i
 s^{2-p_i}V^{p_i-2}Y\\
 &=4\tau^2V+
 \sum_{i<n}(p_i-6)\varepsilon_i
 s^{2-p_i}V^{p_i-1},
\end{align*}
with $Y(0)=Y'(0)=0$.
Using $V\le C\min(s,1)$ and the definition of $M_a$,
we have
\[
\begin{aligned}
 &\int_0^S(1+s)
 \left(
 \tau^2+5s^{-4}V^4
 +\sum_{i<n}(p_i-1)\varepsilon_i
 s^{2-p_i}V^{p_i-2}
 \right) ds\\
 &\qquad\le
 C+C\tau^2S^2
 +CS\sum_{i<n}\varepsilon_i(1+J_{p_i}(S))\\
 &\qquad=C(1+SM_a).
\end{aligned}
\]
Moreover,
\[
 \int_0^S
 \left|
 4\tau^2V+
 \sum_{i<n}(p_i-6)\varepsilon_i
 s^{2-p_i}V^{p_i-1}
 \right| ds
 \le CM_a.
\]
Since $SM_a=o(1)$, Gronwall's inequality applied to
the corresponding integral equation yields
\[
 |Y'|+\frac{|Y|}{1+s}
 \le CM_a
 \qquad(0\le s\le S).
\]
Consequently,
\[
 |(V-V_0)'|+\frac{|V-V_0|}{1+s}
 +|Y'|+\frac{|Y|}{1+s}
 \le CM_a
 \qquad(0\le s\le S).
\]
Since $(V-V_0)(0)=Y(0)=0$, it follows that
\[
 |V(s)-V_0(s)|+|Y(s)|
 \le CM_as
 \qquad(0\le s\le S).
\]

By the equations for $V$, $V_0$, $E_{\rm m}$ and
$E_{p_i}$, the remainder $\mathcal E$ satisfies
\[
 \mathscr L_c\mathcal E
 =R_c+R_{\rm m}+\sum_{i<n}R_i,
 \qquad
 \mathcal E(0)=\mathcal E'(0)=0,
\]
where
\[
\begin{aligned}
 R_c&=s^{-4}\bigl(V^5-V_0^5-5V_0^4(V-V_0)\bigr),\\
 R_{\rm m}&=-\tau^2(V-V_0),\\
 R_i&=\varepsilon_i s^{2-p_i}
       (V^{p_i-1}-V_0^{p_i-1}).
\end{aligned}
\]
Taylor's formula and the mean value theorem imply
\[
 |R_c|\le Cs^{-4}(V+V_0)^3|V-V_0|^2,
 \qquad
 |R_i|\le C\varepsilon_i s^{2-p_i}
 (V+V_0)^{p_i-2}|V-V_0|.
\]
Using the preceding estimates and splitting the
integrals at $s=1$, we obtain
\[
\begin{aligned}
 \int_0^S|R_c| ds
 &\le CM_a^2,\\
 \int_0^S|R_{\rm m}| ds
 &\le C\tau^2M_aS^2,\\
 \int_0^S|R_i| ds
 &\le C\varepsilon_iM_a
 \left(1+\int_1^S(1+s)s^{2-p_i} ds\right).
\end{aligned}
\]

Similarly, by the equations for $Y$, $E_{\rm m}$ and
$E_{p_i}$, the remainder $\mathcal E_1$ satisfies
\begin{align*}
 \mathscr L_c\mathcal E_1
 ={}&5s^{-4}(V^4-V_0^4)Y
 +\tau^2\bigl(4(V-V_0)-Y\bigr)\\
 &+\sum_{i<n}(p_i-6)R_i\\
 &+\sum_{i<n}(p_i-1)\varepsilon_i
   s^{2-p_i}V^{p_i-2}Y,
\end{align*}
with zero initial values and derivatives at the origin.
Since
\[
 |V^4-V_0^4|
 \le C(V+V_0)^3|V-V_0|,
\]
the bounds
\[
 V+V_0\le C\min(s,1),
 \qquad
 |V-V_0|+|Y|\le CM_as
\]
yield
\[
\begin{aligned}
 \int_0^S s^{-4}|V^4-V_0^4||Y| ds
 &\le CM_a^2,\\
 \tau^2\int_0^S|4(V-V_0)-Y| ds
 &\le C\tau^2M_aS^2,\\
 \varepsilon_i\int_0^S
 s^{2-p_i}V^{p_i-2}|Y| ds
 &\le C\varepsilon_iM_a
 \left(1+\int_1^S(1+s)s^{2-p_i} ds\right).
\end{aligned}
\]
Combining these estimates with the preceding bounds
on $R_c$, $R_{\rm m}$ and $R_i$, we obtain
\[
 \int_0^S
 \left(
 |\mathscr L_c\mathcal E|
 +|\mathscr L_c\mathcal E_1|
 \right) ds
 \le C\rho_a.
\]
Applying the Volterra estimate established at the
beginning of the proof, we obtain
\[
 \sup_{0\le s\le S}
 \left(
 |\mathcal E'|+\frac{|\mathcal E|}{1+s}
 +|\mathcal E_1'|+\frac{|\mathcal E_1|}{1+s}
 \right)
 \le C\rho_a.
\]

Evaluating the equation for $\mathcal E$ at $s=S$, we have
\[
 S|\mathcal E''(S)|
 \le CS^{-3}|\mathcal E(S)|
 +S\left(
 |R_c(S)|+|R_{\rm m}(S)|
 +\sum_{i<n}|R_i(S)|
 \right).
\]
The preceding pointwise estimates imply
\[
 S|R_c(S)|\le CM_a^2,
 \qquad
 S|R_{\rm m}(S)|\le C\tau^2M_aS^2,
\]
and
\[
 S|R_i(S)|
 \le C\varepsilon_iM_a(1+S)S^{3-p_i}.
\]
Since
\[
 (1+S)S^{3-p_i}
 \le C\int_{S/2}^S(1+s)s^{2-p_i} ds
\]
for $S\ge2$, with $C$ independent of $p_i\in(2,6)$,
we conclude that
\[
 S|\mathcal E''(S)|\le C\rho_a.
\]
This proves \eqref{eq:critical-interior-remainders}.

Suppose, in addition, that $u_a$ is radially degenerate.
Recall that
\[
 \Phi(s)=s\phi\left(\frac{s}{\sqrt{b_n}a^2}\right).
\]
Differentiating the representation of $V(t,s)$ with
respect to $t$ at $t=0$, at fixed $s$ and fixed
frequency $\lambda$, we obtain
\[
 Y=-V+\Phi-2s^2v'
   =V+\Phi-2sV'.
\]
Consequently,
\[
 J=V+\Phi=Y+2sV'.
\]

By the preceding estimates,
\[
 E_{\rm m}(s)=O(s^2),\qquad
 E_{\rm m}'(s)=O(s)
 \qquad\text{as }s\to\infty.
\]
Since $V_0(s)=\sqrt3+O(s^{-2})$, the equation for
$E_{\rm m}$ yields
\[
 E_{\rm m}''(s)
 =V_0(s)-5s^{-4}V_0(s)^4E_{\rm m}(s)
 =\sqrt3+O(s^{-2}).
\]
Integrating this estimate, we obtain
\[
 E_{\rm m}'(s)=\sqrt3s+O(1),
\]
and hence
\[
 -2E_{\rm m}'(s)+2sE_{\rm m}''(s)=O(1).
\]
Moreover, the explicit expression for $V_0$ gives
\[
 2V_0'(s)+2sV_0''(s)=O(s^{-3}).
\]

Since $\mathscr L_cZ_0=0$ and
$\mathscr L_cE_p=s^{2-p}V_0^{p-1}$, the Wronskian
identity yields
\[
 Z_0(S)E_p'(S)-Z_0'(S)E_p(S)
 =-\int_0^S Z_0s^{2-p}V_0^{p-1} ds.
\]
Using $Z_0=sv_0+2s^2v_0'$, integration by parts yields
\begin{align*}
 \int_0^S Z_0s^{2-p}V_0^{p-1} ds
 &=I_p(S)+\frac2p\int_0^S s^3(v_0^p)' ds\\
 &=-\frac{6-p}{p}I_p(S)
   +\frac2pS^3v_0(S)^p.
\end{align*}
Since $v_0(s)\le C\min(1,s^{-1})$, we have
\[
 I_p(S)\le C(1+J_p(S)).
\]
Moreover, for $S\ge2$,
\[
 S^3v_0(S)^p
 \le CS^{3-p}
 \le C\int_{S/2}^S s^{2-p} ds
 \le CJ_p(S).
\]
All these estimates are uniform with respect to
$p\in(2,4]$.

Together with
\[
 Z_0(S)=-\sqrt3+O(S^{-2}),\qquad
 Z_0'(S)=O(S^{-3}),
\]
and
\[
 |E_p'(S)|+\frac{|E_p(S)|}{1+S}
 \le C(1+J_p(S)),
\]
the Wronskian identity implies
\begin{align*}
 E_p'(S)
 = -\frac{6-p}{p\sqrt3}I_p(S)
 +\frac{2}{p\sqrt3}S^3v_0(S)^p +O\bigl(S^{-2}(1+J_p(S))\bigr).
\end{align*}
On the other hand, by the equation for $E_p$,
\begin{align*}
 2SE_p''(S)
 &=-10S^{-3}V_0(S)^4E_p(S)
   -2S^{3-p}V_0(S)^{p-1}\\
 &=-\frac2{\sqrt3}S^3v_0(S)^p
   +O\bigl(S^{-2}(1+J_p(S))\bigr),
\end{align*}
where we have used
\[
 S^{3-p}V_0(S)^{p-1}
 =\frac{S^3v_0(S)^p}{V_0(S)}
\]
and $V_0(S)=\sqrt3+O(S^{-2})$.
Combining the preceding two estimates, we obtain
\begin{equation}\label{eq:critical-power-response}
 (p-4)E_p'(S)+2SE_p''(S)
 =\mathcal H_p(S)
 +O\bigl(S^{-2}(1+J_p(S))\bigr).
\end{equation}

Finally, differentiating $J=Y+2sV'$ and substituting
the expansions for $V$ and $Y$, we find
\begin{align*}
 J'(S)
 ={}&2V_0'(S)+2SV_0''(S)\\
 &+\tau^2\bigl(-2E_{\rm m}'(S)
                +2SE_{\rm m}''(S)\bigr)\\
 &+\sum_{i<n}\varepsilon_i
 \bigl((p_i-4)E_{p_i}'(S)+2SE_{p_i}''(S)\bigr)\\
 &+\mathcal E_1'(S)+2\mathcal E'(S)
   +2S\mathcal E''(S).
\end{align*}
By \eqref{eq:critical-power-response} and the
definition of $D_a(S)$,
\begin{align*}
 \sum_{i<n}\varepsilon_i
 \bigl((p_i-4)E_{p_i}'(S)+2SE_{p_i}''(S)\bigr) =
 \sum_{i<n}\varepsilon_i\mathcal H_{p_i}(S)
 +O\bigl(S^{-2}D_a(S)\bigr).
\end{align*}
Combining this with
\eqref{eq:critical-interior-remainders} and the
preceding estimates for $V_0$ and $E_{\rm m}$,
we conclude that
\[
 J'(S)
 =\sum_{i<n}\varepsilon_i\mathcal H_{p_i}(S)
 +O\bigl(S^{-3}+\tau^2+S^{-2}D_a(S)+\rho_a\bigr).
\]
This proves \eqref{eq:critical-kernel-response}
and completes the proof.
\end{proof}

\begin{lemma}\label{lem:critical-large-height-nondegeneracy}
The following assertions hold.
\begin{itemize}
 \item[\textup{(i)}]
 Fix $n$ and the coefficients $b_i>0$.
 Then there exist $A_0,\lambda_*>0$, independent of
 the exponents, such that
 \[
  p_{n-1}<4,\qquad a>A_0,\qquad \ell(a)<\lambda_*
  \quad\Rightarrow\quad \ell'(a)\ne0.
 \]

 \item[\textup{(ii)}]
 If $p_{n-1}=4$ and $n\ge3$, then, for fixed
 exponents and coefficients,
 \[
  \ell'(a)<0
  \qquad\text{for all sufficiently large }a.
 \]
\end{itemize}
\end{lemma}

\begin{proof}
\noindent\textit{Proof of \textup{(i)}.}
Suppose by contradiction that there exists a sequence
of radially degenerate solutions with varying exponents
satisfying
\[
 p_{n-1}<4,\qquad a\to\infty,\qquad
 \lambda=\ell(a)\to0.
\]
For brevity, we omit the sequence index.

\medskip
\textit{Step 1: Estimates for the interior
perturbation parameters}

Set
\[
 S=a^{3/2},\qquad D_a=D_a(S),\qquad M_a=M_a(S).
\]
By the definition of $J_p$,
\[
 J_p(S)\le\ln S\max\{1,S^{3-p}\}.
\]
Since
\[
 \varepsilon_i=\frac{b_i}{b_n}a^{p_i-6},
 \qquad
 \tau^2=\frac{\lambda}{b_na^4},
\]
it follows that
\begin{equation}\label{eq:large-height-interior-parameters}
 SD_a=O(a^{-1/2}\ln a),
 \qquad
 \tau^2S^2=O(\lambda a^{-1}).
\end{equation}
We also have
\begin{equation}\label{eq:large-height-D-lower}
 D_a\ge ca^{-3}.
\end{equation}
Indeed, if $p_i\ge3$, then
$\varepsilon_i\ge ca^{-3}$. If $p_i<3$, then
\[
 J_{p_i}(S)\ge\int_{S/2}^S s^{2-p_i} ds
 \ge cS^{3-p_i},
\]
and hence
\[
 \varepsilon_iJ_{p_i}(S)
 \ge c\varepsilon_iS^{3-p_i}
 =ca^{-3+(3-p_i)/2}
 \ge ca^{-3}.
\]
In particular, by \eqref{eq:large-height-interior-parameters}
we have
\[
 SM_a=SD_a+\tau^2S^2
 =O(a^{-1/2}\ln a)=o(1).
\]

We claim that
\begin{equation}\label{eq:large-height-M-D-ratio}
 \frac{M_a}{D_a}\le a^{o(1)}.
\end{equation}
Passing to a subsequence, we may assume either that
$p_1\to2$ or that $p_1$ is bounded away from two.
If $p_1\to2$, then
\[
 D_a\ge c\varepsilon_1S^{3-p_1}
 =ca^{-5/2-(p_1-2)/2},
\]
whereas
\[
 \tau^2S=O(\lambda a^{-5/2}).
\]
Consequently,
\[
 \frac{M_a}{D_a}
 =1+\frac{\tau^2S}{D_a}
 \le1+C\lambda a^{(p_1-2)/2}
 \le a^{o(1)}.
\]

Suppose now that $p_1\ge2+\delta_0$ for some
$\delta_0>0$. By
\eqref{eq:critical-uniform-outer-coefficients} and
\eqref{eq:multiplicity-critical-bound}, there exists
$R_0>0$, independent of the exponents, such that
\[
 s^{-4}V^4+
 \sum_{i<n}\varepsilon_i s^{2-p_i}V^{p_i-2}
 \le\frac{\tau^2}{2}
 \qquad\text{for }s\ge R_0/\tau.
\]
Comparison for $-\frac{d^2}{d_s^2}+\tau^2/2$ therefore yields
\[
 0<V(s)\le
 C\exp\left(-\frac{\tau s-R_0}{\sqrt2}\right),
 \qquad s\ge R_0/\tau.
\]
Combining this estimate with the uniform bound on $V$,
we obtain
\[
 \int_0^\infty s^{2-p_i}V^{p_i} ds
 \le C(1+J_{p_i}(1/\tau)).
\]
Indeed, the integral over $[0,1/\tau]$ is bounded
by $C(1+J_{p_i}(1/\tau))$, while the integral over
$[1/\tau,\infty)$ is bounded by $C\tau^{p_i-3}$.
The latter quantity satisfies
\[
 \tau^{p_i-3}
 \le C\left(1+J_{p_i}(1/\tau)\right).
\]
The integrated Pohozaev identity
\[
 \tau^2\int_0^\infty V^2 ds
 =
 \sum_{i<n}\frac{6-p_i}{2p_i}\varepsilon_i
 \int_0^\infty s^{2-p_i}V^{p_i} ds
\]
and the lower bound
\[
 \int_0^\infty V^2 ds\ge c/\tau
\]
thus imply
\begin{equation}\label{eq:large-height-tau-interior}
 \tau\le C\sum_{i<n}
 \varepsilon_i(1+J_{p_i}(1/\tau)).
\end{equation}

Fix $\delta'\in(0,\min\{\delta_0,1\})$.
Since $\tau S\to0$, we have $1/\tau>S$ for all
sufficiently large $a$. For $p\ge2+\delta_0$,
\[
 J_p(1/\tau)
 =J_p(S)+S^{3-p}J_p(1/(\tau S)).
\]
Using
\[
 S^{3-p}\le C(1+J_p(S)), \qquad
 J_p(1/(\tau S))
 \le C(\tau S)^{-(1-\delta')},
\]
we obtain
\[
 1+J_p(1/\tau)
 \le C(\tau S)^{-(1-\delta')}
       (1+J_p(S)).
\]
Substituting this into
\eqref{eq:large-height-tau-interior} yields
\[
 \tau^2S
 \le C(\tau S)^{\delta'}D_a
 =o(D_a).
\]
Thus $M_a/D_a=1+o(1)$, which completes the proof
of \eqref{eq:large-height-M-D-ratio}.

By Lemma~\ref{lem:critical-interior-response},
\[
 J'(S)
 =\sum_{i<n}\varepsilon_i\mathcal H_{p_i}(S)
 +O\bigl(S^{-3}+\tau^2+S^{-2}D_a+\rho_a\bigr).
\]
Since
\[
 1+\int_1^S(1+s)s^{2-p_i} ds
 \le C S(1+J_{p_i}(S)),
\]
we have
\[
 \rho_a
 \le C\bigl(M_a^2+SM_aD_a+\tau^2M_aS^2\bigr).
\]
Combining
\eqref{eq:large-height-interior-parameters}--
\eqref{eq:large-height-M-D-ratio}, we obtain
\[
 S^{-3}+\tau^2+S^{-2}D_a+\rho_a
 =O(a^{-c}D_a)
\]
for some fixed $c>0$. Consequently,
\begin{equation}\label{eq:large-height-J-expansion}
 J'(S)
 =\sum_{i<n}\varepsilon_i\mathcal H_{p_i}(S)
 +O(a^{-c}D_a).
\end{equation}

\medskip
\textit{Step 2: Positivity of the leading
interior response}

Set
\[
 \delta_a=\min\{p_1-2,4-p_{n-1}\}.
\]
By Lemma~\ref{lem:critical-uniform-endpoint-gaps},
\begin{equation}\label{eq:large-height-delta-gap}
 \delta_a\ln a\rightarrow\infty.
\end{equation}
From the explicit formula for $v_0$, we have,
uniformly for $2\le p\le4$,
\[
 I_p(S)=3^{p/2}J_p(S)+O(1),
 \qquad
 S^3v_0(S)^p
 =3^{p/2}S^{3-p}+O(S^{1-p}).
\]
Using the identities
\[
 S^{3-p}=1+(3-p)J_p(S)
\]
and
\[
 (4-p)(6-p)-8(3-p)=p(p-2),
\]
we obtain
\begin{equation}\label{eq:large-height-H-expansion}
 \mathcal H_p(S)
 =3^{(p-1)/2}(p-2)J_p(S)+O(1).
\end{equation}

We now estimate $\mathcal H_p(S)$ for the exponents
$p=p_i$ appearing in the sequence.
If $2<p\le5/2$, then
\[
 J_p(S)\ge J_{5/2}(S)\ge cS^{1/2}.
\]
Together with
\eqref{eq:large-height-delta-gap}, this yields
\[
 (p-2)J_p(S)
 \ge c\delta_a S^{1/2}\rightarrow\infty.
\]
Consequently, \eqref{eq:large-height-H-expansion}
implies
\[
 \mathcal H_p(S)
 \ge c(p-2)(1+J_p(S)).
\]
If $5/2\le p\le3+\eta$, where $\eta>0$ is fixed
and sufficiently small, then
\[
 J_p(S)\ge J_{3+\eta}(S)
 \rightarrow\frac1\eta
 \qquad\text{as }S\to\infty.
\]
Since $p-2\ge1/2$, we may choose $\eta$ sufficiently
small so that the leading term in
\eqref{eq:large-height-H-expansion} dominates
the uniformly bounded remainder. Thus
\[
 \mathcal H_p(S)\ge c(1+J_p(S)).
\]
Finally, if $3+\eta\le p<4$, then
\[
 I_p(S)\ge c(1+J_p(S)),
 \qquad
 S^3v_0(S)^p=O(S^{-\eta}).
\]
By \eqref{eq:large-height-delta-gap},
\[
 S^{-\eta}=o(\delta_a)=o(4-p).
\]
It follows from the definition of $\mathcal H_p$ that
\[
 \mathcal H_p(S)
 \ge c(4-p)(1+J_p(S)).
\]
Combining these estimates, we obtain
\[
 \mathcal H_{p_i}(S)
 \ge c\delta_a(1+J_{p_i}(S)),
 \qquad i<n,
\]
and hence
\[
 \sum_{i<n}\varepsilon_i\mathcal H_{p_i}(S)
 \ge c\delta_aD_a.
\]
Together with \eqref{eq:large-height-J-expansion},
this yields
\begin{equation}\label{eq:large-height-J-lower}
 J'(S)\ge c\delta_aD_a-O(a^{-c}D_a).
\end{equation}

\medskip
\textit{Step 3: Contradiction with the Wronskian
sign}

The interior estimates in
Lemma~\ref{lem:critical-interior-response}, together
with
\[
 SM_a=O(a^{-1/2}\ln a),
 \qquad
 V_0(S)=\sqrt3+O(S^{-2}),
\]
imply
\[
 V(S)=\sqrt3+O(a^{-c}).
\]
Moreover,
\[
 V'(S)=V_0'(S)+O(M_a)=O(M_a),
\]
where we used $V_0'(S)=O(S^{-3})$ and
\eqref{eq:large-height-D-lower}.
Since $J=Y+2sV'$,
\[
 J(S)=O(SM_a+S^{-2}).
\]
By \eqref{eq:large-height-M-D-ratio}, it follows that
\[
 |V'(S)J(S)|
 \le CM_a(SM_a+S^{-2})
 =O(a^{-c}D_a).
\]
Combining this estimate with
\eqref{eq:large-height-J-lower}, we obtain
\[
\begin{aligned}
 \mathscr W(S) =V(S)J'(S)-V'(S)J(S) \ge c\delta_aD_a-O(a^{-c}D_a)>0,
\end{aligned}
\]
where the strict inequality follows from
\eqref{eq:large-height-delta-gap}.

On the other hand, the unique zero of $\Phi$ converges
to $\sqrt3$. Since $S=a^{3/2}\to\infty$,
\eqref{eq:critical-kernel-wronskian-negative}
implies $\mathscr W(S)<0$ for all sufficiently large $a$.
This contradiction proves \textup{(i)}.

\medskip
\noindent\textit{Proof of \textup{(ii)}.}
Suppose by contradiction that there exists a sequence
of radially degenerate solutions with $a\to\infty$.
By \eqref{eq:critical-large-height-endpoint}, the
corresponding frequencies are bounded.
Set
\[
 S=a^{6/5},
 \qquad
 D_{<4}=\sum_{i<n-1}
             \varepsilon_i(1+J_{p_i}(S)).
\]
Since $n\ge3$ and $2<p_i<4$ for $i<n-1$, we have
\[
 D_{<4}\ge ca^{-3}.
\]
Indeed, if $p_i\ge3$, this follows from
$\varepsilon_i\ge ca^{-3}$, while for $p_i<3$,
\[
 \varepsilon_iJ_{p_i}(S)
 \ge c\varepsilon_iS^{3-p_i}
 =ca^{-3+(3-p_i)/5}.
\]
Furthermore,
\[
 \varepsilon_{n-1}=O(a^{-2}),
 \qquad
 \tau^2=O(a^{-4}),
 \qquad
 M_a(S)=O(a^{-2}).
\]
In particular, $SM_a(S)=o(1)$, and
Lemma~\ref{lem:critical-interior-response} applies.

By the definition of $\rho_a$, the contributions
of the powers below four are bounded by
\[
 CM_aSD_{<4}=o(D_{<4}).
\]
The contribution of the quartic term satisfies
\[
 \varepsilon_{n-1}M_a
 \left(1+\int_1^S(1+s)s^{-2} ds\right)
 =O(a^{-4}\ln a)
 =o(D_{<4}).
\]
Moreover,
\[
 M_a^2+\tau^2M_aS^2=o(D_{<4}).
\]
Consequently,
\[
 \rho_a=o(D_{<4}).
\]
Since $D_a(S)\le M_a(S)=O(a^{-2})$, we also have
\[
 S^{-3}+\tau^2+S^{-2}D_a(S)=o(D_{<4}).
\]

For every fixed $p\in(2,4)$, the estimates established
in the proof of \textup{(i)} yield
\[
 \mathcal H_p(S)\ge c_p(1+J_p(S))
\]
for all sufficiently large $S$. Thus
\[
 \sum_{i<n-1}\varepsilon_i\mathcal H_{p_i}(S)
 \ge cD_{<4}.
\]
For the quartic term, the definition of $\mathcal H_p$
shows
\[
 \mathcal H_4(S)
 =-\frac2{\sqrt3}S^3v_0(S)^4=O(S^{-1}).
\]
Consequently,
\[
 \varepsilon_{n-1}\mathcal H_4(S)
 =O(a^{-16/5})=o(D_{<4}).
\]
It follows from \eqref{eq:critical-kernel-response}
that
\begin{equation}\label{eq:quartic-kernel-response}
 J'(S)\ge cD_{<4}+o(D_{<4}).
\end{equation}

To estimate $J(S)$, we use the expansions for $V$
and $Y$ in Lemma~\ref{lem:critical-interior-response}.
Since $J=Y+2sV'$, the contribution of the quartic
term to $J$ is
\[
 2\varepsilon_{n-1}(sE_4'-E_4).
\]
By the equation for $E_4$ and the bound
\[
 |E_4'(s)|+\frac{|E_4(s)|}{1+s}\le C,
\]
we have
\[
 E_4''(s)
 =-5s^{-4}V_0^4E_4-s^{-2}V_0^3
 =O(s^{-2})
 \qquad(s\ge1).
\]
Since
\[
 (sE_4'-E_4)'=sE_4'',
\]
we get
\[
 sE_4'(s)-E_4(s)=O(1+\ln s).
\]
Combining this estimate with the bounds on
$E_p$, $E_{\rm m}$ and the remainders in
\eqref{eq:critical-interior-remainders}, we obtain
\[
 J(S)=O\left(
 S^{-2}
 +\varepsilon_{n-1}(1+\ln S)
 +SD_{<4}
 +\tau^2S^2
 +S\rho_a
 \right).
\]
Moreover, the interior estimate for $V-V_0$ yields
\[
 V(S)=\sqrt3+o(1),
 \qquad
 V'(S)=O(M_a+S^{-3})=O(a^{-2}).
\]
Since
\[
 SD_{<4}=a^{6/5}D_{<4},
 \qquad
 \tau^2S^2=O(a^{-8/5}),
 \qquad
 \rho_a=o(D_{<4}),
\]
we conclude that
\begin{align*}
 |V'(S)J(S)| \le C a^{-2}
 \left(
 S^{-2}+\varepsilon_{n-1}(1+\ln S)
 +SD_{<4}+\tau^2S^2+S\rho_a
 \right) =o(D_{<4}).
\end{align*}
Together with \eqref{eq:quartic-kernel-response},
this yields
\[
 \mathscr W(S)
 =V(S)J'(S)-V'(S)J(S)
 \ge cD_{<4}+o(D_{<4})>0.
\]
Since $S\to\infty$ and the unique zero of $\Phi$
converges to $\sqrt3$, this contradicts
\eqref{eq:critical-kernel-wronskian-negative}.

Thus $\ell'(a)\ne0$ for all sufficiently large $a$.
By continuity, $\ell'$ has a constant sign on
a half-line. Since $\ell(a)$ converges to $\lambda_b$
from above as $a\to\infty$, this sign must be negative.
Therefore
\[
 \ell'(a)<0
 \qquad\text{for all sufficiently large }a,
\]
which proves \textup{(ii)}.
\end{proof}

\begin{corollary}\label{cor:critical-finite-stationary}
Suppose that either $p_{n-1}<4$, or $p_{n-1}=4$ and
$n\ge3$. For every fixed set of exponents and
coefficients, the frequency function $\ell$ has
only finitely many stationary points in $(0,\infty)$.
\end{corollary}

\begin{proof}
By \eqref{eq:critical-small-height-endpoint},
$\ell'(a)>0$ for all sufficiently small $a>0$.
If $p_{n-1}<4$, then
Lemma~\ref{lem:critical-large-height-nondegeneracy}
\textup{(i)} and the limit $\ell(a)\to0$ as
$a\to\infty$ imply that $\ell'(a)\ne0$ for all
sufficiently large $a$. Since $\ell>0$ and
$\ell(a)\to0$, it follows that $\ell'(a)<0$ on
a half-line.
If $p_{n-1}=4$ and $n\ge3$, the same conclusion
follows from
Lemma~\ref{lem:critical-large-height-nondegeneracy}
\textup{(ii)}.
Consequently, all stationary points of $\ell$ lie
in a compact subinterval of $(0,\infty)$.
Since $\ell$ is real analytic and nonconstant,
the zeros of $\ell'$ are isolated. Hence $\ell$
has only finitely many stationary points.
\end{proof}

\subsection{Transversality with respect to the critical coefficient}

In this subsection, we study the higher-order stationary
points of the frequency curve with respect to variations
of the critical coefficient $b_n$, keeping the exponents
and the coefficients $b_1,\ldots,b_{n-1}$ fixed.

For later use, we establish the following lemma
under the more general assumption $p_n\le6$.

\begin{lemma}\label{lem:modified-variation}
Let
\[
 g(t)=\sum_{i=1}^n b_i|t|^{p_i-2}t,
 \qquad
 n\ge2,\quad 2<p_1<\cdots<p_n\le6,\quad b_i>0.
\]
Suppose that $\ell_a=\ell_{aa}=0$ at a positive radial
solution $u=u_a$. Set
\[
 f(t)=g(t)-\lambda t,\qquad
 L=-\Delta-f'(u),\qquad
 \phi=\partial_a u,\qquad z=-u'>0.
\]
Let
\[
 \psi=\partial_a^2u+c\phi,
\]
where $c\in\mathbb R$ is chosen such that
\[
 \int_0^\infty(u\psi+\phi^2)r^2 dr=0.
\]
Define
\[
 \mathscr K
 =\psi+\frac1{r^2}\left(\frac{r^2\phi^2}{z}\right)',
 \qquad
 A(t)=\int_0^\infty\mathscr K(r)u(r)^{t-1}r^2 dr,
 \quad t>1.
\]
Then $\mathscr K$ has at most three sign changes on
$(0,\infty)$, and $A$ has at most three zeros in
$(1,\infty)$, counted with multiplicities. Moreover,
\begin{equation}\label{eq:critical-modified-moments}
 A(2)=0,\qquad
 \sum_{i=1}^n b_iA(p_i)=0,\qquad
 \sum_{i=1}^n b_i(p_i-2)A(p_i)=0,
\end{equation}
and $A(t)>0$ for all sufficiently large $t$.
\end{lemma}

\begin{proof}
Throughout the proof, integrals without explicitly
specified limits are taken over $(0,\infty)$ with
respect to the measure $r^2 dr$.

By \eqref{eq:profile-parameter-derivatives}, the profile
variations and their radial derivatives decay exponentially,
with at most polynomial factors relative to $u$.
Since $\ell_a=\ell_{aa}=0$, differentiating
\eqref{eqonRNforg} once and twice with respect to $a$
yields
\[
 L\phi=0,\qquad L\psi=g''(u)\phi^2.
\]
By Theorem~\ref{th:graph}, $\phi$ has exactly one zero,
denoted by $R$. Since $\phi(0)=1$, we have
\[
 \phi>0\quad\text{on }(0,R),\qquad
 \phi<0\quad\text{on }(R,\infty).
\]
Recalling the definition $B(t)=th'(t)$ in
Theorem~\ref{th:graph}, we have
\[
 Lu=f(u)-uf'(u)=-uB(u).
\]
Testing this identity against $\phi$ and using $L\phi=0$,
we obtain
\[
 \int uB(u)\phi=0.
\]
The strict monotonicity of $B$ and $u'<0$ imply
\[
 -B(u(R))\int u\phi
 =\int u\bigl(B(u)-B(u(R))\bigr)\phi>0.
\]
Thus
\[
 \int u\phi<0,
\]
which determines the normalising constant $c$ uniquely.
Testing the equation for $\psi$ against $\phi$ yields
\begin{equation}\label{eq:critical-cubic-orthogonality}
 \int f''(u)\phi^3=0.
\end{equation}

\medskip
\textit{Step 1: Moment identities}

Integration by parts, together with $u'=-z$, yields
\begin{equation}\label{eq:critical-modified-moment-integration}
 \int\mathscr K F(u)
 =\int\bigl(\psi F(u)+\phi^2F'(u)\bigr)
\end{equation}
for the functions $F$ considered below.
In particular, we have
\[
 A(2)=\int\mathscr K u
     =\int(u\psi+\phi^2)=0.
\]
Testing $L\psi=f''(u)\phi^2$ against $u$ and using
$Lu=f(u)-uf'(u)$, we obtain
\[
 \int\left[
 \psi\bigl(uf'(u)-f(u)\bigr)+uf''(u)\phi^2
 \right]=0.
\]
By $(tf'(t)-f(t))'=tf''(t)$ and
\eqref{eq:critical-modified-moment-integration},
\[
 \int\mathscr K(uf'(u)-f(u))=0.
\]
Furthermore, the equations for $u$ and $\phi$ imply
\[
 L(ru')=2f(u),\qquad
 L(r\phi')=2f'(u)\phi+ru'f''(u)\phi.
\]
By self-adjointness,
\[
 \begin{aligned}
 2\int\psi f(u)
 &=\int\psi L(ru')
 =\int ru'f''(u)\phi^2,\\
 0
 &=\int\phi L(r\phi')
 =2\int f'(u)\phi^2
   +\int ru'f''(u)\phi^2.
 \end{aligned}
\]
Consequently,
\[
 \int\mathscr K f(u)
 =\int\bigl(\psi f(u)+f'(u)\phi^2\bigr)=0.
\]
Substituting
\[
 f(u)=\sum_{i=1}^n b_i u^{p_i-1}-\lambda u,
 \qquad
 uf'(u)-f(u)
 =\sum_{i=1}^n b_i(p_i-2)u^{p_i-1},
\]
we obtain \eqref{eq:critical-modified-moments}.

In the preceding integrations by parts, we have used that all boundary terms vanish. Indeed, the regular expansions at the origin show
\[
 z(r)=\frac{f(a)}3r+o(r),\qquad
 \phi(r)=1+O(r^2),
\]
while the exterior estimates in
Proposition~\ref{lem:basic} yield exponential decay
of $u$, $\phi$, $\psi$ and their first derivatives,
together with
\[
 z(r)\sim c_zr^{-1}e^{-\sqrt\lambda r}
 \qquad\text{as }r\to\infty
\]
for some $c_z>0$.

\medskip
\textit{Step 2: Wronskian identities}

Set
\[
 w=\frac{\phi}{z},\qquad
 D_1=\frac{\phi'}{u'},\qquad
 \beta=\frac{rf(u)}z,\qquad
 \mathscr W=r^2(\phi\mathscr K'-\phi'\mathscr K).
\]
Differentiating the equations for $u$ and $\phi$, we obtain
\[
 \left(L+\frac2{r^2}\right)z=0,\qquad
 \left(L+\frac2{r^2}\right)\phi'
 =f''(u)u'\phi.
\]
Together with $L\phi=0$, these identities yield
\[
 -(r^2z^2w')'=2z^2w,\qquad
 -(r^2z^2D_1')'=r^2z^2f''(u)\phi.
\]
By the definitions of $w$ and $D_1$,
\[
 r^2z^2w'=r^2(z\phi'-z'\phi),\qquad
 r^2z^2D_1'=r^2(z'\phi'-z\phi'').
\]
The regular expansions at the origin and the
exponential decay at infinity imply that both
quantities vanish at the two endpoints.
Since $z>0$, the functions $w$ and $\phi$ are
positive on $(0,R)$ and negative on $(R,\infty)$.
Integrating the preceding differential identities
from the origin, we obtain, for $0<r\le R$,
\[
 \begin{aligned}
 r^2z^2w'(r)
 &=-2\int_0^r z^2w ds<0,\\
 r^2z^2D_1'(r)
 &=-\int_0^r s^2z^2f''(u)\phi ds<0.
 \end{aligned}
\]
Similarly, integrating from infinity yields, for $r\ge R$,
\[
 \begin{aligned}
 r^2z^2w'(r)
 &=2\int_r^\infty z^2w ds<0,\\
 r^2z^2D_1'(r)
 &=\int_r^\infty s^2z^2f''(u)\phi ds<0.
 \end{aligned}
\]
Here we have used $f''(u)>0$. Consequently,
\[
 w'<0,\qquad D_1'<0
 \quad\text{on }(0,\infty).
\]

Define
\[
 I(r)=\int_0^r s^2z^2ww'D_1' ds.
\]
Multiplying the equation for $D_1$ by $w^2$
and integrating by parts, we obtain
\[
 \int_0^r s^2f''(u)\phi^3 ds
 =-r^2\phi^2D_1'+2I(r).
\]
Passing to the limit as $r\to\infty$ and using
\eqref{eq:critical-cubic-orthogonality}, we obtain
$I(\infty)=0$. Since
\[
 I'>0\quad\text{on }(0,R),\qquad
 I'<0\quad\text{on }(R,\infty),
\]
it follows that
\[
 I(r)>0\qquad(r>0).
\]

Using the dot notation for differentiation with respect
to $\ln r$, we claim that
\begin{equation}\label{eq:critical-modified-wronskian}
\begin{aligned}
 \mathscr W
 &=2\phi^2\bigl((2-\beta)\dot w-2w\bigr)-2I,\\
 L\mathscr K
 &=\frac{2z}{r^3}
 \left((3\beta-4)\dot w^2
       +8w\dot w+(2\beta-4)w^2\right).
\end{aligned}
\end{equation}

Indeed, by the definitions of $\mathscr K$, $w$ and $D_1$
we have
\[
 \frac{\mathscr K-\psi}{\phi}
 =w'-D_1+\frac{2w}{r},
 \qquad r\ne R.
\]
Moreover, the equation for $w$ can be written as
\[
 r^2w''=(2-2\beta)\dot w-2w.
\]
The Wronskian identity associated with $L\phi=0$ and
$L\psi=f''(u)\phi^2$ yields
\[
 \begin{aligned}
 r^2(\phi\psi'-\phi'\psi) =-\int_0^r s^2f''(u)\phi^3 ds =r^2\phi^2D_1'-2I.
 \end{aligned}
\]
Combining these identities yields
\[
 \begin{aligned}
 \mathscr W
 &=r^2(\phi\psi'-\phi'\psi)
   +r^2\phi^2
      \left(w'-D_1+\frac{2w}{r}\right)'\\
 &=\phi^2(r^2w''+2rw'-2w)-2I\\
 &=2\phi^2\bigl((2-\beta)\dot w-2w\bigr)-2I.
 \end{aligned}
\]
The identity extends to $r=R$ by continuity.

For the second identity in \eqref{eq:critical-modified-wronskian}, set
\[
 Y=zw^2,\qquad \mathscr D=\frac{d}{dr}+\frac2r.
\]
Then $\mathscr K=\psi+\mathscr DY$. Using the equations
for $z$ and $w$, we obtain
\[
 \left(L+\frac2{r^2}\right)Y
 =\frac{4zw^2}{r^2}-2z(w')^2.
\]
Since
\[
 L\mathscr DY
 =\mathscr D\left(L+\frac2{r^2}\right)Y
 -f''(u)zY,
\]
and $zY=\phi^2$, the last term cancels with
$L\psi=f''(u)\phi^2$. Consequently,
\[
 L\mathscr K
 =\mathscr D\left(
      \frac{4zw^2}{r^2}-2z(w')^2
             \right).
\]
Substitution of the equations for $z$ and $w$ gives
the desired identity.

\medskip
\textit{Step 3: The sign of $\mathscr W$ before
the zero of $\phi$}

By the proof of Theorem~\ref{th:graph}, $R$ lies before
the unique crossing of $\omega=1$, where $\omega=-ru'/u$, and
\[
 3\omega>3-\beta,\qquad
 0<\omega<1,\qquad f(u)>0
 \quad\text{on }(0,R).
\]
Set
\[
 H_0=3-\beta,\qquad
 k=\frac{uf'(u)}{f(u)},\qquad m=\omega k.
\]
On $(0,R)$, we have
\[
 \dot H_0=(3-H_0)(m-H_0),\qquad
 \dot m=m(2-H_0)+\omega^2(k-uk'(u)).
\]
The identity
\[
 f(u)\bigl((k-1)(5-k)-uk'(u)\bigr)
 =\sum_{i=1}^n b_i(p_i-2)(6-p_i)u^{p_i-1}>0
\]
implies
\[
 k-uk'(u)
 >k^2-5k+5
 =-\frac{k^2}{4}+\frac54(k-2)^2
 \ge-\frac{k^2}{4}.
\]
Hence
\begin{equation}\label{eq:critical-m-comparison}
 \dot m\ge m(2-H_0-m/4).
\end{equation}

For $0<H_0\le1$, define
\[
 M(H_0)=H_0\left(\frac53-\frac{H_0}{5}
                         -\frac{H_0^2}{15}\right),
 \qquad
 G(H_0)=(3-H_0)(M(H_0)-H_0).
\]
A direct calculation yields
\[
 M(2-H_0-M/4)-M'G =\frac{H_0^2}{900}
 \left(11H_0^4+18H_0^3-227H_0^2
                    +114H_0+135\right)>0,
\]
where we used
\[
 135+114H_0-227H_0^2\ge22
 \qquad(0\le H_0\le1).
\]

The regular expansions at the origin yield
\[
 H_0=\frac{f'(a)}5r^2+o(r^2),\qquad
 m=\frac{f'(a)}3r^2+o(r^2).
\]
In particular, $H_0>0$ near the origin and
$m-M(H_0)\to0$ as $r\downarrow0$.
By \eqref{eq:critical-m-comparison},
\[
 \begin{aligned}
 (m-M(H_0))^{\boldsymbol\cdot}
 \ge M(2-H_0-M/4)-M'G +
 \left(2-H_0-\frac{m+M}{4}-(3-H_0)M'\right)
 (m-M).
 \end{aligned}
\]
The coefficient of $m-M$ tends to $-3$ as
$r\downarrow0$. Therefore, integration of this differential
inequality from $\ln r=-\infty$ implies
\[
 m>M(H_0),\qquad
 \dot H_0>G(H_0)>0
\]
until the first crossing of $H_0=1$, or until $r=R$
if no such crossing occurs.

At the first crossing of $H_0=1$, if it occurs in
$(0,R)$, we have $m>7/5$. We claim that $\beta$
cannot subsequently return to $2$ on $(0,R)$.
Indeed, such a return from below would require $m\le1$.
However, as long as $\beta\ge5/4$,
by \eqref{eq:critical-m-comparison},
\[
 \dot m\ge\frac14m(1-m),
\]
which precludes $m$ from reaching $1$ in finite
logarithmic time.
If $\beta$ reaches $5/4$ before returning to $2$,
then $H_0=7/4$ at that point, and by $3\omega>H_0$,
\[
 \omega H_0>\frac{H_0^2}{3}=\frac{49}{48}.
\]
On the other hand, since $k>1$ and thus $m>\omega$,
\[
 \frac{(\omega H_0)^{\boldsymbol\cdot}}{\omega}
 =(\omega-1)H_0+\beta m
 >3\omega-H_0>0.
\]
A subsequent return to $\beta=2$ would yield
$\omega H_0=\omega<1$, a contradiction. Since $\beta(r)\to3$ as $r\downarrow0$ and
$\beta$ cannot return to $2$ after its first
downward crossing, there exists $R_0\in(0,R]$ such that
\[
 \{r\in(0,R):\beta(r)>2\}=(0,R_0).
\]

On $(0,R_0)$, define
\[
 J=-\frac{w}{\dot w}.
\]
Since $w>0>\dot w$, we have $J>0$. By the equation for $w$,
\[
 \dot J=-1+(3-2H_0)J-2J^2,\qquad
 \lim_{r\downarrow0}J(r)=1.
\]
Consider the comparison function
\[
 P(H_0)=1-\frac{14H_0+2H_0^2+3H_0^3}{20}.
\]
For $0\le H_0\le1$, we have
\[
 P'<0,\qquad P>\frac{1-H_0}{2}.
\]
Moreover,
\[
\begin{aligned}
 &-1+(3-2H_0)P-2P^2-P'G\\
 &\quad=
 \frac{H_0}{10}+\frac{H_0^2}{30}
 +\frac{43H_0^3}{60}-\frac{199H_0^4}{300}
 -\frac{7H_0^5}{150}-\frac{3H_0^6}{200}\\
 &\quad\ge
 \frac{H_0}{10}+\frac{H_0^2}{30}
 -\frac{H_0^3}{120}>0
\end{aligned}
\]
for $0<H_0\le1$.
Since $\dot H_0>G(H_0)$ and $P'<0$, it follows that
\[
 (J-P)^{\boldsymbol\cdot}
 >-1+(3-2H_0)P-2P^2-P'G +
 \bigl(3-2H_0-2(J+P)\bigr)(J-P).
\]
The coefficient of $J-P$ tends to $-1$ at the origin.
As $J-P\to0$ there, similar to establishing
$m>M(H_0)$, the integrating argument
yields
\[
 J>P>\frac{\beta-2}{2}.
\]
Consequently,
\[
 (2-\beta)\dot w-2w
 =\dot w(2-\beta+2J)<0.
\]
The same inequality holds wherever $\beta\le2$,
because $w>0>\dot w$. By
\eqref{eq:critical-modified-wronskian} and $I>0$,
we conclude that
\begin{equation}\label{eq:critical-modified-wronskian-inner}
 \mathscr W<0\qquad\text{on }(0,R).
\end{equation}

\medskip
\textit{Step 4: The sign changes of $\mathscr K$
before the zero of $\phi$}

The origin expansions
\[
 z(r)=\frac{f(a)}3r+o(r),\qquad
 \phi(r)=1+O(r^2)
\]
yield
\[
 \mathscr K(r)\sim\frac{3}{f(a)r^2}
 \qquad\text{as }r\downarrow0.
\]
In particular, $\mathscr K$ is positive near the origin.
At $r=R$, we have $\mathscr K(R)=\psi(R)$. Evaluating
the identity
\[
 r^2(\phi\psi'-\phi'\psi)
 =-\int_0^r s^2f''(u)\phi^3 ds
\]
at $r=R$, we have
\[
 R^2\phi'(R)\psi(R)
 =\int_0^R s^2f''(u)\phi^3 ds>0.
\]
Since $\phi'(R)<0$, it follows that
$\mathscr K(R)=\psi(R)<0$.

Furthermore,
\[
 \left(\frac{\mathscr K}{\phi}\right)'
 =\frac{\mathscr W}{r^2\phi^2}<0
 \qquad\text{on }(0,R)
\]
by \eqref{eq:critical-modified-wronskian-inner}.
Thus $\mathscr K$ has exactly one zero in $(0,R)$,
at which it changes sign from positive to negative.

\medskip
\textit{Step 5: The sign changes of $\mathscr K$
after the zero of $\phi$}

For $r>R$, set
\[
 T=\frac{\dot w}{w}>0,\qquad
 \mathcal B(T)=\frac{4(T-1)^2}{3T^2+2}.
\]
By the equation for $w$,
\[
 \dot T=-T^2+(3-2\beta)T-2.
\]
Since $L\phi=0$,
\[
 \mathscr W'=-r^2\phi L\mathscr K.
\]
Using $\phi<0$ and
\eqref{eq:critical-modified-wronskian}, we obtain
\[
 \operatorname{sgn}\mathscr W'
 =\operatorname{sgn}
 \left(\beta(3T^2+2)-4(T-1)^2\right)
 =\operatorname{sgn}(\beta-\mathcal B(T)).
\]

Let $r_f>R$ be the unique zero of $f(u(r))$.
Since $\beta<0$ on $(r_f,\infty)$, we have
$\mathscr W'<0$ there. To justify the boundary value
of $\mathscr W$ at infinity, recall from
Proposition~\ref{lem:basic} that
\[
 u(r)\sim c_u r^{-1}e^{-\sqrt\lambda r},
 \qquad z(r)/u(r)\to\sqrt\lambda,
 \qquad c_u>0.
\]
The profile equation yields $z'=O(u)$, and
$(L+2/r^2)z=0$ then proves $z''=O(u)$.
Similarly, $L\phi=0$ and
\eqref{eq:profile-parameter-derivatives} imply
$\phi''=O((1+r)u)$ at infinity. Using the identity
\[
 \mathscr K=\psi+\frac{2\phi\phi'}z
             -\frac{\phi^2z'}{z^2}
             +\frac{2\phi^2}{rz},
\]
together with $z\asymp u$ and
\eqref{eq:profile-parameter-derivatives} for $\phi$,
$\psi$ and their first derivatives, we obtain, upon
differentiating the last identity,
\[
 |\mathscr K(r)|+|\mathscr K'(r)|
 \le C(1+r)^M u(r)
\]
for all sufficiently large $r$ and some $C,M>0$.
Consequently,
\[
 |\mathscr W(r)|\le C r^2(1+r)^{M+1}u(r)^2
 \rightarrow0
 \qquad\text{as }r\to\infty.
\]
Hence
\[
 \mathscr W>0\qquad\text{on }[r_f,\infty).
\]

It remains to examine the zeros of $\mathscr W$
in $(R,r_f)$. On this interval, $\beta>0$,
and at any point where $T=1$,
\[
 \dot T=-2\beta<0.
\]
Thus $T$ can cross $1$ only from above to below.

First, suppose that $T\ge1$ and $\mathscr W'\le0$.
Then
\[
 \beta\le\mathcal B(T)\le2-\frac2T,
\]
where the second inequality follows from
\[
 2-\frac2T-\mathcal B(T)
 =\frac{2(T-1)(T^2+2T+2)}{T(3T^2+2)}
 \ge0.
\]
Since $w<0$, we obtain
\[
 (2-\beta)\dot w-2w
 =w\bigl((2-\beta)T-2\bigr)\le0.
\]
By \eqref{eq:critical-modified-wronskian} and $I>0$,
this implies $\mathscr W<0$.
Consequently, every zero of $\mathscr W$ in the region
$T\ge1$ satisfies $\mathscr W'>0$.

Next, consider the region $0<T<1$.
At any point where $\beta=\mathcal B(T)$,
the identities for $\beta$ and $T$, together with
$m>\omega>1-\beta/3$, imply
\[
\begin{aligned}
 \frac{\dot{\beta}-\mathcal B'(T)\dot T}{\beta}
 &<2-\frac23\mathcal B(T) -\frac{\mathcal B'(T)}{\mathcal B(T)}
 \bigl(-T^2+(3-2\mathcal B(T))T-2\bigr)\\
 &=\frac{4(T-1)(21T^3+51T^2+38T+10)}
        {3(3T^2+2)^2}<0.
\end{aligned}
\]
Thus $\beta-\mathcal B(T)$ can cross zero only from
positive to negative. Accordingly, $\mathscr W'$ can
change sign only from positive to negative in this
region. Since $\mathscr W(r_f)>0$, any zero of
$\mathscr W$ in this region must also satisfy
$\mathscr W'>0$.

Finally, by \eqref{eq:critical-modified-wronskian},
\[
 \mathscr W(R)=-2I(R)<0.
\]
Together with $\mathscr W(r_f)>0$ and the preceding
characterisation of its zeros, this shows that there
exists a unique $r_*\in(R,r_f)$ such that
\[
 \mathscr W<0\quad\text{on }(R,r_*),\qquad
 \mathscr W>0\quad\text{on }(r_*,\infty).
\]
It follows from
\[
 \left(\frac{\mathscr K}{\phi}\right)'
 =\frac{\mathscr W}{r^2\phi^2}
\]
that $\mathscr K/\phi$ is strictly decreasing on
$(R,r_*)$ and strictly increasing on $(r_*,\infty)$.
Since $\phi$ does not vanish on $(R,\infty)$,
$\mathscr K$ has at most two zeros there.

Combining this with Step~4, we conclude that
$\mathscr K$ has at most three sign changes on
$(0,\infty)$.

\medskip
\textit{Step 6: The zeros of the moment function}

We first establish the analyticity of $A$. By the
origin expansion in Step~4, $\mathscr K(r)=O(r^{-2})$
as $r\downarrow0$. At infinity, the estimates in
Step~5 yield $|\mathscr K(r)|\le C(1+r)^M u(r)$
and $|\ln u(r)|=O(1+r)$.
For $\operatorname{Re}t>1$, let
$u(r)^{t-1}=\exp((t-1)\ln u(r))$. On every compact
subset of this half-plane, the integrand defining $A$,
as well as its product with any fixed power of
$\ln u(r)$, has an integrable majorant with respect
to $r^2\,dr$: near zero this follows from
$u(r)\to a>0$ and the estimate on $\mathscr K$, and
at infinity from the preceding polynomially weighted
exponential estimates. Thus $A$ extends holomorphically
to $\operatorname{Re}t>1$, with derivatives obtained
by differentiation under the integral sign.

We use the strict monotonicity of $u$ to show that the
number of zeros of $A(t)$, counted with multiplicities,
does not exceed the number of sign changes of
$\mathscr K$.

Under the substitution $x=\ln(a/u(r))$, where
$a=u(0)$, the moment function is, up to a positive
factor, a Laplace transform of a signed measure.
The zero-counting argument below is of the
variation-diminishing type associated with
Tchebycheff systems (cf.~\cite{KS1966}).
We include a direct proof for the present weight.

If $\mathscr K$ has no sign changes, then $A$ has
a fixed strict sign. Otherwise, let $r_0$ be a
sign-change point of $\mathscr K$. We have
\[
 \frac{d}{dt}\bigl(u(r_0)^{1-t}A(t)\bigr)
 =u(r_0)^{1-t}
 \int\mathscr K u^{t-1}
          \ln\frac{u}{u(r_0)}.
\]
Since $u$ is strictly decreasing,
$\ln(u/u(r_0))$ is positive on $(0,r_0)$ and negative
on $(r_0,\infty)$. Hence the weight
\[
 \mathscr K(r)\ln\frac{u(r)}{u(r_0)}
\]
has one fewer sign change than $\mathscr K$.
Multiplication of the weight by any finite product
of such logarithmic factors preserves the integrability
and holomorphic dependence established above.
Induction on the number of sign changes, together
with Rolle's theorem counting multiplicities on each
compact subinterval of $(1,\infty)$, therefore proves
that $A$ is not identically zero and has at most
three zeros in $(1,\infty)$, counted with multiplicities.

Finally, choose $\delta>0$ such that
$\mathscr K>0$ on $(0,\delta)$. Fix
$0<\delta_1<\delta$ and $t_0>1$. For $t\ge t_0$,
\[
 \begin{aligned}
 A(t) \ge
 u(\delta_1)^{t-t_0}
 \int_0^{\delta_1}\mathscr K u^{t_0-1}r^2 dr -
 u(\delta)^{t-t_0}
 \int_\delta^\infty|\mathscr K|u^{t_0-1}r^2 dr.
 \end{aligned}
\]
Since $u(\delta_1)>u(\delta)$ and the first integral
is strictly positive, it follows that
$A(t)>0$ for all sufficiently large $t$.
\end{proof}

\begin{lemma}\label{lem:mixed-variation}
Under the hypotheses and notation of
Lemma~\ref{lem:modified-variation}, let $\mu$
be one of the coefficients or exponents of $g$, and
write $g_\mu(t)=\partial_\mu g(t)$ for $t>0$.
Then, at $\ell_a=\ell_{aa}=0$,
\begin{equation}\label{eq:mixed-variation}
 \ell_{a\mu}\int_0^\infty u\phi r^2\,dr
 =\int_0^\infty\mathscr K g_\mu(u)r^2\,dr .
\end{equation}
\end{lemma}

\begin{proof}
The joint analytic dependence in Proposition~\ref{lem:basic}
and Theorem~\ref{th:graph} permits differentiation:
\[
 \begin{aligned}
 L u_\mu&=g_\mu(u)-\ell_\mu u,\\
 L\phi_\mu&=g''(u)u_\mu\phi+g_\mu'(u)\phi
             -\ell_\mu\phi-\ell_{a\mu}u.
 \end{aligned}
\]
Estimate \eqref{eq:profile-parameter-derivatives} gives
exponential decay of $u_\mu,\phi_\mu$ and their first
radial derivatives. In particular, it supplies the
integrability needed for the terms containing $g''(u)$
or exponent derivatives $g_\mu(u)$.
Testing against $\psi$ and $\phi$, respectively, and
using $L\psi=g''(u)\phi^2$, $L\phi=0$ and the
normalization $\int(u\psi+\phi^2)=0$, we obtain
\[
 \ell_{a\mu}\int u\phi
 =\int\bigl(\psi g_\mu(u)+\phi^2g_\mu'(u)\bigr),
\]
where the integrals are with respect to $r^2\,dr$.
Identity \eqref{eq:critical-modified-moment-integration}
yields \eqref{eq:mixed-variation}.
\end{proof}

\begin{proposition}\label{prop:critical-coefficient-transversality}
Assume $n\ge3$ and fix the exponents $p_1,\ldots,p_n$
and the coefficients $b_1,\ldots,b_{n-1}$.
Then the frequency function $\ell=\ell(a,b_n)$ satisfies
\begin{equation}\label{eq:critical-coefficient-transversality}
 \ell_a(a,b_n)=\ell_{aa}(a,b_n)=0
 \quad\Rightarrow\quad
 \ell_{ab_n}(a,b_n)<0.
\end{equation}
Consequently, there exists an at most countable set
$\mathcal B\subset(0,\infty)$ such that, for every
$b_n\in(0,\infty)\setminus\mathcal B$, all stationary
points of $a\mapsto\ell(a,b_n)$ are nondegenerate, i.e.,
\[
 \ell_a(a,b_n)=0
 \quad\Rightarrow\quad
 \ell_{aa}(a,b_n)\ne0.
\]
\end{proposition}

\begin{proof}
Suppose that $\ell_a=\ell_{aa}=0$ and retain the
notation of Lemma~\ref{lem:modified-variation}.
Throughout the proof, integrals without specified
limits are taken over $(0,\infty)$ with respect to
$r^2 dr$.

By \eqref{eq:critical-modified-moments},
\[
 \sum_{i=1}^n b_iA(p_i)=0,\qquad
 \sum_{i=1}^n b_ip_iA(p_i)=0.
\]
Since $A(2)=0$, $n\ge3$, and $A$ has at most three
zeros in $(1,\infty)$, the numbers
$A(p_1),\ldots,A(p_n)$ cannot all vanish.

We claim that the sequence $\{A(p_i)\}_{i=1}^n$ has
at least two sign changes after the zero terms are
omitted. Indeed, since $b_i>0$, the first moment
identity implies that both positive and negative
terms occur. If there were exactly one sign change,
one could choose $t_0$ strictly between the exponents
corresponding to two consecutive nonzero terms of
opposite signs, so that all nonzero terms
$(p_i-t_0)A(p_i)$ have the same sign.
This contradicts the identity
\[
 \sum_{i=1}^n b_i(p_i-t_0)A(p_i)=0.
\]
Consequently, $A$ has at least two distinct zeros in
$(p_1,p_n)$. Together with the zero at $t=2$, these
exhaust all the zeros of $A$ in $(1,\infty)$,
counted with multiplicities. In particular, $A$
does not vanish on $[p_n,\infty)$.
Since $A(t)>0$ for all sufficiently large $t$, we obtain
\begin{equation}\label{eq:critical-highest-moment}
 A(p_n)>0.
\end{equation}

By Lemma~\ref{lem:mixed-variation}, with
$g_{b_n}(t)=t^{p_n-1}$,
\[
 \ell_{ab_n}\int u\phi=A(p_n).
\]
Since $\int u\phi<0$ by the proof of
Lemma~\ref{lem:modified-variation},
\eqref{eq:critical-highest-moment} implies
\eqref{eq:critical-coefficient-transversality}.

It remains to prove the countability assertion.
Define
\[
 \mathcal C=
 \left\{(a,b_n)\in(0,\infty)^2:
       \ell_a(a,b_n)=\ell_{aa}(a,b_n)=0\right\}.
\]
By \eqref{eq:critical-coefficient-transversality}
and the analytic implicit function theorem, near
each point of $\mathcal C$, the zero set of $\ell_a$
is represented by a real analytic graph
$b_n=\gamma(a)$. After shrinking the neighbourhood,
we may assume that $\ell_{ab_n}\ne0$ throughout.
Differentiating $\ell_a(a,\gamma(a))=0$, we obtain
\[
 \ell_{aa}(a,\gamma(a))
 +\ell_{ab_n}(a,\gamma(a))\gamma'(a)=0.
\]
Thus, along this graph,
\[
 (a,\gamma(a))\in\mathcal C
 \quad\Longleftrightarrow\quad
 \gamma'(a)=0.
\]
The function $\gamma$ cannot be constant on any
nonempty open interval. Otherwise, for some
$b_n^*>0$, the identity $\ell_a(a,b_n^*)=0$
would hold throughout an open interval.
By analyticity, $\ell(a,b_n^*)$ would be constant
on $(0,\infty)$, contradicting
\[
 \ell(a,b_n^*)>0\quad(a>0),\qquad
 \lim_{a\downarrow0}\ell(a,b_n^*)=0.
\]
Hence $\gamma'$ is not identically zero, and its
zeros are isolated. Consequently, $\mathcal C$
is a discrete subset of $(0,\infty)^2$.
Since $(0,\infty)^2$ is second countable,
$\mathcal C$ is at most countable.
Finally, define
\[
 \mathcal B
 =\left\{b_n>0:(a,b_n)\in\mathcal C
                    \text{ for some }a>0\right\}.
\]
As the projection of an at most countable set,
$\mathcal B$ is at most countable. By construction,
for every $b_n\notin\mathcal B$, all stationary
points of $a\mapsto\ell(a,b_n)$ satisfy
$\ell_{aa}(a,b_n)\ne0$.
\end{proof}

\subsection{Proof of Theorem~\ref{thm:nonuniqueness}}

\begin{proof}[Proof of Theorem~\ref{thm:nonuniqueness}]
	We divide the proof into three steps.

\vskip0.1in
\textit{Step 1: Exact solution counts for small frequencies}

Suppose first that $p_{n-1}<4$.
Combining Lemmas~\ref{lem:uniform-small-height} and
\ref{lem:critical-large-height-nondegeneracy} (i)
with the uniform positive lower bound for the frequencies
on compact intervals of central values established above,
we obtain constants $0<a_0<A_0<\infty$ and $\lambda_0>0$,
depending only on $n$ and the coefficients $b_i$, such that
\[
\begin{cases}
 \ell'(a)>0,
 &0<a<a_0,\quad \ell(a)<\lambda_0,\\
 \ell(a)>\lambda_0,
 &a_0\le a\le A_0,\\
 \ell'(a)\ne0,
 &a>A_0,\quad \ell(a)<\lambda_0,
\end{cases}
\]
uniformly over the admissible exponents.

By \eqref{eq:critical-small-height-endpoint} and
\eqref{eq:critical-large-height-endpoint},
\[
 \lim_{a\downarrow0}\ell(a)
 =\lim_{a\to\infty}\ell(a)=0.
\]
Hence the open sublevel set
\[
 \{a>0:\ell(a)<\lambda_0\}
\]
has a connected component adjacent to zero and an
unbounded connected component. On each connected
component, $\ell'$ has a constant nonzero sign.
No bounded component with both endpoints in $(0,\infty)$
can occur, since $\ell$ would attain the same value
$\lambda_0$ at both endpoints while being strictly
monotone on that component.

Consequently, the sublevel set consists of exactly two
connected components. The endpoint limits imply that
$\ell$ is strictly increasing on the component adjacent
to zero and strictly decreasing on the unbounded
component. Moreover, each component is mapped by $\ell$
onto $(0,\lambda_0)$. Thus, for every
$\lambda\in(0,\lambda_0)$, there are exactly two positive
radial solutions of \eqref{eqonRNforg}.
By \eqref{eq:critical-index-classification}, both solutions
are radially nondegenerate and have Morse indices one
and two, respectively.

Suppose next that $p_{n-1}=4$ and $n\ge3$.
By Lemma~\ref{lem:critical-uniform-endpoint-gaps} and
the uniform positive lower bound for the frequencies
on compact intervals of central values, any sequence
of positive solutions with frequencies tending to zero
must have central values tending to zero, even when
the exponents vary in the admissible range.
Combining this observation with
Lemma~\ref{lem:uniform-small-height}, we obtain
$\lambda_0\in(0,\lambda_b]$, depending only on $n$
and the coefficients $b_i$, such that
\[
 \ell(a)<\lambda_0
 \quad\Rightarrow\quad
 \ell'(a)>0.
\]
Since $\ell(a)\to0$ as $a\downarrow0$, the sublevel
set $\{a>0:\ell(a)<\lambda_0\}$ contains a component
adjacent to zero. No other component can occur,
because $\ell$ is strictly increasing on every
connected component of this set.
Therefore, $\ell$ maps the sublevel set bijectively
onto $(0,\lambda_0)$.
It follows that, for every $\lambda\in(0,\lambda_0)$,
there exists exactly one positive radial solution,
which is radially nondegenerate and has Morse index
one by \eqref{eq:critical-index-classification}.

\medskip
\textit{Step 2: Global solution counts and
radial nondegeneracy}

By Corollary~\ref{cor:critical-finite-stationary},
the frequency function $\ell$ has only finitely many
stationary points. Define
\[
 \mathcal E=
 \left\{
 \ell(a_*):
 \begin{array}{l}
 \ell'(a_*)=0,\ \text{and the first nonzero term in the}\\
 \text{Taylor expansion of $\ell(a)-\ell(a_*)$ at $a_*$}\\
 \text{has odd order}
 \end{array}
 \right\}.
\]
By the analyticity and nonconstancy of $\ell$, the first
nonzero term in the Taylor expansion exists at every
stationary point. In particular, $\mathcal E$ is finite,
and the stationary points contributing to $\mathcal E$
have odd order at least three.
For every $\lambda\in(0,\infty)\setminus\mathcal E$,
an upward crossing of the level $\lambda$ necessarily
satisfies $\ell'(a)>0$, while a downward crossing
necessarily satisfies $\ell'(a)<0$.

First, assume that $p_{n-1}<4$.
Since $\ell>0$ on $(0,\infty)$ and
\[
 \lim_{a\downarrow0}\ell(a)
 =\lim_{a\to\infty}\ell(a)=0,
\]
the function $\ell$ attains its positive global maximum
\[
 \lambda_1=\max_{a>0}\ell(a)>0.
\]
For every $\lambda\in(0,\lambda_1)$, the endpoint limits
and the existence of a global maximizer imply that
the level $\lambda$ is crossed at least once upwards
and at least once downwards. Thus, \eqref{eqonRNforg}
admits at least two positive radial solutions.
If $\lambda\notin\mathcal E$, the crossing solutions
are radially nondegenerate and have Morse indices one
and two, respectively, by
\eqref{eq:critical-index-classification}.

At $\lambda=\lambda_1$, every positive radial solution
corresponds to a global maximizer of $\ell$, and hence
satisfies $\ell'(a)=0$. By
\eqref{eq:critical-index-classification}, every such
solution is radially degenerate and has Morse index
one. By the definition of $\lambda_1$, no positive
radial solution exists for $\lambda>\lambda_1$.
Together with Step~1, this proves \textup{(i)}.

Next, assume that $p_{n-1}=4$ and $n\ge3$.
By \eqref{eq:critical-large-height-endpoint},
\[
 \lim_{a\to\infty}\ell(a)=\lambda_b,
 \qquad
 \ell(a)>\lambda_b
 \quad\text{for all sufficiently large }a.
\]
Since $\ell(a)\to0$ as $a\downarrow0$, the function
$\ell$ attains its global maximum
\[
 \lambda_1=\max_{a>0}\ell(a)>\lambda_b.
\]
For every $\lambda\in(0,\lambda_b]$, the level
$\lambda$ is crossed at least once upwards.
For every $\lambda\in(\lambda_b,\lambda_1)$,
the level $\lambda$ is crossed at least once upwards
and at least once downwards.
Thus, \eqref{eqonRNforg} admits at least one positive
radial solution in the former frequency interval
and at least two in the latter.
Whenever $\lambda\notin\mathcal E$, the solutions
corresponding to upward and downward crossings are
radially nondegenerate, with Morse indices one and
two, respectively, by
\eqref{eq:critical-index-classification}.

As in the preceding case, every positive radial
solution at $\lambda=\lambda_1$ is radially degenerate
and has Morse index one, whereas no positive radial
solution exists for $\lambda>\lambda_1$.
Together with Step~1, this proves \textup{(ii)}.

\medskip
\textit{Step 3: Removal of exceptional frequencies
for generic critical coefficients}

Assume $n\ge3$ and fix the exponents $p_1,\ldots,p_n$
and the coefficients $b_1,\ldots,b_{n-1}$.
By Proposition~\ref{prop:critical-coefficient-transversality},
there exists an at most countable set
$\mathcal B\subset(0,\infty)$ such that, for every
$b_n\in(0,\infty)\setminus\mathcal B$,
\[
 \ell_a(a,b_n)=0
 \quad\rightarrow\quad
 \ell_{aa}(a,b_n)\ne0.
\]
Thus every stationary point of $a\mapsto\ell(a,b_n)$
is a strict local extremum, and no stationary point
can be a crossing of its frequency level.
Consequently, $\mathcal E=\varnothing$.
The radial nondegeneracy and Morse index assertions
in \textup{(i)} and \textup{(ii)} therefore hold
for every frequency in the respective intervals,
without exceptional frequencies.
\end{proof}

\section{Critical double-power nonlinearities near the cubic exponent}
\label{sec:critical-doublepower}

This section is devoted to the proof of
Theorem~\ref{thm:doublecritical}. We consider the
critical double-power equation
\begin{equation}\label{eq:critical-doublepower}
 -\Delta u+\lambda u=u^{q-1}+u^5
 \quad\text{in }\R^3,\qquad
 u>0,\quad u\in H^1_{\rm rad}(\R^3),
\end{equation}
where $q$ is sufficiently close to four.

For
\[
 g(t)=t^{q-1}+t^5,\qquad
 h(t)=t^{q-2}+t^4,
\]
we have
\[
 B(t)=th'(t)=(q-2)t^{q-2}+4t^4,
 \qquad
 4h(t)-B(t)=(6-q)t^{q-2}.
\]
Moreover,
\[
 \frac{B'(t)}{h'(t)}
 =
 \frac{(q-2)^2+16t^{6-q}}
      {q-2+4t^{6-q}}
\]
is strictly increasing for $2<q<6$, so that
$B\circ h^{-1}$ is convex.
The remaining hypotheses of Theorem~\ref{th:graph}
follow from Remark~\ref{rem:general-power-superposition}.

Consequently, for every $a>0$, there exists a unique
positive radial solution $u_{a,q}$ of
\eqref{eq:critical-doublepower} with $u_{a,q}(0)=a$,
at the frequency
\[
 \lambda=\ell_q(a).
\]
By Theorem~\ref{th:graph} and the analytic matching
construction in Proposition~\ref{lem:basic}, the
frequency function $(a,q)\mapsto\ell_q(a)$ is real
analytic on $(0,\infty)\times(2,6)$.

We also record the local analytic dependence at $p=6$
of the frequency function for the double-power
nonlinearity $g_{q,p}(t)=|t|^{q-2}t+|t|^{p-2}t$.
Fix $a_0>0$ and $q_0\in(2,6)$. The positive
profile at $(a_0,q_0,6)$, with frequency
$\lambda_0=\ell_{q_0}(a_0)>0$, is a reference
solution for the analytic interior--exterior
matching construction in Proposition~\ref{lem:basic}
\textup{(ii)}.
On a sector about the positive real axis, the function
\[
 h(z;q,p)=z^{q-2}+z^{p-2}
\]
is defined using a holomorphic branch of the logarithm.
For $(q,p)$ in a sufficiently small complex neighborhood
of $(q_0,6)$, both $\operatorname{Re}(q-2)$ and
$\operatorname{Re}(p-2)$ are bounded below by a
positive constant. Thus $h$ satisfies the uniform
sector estimate required in that proposition.
The construction of the local matching function
$\widehat D(a,\lambda,q,p)$ uses only the reference
profile, its positive frequency and the hypotheses on
the local nonlinearity; it does not require the
global shooting hypothesis $(H)$ for the nearby
parameters. Hence $\widehat D$ is jointly real
analytic on an open neighborhood of
$(a_0,\lambda_0,q_0,6)$.
By Theorem~\ref{th:graph},
\[
 \widehat D_\lambda(a_0,\lambda_0,q_0,6)<0.
\]
The analytic implicit function theorem gives a
local real-analytic frequency function of $(a,q,p)$
on an open neighborhood of $(a_0,q_0,6)$.
For $p\le6$, uniqueness at a prescribed central
value in Theorem~\ref{th:graph} identifies this
function with $\ell(a;q,p)$. 
In particular, $\ell(a;q,6)=\ell_q(a)$.
By a finite covering argument,
\begin{equation}\label{eq:compact-height-convergence}
 \lim_{\substack{(q,p)\to(q_0,6)\\p\le6}}
 \|\partial_a\ell(\cdot;q,p)-\ell_{q_0}'\|_{C(I)}
 =0
\end{equation}
for every compact interval $I\subset(0,\infty)$.

Set
\[
 \lambda_b=\frac{3\pi^2}{64},
 \qquad
 \kappa_b=\sqrt{\lambda_b}=\frac{\sqrt3\pi}{8}.
\]
The proof of Theorem~\ref{thm:doublecritical} relies
on a differentiable asymptotic expansion of $\ell_q$
at large central values, uniform with respect to $q$
in a neighbourhood of four.

Related critical perturbation and profile asymptotics
are studied in~\cite{CG2020,MM2023}. The differentiability
and uniformity in $q$ of the expansion below are needed
here to count the stationary points of $\ell_q$, rather
than only to determine its limiting value.

\subsection{Uniform matching near the critical exponent pair}

We treat the critical and subcritical double-power problems
in a common rescaling. Set
\[
\begin{aligned}
 &d=6-p,\qquad e=4-q,\qquad
 \eta=a^{q-p},\qquad s=a^{(p-2)/2}r,\\
 &w(s)=a^{-1}u_a(r),\qquad V=sw,\qquad
 \tau=a^{-(p-2)/2}\sqrt{\ell(a;q,p)}.
\end{aligned}
\]
The critical problem corresponds to $d=0$ and
$\ell(a;q,6)=\ell_q(a)$.
The rescaled problem reads
\begin{equation}\label{eq:double-subcritical-rescaled}
 \begin{cases}
 -V''+\tau^2V
 =s^{2-p}V^{p-1}+\eta s^{2-q}V^{q-1},
 &s>0,\\
 V(0)=0,\quad V'(0)=1,\\
 V(s)>0,\quad V(s)\to0,&s\to\infty.
 \end{cases}
\end{equation}
Let
\[
 w_0(s)=\left(1+\frac{s^2}{3}\right)^{-1/2},
 \qquad V_0(s)=sw_0(s).
\]
For $j>3$, define
\[
 I_j=\int_0^\infty s^2w_0^j\,ds,\qquad
 c_q=\frac{(6-q)I_q}{3q}.
\]
In particular,
\[
 I_4=\frac{3\sqrt3\pi}{4},\qquad
 c_4=\kappa_b.
\]
We also set
\[
c_*:=\frac{I_6}{18}
 =\frac{\sqrt3\pi}{96}
 =\frac{\kappa_b}{12}.
 \]

\begin{lemma}\label{lem:double-subcritical-matching}
Let $|q-4|\le1/8$, $d\ge0$ and $\eta>0$, and set
\[
 \chi=d+\eta,\qquad \rho=\frac d\chi.
\]
For all sufficiently small $\chi>0$,
\[
 \tau=\chi k_*(\chi,\rho,q).
\]
Moreover, with $\mathscr D_\chi=\chi\partial_\chi$,
\begin{equation}\label{eq:double-subcritical-matching-estimate}
 \mathscr D_\chi^i\partial_\rho^j\partial_q^h
 \bigl(k_*-(1-\rho)c_q-\rho c_*\bigr)
 =O(\chi^{3/4}),
 \qquad i+j+h\le4,
\end{equation}
uniformly for $\rho\in[0,1)$ and $|q-4|\le1/8$,
with one-sided derivatives at $\rho=0$.
\end{lemma}

\begin{proof}
Write
\[
 p=6-\rho\chi,\qquad
 \eta=(1-\rho)\chi,\qquad \tau=\chi K,
\]
where $K$ belongs to a fixed compact interval
$\mathcal I\subset(0,\infty)$ containing
\[
 \bigl\{(1-\rho)c_q+\rho c_*:
 \rho\in[0,1],\ |q-4|\le1/8\bigr\}
\]
in its interior. The notation $O_{m,R}(\chi^\alpha)$
refers to estimates under any product of at most
$m$ of the operators
$\mathscr D_\chi,\partial_\rho,\partial_q,\partial_K$,
uniformly in the prescribed parameter ranges.

\medskip
\textit{Step 1: Interior and exterior estimates}

Fix $R>1$ sufficiently large.
By smooth parameter dependence for the Volterra
equation
\[
 w(s)=1+\int_0^s t^{-2}\int_0^t
 r^2(\tau^2w-w^{p-1}-\eta w^{q-1})\,dr\,dt,
\]
obtained by local contraction and continuation
on $[0,R]$, the regular interior solution satisfies
\begin{equation}\label{eq:matching-interior-estimate}
 w_{\rm in}-w_0=O_{4,R}(\chi)
 \qquad\text{in }C^1([0,R]).
\end{equation}

Set $V_{\rm in}=sw_{\rm in}$ and
$V_{\rm out}(s)=e^{-\tau(s-R)}Z(s)$, $s\ge R$.
The exterior problem is equivalent to
\begin{equation}\label{eq:double-subcritical-exterior}
 Z(s)=V_{\rm in}(R)+\int_R^\infty
 \left[
 A_{\tau,p}(s,t)t^{2-p}Z^{p-1}
 +\eta A_{\tau,q}(s,t)t^{2-q}Z^{q-1}
 \right]\,dt,
\end{equation}
where
\[
 \begin{aligned}
 K_\tau(s,t)
 &=\int_0^{\min(s,t)-R}
 e^{-2\tau(x+(t-s)_+)}\,dx,\\
 A_{\tau,j}(s,t)
 &=K_\tau(s,t)e^{-(j-2)\tau(t-R)}.
 \end{aligned}
\]
For $j\in[31/8,6]$ and nonnegative integers $i,h$,
direct differentiation yields
\begin{align}
 |(\tau\partial_\tau)^i\partial_j^h
 A_{\tau,j}(s,t)|
 &\le C_{i,h}\min(s,t,\tau^{-1}),
 \label{eq:critical-kernel-estimates}\\
 |(\tau\partial_\tau)^i\partial_j^h
 (A_{\tau,j}-K_0)(s,t)|
 &\le C_{i,h}\min(t,\tau t^2).
 \notag
\end{align}

Let $\mathcal T_\theta$ denote the right-hand side
of \eqref{eq:double-subcritical-exterior},
where $\theta=(\chi,\rho,q,K)$, and set
\[
 \mathcal B=
 \left\{Z\in C_b([R,\infty)):
 \|Z-\sqrt3\|_\infty\le\frac{\sqrt3}{2}\right\}.
\]
Since $\tau\asymp\chi$, $\eta\le\chi$ and $p\ge11/2$
for small $\chi$, the Lipschitz constant of
$\mathcal T_\theta$ on $\mathcal B$ is bounded by
\[
 C\int_R^\infty t^{3-p}\,dt
 +C\chi\int_R^\infty
 \min(t,\tau^{-1})t^{2-q}\,dt.
\]
More generally, for every fixed integer $m\ge0$,
\begin{equation}\label{eq:matching-lower-power-estimate}
 \chi\int_R^\infty
 \min(t,\tau^{-1})t^{2-q}(1+|\ln t|^m) dt  \le
 C_{m,R}\chi^{7/8}(1+|\ln\chi|^{m+1})
 =O_R(\chi^{3/4}).
\end{equation}
For sufficiently large $R$ and sufficiently small
$\chi$, \eqref{eq:matching-interior-estimate},
\eqref{eq:matching-lower-power-estimate} and
$V_0(R)\to\sqrt3$ imply that $\mathcal T_\theta$
maps $\mathcal B$ into itself and has Lipschitz
constant at most $1/2$.

By \eqref{eq:critical-kernel-estimates} and
\eqref{eq:matching-lower-power-estimate},
\[
 \eta\int_R^\infty
 A_{\tau,q}(s,t)t^{2-q}Z(t)^{q-1}\,dt
 =O_{4,R}(\chi^{3/4})
 \quad\text{in }C_b([R,\infty)),
\]
uniformly in $Z\in\mathcal B$, with parameter
derivatives taken at fixed $Z$. Since $6-p=\rho\chi$, by the mean value theorem
and \eqref{eq:critical-kernel-estimates},
\[
 \int_R^\infty A_{\tau,p}(s,t)
 \left(t^{2-p}V_0^{p-1}-t^{-4}V_0^5\right)dt=
 O_{4,R}\left(
 \chi\int_R^\infty
 t^{3-p}(1+|\ln t|^5)\,dt
 \right)
 =O_{4,R}(\chi).
\]
Moreover, by \eqref{eq:critical-kernel-estimates},
\[
 \int_R^\infty
 (A_{\tau,p}(s,t)-K_0(s,t))
 t^{-4}V_0^5dt =
 O_{4,R}\left(
 \tau\int_R^\infty t^{-2}\,dt
 \right)
 =O_{4,R}(\chi).
\]
Thus
\[
 \mathcal T_\theta(V_0)-V_0
 =O_{4,R}(\chi^{3/4})
 \qquad\text{in }C_b([R,\infty)),
\]
and the required mixed parameter and Fr\'echet
derivatives of $\mathcal T_\theta$ are uniformly
bounded on $\mathcal B$.

By the uniform contraction theorem
\cite[Theorem~1.174]{Chicone},
the unique fixed point $Z$ is of class $C^4$
with respect to the parameters for $\chi>0$.
Setting $U=Z-V_0$, the contraction estimate implies
\[
 \|U\|_\infty
 \le2\|\mathcal T_\theta(V_0)-V_0\|_\infty.
\]
For any product $P$ of at most four parameter
differential operators,
\begin{equation}\label{eq:matching-differentiated-fixed-point}
 (I-D_Z\mathcal T_\theta(Z))PU
 =
 P(\mathcal T_\theta(V_0)-V_0)+\mathcal R_P,
\end{equation}
where $\mathcal R_P$ contains lower-order
derivatives of $U$ and differences of parameter
derivatives of $\mathcal T_\theta$ at $Z$ and $V_0$.
Since
\[
 \|(I-D_Z\mathcal T_\theta(Z))^{-1}\|\le2,
\]
the uniform mixed derivative bounds and induction
on the order of $P$ imply
\begin{equation}\label{eq:double-subcritical-exterior-estimate}
 Z-V_0=O_{4,R}(\chi^{3/4})
 \qquad\text{in }C_b([R,\infty)).
\end{equation}
The estimates are uniform as $\rho\uparrow1$ and
extend to the one-sided derivatives at $\rho=0$.

\medskip
\textit{Step 2: Moment estimates}

Define
\[
 V(s)=
 \begin{cases}
 V_{\rm in}(s),&0\le s\le R,\\
 V_{\rm out}(s),&s\ge R,
 \end{cases}
\]
and set
\[
 T=2\tau\int_0^\infty V^2\,ds,\qquad
 J_j=\int_0^\infty s^{2-j}V^j\,ds,
 \qquad j=p,q.
\]
By \eqref{eq:matching-interior-estimate},
\eqref{eq:double-subcritical-exterior-estimate}
and
\[
 \int_R^\infty t^{2-j}(1+|\ln t|^4)
 \min(1,\tau t)\,dt
 =O_R(\chi^{3/4}),
\]
we have
\[
 J_j-I_j=O_{4,R}(\chi^{3/4}),
 \qquad j=p,q.
\]
Moreover, $I_p-I_6=O_{4,R}(\chi)$.

For $T$, we write
\[
\begin{aligned}
 T-3={}&2\tau\int_0^R V_{\rm in}^2\,ds\\
 &+2\tau\int_R^\infty e^{-2\tau(s-R)}
 (Z^2-V_0^2)\,ds\\
 &+2\tau\int_R^\infty e^{-2\tau(s-R)}
 (V_0^2-3)\,ds.
\end{aligned}
\]
For any product $P$ of at most four parameter
differential operators,
\[
 |P(2\tau e^{-2\tau(s-R)})|
 \le C\tau(1+\tau(s-R))^4e^{-2\tau(s-R)}.
\]
The right-hand side is bounded in $L^1(R,\infty)$
and is pointwise $O(\tau)$. Thus
\eqref{eq:matching-interior-estimate},
\eqref{eq:double-subcritical-exterior-estimate}
and $V_0^2-3=O(s^{-2})$ imply
\begin{equation}\label{eq:double-subcritical-moments}
 \begin{gathered}
 T=3+O_{4,R}(\chi^{3/4}),\\
 J_p=I_6+O_{4,R}(\chi^{3/4}),\qquad
 J_q=I_q+O_{4,R}(\chi^{3/4}).
 \end{gathered}
\end{equation}

\medskip
\textit{Step 3: Matching condition}

Set
\[
 \mathcal P(s)
 =s(V'^2-\tau^2V^2)-VV'
 +\frac2p s^{3-p}V^p
 +\frac{2\eta}{q}s^{3-q}V^q.
\]
By \eqref{eq:double-subcritical-rescaled},
\[
 \mathcal P'
 =-2\tau^2V^2
 +\frac{d}{p}s^{2-p}V^p
 +\eta\frac{6-q}{q}s^{2-q}V^q
\]
on $(0,R)\cup(R,\infty)$.
Differentiating \eqref{eq:double-subcritical-exterior}
with respect to $s$, we have
\[
 Z'(s)=\int_s^\infty e^{-2\tau(t-s)}
 \bigl[
 t^{2-p}e^{-(p-2)\tau(t-R)}Z^{p-1}+\eta t^{2-q}e^{-(q-2)\tau(t-R)}
 Z^{q-1}\bigr]\,dt.
\]
In particular, $Z'$ is bounded.
Since $\mathcal P(0)=\mathcal P(\infty)=0$,
integration and \eqref{eq:double-subcritical-moments}
yield
\begin{equation}\label{eq:double-subcritical-jump}
\begin{aligned}
 \frac{\mathcal P(R^-)-\mathcal P(R^+)}{3\chi}
 &=\frac13\left(
 -KT+\frac{\rho}{p}J_p
 +(1-\rho)\frac{6-q}{q}J_q\right)\\
 &=(1-\rho)c_q+\rho c_*-K
 +O_{4,R}(\chi^{3/4}).
\end{aligned}
\end{equation}
By continuity of $V$ at $R$,
\[
 \mathcal P(R^-)-\mathcal P(R^+)
 =[R(V_{\rm in}'(R)+V_{\rm out}'(R))-V(R)][V_{\rm in}'(R)-V_{\rm out}'(R)].
\]
By \eqref{eq:matching-interior-estimate},
\eqref{eq:double-subcritical-exterior-estimate}
and the integral representation of $Z'$,
the first factor converges uniformly to
\[
 2RV_0'(R)-V_0(R)<0.
\]
Hence the vanishing of the jump is equivalent to
$V_{\rm in}'(R)=V_{\rm out}'(R)$.

By \eqref{eq:double-subcritical-jump},
the normalized jump has opposite signs at the
endpoints of $\mathcal I$, and its $K$-derivative
is $-1+O(\chi^{3/4})$. Consequently, there exists
a unique matching root $K=k_*(\chi,\rho,q)$
in $\mathcal I$.

Set $k_0=(1-\rho)c_q+\rho c_*$.
The matching equation reads
\[
 k_*-k_0=E(\chi,\rho,q,k_*),
 \qquad E=O_{4,R}(\chi^{3/4}).
\]
Since $|1-E_K|\ge1/2$ and the derivatives of $k_0$
through order four are uniformly bounded,
successive implicit differentiation yields
\eqref{eq:double-subcritical-matching-estimate}.

By \eqref{eq:matching-interior-estimate} and
$Z\in\mathcal B$, the matched solution is positive
and exponentially decaying. Rescaling yields
a positive radial $H^1$ solution with central
value $a=\eta^{-1/(p-q)}$.
The identification of its frequency with
$\ell(a;q,p)$ follows from Theorem~\ref{th:graph}.
\end{proof}

\begin{lemma}\label{lem:critical-uniform-expansion}
Assume $p=6$. There exists $\eta_0>0$ such that,
for $|q-4|\le1/8$ and $0<\eta<\eta_0$,
\[
 \tau=\eta k(\eta,q).
\]
Setting $\mathscr D=\eta\partial_\eta$, we have
\begin{equation}\label{eq:critical-coarse-expansion}
 \mathscr D^j\partial_q^i
 \bigl(k(\eta,q)-c_q\bigr)
 =O(\eta^{3/4}),
 \qquad 0\le j\le3,\quad 0\le i\le1.
\end{equation}
Moreover, with $L_\eta=\ln(1/\eta)$,
\begin{equation}\label{eq:critical-sharp-expansion}
 \mathscr D^j
 \left(k(\eta,q)-c_q+12\kappa_b\eta L_\eta\right)
 =O\bigl(\eta+|q-4|\eta^{3/4}\bigr),
 \qquad 0\le j\le3.
\end{equation}
All estimates are uniform for $|q-4|\le1/8$.
\end{lemma}

\begin{proof}
The representation and
\eqref{eq:critical-coarse-expansion} follow from
Lemma~\ref{lem:double-subcritical-matching}
with $\rho=0$. We retain the notation of its proof,
with $\chi=\eta$, $K=k$ and $\tau=\eta k$.
Here $O_{m,R}$ refers to estimates under any
product of at most $m$ of the operators
$\mathscr D$ and $\partial_k$.

By \eqref{eq:double-subcritical-jump},
the matching equation is
\begin{equation}\label{eq:critical-matching-equation}
 \mathcal F(\eta,k,q)
 :=\frac13\left(\frac{6-q}{q}J_q-kT\right)=0.
\end{equation}

\medskip
\textit{Step 1: Exterior expansion
at $q=4$}

We claim that
\begin{equation}\label{eq:critical-exterior-log-expansion}
 Z(s)=V_0(s)+3\sqrt3\eta
 \ln\frac{s}{1+\tau s}+O_{3,R}(\eta)
\end{equation}
uniformly for $s\ge R$.

Consider the weighted norm
\[
 \|f\|_{\ln}
 =\sup_{s\ge R}\frac{|f(s)|}{1+\ln s}.
\]
By \eqref{eq:critical-kernel-estimates},
the Lipschitz constant of $\mathcal T_{\eta,k,4}$
on $\mathcal B$ with respect to this norm
is bounded by
\[
 C\int_R^\infty t^{-3}(1+\ln t)\,dt
 +C\eta(1+\ln^2(1/\tau)),
\]
and hence is at most $1/2$ for large $R$
and small $\eta$.

Moreover, by \eqref{eq:critical-kernel-estimates},
\[
 \int_R^\infty
 (A_{\tau,6}-K_0)t^{-4}V_0^5\,dt
 =O_{3,R}(\eta)
\]
uniformly for $s\ge R$. Since
\[
 \int_R^\infty\min(s,t)t^{-2}\,dt
 =1+\ln\frac{s}{R},
\]
it follows from
\eqref{eq:matching-interior-estimate} that
\[
 \mathcal T_{\eta,k,4}(V_0)-V_0
 =O_{3,R}(\eta)
 \quad\text{with respect to }\|\cdot\|_{\ln}.
\]
The mixed derivative bounds remain valid when
one factor is estimated in the weighted norm
and the remaining factors in the uniform norm.
Thus \eqref{eq:matching-differentiated-fixed-point}
and \eqref{eq:double-subcritical-exterior-estimate}
imply, by induction,
\begin{equation}\label{eq:critical-log-norm-bound}
 \|\mathscr D^\alpha\partial_k^\beta
 (Z-V_0)\|_{\ln}\le C_R\eta,
 \qquad \alpha+\beta\le3.
\end{equation}

By \eqref{eq:critical-log-norm-bound},
\[
 Z(t)-V_0(t)
 =O_{3,R}\bigl(\eta(1+\ln t)\bigr).
\]
Consequently,
\[
 \int_R^\infty t^{-4}
 (A_{\tau,6}Z^5-K_0V_0^5)\,dt=
 O_{3,R}\left(
 \eta+\eta\int_R^\infty
 t^{-3}(1+\ln t)\,dt\right)
 =O_{3,R}(\eta).
\]
Similarly, since $V_0(t)=\sqrt3+O(t^{-2})$,
\[
 Z(t)^3-3\sqrt3
 =O(t^{-2})
 +O_{3,R}\bigl(\eta(1+\ln t)\bigr),
\]
and hence
\[
\begin{aligned}
 &\eta\int_R^\infty A_{\tau,4}t^{-2}
 (Z^3-3\sqrt3)\,dt\\
 &\qquad=
 O_{3,R}\left(
 \eta\int_R^\infty\min(t,\tau^{-1})t^{-2}
 [t^{-2}+\eta(1+\ln t)]\,dt\right)\\
 &\qquad=O_{3,R}(\eta).
\end{aligned}
\]
By \eqref{eq:double-subcritical-exterior},
\[
 Z(s)-V_0(s)
 =3\sqrt3\eta\int_R^\infty
 A_{\tau,4}(s,t)t^{-2}\,dt+O_{3,R}(\eta).
\]

Set $s_0=\min(s,\tau^{-1})$. For $R\le t\le s_0$,
\[
 A_{\tau,4}(s,t)=t-R+O(\tau t^2),
\]
whereas $|A_{\tau,4}(s,t)|\le Cs_0$ for $t\ge s_0$.
Thus
\[
\begin{aligned}
 \int_R^\infty A_{\tau,4}(s,t)t^{-2}\,dt
 &=\int_R^{s_0}(t-R)t^{-2}\,dt+O_R(1)\\
 &=\ln\frac{s}{1+\tau s}+O_R(1).
\end{aligned}
\]
Furthermore, for $1\le j\le3$,
\[
 |(\tau\partial_\tau)^j A_{\tau,4}(s,t)|
 \le
 \begin{cases}
 C_j\tau t^2,&R\le t\le s_0,\\
 C_js_0,&t\ge s_0.
 \end{cases}
\]
Consequently,
\[
 \left|(\tau\partial_\tau)^j
 \int_R^\infty A_{\tau,4}(s,t)t^{-2}\,dt\right|
 \le C_j,
\]
while
\[
 \left|(\tau\partial_\tau)^j
 \ln\frac{s}{1+\tau s}\right|\le C_j.
\]
Since $\tau=\eta k$ and $k\in\mathcal I$,
\[
 \int_R^\infty A_{\tau,4}(s,t)t^{-2}\,dt
 =\ln\frac{s}{1+\tau s}+O_{3,R}(1).
\]
This proves \eqref{eq:critical-exterior-log-expansion}.

\medskip
\textit{Step 2: Refined moment estimates}

By \eqref{eq:matching-interior-estimate},
\eqref{eq:critical-log-norm-bound} and
$V_0^4=9+O(s^{-2})$,
\[
 J_4-I_4
 =9\int_R^\infty s^{-2}
 (e^{-4\tau(s-R)}-1)\,ds+O_{3,R}(\eta).
\]
Integration by parts yields
\[
 \int_R^\infty s^{-2}
 (e^{-4\tau(s-R)}-1)\,ds
 =-4\tau e^{4\tau R}
 \int_{4\tau R}^\infty\frac{e^{-x}}x\,dx.
\]
Since the function
\[
 z\mapsto
 \int_z^\infty\frac{e^{-x}}x\,dx+\ln z
\]
extends smoothly to $z=0$, we obtain
\begin{equation}\label{eq:critical-J4-expansion}
 J_4=I_4-36\tau L_\eta+O_{3,R}(\eta).
\end{equation}

By \eqref{eq:critical-exterior-log-expansion}
and $V_0(s)=\sqrt3+O(s^{-2})$,
\[
 Z(s)^2=V_0(s)^2
 +18\eta\ln\frac{s}{1+\tau s}
 +O_{3,R}(\eta).
\]
Moreover,
\[
\begin{aligned}
 &2\tau\int_R^\infty e^{-2\tau(s-R)}
 \ln\frac{s}{1+\tau s}\,ds\\
 &\qquad=\ln(1/\tau)
 +2e^{2\tau R}\int_{\tau R}^\infty
 e^{-2x}\ln\frac{x}{1+x}\,dx\\
 &\qquad=L_\eta+O_{3,R}(1),
\end{aligned}
\]
where the differentiated lower-endpoint terms
are $O_R(\tau(1+|\ln\tau|))$.
Together with
\eqref{eq:matching-interior-estimate}
and $V_0^2-3=O(s^{-2})$, this implies
\begin{equation}\label{eq:critical-mass-expansion}
 T=3+18\eta L_\eta+O_{3,R}(\eta).
\end{equation}

\medskip
\textit{Step 3: Refined matching equation}

Substituting \eqref{eq:critical-J4-expansion}
and \eqref{eq:critical-mass-expansion} into
\eqref{eq:critical-matching-equation}, we have
\[
 \mathcal F(\eta,k,4)
 =\frac{J_4}{6}-\frac{kT}{3}=\kappa_b-k-12k\eta L_\eta+O_{3,R}(\eta).
\]
By \eqref{eq:critical-coarse-expansion},
the logarithmic derivatives of $k(\eta,4)$
through order three are bounded.
Since $\mathcal F(\eta,k(\eta,4),4)=0$,
the chain rule yields
\[
 k(\eta,4)(1+12\eta L_\eta)
 =\kappa_b+O_3(\eta).
\]
Using $(\eta L_\eta)^2=O_3(\eta)$, we obtain
\begin{equation}\label{eq:critical-k-at-four}
 k(\eta,4)
 =\kappa_b-12\kappa_b\eta L_\eta+O_3(\eta).
\end{equation}
Finally, \eqref{eq:critical-coarse-expansion}
and the mean value theorem imply
\[
\mathscr D^j
 \bigl[(k(\eta,q)-c_q)-(k(\eta,4)-c_4)\bigr]=O(|q-4|\eta^{3/4}),
 \qquad 0\le j\le3.
\]
The assertion follows from
\eqref{eq:critical-k-at-four}.
\end{proof}

\subsection{Uniqueness of the critical point of $\ell_q$}

We now apply Lemma~\ref{lem:critical-uniform-expansion}
to determine the number and nature of the stationary
points of $\ell_q$ for $q<4$ sufficiently close to four.

\begin{lemma}\label{lem:critical-unique-maximum}
There exists $\delta>0$ such that, for every
$q\in(4-\delta,4)$, the frequency function $\ell_q$
has exactly one stationary point $a_*(q)$.
Moreover,
\[
 \ell_q'(a)>0\quad\text{if }0<a<a_*(q),
 \qquad
 \ell_q'(a)<0\quad\text{if }a>a_*(q),
\]
and
\[
 \ell_q''(a_*(q))<0.
\]
As $q\uparrow4$, we have
\begin{equation}\label{eq:critical-max-height}
 a_*(q)^2
 \sim\frac{24}{4-q}\ln\frac1{4-q},
\end{equation}
and
\begin{equation}\label{eq:critical-max-frequency}
 \lambda_b-\ell_q(a_*(q))
 \sim\lambda_b(4-q)\ln\frac1{4-q}.
\end{equation}
\end{lemma}

\begin{proof}
\textit{Step 1. Reduction to large central values.}

By Theorem~\ref{th:free7},
\[
 \ell_4'(a)>0\qquad(a>0).
\]
The joint analyticity of $(a,q)\mapsto\ell_q(a)$ yields
\[
 \ell_q'\rightarrow\ell_4'
 \quad\text{locally uniformly on }(0,\infty)
 \qquad\text{as }q\to4.
\]
Hence $\ell_q'>0$ on every compact subinterval of
$(0,\infty)$ for $q$ sufficiently close to four.

For $a_k\to0$ and $q_k\to4$, the unit-height rescaling
has nonlinearity
\[
 g_k(t)=|t|^{q_k-2}t+a_k^{6-q_k}|t|^4t
 \rightarrow t^3
 \quad\text{in }C^1_{\rm loc}(\R).
\]
Lemma~\ref{lem:pure-power-spectral-limit} and
Theorem~\ref{th:graph}\textup{(ii)} imply
$\ell_{q_k}'(a_k)>0$ for all sufficiently large $k$,
so positivity holds uniformly near $a=0$.

Combining this result with the local uniform convergence
of $\ell_q'$ to $\ell_4'$, we conclude that, for every
$A>0$, there exists $\delta_A>0$ such that
\[
 \ell_q'(a)>0
 \qquad\text{for }0<a\le A,\quad |q-4|<\delta_A.
\]
Consequently, if $q_k\uparrow4$ and
$\ell_{q_k}'(a_k)=0$, then necessarily $a_k\to\infty$.
Recalling that $\eta=a^{q-6}$, we may therefore
restrict the subsequent analysis to $0<\eta<\eta_0$,
where $\eta_0>0$ is sufficiently small and fixed.

\medskip
\textit{Step 2: Existence and uniqueness of the
stationary point}

Set
\[
 e=4-q>0,\qquad
 \alpha=\frac{2}{6-q}=\frac{2}{2+e}.
\]
Recalling that $\eta=a^{q-6}$ and $\tau=\eta k(\eta,q)$,
we have
\[
 \sqrt{\ell_q(a)}
 =a^2\tau
 =\eta^{1-\alpha}k(\eta,q).
\]
Define
\[
 \mathcal G(\eta,e)
 =(1-\alpha)k(\eta,4-e)
  +\mathscr Dk(\eta,4-e).
\]
Since
\[
 \frac{d\eta}{da}=-\frac{6-q}{a}\eta,
\]
we have
\begin{equation}\label{eq:critical-slope-sign}
 \frac{d}{da}\sqrt{\ell_q(a)}
 =
 -\frac{6-q}{a}\eta^{1-\alpha}
       \mathcal G(\eta,e).
\end{equation}
In particular,
\[
 \operatorname{sgn}\ell_q'(a)
 =-\operatorname{sgn}\mathcal G(\eta,e).
\]

By \eqref{eq:critical-sharp-expansion},
\[
\begin{aligned}
 k(\eta,q)
 &=c_q-12\kappa_b\eta L_\eta
   +O\bigl(\eta+e\eta^{3/4}\bigr),\\
 \mathscr Dk(\eta,q)
 &=-12\kappa_b\eta(L_\eta-1)
   +O\bigl(\eta+e\eta^{3/4}\bigr),\\
 \mathscr D^2k(\eta,q)
 &=-12\kappa_b\eta(L_\eta-2)
   +O\bigl(\eta+e\eta^{3/4}\bigr).
\end{aligned}
\]
Since
\[
 1-\alpha=\frac{e}{2+e}
        =\frac{e}{2}+O(e^2),
 \qquad
 c_q=\kappa_b+O(e),
\]
and $\eta L_\eta=O(\eta^{3/4})$, substitution into
the definition of $\mathcal G$ yields
\begin{equation}\label{eq:critical-turning-function}
 \mathcal G(\eta,e)
 =
 \kappa_b\left(
 \frac{e}{2}-12\eta L_\eta\right)
 +O\bigl(e^2+\eta
                  +e\eta^{3/4}\bigr).
\end{equation}
Similarly, using
\[
 \mathscr D\mathcal G
 =(1-\alpha)\mathscr Dk+\mathscr D^2k,
\]
we obtain
\begin{equation}\label{eq:critical-turning-derivative}
 \mathscr D\mathcal G(\eta,e)
 =
 -12\kappa_b\eta L_\eta
 +O\bigl(\eta+e\eta^{3/4}\bigr).
\end{equation}
Both estimates are uniform for sufficiently small
$\eta>0$ and $e\ge0$.

For every fixed sufficiently small $e>0$,
\eqref{eq:critical-coarse-expansion} implies
\[
 \lim_{\eta\downarrow0}\mathcal G(\eta,e)
 =(1-\alpha)c_{4-e}>0.
\]
On the other hand, at $e=0$,
\eqref{eq:critical-turning-function} yields
\[
 \mathcal G(\eta,0)
 =-12\kappa_b\eta L_\eta+O(\eta)<0
\]
for all sufficiently small $\eta>0$.
Fix $\eta_0>0$ sufficiently small. By continuity
with respect to $e$, there exists $\delta>0$
such that
\[
 \mathcal G(\eta_0,e)<0
 \qquad(0<e<\delta).
\]
Hence, for every $e\in(0,\delta)$,
the function $\mathcal G(\cdot,e)$ has
at least one zero in $(0,\eta_0)$.

Let $\eta_*$ be any such zero.
By \eqref{eq:critical-slope-sign}, the corresponding
central value
\[
 a=\eta_*^{-1/(2+e)}
\]
is a stationary point of $\ell_{4-e}$.
By Step~1,
\[
 \eta_*\to0\qquad\text{as }e\downarrow0.
\]
Since
\[
 e^2+\eta_*+e\eta_*^{3/4}
 =o\bigl(e+\eta_*L_{\eta_*}\bigr),
\]
the identity $\mathcal G(\eta_*,e)=0$
and \eqref{eq:critical-turning-function} yield
\[
 \frac{e}{2}-12\eta_*L_{\eta_*}
 =o\bigl(e+\eta_*L_{\eta_*}\bigr).
\]
Consequently,
\begin{equation}\label{eq:critical-turning-scale}
 \eta_*L_{\eta_*}\sim\frac{e}{24}
 \qquad\text{as }e\downarrow0.
\end{equation}
In particular,
\[
 \eta_*+e\eta_*^{3/4}
 =o(\eta_*L_{\eta_*}).
\]
Substituting these estimates into
\eqref{eq:critical-turning-derivative}, we obtain
\[
 \mathscr D\mathcal G(\eta_*,e)
 \sim-12\kappa_b\eta_*L_{\eta_*}
 \sim-\frac{\kappa_b}{2}e.
\]
Since this asymptotic relation holds along every
sequence of zeros with $e\downarrow0$,
decreasing $\delta$ if necessary, we have
\[
 \partial_\eta\mathcal G(\eta_*,e)
 =\eta_*^{-1}\mathscr D\mathcal G(\eta_*,e)
 <0
\]
at every zero $\eta_*\in(0,\eta_0)$ of
$\mathcal G(\cdot,e)$, for every
$e\in(0,\delta)$.

Thus all zeros of $\mathcal G(\cdot,e)$
are simple, and the function changes sign from
positive to negative at each zero.
For fixed $e\in(0,\delta)$, the positivity
near $\eta=0$ and the negativity at $\eta=\eta_0$
imply that all zeros lie in a compact subinterval
of $(0,\eta_0)$. Since they are isolated, there
are only finitely many. If two consecutive zeros
existed, $\mathcal G$ would be negative immediately
to the right of the first and positive immediately
to the left of the second, contradicting the absence
of zeros between them.

Therefore, $\mathcal G(\cdot,e)$ has exactly
one zero $\eta_*(e)$ in $(0,\eta_0)$, and
\[
 \begin{cases}
 \mathcal G(\eta,e)>0,
       &0<\eta<\eta_*(e),\\
 \mathcal G(\eta,e)<0,
       &\eta_*(e)<\eta<\eta_0.
 \end{cases}
\]
Set
\[
 a_*(q)=\bigl(\eta_*(4-q)\bigr)^{-1/(6-q)}.
\]
Since $\eta=a^{q-6}$ is strictly decreasing in $a$,
\eqref{eq:critical-slope-sign} and Step~1 imply
\[
 \ell_q'(a)>0\qquad(0<a<a_*(q)),
\]
and
\[
 \ell_q'(a)<0\qquad(a>a_*(q)).
\]
Hence $a_*(q)$ is the unique stationary point and
the unique global maximiser of $\ell_q$.

Finally, differentiating \eqref{eq:critical-slope-sign}
at $a=a_*(q)$ and using
$\mathcal G(\eta_*,e)=0$, we obtain
\[
 \left.
 \frac{d^2}{da^2}\sqrt{\ell_q(a)}
 \right|_{a=a_*(q)}
 =
 \frac{(6-q)^2}{a_*(q)^2}
 \eta_*^{1-\alpha}
 \mathscr D\mathcal G(\eta_*,e).
\]
Since $\ell_q'(a_*(q))=0$,
\[
 \ell_q''(a_*(q))
 =
 2\sqrt{\ell_q(a_*(q))}
 \frac{(6-q)^2}{a_*(q)^2}
 \eta_*^{1-\alpha}
 \mathscr D\mathcal G(\eta_*,e)<0.
\]

\medskip
\textit{Step 3: Asymptotic behaviour of the
maximum point and the maximal frequency}

By \eqref{eq:critical-turning-scale},
\[
 \eta_*\ln\frac1{\eta_*}\sim\frac{e}{24}
 \qquad\text{as }e\downarrow0.
\]
Taking logarithms, we obtain
\[
 \ln\frac1{\eta_*}
 -\ln\ln\frac1{\eta_*}
 =
 \ln\frac{24}{e}+o(1).
\]
Since $\eta_*\to0$, it follows that
\[
 \ln\frac1{\eta_*}\sim\ln\frac1{e},
 \qquad
 \eta_*\sim
 \frac{e}{24\ln(1/e)}.
\]
Recalling that
\[
 a_*(q)^2
 =\eta_*^{-2/(2+e)}
 =\eta_*^{-1}
 \exp\left(
 -\frac{e}{2+e}
 \ln\frac1{\eta_*}\right),
\]
and using
\[
 e\ln\frac1{\eta_*}\rightarrow0,
\]
we conclude that
\[
 a_*(q)^2
 \sim\eta_*^{-1}
 \sim\frac{24}{e}\ln\frac1{e}.
\]
Since $e=4-q$, this proves
\eqref{eq:critical-max-height}.

We next determine the asymptotic behaviour of the
maximal frequency
\[
 \lambda_1(q)=\ell_q(a_*(q)).
\]
By \eqref{eq:critical-sharp-expansion} and
\eqref{eq:critical-turning-scale},
\[
 k(\eta_*,q) =c_q-12\kappa_b\eta_*L_{\eta_*}
   +O\bigl(\eta_*+e\eta_*^{3/4}\bigr) =\kappa_b+O(e).
\]
Since
\[
 \sqrt{\lambda_1(q)}
 =\eta_*^{1-\alpha}k(\eta_*,q),
 \qquad
 \lambda_b=\kappa_b^2,
\]
we have
\begin{align*}
 \ln\frac{\lambda_1(q)}{\lambda_b}
 &=
 2(1-\alpha)\ln\eta_*
 +2\ln\frac{k(\eta_*,q)}{\kappa_b}\\
 &=
 -\frac{2e}{2+e}
      \ln\frac1{\eta_*}
 +O(e)\\
 &\sim-e\ln\frac1{e}.
\end{align*}
In particular, $\lambda_1(q)\to\lambda_b$ as $q\uparrow4$.
Using
\[
 \ln\frac{\lambda_1(q)}{\lambda_b}
 =
 \frac{\lambda_1(q)-\lambda_b}{\lambda_b}
 +o\bigl(|\lambda_1(q)-\lambda_b|\bigr),
\]
we conclude that
\[
 \lambda_b-\lambda_1(q)
 \sim\lambda_b(4-q)\ln\frac1{4-q}.
\]
This proves \eqref{eq:critical-max-frequency}
and completes the proof.
\end{proof}

\subsection{Proof of Theorem~\ref{thm:doublecritical}}

\begin{proof}[Proof of Theorem~\ref{thm:doublecritical}]
Let $\delta>0$ be given by
Lemma~\ref{lem:critical-unique-maximum}, and fix
$q\in(4-\delta,4)$.
By Theorem~\ref{th:graph},
\[
 \lim_{a\downarrow0}\ell_q(a)=0.
\]
On the other hand, by
Lemma~\ref{lem:critical-uniform-expansion},
\[
 \sqrt{\ell_q(a)}
 =a^{q-4}k(a^{q-6},q)
 \sim c_q a^{q-4}
 \qquad\text{as }a\to\infty.
\]
Since $q<4$, it follows that
\[
 \lim_{a\to\infty}\ell_q(a)=0.
\]

By Lemma~\ref{lem:critical-unique-maximum}, the function
$\ell_q$ has a unique stationary point $a_*(q)$ and
satisfies
\[
 \ell_q'(a)>0\quad(0<a<a_*(q)),\qquad
 \ell_q'(a)<0\quad(a>a_*(q)).
\]
Set
\[
 \lambda_1(q)=\ell_q(a_*(q))
             =\max_{a>0}\ell_q(a).
\]
By Theorem~\ref{th:graph} (i), the positive
radial solutions of \eqref{eq:critical-doublepower}
at frequency $\lambda$ are in one-to-one correspondence
with the elements of $\ell_q^{-1}(\lambda)$.
The strict monotonicity of $\ell_q$ on
$(0,a_*(q))$ and $(a_*(q),\infty)$, together with
the endpoint limits, yields
\[
 n_0(\lambda)=
 \begin{cases}
 2,&0<\lambda<\lambda_1(q),\\
 1,&\lambda=\lambda_1(q),\\
 0,&\lambda>\lambda_1(q).
 \end{cases}
\]

For $\lambda\in(0,\lambda_1(q))$, denote the two
positive radial solutions by $u_\lambda^{\rm low}$
and $u_\lambda^{\rm high}$, with
\[
 u_\lambda^{\rm low}(0)
 <a_*(q)
 <u_\lambda^{\rm high}(0).
\]
By \eqref{eq:critical-index-classification} and
the sign of $\ell_q'$ on the two branches, we have
\[
 \begin{aligned}
 m_{\rm rad}(u_\lambda^{\rm low})&=1,
 &\qquad \nu(u_\lambda^{\rm low})&=0,\\
 m_{\rm rad}(u_\lambda^{\rm high})&=2,
 &\qquad \nu(u_\lambda^{\rm high})&=0.
 \end{aligned}
\]
At $\lambda=\lambda_1(q)$, the unique positive
radial solution $u_*$ has central value $a_*(q)$.
Since $\ell_q'(a_*(q))=0$,
\eqref{eq:critical-index-classification} yields
\[
 m_{\rm rad}(u_*)=1,\qquad \nu(u_*)=1.
\]

It remains to determine the full Morse index and
kernel of the linearised operator
\[
 L=-\Delta+\lambda-(q-1)u^{q-2}-5u^4.
\]
By \eqref{eq:full-kernel-decomposition}, the full Morse
index equals the radial Morse index. The full kernel
has dimension three on both nondegenerate branches,
whereas at $u_*$ it is
\[
 \ker_{H^1(\R^3)}L_{u_*}
 =\operatorname{span}\left\{
 \partial_{x_1}u_*,\partial_{x_2}u_*,\partial_{x_3}u_*,
 \left.\partial_a u_a\right|_{a=a_*(q)}
 \right\}.
\]
Indeed, the last function spans the radial kernel
and is normalized to have value one at the origin.
Thus the full nullity at the maximum is four.

Finally, the asymptotic formulae for $a_*(q)$
and $\lambda_1(q)$ follow from
\eqref{eq:critical-max-height} and
\eqref{eq:critical-max-frequency}.
\end{proof}

\section{The multiplicity threshold in the exponent plane}
\label{sec:exponent-monotonicity}

We establish the monotonicity of the multiplicity region
and the local bi-Lipschitz regularity of its boundary,
as asserted in Theorem~\ref{thm:double}. The threshold
asymptotics are derived in
Section~\ref{sec:double-exact-multiplicity}.

The nonuniqueness result of D\'avila, del Pino and
Guerra~\cite{DDG2013} supplies examples of subcritical
exponents for which $\mathcal M$ is nonempty.
The transversality argument developed below is needed
to control the dependence of multiplicity on both
exponents and to identify its boundary.

\subsection{Monotonicity with respect to the exponents}

For $(q,p)\in\mathcal Q$, set
\[
 g_{q,p}(t)=|t|^{q-2}t+|t|^{p-2}t,
\]
and denote by $(u_a,\ell(a;q,p))$ the corresponding pair
in Theorem~\ref{th:graph}. Recall that
\[
 \mathcal M=\bigl\{(q,p)\in\mathcal Q:
                  n_0(\lambda)>1
                  \text{ for some }\lambda>0\bigr\}.
\]
By Proposition~\ref{lem:basic} and Theorem~\ref{th:graph},
$\ell$ is jointly real analytic on $(0,\infty)\times\mathcal Q$,
and
\[
 \lim_{a\downarrow0}\ell(a;q,p)=0,\qquad
 \lim_{a\to\infty}\ell(a;q,p)=\infty.
\]
Moreover, for every compact subset $\mathcal K$ of $\mathcal Q$,
there exist $0<a_-<a_+<\infty$ such that
\begin{equation}\label{eq:exponent-endpoint-slopes}
 \partial_a\ell(a;q,p)>0
 \quad\text{for all }(q,p)\in\mathcal K,\quad
 a\in(0,a_-)\cup(a_+,\infty).
\end{equation}
Indeed, for any sequence $(q_k,p_k)\to(q,p)$ in $\mathcal Q$,
\[
 \frac{g_{q_k,p_k}(a_kt)}{g_{q_k,p_k}(a_k)}
 \rightarrow
 \begin{cases}
 |t|^{q-2}t,& a_k\to0,\\
 |t|^{p-2}t,& a_k\to\infty
 \end{cases}
 \quad\text{in }C^1_{\rm loc}(\R).
\]
Thus \eqref{eq:exponent-endpoint-slopes} follows from
the rescaling and spectral limit in Lemma~\ref{lem:pure-power-spectral-limit},
together with Theorem~\ref{th:graph}~\textup{(ii)}.

\begin{lemma}\label{lem:exponent-transversality}
Let $(a,q,p)\in(0,\infty)\times\mathcal Q$ satisfy
\[
 \partial_a\ell(a;q,p)
 =\partial_{aa}\ell(a;q,p)=0.
\]
Then
\begin{equation}\label{eq:exponent-transversality}
 \partial_{ap}\ell(a;q,p)<0<
 \partial_{aq}\ell(a;q,p).
\end{equation}
\end{lemma}

\begin{proof}
Retain the notation of
Lemma~\ref{lem:modified-variation} with
$n=2$, $(p_1,p_2)=(q,p)$ and $b_1=b_2=1$.
Throughout the proof, integrals without specified
limits are taken over $(0,\infty)$ with respect to
$r^2\,\mathrm dr$.

By \eqref{eq:critical-modified-moments},
\[
 A(2)=0,\qquad
 A(q)+A(p)=0,\qquad
 (q-2)A(q)+(p-2)A(p)=0.
\]
Since $2<q<p$, we have
\[
 A(2)=A(q)=A(p)=0.
\]
By Lemma~\ref{lem:modified-variation},
these are the only zeros of $A$ in $(1,\infty)$,
and all are simple. Moreover, $A(t)>0$ for all
sufficiently large $t$. Consequently,
\begin{equation}\label{eq:exponent-moment-derivatives}
 A'(q)<0<A'(p).
\end{equation}

Applying Lemma~\ref{lem:mixed-variation} with
$g_j(t)=t^{j-1}\ln t$, we obtain
\begin{equation}\label{eq:exponent-mixed-moment}
 (\partial_{aj}\ell)\int u\phi=A'(j),\qquad j=q,p.
\end{equation}
Since $\int u\phi<0$ by the proof of
Lemma~\ref{lem:modified-variation},
\eqref{eq:exponent-moment-derivatives} and
\eqref{eq:exponent-mixed-moment} imply
\[
 \partial_{ap}\ell<0<\partial_{aq}\ell.
\]
\end{proof}

\begin{proposition}\label{prop:exponent-monotonicity}
The set $\mathcal M$ is open in $\mathcal Q$ and satisfies
\begin{equation}\label{eq:exponent-monotonicity}
 (q,p)\in\mathcal M,\qquad
 2<\widetilde q\le q<p\le\widetilde p<6
 \quad\Rightarrow\quad
 (\widetilde q,\widetilde p)\in\mathcal M.
\end{equation}
For each $(q,p)\in\mathcal M$, there exists a nonempty
open interval of frequencies such that, for every
$\lambda$ in this interval, there are at least three
radially nondegenerate positive radial solutions
$u_\lambda^{\rm low}$, $u_\lambda^{\rm mid}$ and
$u_\lambda^{\rm high}$ satisfying
\[
 \begin{gathered}
 u_\lambda^{\rm low}(0)<u_\lambda^{\rm mid}(0)
                         <u_\lambda^{\rm high}(0),\\
 m_{\rm rad}(u_\lambda^{\rm low})
 =m_{\rm rad}(u_\lambda^{\rm high})=1,\qquad
 m_{\rm rad}(u_\lambda^{\rm mid})=2.
 \end{gathered}
\]
If $(q,p)\in\operatorname{int}_{\mathcal Q}
(\mathcal Q\setminus\mathcal M)$, then
\[
 \partial_a\ell(a;q,p)>0
 \qquad\text{for all }a>0.
\]
If $(q,p)\in\partial_{\mathcal Q}\mathcal M$,
then $\ell(\cdot;q,p)$ is strictly increasing and
has a finite nonempty set of stationary points.

Moreover, for every
$(q_*,p_*)\in\partial_{\mathcal Q}\mathcal M$,
there exist an open neighborhood $U$ of $(q_*,p_*)$
and a strictly increasing bi-Lipschitz function
$\gamma$ defined on a neighborhood of $q_*$ such that
\[
 \gamma(q_*)=p_*,\qquad
 \mathcal M\cap U
 =\{(q,p)\in U:p>\gamma(q)\}.
\]
\end{proposition}

\begin{proof}
By the analyticity of $\ell$ and its endpoint limits,
\begin{equation}\label{eq:exponent-multiplicity-equivalence}
 (q,p)\in\mathcal M
 \quad\Longleftrightarrow\quad
 \partial_a\ell(a;q,p)<0
 \quad\text{for some }a>0.
\end{equation}
Indeed, if $\partial_a\ell\ge0$ on $(0,\infty)$,
then $\ell$ is strictly increasing. Conversely,
if $\partial_a\ell<0$ on some interval, then every
frequency in the image of this interval is attained
at least three times, by the endpoint limits of $\ell$.
In particular, $\mathcal M$ is open.

Suppose that $(q,p)\notin\mathcal M$ and
$\partial_a\ell(a;q,p)=0$ for some $a>0$.
Since $\partial_a\ell(\cdot;q,p)\ge0$, we have
$\partial_{aa}\ell(a;q,p)=0$. By
Lemma~\ref{lem:exponent-transversality},
\[
 \partial_{ap}\ell(a;q,p)<0,
\]
and hence
\[
 \partial_a\ell(a;q,p+\varepsilon)<0
 \qquad\text{for all sufficiently small }\varepsilon>0.
\]
Thus $(q,p)\in\partial_{\mathcal Q}\mathcal M$.

Conversely, let
$(q_*,p_*)\in\partial_{\mathcal Q}\mathcal M$.
Then $\partial_a\ell(\cdot;q_*,p_*)\ge0$.
By \eqref{eq:exponent-endpoint-slopes} and continuity,
the set
\[
 \mathcal Z_*=
 \{a>0:\partial_a\ell(a;q_*,p_*)=0\}
\]
is nonempty and compact. By analyticity,
$\mathcal Z_*$ is finite.
Write $\mathcal Z_*=\{a_1,\ldots,a_k\}$.
Since
\[
 \partial_a\ell(a_i;q_*,p_*)
 =\partial_{aa}\ell(a_i;q_*,p_*)=0,
\]
Lemma~\ref{lem:exponent-transversality} implies
\[
 \partial_{ap}\ell(a_i;q_*,p_*)<0
 <\partial_{aq}\ell(a_i;q_*,p_*).
\]
By the implicit function theorem, there exists a
real analytic function $P_i$ defined near $(a_i,q_*)$
such that
\[
 \partial_a\ell(a;q,P_i(a,q))=0,\qquad
 P_i(a_i,q_*)=p_*.
\]
Moreover,
\[
 \partial_qP_i(a,q)
 =-\frac{\partial_{aq}\ell(a;q,P_i(a,q))}
         {\partial_{ap}\ell(a;q,P_i(a,q))}>0.
\]

Choose pairwise disjoint compact intervals $I_i$
with $a_i\in\operatorname{int}I_i$ and a neighborhood
$J$ of $q_*$ such that each $P_i$ is defined on
$I_i\times J$ and
\[
 0<c\le\partial_qP_i(a,q)\le C
 \qquad
 \text{for }(a,q)\in I_i\times J,\quad 1\le i\le k,
\]
for some constants $c,C>0$.
After shrinking these neighborhoods, the strict
negativity of $\partial_{ap}\ell$ implies
\[
 \partial_a\ell(a;q,p)<0
 \quad\Longleftrightarrow\quad
 p>P_i(a,q)
 \qquad(a\in I_i)
\]
for $(q,p)$ sufficiently close to $(q_*,p_*)$.
By \eqref{eq:exponent-endpoint-slopes} and compactness,
\[
 \partial_a\ell(a;q,p)>0
 \qquad
 \text{for }a\in(0,\infty)\setminus\bigcup_{i=1}^k I_i
\]
in a neighborhood of $(q_*,p_*)$.

Define
\[
 \gamma(q)=\min_{1\le i\le k}\min_{a\in I_i}P_i(a,q),
 \qquad q\in J.
\]
By \eqref{eq:exponent-multiplicity-equivalence},
\[
 (q,p)\in\mathcal M
 \quad\Longleftrightarrow\quad p>\gamma(q)
\]
locally near $(q_*,p_*)$, with $\gamma(q_*)=p_*$.
Furthermore, for $q_1,q_2\in J$ with $q_1<q_2$,
\[
 c(q_2-q_1)
 \le P_i(a,q_2)-P_i(a,q_1)
 \le C(q_2-q_1)
\]
for every $a\in I_i$ and $1\le i\le k$.
Taking minima, we obtain
\[
 c(q_2-q_1)
 \le\gamma(q_2)-\gamma(q_1)
 \le C(q_2-q_1).
\]
Thus $\gamma$ is strictly increasing and bi-Lipschitz.

For fixed $q\in(2,6)$, every nonempty connected
component of
\[
 \{p\in(q,6):(q,p)\in\mathcal M\}
\]
has right endpoint $6$. Otherwise, its right endpoint
would contradict the local characterization
$p>\gamma(q)$ established above.
Similarly, for fixed $p\in(2,6)$, every nonempty
connected component of
\[
 \{q\in(2,p):(q,p)\in\mathcal M\}
\]
has left endpoint $2$, by the strict monotonicity
of $\gamma$. This proves
\eqref{eq:exponent-monotonicity}.

Finally, let $(q,p)\in\mathcal M$.
By \eqref{eq:exponent-multiplicity-equivalence},
there exists an interval $(a_-,a_+)$ on which
$\partial_a\ell<0$.
Since $\ell$ has finitely many critical values by
Theorem~\ref{th:graph}, there exists a nonempty
open interval
\[
 \mathcal I\subset
 \bigl(\ell(a_+;q,p),\ell(a_-;q,p)\bigr)
\]
consisting of regular values of $\ell(\cdot;q,p)$.
For each $\lambda\in\mathcal I$, let
$a_{\rm low}$ and $a_{\rm high}$ be the smallest
and largest roots of $\ell(a;q,p)=\lambda$,
respectively, and let $a_{\rm mid}\in(a_-,a_+)$
be the unique root in this interval.
By the endpoint limits of $\ell$,
\[
 a_{\rm low}<a_{\rm mid}<a_{\rm high},
\]
and
\[
 \partial_a\ell(a_{\rm low};q,p)>0,\qquad
 \partial_a\ell(a_{\rm mid};q,p)<0,\qquad
 \partial_a\ell(a_{\rm high};q,p)>0.
\]
The radial nondegeneracy and the asserted Morse
indices follow from Theorem~\ref{th:graph}~(ii).
\end{proof}

\subsection{A uniform uniqueness region}

\begin{lemma}\label{lem:double-uniform-uniqueness}
For $2<q<p\le4$, we have
\[
 \partial_a\ell(a;q,p)>0
 \qquad\text{for all }a>0.
\]
In particular, $(q,p)\notin\mathcal M$.
\end{lemma}

\begin{proof}
Fix $a>0$ and retain the notation of the proof of
Theorem~\ref{th:graph}. In particular,
\[
 \begin{gathered}
 h(t)=t^{q-2}+t^{p-2},\qquad B(t)=th'(t),\\
 F_0(t)=4(h(t)-\lambda)-B(t),\\
 \beta=3-H_0=\frac{rf(u)}{z},\qquad
 D=3\omega-H_0>0.
 \end{gathered}
\]
By Lemma~\ref{lem:radial_profile_monotonicity},
$H_0>\omega$. Setting $G=r^{1/2}u$, we infer from
\eqref{eq:general-LG} that
\begin{equation}\label{eq:double-uniform-supersolution}
 \frac{\mathcal LG}{G}
 =2\beta D-r^2F_0(u)
 =r^2B(u)-2\beta(H_0-\omega).
\end{equation}
Hence $\mathcal LG>0$ wherever $\beta\le0$ or
$F_0(u)\le0$.

We claim that $F_0(a)>0$. Otherwise, the strict
monotonicity of $F_0$ and $u(r)<a$ imply that
$F_0(u(r))<0$ for all $r>0$.
Since $\beta-\omega\to3$ as $r\downarrow0$,
\eqref{eq:general-D-dot} yields
\[
 \dot D=r^2F_0(u)-(\beta-\omega)D<0
\]
for all sufficiently small $r>0$, contradicting
$D>0$ and $\lim_{r\downarrow0}D(r)=0$.
Since $F_0$ is strictly increasing, $u$ is strictly
decreasing and $F_0(0)=-4\lambda<0$, there exists
a unique $R_0>0$ such that
\[
 \{r>0:F_0(u(r))>0\}=(0,R_0).
\]

On $(0,R_0)$, the inequality $F_0(u)>0$ implies
$h(u)-\lambda>0$, and hence $\beta>0$. Set
\[
 j=\frac{F_0(u)}{h(u)-\lambda},\qquad
 c=\frac{uF_0'(u)}{F_0(u)},\qquad
 \Gamma=\frac{r^2F_0(u)}{\beta D}
        =\frac{j\omega}{D}.
\]
By the definition of $F_0$, we have $0<j<4$.
Since $2<q<p\le4$,
\[
 uF_0'(u)
 =\sum_{\sigma\in\{q,p\}}
   (\sigma-2)(6-\sigma)u^{\sigma-2}
 \ge2B(u).
\]
It follows that
\[
 cj\ge\frac{2B(u)}{h(u)-\lambda}=2(4-j).
\]
By \eqref{eq:general-profile-system} and
\eqref{eq:general-D-dot},
\[
 \frac{\dot\beta}{\beta}
 =-2\omega+(\Gamma-1)D,\qquad
 \frac{\dot D}{D}
 =\omega+(\Gamma-1)\beta.
\]
Consequently,
\begin{equation}\label{eq:double-uniform-ratio}
 \frac{\dot\Gamma}{\Gamma}
 =2-c\omega-\frac{\dot\beta}{\beta}
                  -\frac{\dot D}{D}
 =2+(1-c)\omega-(\Gamma-1)(\beta+D).
\end{equation}

As $r\downarrow0$, the regular expansions at the origin yield
\[
 \beta=3+O(r^2),\qquad
 \omega=O(r^2),\qquad D=O(r^2).
\]
By \eqref{eq:general-D-dot},
\[
 (r^3D)'=r^2(\dot D+3D)
        =r^4F_0(a)+O(r^6).
\]
Integrating from $0$ to $r$, we obtain
\[
 D(r)=\frac{F_0(a)}5r^2+O(r^4).
\]
Since $F_0(a)>0$, it follows that
\[
 \lim_{r\downarrow0}\Gamma(r)=\frac53.
\]

We claim that $\Gamma<2$ on $(0,R_0)$.
Otherwise, let $r_*\in(0,R_0)$ be the first point
such that $\Gamma(r_*)=2$. At $r_*$,
\[
 \dot\Gamma\ge0,\qquad
 D=\frac{j\omega}{2},\qquad
 \beta=3-(3-j/2)\omega>0.
\]
By \eqref{eq:double-uniform-ratio},
\[
 \frac{\dot\Gamma}{\Gamma}
 =-1+(4-c-j)\omega.
\]
Since $cj\ge2(4-j)$ and $0<j<4$, we have
\[
 4-c-j
 \le\frac{(4-j)(j-2)}{j}
 <\frac{3-j/2}{3},
\]
where the strict inequality follows from
\[
 j(3-j/2)-3(4-j)(j-2)
 =\frac52(j-3)^2+\frac32>0.
\]
Therefore,
\[
 \frac{\dot\Gamma}{\Gamma}
 <-1+\frac{(3-j/2)\omega}{3}
 =-\frac{\beta}{3}<0,
\]
contrary to $\dot\Gamma(r_*)\ge0$. Thus $\Gamma<2$ on $(0,R_0)$. By
\eqref{eq:double-uniform-supersolution},
\[
 \frac{\mathcal LG}{G}
 =\beta D(2-\Gamma)>0
 \qquad\text{on }(0,R_0).
\]
Together with the positivity established on $[R_0,\infty)$,
this implies that $\mathcal LG>0$ on $(0,\infty)$.

By regularity at the origin and exponential decay at
infinity, $G=r^{1/2}u$ satisfies the hypotheses of
Lemma~\ref{lem:wr}. That lemma implies
\[
 m_{\rm rad}(u)=1,\qquad
 \nu(u)=0,\qquad
 \partial_a\ell(a;q,p)>0.
\]
\end{proof}

\subsection{Existence and regularity of the threshold}

\begin{proof}[Proof of Theorem~\ref{thm:double} \textup{(i)--(ii)} and preparation for the asymptotics]
The proof includes two steps.

\medskip
\textit{Step 1: Existence and regularity of the threshold}

By Theorem~\ref{thm:uniqueness}~\textup{(i)},
\[
 \partial_a\ell(a;q,p)>0
 \qquad\text{for all }a>0,\quad 4\le q<p<6.
\]
For each $q\in(2,4)$,
Theorem~\ref{th:critical-frequency-subquartic} implies
\[
 \lim_{a\to\infty}\ell(a;q,6)=0.
\]
Since $\ell(a;q,6)>0$ for all $a>0$, there exists
$a_q>0$ such that
\[
 \partial_a\ell(a_q;q,6)<0.
\]
By the local analytic dependence at $p=6$ established
in Section~\ref{sec:critical-doublepower}, this inequality
persists for $p<6$ sufficiently close to $6$. In particular,
$(q,p)\in\mathcal M$ for such $p$.

For $q\in(2,4)$, define
\[
 p_c(q)=\inf\{p\in(q,6):(q,p)\in\mathcal M\}.
\]
By Lemma~\ref{lem:double-uniform-uniqueness},
\[
 4\le p_c(q)<6.
\]
Since $\mathcal M$ is open and satisfies
\eqref{eq:exponent-monotonicity},
\begin{equation}\label{eq:double-multiplicity-region}
 \mathcal M=
 \bigl\{(q,p)\in\mathcal Q:
        2<q<4,\ p>p_c(q)\bigr\}.
\end{equation}
In particular,
\[
 \bigl\{(q,p_c(q)):2<q<4\bigr\}
 \subset\partial_{\mathcal Q}\mathcal M.
\]
The local characterization of
$\partial_{\mathcal Q}\mathcal M$ in
Proposition~\ref{prop:exponent-monotonicity}
implies that $p_c$ is strictly increasing and locally
bi-Lipschitz on $(2,4)$. Consequently,
\[
 p_0:=\lim_{q\downarrow2}p_c(q)\ge4.
\]

We next prove that
\[
 \lim_{q\uparrow4}p_c(q)=6.
\]
Suppose otherwise and choose
\[
 \lim_{q\uparrow4}p_c(q)<p<6.
\]
By Theorem~\ref{thm:uniqueness}~\textup{(i)},
$\partial_a\ell(a;4,p)>0$ for all $a>0$.
Proposition~\ref{prop:exponent-monotonicity}
therefore implies
\[
 (4,p)\in\operatorname{int}_{\mathcal Q}
              (\mathcal Q\setminus\mathcal M).
\]
On the other hand, by
\eqref{eq:double-multiplicity-region},
$(q,p)\in\mathcal M$ for all $q\in(2,4)$ sufficiently
close to $4$, a contradiction.

By Proposition~\ref{prop:exponent-monotonicity},
for $2<q<4$ and $p<p_c(q)$, the frequency function
satisfies $\partial_a\ell(a;q,p)>0$ for all $a>0$,
whereas for $p=p_c(q)$ it is strictly increasing
and has a finite nonempty set of stationary points.
Since
\[
 \lim_{a\downarrow0}\ell(a;q,p)=0,\qquad
 \lim_{a\to\infty}\ell(a;q,p)=\infty,
\]
the positive radial solution is unique at every
positive frequency in both cases.
The nondegeneracy and Morse index assertions follow
from Theorem~\ref{th:graph}~\textup{(ii)}.

For $(q,p)\in\mathcal M$, the multiplicity,
nondegeneracy and Morse index assertions follow
directly from Proposition~\ref{prop:exponent-monotonicity}.
This proves \textup{(i)} and \textup{(ii)}.

\medskip
\textit{Step 2: Divergence of the stationary central values}

Set
\[
 e=4-q,\qquad d_c(e)=6-p_c(4-e).
\]
By Step~1, $d_c(e)>0$ and $d_c(e)\to0$ as $e\downarrow0$.
By Proposition~\ref{prop:exponent-monotonicity},
\[
 \partial_a\ell(a;4-e,6-d_c(e))\ge0
 \qquad\text{for all }a>0,
\]
and there exists $a_e>0$ such that
\[
 \partial_a\ell(a_e;4-e,6-d_c(e))=0.
\]

We claim that $a_e\to\infty$ as $e\downarrow0$.
By Theorem~\ref{th:free7},
\[
 \partial_a\ell(a;4,6)>0
 \qquad\text{for all }a>0.
\]
By the compact-height convergence established in
Section~\ref{sec:critical-doublepower},
the slope remains positive on every compact height
interval for $(q,p)$ sufficiently close to $(4,6)$,
with $p\le6$.
Moreover, the rescaling, compactness and spectral
perturbation argument used in the proof of
\eqref{eq:exponent-endpoint-slopes} yields
\[
 \partial_a\ell(a;q,p)>0
\]
for all sufficiently small $a>0$, uniformly for
$(q,p)$ near $(4,6)$ with $p\le6$.
Indeed, the normalized nonlinearities converge to
$t^3$ in $C^1_{\rm loc}(\R)$ as $a\downarrow0$
and $(q,p)\to(4,6)$.
Thus $a_e$ cannot accumulate at zero, and hence
\[
 a_e\to\infty,\qquad
 \eta_e:=a_e^{q-p_c(q)}\to0
 \qquad\text{as }e\downarrow0.
\]

The asymptotic formula for $p_c$ will be proved
together with Theorem~\ref{thm:doublepertubation} in
Section~\ref{sec:double-exact-multiplicity}.
\end{proof}

\section{Exact multiplicity near the critical exponent pair}
\label{sec:double-exact-multiplicity}

We complete the proof of Theorem~\ref{thm:double}
and prove Theorem~\ref{thm:doublepertubation}.
Retain the rescaling of Section~\ref{sec:critical-doublepower}
and set
\[
 \mathscr S(\eta,d,e)=\eta\partial_\eta\tau-\alpha\tau,
 \qquad \alpha=\frac{p-2}{2(p-q)}.
\]
Since $\sqrt{\ell(a;q,p)}=\eta^{-\alpha}\tau$ and
$\eta=a^{q-p}$, the chain rule shows that
\begin{equation}\label{eq:exact-multiplicity-slope}
 \operatorname{sgn}\partial_a\ell(a;q,p)
 =-\operatorname{sgn}\mathscr S(\eta,d,e).
\end{equation}

\begin{proof}[Proof of the asymptotic formula in Theorem~\ref{thm:double}
and of Theorem~\ref{thm:doublepertubation}] 
We divide the proof into four steps.

\medskip
\textit{Step 1: The turning set}

Set $t=\ln\eta$, with $\partial_t$ taken at fixed $(d,e)$
and $\partial_d$ at fixed $(\eta,e)$.
Writing
\[
 \tau=c_q\eta+c_*d+\chi E_*,
 \qquad E_*=k_*-(1-\rho)c_q-\rho c_*,
\]
we have $\mathscr D_\chi^i\partial_\rho^j\partial_q^h E_*
=O(\chi^{3/4})$ for $i+j+h\le4$, by
Lemma~\ref{lem:double-subcritical-matching}.
Using the identities
\[
 \partial_t=(1-\rho)(\mathscr D_\chi-\rho\partial_\rho),
 \qquad
 \partial_d=\chi^{-1}
 (\mathscr D_\chi+(1-\rho)\partial_\rho),
\]
we obtain
\[
 \partial_d\tau-c_*
 =E_*+\mathscr D_\chi E_*+(1-\rho)\partial_\rho E_*.
\]
All coefficients of $\partial_t$ in the above
operator representation, together with their iterated
derivatives, are uniformly bounded for $0\le\rho<1$.
Consequently,
\[
 \partial_t^j\tau=O(\chi),\qquad
 \partial_t^j\bigl(\partial_d\tau-c_*\bigr)
 =O(\chi^{3/4}),\qquad 0\le j\le3.
\]
Since $\alpha$ is independent of $\eta$ and
$\partial_d\alpha$ is bounded, the identity
\[
 \partial_d\mathscr S
 =\partial_t\partial_d\tau-\alpha\partial_d\tau
                  -(\partial_d\alpha)\tau
\]
yields
\begin{equation}\label{eq:double-higher-transversality}
 \partial_t^j\bigl(\partial_d\mathscr S+\alpha c_*\bigr)
 =O(\chi^{3/4}),\qquad 0\le j\le2.
\end{equation}
In particular, for some $d_0,\eta_0,e_0>0$,
\[
 \partial_d\mathscr S\le-\frac{c_*}{2}
 \qquad
 (0\le d\le d_0,\ 0<\eta\le\eta_0,\ 0<e<e_0).
\]

For $d=0$, substituting the differentiated estimates
\eqref{eq:critical-sharp-expansion} into
\[
 \mathscr S(\eta,0,e)
 =\eta\left(\frac{e}{2+e}k+\partial_t k\right)
\]
yields, for $j=0,1,2$,
\begin{equation}\label{eq:double-higher-critical-slope}
 \partial_t^j\mathscr S(\eta,0,e)
 =\kappa_b\eta
 \left(\frac e2-12\cdot2^j\eta L_\eta
             +O(e^2+\eta+e\eta^{3/4})\right),
\end{equation}
where we have used $c_q=\kappa_b+O(e)$ and
$e\eta L_\eta=O(e\eta^{3/4})$. In particular,
the remainder in parentheses is
$o(e+\eta L_\eta)$ as $e+\eta\to0$.

Take $\eta_0<1$ sufficiently small.
For $(q,p)$ in a sufficiently small neighborhood of
$(4,6)$ with $p\le6$, we have $p-q\ge1$.
Thus $\eta=a^{q-p}\ge\eta_0$ implies
$a\le A_0:=\eta_0^{-1}$. By the uniform small-height
positivity of $\partial_a\ell$ proved in Step~2 of
the proof of Theorem~\ref{thm:double}, and by the
compact-height convergence of $\partial_a\ell(\cdot;q,p)$
to $\partial_a\ell(\cdot;4,6)>0$ established in
Section~\ref{sec:critical-doublepower} (see \eqref{eq:compact-height-convergence}), decreasing
$d_0$ and $e_0$ if necessary
yields
\[
 \partial_a\ell(a;q,p)>0
 \qquad\text{whenever }\eta\ge\eta_0,
 \quad 0\le d\le d_0,\quad 0<e<e_0.
\]
Thus every stationary point is represented by a zero
of $\mathscr S$ with $0<\eta<\eta_0$.

By Lemma~\ref{lem:critical-unique-maximum}, at $d=0$
there exists a unique zero $\eta_*(e)\in(0,\eta_0)$
of $\mathscr S$, and
\[
 \begin{cases}
 \mathscr S(\eta,0,e)>0,&0<\eta<\eta_*(e),\\
 \mathscr S(\eta,0,e)<0,&\eta_*(e)<\eta\le\eta_0.
 \end{cases}
\]
Moreover, $\eta_*(e)\to0$ as $e\downarrow0$.
For $0<\eta<\eta_*(e)$,
\eqref{eq:double-higher-critical-slope} implies
\[
 \eta L_\eta=O(e),\qquad
 0<\mathscr S(\eta,0,e)\le Ce\eta,
\]
uniformly on this interval.
Together with \eqref{eq:double-higher-transversality},
this implies that $\mathscr S(\eta,d,e)=0$ admits a
unique solution $d=\Delta_e(\eta)$ in $(0,d_0)$, with
\[
 0<\Delta_e(\eta)\le C e\eta.
\]
Indeed, $\mathscr S(\eta,d,e)$ is strictly decreasing
in $d$ and is negative at $d=C_1 e\eta$ for a sufficiently
large fixed $C_1$. By the implicit function theorem,
$\Delta_e$ is of class $C^2$ on $(0,\eta_*(e))$.
It extends continuously to the endpoints, with
\[
 \Delta_e(0)=\Delta_e(\eta_*(e))=0.
\]
The first equality follows from $\Delta_e(\eta)\le Ce\eta$,
and the second from
$\Delta_e(\eta)\le 2\mathscr S(\eta,0,e)/c_*$.
For $\eta\ge\eta_*(e)$, within the matching range,
$\mathscr S(\eta,d,e)<0$ whenever $d>0$.
Thus all the zeros of $\mathscr S$ for $0<d<d_0$
lie on the graph of $\Delta_e$.

\medskip
\textit{Step 2: Uniqueness of the maximum of $\Delta_e$}

Along $d=\Delta_e(\eta)$, we have
\[
 d=O(e\eta),\qquad
 \chi\asymp\eta,\qquad
 \eta L_\eta=O(e).
\]
Since $\eta_*(e)\to0$ as $e\downarrow0$, these estimates
imply
\[
 \eta=o(e),\qquad
 d\chi^{3/4}=o(e\eta),
\]
uniformly for $0<\eta<\eta_*(e)$.
Integrating \eqref{eq:double-higher-transversality}
with respect to $d$ and using
\eqref{eq:double-higher-critical-slope}, we obtain
\begin{equation}\label{eq:double-turning-derivatives}
 \partial_t^j\mathscr S(\eta,\Delta_e(\eta),e)
 =\kappa_b\eta
 \left(\frac e2-12\cdot2^j\eta L_\eta+o(e)\right),
 \qquad j=1,2,
\end{equation}
uniformly for $0<\eta<\eta_*(e)$ as $e\downarrow0$.

Regarding $\Delta_e$ as a function of $t=\ln\eta$,
we infer from
$\mathscr S(\eta,\Delta_e(\eta),e)=0$ that
\[
 \partial_t\Delta_e
 =-\frac{\partial_t\mathscr S}{\partial_d\mathscr S}.
\]
In particular, at every critical point of $\Delta_e$,
$\partial_t\mathscr S=0$, and hence
\[
 \eta L_\eta=\frac{e}{48}(1+o(1))
\]
by \eqref{eq:double-turning-derivatives} with $j=1$.
The same estimate with $j=2$ yields
\[
 \partial_{tt}\mathscr S
 =-\frac{\kappa_b}{2}e\eta(1+o(1))<0.
\]
Since $\partial_d\mathscr S<0$, it follows that
\[
 \partial_{tt}\Delta_e
 =-\frac{\partial_{tt}\mathscr S}
         {\partial_d\mathscr S}<0
\]
at every critical point of $\Delta_e$, for all
sufficiently small $e>0$.

Since $\Delta_e>0$ in $(0,\eta_*(e))$ and
$\Delta_e(0)=\Delta_e(\eta_*(e))=0$, it attains
its maximum in the interior.
Moreover, every critical point is a strict local maximum,
and hence there exists a unique critical point
$\eta_c(e)\in(0,\eta_*(e))$. Consequently,
\[
 \begin{cases}
 \Delta_e'(\eta)>0,&0<\eta<\eta_c(e),\\
 \Delta_e'(\eta)<0,&\eta_c(e)<\eta<\eta_*(e).
 \end{cases}
\]

Set $d_c(e)=6-p_c(4-e)$. By
Step~1 of the proof of Theorem~\ref{thm:double} (i)--(ii),
we have $0<d_c(e)<d_0$
for sufficiently small $e>0$.
Moreover, Proposition~\ref{prop:exponent-monotonicity}
and \eqref{eq:exact-multiplicity-slope} imply that
\[
 \mathscr S(\eta,d_c(e),e)\le0
 \qquad\text{for all }\eta>0,
\]
with equality for some $\eta\in(0,\eta_*(e))$.
Since $\partial_d\mathscr S<0$ and
\[
 \mathscr S(\eta,\Delta_e(\eta),e)=0
 \qquad(0<\eta<\eta_*(e)),
\]
we have
\[
 \Delta_e(\eta)\le d_c(e)
 \qquad(0<\eta<\eta_*(e)),
\]
with equality at some point. Consequently,
\[
 \Delta_e(\eta_c(e))
 =\max_{0<\eta<\eta_*(e)}\Delta_e(\eta)
 =d_c(e).
\]

To obtain the threshold asymptotics, set $L_e=\ln(1/e)$.
The critical point identity established above yields
\[
 \eta_c L_{\eta_c}\sim\frac{e}{48},
 \qquad \eta_c\sim\frac{e}{48L_e}.
\]
The second equivalence follows by taking logarithms
in the first, which yields $L_{\eta_c}\sim L_e$.
Integrating \eqref{eq:double-higher-transversality}
in $d$ and using \eqref{eq:double-higher-critical-slope}
with $j=0$ at the point $(\eta_c,d_c(e),e)$, we obtain
\[
 (c_*+o(1))d_c(e)
 =\kappa_b\eta_c
     \left(\frac e2-12\eta_c L_{\eta_c}+o(e)\right).
\]
Consequently,
\[
 6-p_c(4-e)=d_c(e)
 \sim\frac{\kappa_b e^2}{192c_* L_e}
 =\frac{e^2}{16L_e},
 \qquad e\downarrow0.
\]

\medskip
\textit{Step 3: The stationary point on the threshold}

At $d=d_c(e)$, the uniqueness of the maximum of
$\Delta_e$ and Step~1 imply that $\mathscr S$ has exactly
one zero, namely $\eta_c(e)$, and at this point
\[
 \mathscr S=\partial_t\mathscr S=0,\qquad
 \partial_{tt}\mathscr S<0,\qquad
 \partial_d\mathscr S<0.
\]
Set $q=4-e$, $p=p_c(q)$ and
$a_c(q)=\eta_c(e)^{-1/(p-q)}$.
For fixed $(q,p)$ the exact derivative identity is
\[
 \partial_a\ell=-C(a;q,p)\mathscr S,
 \qquad
 C(a;q,p)=\frac{2(p-q)}a\sqrt{\ell(a;q,p)}\,
               \eta^{-\alpha}>0 .
\]
Since $\partial_a t=-(p-q)/a$, the identities at
$\eta_c$ imply
\[
 \ell_a(a_c;q,p)=\ell_{aa}(a_c;q,p)=0,\qquad
 \ell_{aaa}(a_c;q,p)
 =-C(a_c;q,p)\frac{(p-q)^2}{a_c^2}
                \partial_{tt}\mathscr S>0.
\]
At fixed $(a,q)$, we have $\partial_p d=-1$ and
$\partial_p t=-\ln a$. Since $\mathscr S=\partial_t\mathscr S=0$
at the critical point, differentiation of the exact
identity for $\ell_a$ with respect to $p$ gives
\[
 \ell_{ap}(a_c;q,p)
 =C(a_c;q,p)\bigl(
 \partial_d\mathscr S+\ln a_c\,\partial_t\mathscr S\bigr)
 =C(a_c;q,p)\partial_d\mathscr S<0.
\]
For positive $\eta$ and $d$ in the subcritical exponent
range, the function $\mathscr S$ is jointly real analytic
by the joint analyticity of $\ell(a;q,p)$ and the
rescaling in Section~\ref{sec:critical-doublepower}.
The Jacobian of $(\mathscr S,\partial_t\mathscr S)$
with respect to $(d,t)$ at $(d_c,\ln\eta_c,e)$ has
determinant
\[
 \partial_d\mathscr S\,\partial_{tt}\mathscr S\ne0.
\]
The analytic implicit function theorem, together with
the uniqueness established in Step~2, implies that
$d_c(e)$ and $\eta_c(e)$ are real analytic for all
sufficiently small $e>0$. Hence $p_c(q)$ and $a_c(q)$
are real analytic on $(4-\delta,4)$, after decreasing
$\delta$ if necessary. Moreover, since
$p-q=2+e-d_c(e)$ and
$(e-d_c(e))\ln(1/\eta_c)\to0$, we obtain
\[
 a_c(q)^2=\eta_c^{-2/(2+e-d_c(e))}
 \sim\eta_c^{-1}
 \sim\frac{48}{e}\ln\frac1e.
\]
By Theorem~\ref{thm:double} (i), the frequency function
is strictly increasing on the threshold. The unique
stationary point is radially degenerate with Morse
index one, and all other solutions are nondegenerate
with Morse index one by Theorem~\ref{th:graph} (ii).
This proves Theorem~\ref{thm:doublepertubation} (a).

\medskip
\textit{Step 4: Exact multiplicity and Morse indices above the threshold}

Let $0<e<e_0$ and $0<d<d_c(e)$, or equivalently
$4-e_0<q<4$ and $p_c(q)<p<6$.
By Step~2, the equation $\Delta_e(\eta)=d$ has
exactly two solutions $\eta_-<\eta_+$.
Since $\partial_d\mathscr S<0$ in the matching
range, Step~1 implies that
\[
 \begin{cases}
 \mathscr S(\eta,d,e)>0,&\eta_-<\eta<\eta_+,\\
 \mathscr S(\eta,d,e)<0,
   &\eta\in(0,\eta_-)\cup(\eta_+,\infty).
 \end{cases}
\]
Moreover,
\[
 \partial_\eta\mathscr S(\eta_\pm,d,e)
 =-\partial_d\mathscr S(\eta_\pm,d,e)
                     \Delta_e'(\eta_\pm)\ne0.
\]
Thus $\eta_-$ and $\eta_+$ are simple zeros of
$\mathscr S(\cdot,d,e)$.

Set
\[
 a_{\max}=\eta_+^{-1/(p-q)},\qquad
 a_{\min}=\eta_-^{-1/(p-q)}.
\]
By \eqref{eq:exact-multiplicity-slope}, these are
the only stationary points of $\ell(\cdot;q,p)$,
and
\[
 \begin{cases}
 \partial_a\ell(a;q,p)>0,
   &a\in(0,a_{\max})\cup(a_{\min},\infty),\\
 \partial_a\ell(a;q,p)<0,
   &a\in(a_{\max},a_{\min}).
 \end{cases}
\]
Moreover, the simplicity of $\eta_\pm$ implies
\[
 \partial_{aa}\ell(a_{\max};q,p)<0,\qquad
 \partial_{aa}\ell(a_{\min};q,p)>0.
\]
Define
\[
 \lambda_0=\ell(a_{\min};q,p),\qquad
 \lambda_1=\ell(a_{\max};q,p).
\]
Then $0<\lambda_0<\lambda_1<\infty$.
Since
\[
 \lim_{a\downarrow0}\ell(a;q,p)=0,\qquad
 \lim_{a\to\infty}\ell(a;q,p)=\infty,
\]
the above monotonicity yields
\[
 n_0(\lambda)=
 \begin{cases}
  1,&\lambda\in(0,\lambda_0)\cup(\lambda_1,\infty),\\
  2,&\lambda\in\{\lambda_0,\lambda_1\},\\
  3,&\lambda\in(\lambda_0,\lambda_1).
 \end{cases}
\]

By Theorem~\ref{th:graph}~\textup{(ii)},
\[
 (m_{\rm rad}(u_a),\nu(u_a))=
 \begin{cases}
  (1,0),&a\in(0,a_{\max})\cup(a_{\min},\infty),\\
  (1,1),&a\in\{a_{\max},a_{\min}\},\\
  (2,0),&a\in(a_{\max},a_{\min}).
 \end{cases}
\]
In particular, at $\lambda=\lambda_0$ and
$\lambda=\lambda_1$, the degenerate states are,
respectively, $u_{\lambda_0}^{\rm high}$ and
$u_{\lambda_1}^{\rm low}$.
The full Morse index and nondegeneracy assertions
follow from the spherical harmonic decomposition
\eqref{eq:full-kernel-decomposition}.
This completes the proof.
\end{proof}

\bigskip

\noindent \textbf{Statements and Declarations:} The authors have no relevant financial or non-financial interests to disclose.
\vskip0.1in
\noindent \textbf{Data availability:} Data sharing is not applicable to this article as no datasets were generated or analysed during the current study.
\vskip0.1in
\noindent \textbf{Acknowledgements:} This work is funded by National Key R\&D Program of China (Grant 2023YFA1010001), NSFC(12571123) and NSFC(12671139). It was completed when Song was visiting the Universit\'e Marie et Louis Pasteur, LmB (UMR 6623). Song is supported by the China Postdoctoral Science Foundation (2024T170452).
\vskip0.1in
\noindent\textbf{AI use declaration:} We provide the core ideas and proof framework. During the preparation process of the article, AI is used to assist in calculations, especially for some technical results. We wrote the paper, in which AI was used to improve language and expression, check the article to avoid errors. The authors assume full responsibility for the mathematical validity, accuracy, and integrity of the proofs.

\end{document}